\pdfoutput=1 % Fixes tikz issues on arXiv

\documentclass[a4paper, 11pt,reqno]{amsart}

\usepackage[top = 1in, bottom = 1in, left=1.25in, right=1.25in]{geometry}

\usepackage{amssymb,amsmath,amsthm,graphicx,xcolor,mathtools,mathrsfs,tabularx,bbm,tikz,url}
\usepackage{mathabx}\changenotsign
\usepackage{dsfont}
\usepackage[shortlabels]{enumitem}
\usepackage{lmodern}
\usepackage[babel]{microtype}
\usepackage[british]{babel}
\usepackage[utf8]{inputenc}
\allowdisplaybreaks
\def\RMlabel{\upshape(\Roman*)}

\def\rmlabel{\upshape({\kern-0.0833em\itshape\roman*\kern+0.0833em})}
\def\nlabel{\upshape(\kern-0.0833em{\itshape\arabic*}\kern0.0833em)}
\def\alabel{\upshape({\kern-0.0833em\itshape\alph*\kern0.0833em})}
\def\Alabel{\upshape({\kern-0.0833em\itshape\Alph*\kern0.1111em})}

\usepackage{scalerel}

\makeatletter
\newcommand{\overrighharpoonup}[1]{\ThisStyle{%
		\vbox {\m@th\ialign{##\crcr
				\rightharpoonupfill \crcr
				\noalign{\kern-\p@\nointerlineskip}
				$\hfil\SavedStyle#1\hfil$\crcr}}}}

\def\rightharpoonupfill{%
	$\SavedStyle\m@th\mkern+0.8mu\cleaders\hbox{$\shortbar\mkern-4mu$}\hfill\rightharpoonuptip\mkern+0.8mu$}

\def\rightharpoonuptip{%
	\raisebox{\z@}[2pt][1pt]{\scalebox{0.55}{$\SavedStyle\rightharpoonup$}}}

\def\shortbar{%
	\smash{\scalebox{0.55}{$\SavedStyle\relbar$}}}
\makeatother

\def\ssign{\textsection\nobreak\hspace{1pt plus 0.3pt}}
\makeatletter
\let\origsection=\section 
\def\mysection{\@mystartsection{section}{1}\z@{.7\linespacing\@plus\linespacing}{.5\linespacing}{\normalfont\scshape\centering\ssign}}
\def\section{\@ifstar{\origsection*}{\mysection}}
\def\appendix{\par\c@section\z@ \c@subsection\z@
		\let\sectionname\appendixname
		\let\section=\origsection
		\def\thesection{\@Alph\c@section}}
\def\@mystartsection#1#2#3#4#5#6{\if@noskipsec \leavevmode \fi
		\par \@tempskipa #4\relax
		\@afterindenttrue
		\ifdim \@tempskipa <\z@ \@tempskipa -\@tempskipa \@afterindentfalse\fi
		\if@nobreak \everypar{}\else
		\addpenalty\@secpenalty\addvspace\@tempskipa\fi
		\@dblarg{\@mysect{#1}{#2}{#3}{#4}{#5}{#6}}}
\def\@mysect#1#2#3#4#5#6[#7]#8{\edef\@toclevel{\ifnum#2=\@m 0\else\number#2\fi}\ifnum #2>\c@secnumdepth \let\@secnumber\@empty
		\else \@xp\let\@xp\@secnumber\csname the#1\endcsname\fi
		\@tempskipa #5\relax
		\ifnum #2>\c@secnumdepth
		\let\@svsec\@empty
		\else
		\refstepcounter{#1}\edef\@secnumpunct{\ifdim\@tempskipa>\z@ \@ifnotempty{#8}{\@nx\enspace}\else
				\@ifempty{#8}{.}{\@nx\enspace}\fi
			}\@ifempty{#8}{\ifnum #2=\tw@ \def\@secnumfont{\bfseries}\fi}{}\protected@edef\@svsec{\ifnum#2<\@m
				\@ifundefined{#1name}{}{\ignorespaces\csname #1name\endcsname\space
					}\fi
				\@seccntformat{#1}}\fi
		\ifdim \@tempskipa>\z@ \begingroup #6\relax
		\@hangfrom{\hskip #3\relax\@svsec}{\interlinepenalty\@M #8\par}\endgroup
		\ifnum#2>\@m \else \@tocwrite{#1}{#8}\fi
		\else
		\def\@svsechd{#6\hskip #3\@svsec
				\@ifnotempty{#8}{\ignorespaces#8\unskip
						\@addpunct.}\ifnum#2>\@m \else \@tocwrite{#1}{#8}\fi
			}\fi
		\global\@nobreaktrue
		\@xsect{#5}}
\makeatother
\usepackage{pgfplots}
\pgfplotsset{compat=1.15}
\usepackage{mathrsfs}
\usetikzlibrary{arrows}

\usetikzlibrary{arrows.meta,    % <---
	positioning,
	quotes}         % <--

\usepackage{setspace}
\def\rmlabel{\upshape({\itshape \roman*\,})}
\def\RMlabel{\upshape(\Roman*)}
\def\alabel{\upshape({\itshape \alph*\,})}
\def\Alabel{\upshape({\itshape \Alph*\,})}
\def\nlabel{\upshape({\itshape \arabic*\,})}
\let\setminus=\smallsetminus
\let\emptyset=\varnothing

\makeatletter
\def\moverlay{\mathpalette\mov@rlay}
\def\mov@rlay#1#2{\leavevmode\vtop{   \baselineskip\z@skip \lineskiplimit-\maxdimen
		\ialign{\hfil$\m@th#1##$\hfil\cr#2\crcr}}}
\newcommand{\charfusion}[3][\mathord]{
	#1{\ifx#1\mathop\vphantom{#2}\fi
		\mathpalette\mov@rlay{#2\cr#3}
	}
	\ifx#1\mathop\expandafter\displaylimits\fi}
\makeatother

\newcommand{\dcup}{\charfusion[\mathbin]{\cup}{\cdot}}
\newcommand{\bigdcup}{\charfusion[\mathop]{\bigcup}{\cdot}}

\usepackage{caption}
\usepackage{subcaption}
\usepackage[mathlines]{lineno}
\usepackage{etoolbox} %% <- for \pretocmd, \apptocmd and \patchcmd

\newcommand*\linenomathpatch[1]{%
	\expandafter\pretocmd\csname #1\endcsname {\linenomath}{}{}%
	\expandafter\pretocmd\csname #1*\endcsname{\linenomath}{}{}%
	\expandafter\apptocmd\csname end#1\endcsname {\endlinenomath}{}{}%
	\expandafter\apptocmd\csname end#1*\endcsname{\endlinenomath}{}{}%
}
\newcommand*\linenomathpatchAMS[1]{%
	\expandafter\pretocmd\csname #1\endcsname {\linenomathAMS}{}{}%
	\expandafter\pretocmd\csname #1*\endcsname{\linenomathAMS}{}{}%
	\expandafter\apptocmd\csname end#1\endcsname {\endlinenomath}{}{}%
	\expandafter\apptocmd\csname end#1*\endcsname{\endlinenomath}{}{}%
}

\expandafter\ifx\linenomath\linenomathWithnumbers
\let\linenomathAMS\linenomathWithnumbers
\patchcmd\linenomathAMS{\advance\postdisplaypenalty\linenopenalty}{}{}{}
\else
\let\linenomathAMS\linenomathNonumbers
\fi

\linenomathpatchAMS{gather}
\linenomathpatchAMS{multline}
\linenomathpatchAMS{align}
\linenomathpatchAMS{alignat}
\linenomathpatchAMS{flalign}
\linenomathpatch{equation}

\usepackage[colorinlistoftodos]{todonotes}
\usepackage{etoolbox}

\usepackage[backref, hypertexnames=false]{hyperref} 
\hypersetup{
	colorlinks,
	linkcolor={red!60!black},
	citecolor={green!60!black},
	urlcolor={blue!60!black}
}
\usepackage{cleveref}

\crefname{enumi}{part}{parts}
\Crefname{enumi}{Part}{Parts}

\theoremstyle{plain}
\newtheorem{theorem}{Theorem}[section]
\crefname{theorem}{Theorem}{Theorems}

\newtheorem{proposition}[theorem]{Proposition}
\crefname{proposition}{Proposition}{Propositions}

\newtheorem{corollary}[theorem]{Corollary}
\crefname{corollary}{Corollary}{Corollaries}

\newtheorem{lemma}[theorem]{Lemma}
\crefname{lemma}{Lemma}{Lemmata}
\newtheorem{conjecture}[theorem]{Conjecture}
\crefname{conjecture}{Conjecture}{Conjectures}

\crefname{problem}{Problem}{Problem}

\newtheorem{claim}[theorem]{Claim}
\crefname{claim}{Claim}{Claims}

\newtheorem{observation}[theorem]{Observation}
\crefname{observation}{Observation}{Observations}

\crefname{setup}{Setup}{Setups}

\newtheorem{fact}[theorem]{Fact}
\crefname{fact}{Fact}{Facts}

\crefname{algorithm}{Algorithm}{Algorithms}

\newtheorem{remark}[theorem]{Remark}
\crefname{remark}{Remark}{Remarks}

\crefname{example}{Example}{Examples}

\theoremstyle{definition}
\newtheorem{definition}[theorem]{Definition}
\crefname{definition}{Definition}{Definitions}

\crefname{construction}{Construction}{Constructions}

\crefname{question}{Question}{Questions}

\numberwithin{equation}{section}

\crefformat{section}{\S#2#1#3}
\crefformat{subsection}{\S#2#1#3}
\crefformat{subsubsection}{\S#2#1#3}
\crefrangeformat{section}{\S\S#3#1#4 to~#5#2#6}
\crefmultiformat{section}{\S\S#2#1#3}{ and~#2#1#3}{, #2#1#3}{ and~#2#1#3}

\crefname{appendix}{Appendix}{Appendix}

\crefname{figure}{Figure}{Figures}

\newcommand*{\settheoremreftype}[1]{%
	\AtBeginEnvironment{#1}{\crefalias{theorem}{#1}}}

\forcsvlist{\settheoremreftype}{%
	theorem,proposition,corollary,lemma,conjecture,problem,claim,observation,%
	setup,fact,algorithm,remark,example,definition,construction,question}
\newenvironment{proofclaim}[1][Proof of the claim]{\begin{proof}[#1]}{\end{proof}}
\def\COMMENT#1{}

\usepackage{comment}
\let\polishlcross=\l
\def\l{\ifmmode\ell\else\polishlcross\fi}
 
\newcommand{\es}{\emptyset}
\newcommand{\eps}{\varepsilon}
\renewcommand{\rho}{\varrho}
\newcommand{\sm}{\setminus}
\renewcommand{\subset}{\subseteq}

\newcommand{\NATS}{\mathbb{N}}
\newcommand{\NATSZ}{\mathbb{N}_0}
\newcommand{\INTS}{\mathbb{Z}}

\newcommand{\Prob}{\mathbb{P}}
\newcommand{\Exp}{\mathbb{E}}

\newcommand{\err}{\text{err}}
\newcommand{\change}{\text{ch}}

\newcommand{\inter}[1]{\mathring{#1}}

\def\qand{\quad\text{and}\quad}

\newcommand{\cB}{\mathcal{B}}
\newcommand{\cC}{\mathcal{C}}
\newcommand{\cD}{\mathcal{D}}

\newcommand{\cF}{\mathcal{F}}
\newcommand{\cG}{\mathcal{G}}
\newcommand{\cH}{\mathcal{H}}

\newcommand{\cL}{\mathcal{L}}
\newcommand{\cM}{\mathcal{M}}
\newcommand{\cN}{\mathcal{N}}

\newcommand{\cP}{\mathcal{P}}
\newcommand{\cQ}{\mathcal{Q}}
\newcommand{\cR}{\mathcal{R}}
\newcommand{\cS}{\mathcal{S}}
\newcommand{\cT}{\mathcal{T}}
\newcommand{\cU}{\mathcal{U}}
\newcommand{\cV}{\mathcal{V}}
\newcommand{\cW}{\mathcal{W}}
\newcommand{\cX}{\mathcal{X}}
\newcommand{\cY}{\mathcal{Y}}
\newcommand{\cZ}{\mathcal{Z}}

{}

\newcounter{propcounter}

\usepackage[mathscr]{eucal}

\newcommand{\fP}{\mathscr{P}}

\newcommand{\fW}{\mathscr{W}}

\newcommand{\fG}{\mathscr{G}}

\newcommand{\fC}{\mathscr{C}}

\newcommand{\cc}{\mathfrak c}

\newcommand{\hk}{h_{\ref{thm:keevash-directed}}}

\DeclareMathOperator{\con}{\mathsf{Con}}

\DeclareMathOperator{\ham}{\mathsf{Ham}}

\DeclareMathOperator{\buf}{\mathsf{Buf}}

\DeclareMathOperator{\exc}{\mathsf{{Exc}}}

\DeclareMathOperator{\rem}{\mathsf{Rem}}
\DeclareMathOperator{\pip}{\mathsf{{Pipe}}}

\DeclareMathOperator{\short}{\mathsf{{Short}}}
\DeclareMathOperator{\lang}{\mathsf{{Long}}}

\newcommand{\mc}[1]{\mathcal{#1}}
\newcommand{\mb}[1]{\mathbb{#1}}

\newcommand{\bsize}[1]{\left| #1 \right|}

\newcommand{\Ra}{\Rightarrow}

\newcommand{\LH}{\text{LH}}

\title{Hypergraph Hamilton decompositions}
\author[R.~Lang]{Richard Lang}
\address[R.~Lang]{
	Departament de Matemàtiques,
	Universitat Politècnica de Catalunya,
	Barcelona, Spain and
	Centre de Recerca Matemàtica, Barcelona, Spain
}
\address[R.~Lang]{Centre de Recerca Matemàtica, Barcelona, Spain}
\email{richard.lang@upc.edu}
\author[S.~Piga]{Simón Piga}
\address[S. Piga]{
    Extremal Combinatorics and Probability Group, Institute for Basic Science, Daejeon,
    South Korea
}
 \address[S. Piga]{Institute for Basic Science, Daejeon, South Korea 
}

\email{sipiga@ibs.re.kr}
\author[N.~Sanhueza-Matamala]{Nicolás Sanhueza-Matamala}
\address[N.~Sanhueza-Matamala]{ 
		Departamento de Ingeniería Matemática and CI$^2$MA,
		Facultad de Ciencias Físicas y Matemáticas,
		Universidad de Concepción,
		Concepción, Chile
	}
\email{nsanhuezam@udec.cl}

\begin{document}

	\begin{abstract}
		%		We decompose the complete $k$-uniform hypergraph on $n$ vertices into tight Hamilton cycles whenever the  $\binom{n-1}{k-1}$ is divisible by $k$ and large enough.
		We extend Walecki's theorem to hypergraphs by decomposing every large enough complete $k$-uniform hypergraph into Hamilton $\ell$-cycles whenever the necessary divisibility conditions are met.
		% This asymptotically confirms the Wreath Conjecture of Baranyai and Katona.
	\end{abstract}

    \maketitle
	
	%	\subjclass[2020]{\blue{05C35 (primary), 05C45, 05C65 (secondary)}}
	%	\keywords{Hamilton cycle, decomposition, hypergraphs}
	
	%

	%\thispagestyle{empty}
	\vspace{-0.8cm}

	\section{Introduction}
    
	A fundamental problem in mathematics concerns the decomposition of complex structures into basic components.
	In combinatorics, this takes the form of hypergraph decompositions, where the goal is to partition the edges of a given hypergraph into subgraphs from a particular family, called \emph{tiles}.
	A central problem connected to the work of Steiner~\cite{Ste53} in 1853 is the Existence of Designs Conjecture, which asserts that large enough complete hypergraphs can be decomposed into cliques of fixed order.
	The special case of decomposing complete graphs into triangles was resolved by Kirkman~\cite{Kir1847} already in 1847.
	It took another century, before Wilson~\cite{Wil72a, Wil72b, Wil75} confirmed the conjecture for sufficiently large graphs.
	Decompositions of complete hypergraphs into cliques proved to be more difficult.
	Following an approximate solution by Rödl~\cite{Rod85}, the full conjecture was subsequently resolved in the seminal work of Keevash~\cite{Kee14}.
	Further advances~\cite{DP24,GKL+23,Kee18, Kee2018, Kee2024} have lead to a good understanding whenever the tiles are graphs of bounded order.

    It is natural to ask whether these results extend to larger tiles, including vertex-spanning tiles.
    The basic question here is the existence of \emph{resolvable $F$-decompositions}, which is a decomposition into $F$-factors.
    For instance, Kirkman's schoolgirl problem from 1847 asks not only for a triangle decomposition, but for a resolvable triangle decomposition.
    This leads naturally to the question whether complete hypergraphs can be decomposed into perfect matchings, which was confirmed by Baranyai~\cite{Bar75} in 1975.
    More generally, the existence of resolvable $F$-decompositions in suitable hypergraphs follows from the work of Keevash~\cite{Kee2018} after work of Ray-Chaudhuri and Wilson~\cite{RayChaudhuriWilson1971, RayChaudhuriWilson1971b} in the graph setting.
	
	One of the remaining challenges is to decompose hypergraphs into large interconnected tiles.
	A classic result in this direction dates back to Walecki in the 19th century: every complete graph of odd order has a {Hamilton decomposition}, meaning that its edges can partitioned into Hamilton cycles (see the work of Lucas~\cite{Luc1892} and, more recently, Alspach~\cite{Als08}).
	We prove the following generalisation of Walecki's theorem to hypergraphs.
	A subgraph $C$ of a $k$-uniform hypergraph $G$ on $n$ vertices is called a \emph{(tight) Hamilton cycle} if the vertices of $G$ can be ordered cyclically such that the edges of $C$ are formed (precisely) by the sets of $k$ consecutive vertices.
	A \emph{Hamilton decomposition} is a partition of the edges of $G$ into Hamilton cycles.
    Since a Hamilton cycle has $n$ edges, a Hamilton decomposition requires that $|E(G)|$ is divisible by $n$.
		We prove that this condition is in fact sufficient if $n$ is large enough.\footnote{
        The proofs were developed between 2023 and 2026.
    A presentation of the results was given on the workshop \emph{New Frontiers in Design Theory}, Banff, November 2026.
    Similar results to the one presented in this paper were independently obtained by Keevash and Staden~\cite{KS26}.}
	\begin{theorem}\label{thm:walecki}
		For every $k\geq 2$, there is $n_0$ such that for every $n\geq n_0$ dividing $\binom{n}{k}$,
		the complete $k$-uniform hypergraph of order $n$ has a Hamilton decomposition.
	\end{theorem}
    This confirms a natural conjecture that circulated in the community and was explicitly stated by Bailey and Stevens~\cite{BS10}.
	% This confirms, for sufficiently large hypergraphs, a conjecture  by Bailey and Stevens~\cite{BS10}.

    \subsection{The wreath conjecture}
    \cref{thm:walecki} is a consequence of a more general result about a broader class of Hamilton cycles.
	Conjectures about Hamilton compositions (in a broader sense) have emerged organically and often in parallel within the field over the past decades.
	One of the earliest instances dates back to the work of Baranyai and Katona in the 1970s\footnote{According to Katona and Katona~\cite{KatonaKatona2023}, the conjecture was jointly made by Baranyai and Katona in the 1970s, but it appeared in print only in 1991~\cite[Section 3]{Kat91}.} and concerns decompositions into wreaths.
	A $k$-uniform \emph{wreath} comes with a cyclically order set of $n$ vertices with edges added greedily one after another such that the following edge starts right behind that last one until a regular hypergraph is achieved.
	So for instance, {$1234$, $5612$, $3456$} is a $4$-uniform wreath of order $6$.
	(An alternative more explicit definition of wreath is given below.)
	Free of divisibility constraints, the family of wreaths allows for the following elegant conjecture~\cite{Bar75,Kat91}.
	
	\begin{conjecture}[Wreath Conjecture]\label{con:wdc}
		Every complete $k$-uniform graph on $n$ vertices can be decomposed into wreaths.
	\end{conjecture}
	
	This conjecture embodies a collective intuition about extending Walecki's theorem to hypergraphs.
	When $k$ divides $n$, a wreath corresponds to a perfect matching.
	This case of \cref{con:wdc} was already confirmed in the classic work of Baranyai~\cite{Bar75}.
	On the other hand, when the order $n$ is coprime to $k$, then a wreath corresponds to a Hamilton cycle, and thus \cref{thm:walecki} confirms \cref{con:wdc} for $n$ large enough, whenever $n$ is coprime with $k$.
	The following result goes further.
	
	\begin{theorem}\label{thm:wdc}
		\cref{con:wdc} holds for every $n$ that is large enough with respect to $k$.
	\end{theorem}
	
	We can generalise the notion of (tight) cycles as follows.
	For $0 \leq \ell \leq k-1$, a $k$-graph $C$ is an \emph{$\ell$-cycle} if its vertices admit a cyclic ordering in which every edge of $C$ is a segment of $k$ consecutive vertices and every two consecutive edges in the natural order overlap in exactly $\ell$ vertices.
	It is a \emph{Hamilton $\ell$-cycle} in $G$ if $C\subseteq G$ and $V(C)=V(G)$.
	So for $\ell=0$, we are in the case of a perfect matching and for $\ell=k-1$ we are in the case of a (tight) cycle.
	In fact, it is not hard to see that every wreath corresponds to a Hamilton $\ell$-cycle with $\ell = k - \gcd(n,k)$.
	In particular, the example {$1234$, $5612$, $3456$} from above corresponds to a $4$-uniform $2$-cycle.
	The following generalisation of \cref{con:wdc} was put forward by Bailey and Stevens~\cite{BS10} for $\ell=k-1$ and Kühn and Osthus~\cite[Conjecture 3]{KO14} for $1 \leq \ell \leq k-2$.
	(We added the case $\ell=0$ for sake of completeness.)
	
	\begin{conjecture}\label{con:KO}
		For every $0\leq \ell < k$, there is $n_0$ such that for every $n\geq n_0$ with $k-\ell$ dividing $n$ and $\frac{n}{k-\ell}$ dividing $\binom{n}{k}$, the complete $k$-uniform hypergraph on $n$ vertices has a decomposition into Hamilton $\ell$-cycles.
	\end{conjecture}
	
	Note that the case $\ell = 0$ is covered by the work of Baranyai~\cite{Bar75}, while the case $\ell=1$ and $k=2$ follows from Walecki's theorem.
	Our main result establishes the conjecture in all other cases, which in particular implies \cref{thm:walecki}.
	
	\begin{theorem}\label{thm:main}
		\cref{con:KO} holds.
	\end{theorem}

    As a consequence of \cref{thm:walecki}, we obtain the following for decompositions into tight Hamilton paths, which are defined analogously.
    \begin{corollary}\label{cor:walecki-paths}
		Given $k \geq 2$, let $n$ be sufficiently large such that $n-k+1$ divides~$\binom{n}{k}$.
		Then the complete $k$-uniform hypergraph on $n$ vertices can be decomposed into tight Hamilton paths.
	\end{corollary}
	\begin{proof}[Proof of \cref{cor:walecki-paths}]
		We have
		\[ \binom{n+1}{k} = \binom{n}{k} + \binom{n}{k-1} = \binom{n}{k} \left( 1 + \frac{k}{n-k+1} \right) = \binom{n}{k} \frac{n+1}{n-k+1} \,, \]
		by assumption $\frac{1}{n-k+1} \binom{n}{k}$ is an integer, so we have that $n+1$ divides $\binom{n+1}{k}$.
		Then the complete $k$-graph on $n+1$ vertices can be decomposed into tight Hamilton cycles.
		Removing a vertex yields a decomposition of a complete $k$-graph on $n$ vertices into tight Hamilton paths.
	\end{proof}
	
	A similar manipulation of the binomial coefficients shows that $\binom{n}{k} = \binom{n-1}{k-1} \frac{n}{k}$, so we have that $k$ divides $\binom{n-1}{k-1}$ if and only if $n$ divides $\binom{n}{k}$.
    
    \subsection{Former work}
	Many partial results towards the resolution of the above detailed problems have been obtained.
	Similar to the existence of designs before the work of Keevash~\cite{Kee14}, \cref{thm:walecki} has already been confirmed to hold for sporadic values of $n$ when $k=3$~\cite{HZFYJ15,MR2009, XW02, SU24}.
	In analogy to Rödl's approximate solution of the Existence of Designs Conjecture, Frieze and Krivelevich~\cite{FK12}, Frieze, Krivelevich and Loh~\cite{FKL12},
	and Bal and Frieze~\cite{BF12} gave approximate versions of \cref{thm:walecki} by partitioning most edges of the complete $n$-vertex $k$-uniform hypergraph into various types of $\ell$-Hamilton cycles (their work more generally concerns quasirandom hypergraphs, but also require some additional divisibility constraints on $n$).
	Joos, Kühn and Schülke~\cite{JKS23} extended those results beyond quasirandom $k$-graphs, and find almost Hamilton decompositions in vertex-regular $k$-graphs satisfying large codegree conditions.

    Other variants of Baranyai's result and the Wreath Conjecture have been obtained in terms of Berge cycles and other `connected' hypergraphs by Bahmanian~\cite{Bahmanian2014} and Bahmanian and Haghshenas~\cite{BahmanianHaghshenas2018}.
    For more detailed overview of the progress on the Wreath Conjecture, we refer the reader to the recent work of Petr and Turek~\cite{PT25}.

    \subsection{Organisation of the paper}

    The remainder of the paper is organised as follows.
    In the next section, we reduce our main result (\cref{thm:main}) to the case of tight cycles (\cref{thm:main-preprocessed}).
    In \cref{sec:intermediate-results}, we present a series of intermediate results that we require for the main proof.
    \cref{thm:main-preprocessed} is then proved in \cref{sec:walecki-proof}.
    The last sections, \cref{sec:allocation-proof} to~\cref{sec:factor-connector-proof}, is dedicated to the proofs of the intermediate results from \cref{sec:intermediate-results} and one of our key claims (\cref{cla:pipeline}).

	\section{Reduction to tight cycles}\label{sec:reduction-tight-cycles}

	In this section, we derive \cref{thm:main} by reducing to the following result on Hamilton $(k-1)$-cycle decompositions.
	We express some of the constant hierarchies in standard $\gg$-notation.
	To be precise, we write $y \gg x$ to mean that for any $y \in (0, 1]$ there exists an $x_0 \in (0,1)$ such that for all $x \in (0,x_0]$ the subsequent statements hold.
	Hierarchies with more constants are defined in a similar way and are to be read from left to right following the order that the constants are chosen.
	For $x,y,z \geq 0$, we write $x = y \pm z$ to mean $y - z \leq x \leq y+z$.
	
	\begin{theorem}\label{thm:main-preprocessed}
		Let $1/3 \geq 1/k \gg \eps \gg 1/n$ and $f$ be an integer with $kf \geq  \binom{n-1}{k-1} - k$.
		Let $G$ be $k$-graph on $n$ vertices.
		Let $U \subset V(G)$ be a set with $|U| = \lceil\eps n\rceil\pm k$ such that $k$ divides $\binom{|U|-1}{k-1}$.
		Suppose that $G$ is $kf$-regular and contains all edges with at least $2$ vertices in $U$.
		Then $G$ has a decomposition into Hamilton $(k-1)$-cycles.
	\end{theorem}
	
	For the reduction, we also require the following simple lemma whose proof we defer to the end of this section.
	
	\begin{lemma}\label{lem:regular-cycle-packing-specialised}
		Consider integers $1 \leq \ell < k$, $n\geq 2k-\ell$ and $s$ with $k-\ell$ dividing $n$ and $s \tfrac{n}{\gcd(k,\ell)} = \binom{n}{k}$.
		Let $t \equiv s  \bmod \gcd(k,\ell)$ with $1\leq t \leq \gcd(k,\ell)$.
		Let $\lambda = (k-\ell) / \gcd(k,\ell)$.
		Let $G$ be the complete $k$-graph with vertex set $[n]$.
		Then there is a regular $F \subset G$ such that $F$ can be decomposed into $\lambda t$ Hamilton $\ell$-cycles of $G$ following the natural ordering.
		Moreover, $G-F$ is $kf$-regular for $f = {(s-t)}/{\gcd(k,\ell)}$.
	\end{lemma}
	
	\begin{proof}[Proof of \cref{thm:main}]
		Let $0 \leq \ell \leq k-1$ and $1/k \gg \eps \gg 1/n$ such that $k-\ell$ divides $n$, $\frac{n}{k-\ell}$ divides $\binom{n}{k}$.
		By Walecki's theorem and Baranyai's theorem, we may assume that $k\geq 3$ and $1 \leq \ell \leq k-1$.
		Let $G$ be a complete $k$-graph on vertex set $[n]$.
		We have to show that $G$ has a decomposition into Hamilton $\ell$-cycles.
		
		Let $U \subset V(G)$ be a set with $|U| = \lceil\eps n\rceil\pm k$ and $k$ dividing $\binom{|U|-1}{k-1}$ such that any two vertices of $U$ have cyclic distance at least $k$ in the natural ordering of $[n]$.
		Let $d = k-\ell$, $g = \gcd(k,\ell)$ and $\lambda = d/g$.
		By \cref{fac:divisibility-l-cycles}, there is an integer $s$ such that $sn/g = \binom nk$.
		Let $1 \leq t \leq g$ be the unique representative of $s$ modulo $g$.
		Set $f=(s-t)/g$, and note that $f$ is integral.
		By \cref{lem:regular-cycle-packing-specialised}, there is a regular $F \subset G$ such that $F$ can be decomposed into $\lambda t$ Hamilton $\ell$-cycles of $G$.
		Moreover, $G-F$ is $kf$-regular with $\binom{n-1}{k-1}=\frac{k}{n}\binom nk=\frac{ks}{g}$ and $kf=\frac{k(s-t)}{g}
		=\binom{n-1}{k-1}-\frac{kt}{g}
		\geq\binom{n-1}{k-1}-k$. 
		Finally, by choice of $U$ (relative to the natural ordering of $[n]$), every edge of $F$ contains at most one vertex of $U$.
		
		We may therefore apply \cref{thm:main-preprocessed} with $G-F$ playing the r\^ole of $G$ to obtain a decomposition of $G-F$ into Hamilton $(k-1)$-cycles.
		By \cref{lem:regular-cycle-packing} for $t = \gcd(k,\ell)$, each of these $(k-1)$-cycles can be decomposed into $\ell$-cycles, as desired.
	\end{proof}
	
	It remains to show \cref{lem:regular-cycle-packing-specialised}.
	We require the following simple lemma.
	
	\begin{lemma} \label{lem:regular-cycle-packing}
		For $0 \leq \ell < k$, $g = \gcd(k,\ell)$, $d = k-\ell$, $\lambda = d / g$,  $1 \leq t \leq g$ and $n \geq 2k-\ell$ with $n$ is divisible by $d$.
		Then there are $\lambda t$ edge-disjoint $\ell$-cycles on $[n]$ following the natural ordering, whose union is $(kt/g)$-regular.
	\end{lemma}
	
	\begin{proof}
		For $i \in \{0,g,\dots,(\lambda-1)g\}$, let $C_i$ be the $\ell$-cycle on $[n]$ following the natural ordering whose edge starts are congruent to $i$ modulo $d$.
		These $\lambda$ cycles are edge-disjoint and their union consists of all $k$-intervals whose starts are congruent to $0$ modulo $g$.
		It follows that $C = C_0 \cup  \dots \cup C_{(\lambda-1)g}$ is a $(k-g)$-cycle.
		Shifting this union by $j=0,\dots,t-1$ gives $t$ edge-disjoint copies and therefore $\lambda t$ edge-disjoint Hamilton $\ell$-cycles.
		Finally, note that each shifted $(k-g)$-cycle is $k/g$-regular and the $t$ shifts use distinct start residues modulo $g$.
		Hence the union is $(kt/g)$-regular as desired.
	\end{proof}
	
	Note that for $t = \gcd(k,\ell)$, the union of the $\ell$-cycles is the natural $(k-1)$-cycle.
	We also require the following numerical fact.
	
	\begin{fact}\label{fac:divisibility-l-cycles}
		Consider integers $1 \leq \ell < k \leq n$ with $g = \gcd(k,\ell)$ and $d=k-\ell$.
		If $d$ divides $n$ and $n/d$ divides $\binom{n}{k}$, then there is an integer $s$ such that  $sn/g = \binom{n}{k}$.
	\end{fact}
	
	Note that if an integer $m$ satisfies $mn/d = \binom{n}{k}$ in the above context, then $d/g$ divides $m$ and $m=sd/g$.
	Equivalently, $m=sd/g$ for the integer $s=mg/d$.
	
	\begin{proof}[Proof of \cref{fac:divisibility-l-cycles}]
		Let $k' = k/g$ and $\ell' = \ell/g$, so that $\gcd(k',\ell')=1$ and $d/g=k'-\ell'$.
		Suppose that $d$ divides $n$ and $n/d$ divides $\binom{n}{k}$.
		So there is an integer $m$ with $m \frac{n}{k-\ell} = \binom{n}{k}$.
		Then
		\[
		\binom{n-1}{k-1} = m\frac{k}{k-\ell} = m\frac{k'}{k'-\ell'}\,.
		\]
		Since $\gcd(k',k'-\ell')=1$, the integrality of the left-hand side implies that $k'-\ell'$ divides $m$.
		Recall that $k'-\ell'=d/g$, and put $s=mg/d$.
		Then $s$ is an integer and $sn/g=mn/d=\binom nk$.
	\end{proof}
	
	Now we are ready to show \cref{lem:regular-cycle-packing-specialised}.
	
	\begin{proof}[Proof of \cref{lem:regular-cycle-packing-specialised}]
		By \cref{lem:regular-cycle-packing}, there is a regular $F \subset G$ such that $F$ can be decomposed into $\lambda t$ Hamilton $\ell$-cycles of $G$.
		Each of these cycles has $n/(k-\ell)$ edges.
		It follows that
		\begin{align*}
			e(G-F)= \binom{n}{k} - \lambda t  \frac{n}{k-\ell} &= s \frac{n}{\gcd(k,\ell)}  - t \lambda \frac{n}{k-\ell}  \\
			&= s\lambda \frac{n}{k-\ell} - t \lambda \frac{n}{k-\ell}  \\
			&= (s-t)  \lambda \frac{n}{k-\ell}  \\
			&= \frac{s-t}{\gcd(k,\ell)} n \,,
		\end{align*}
		which by choice of $t$ gives the conclusion.
		Since $F$ is regular, there is an integer $r$ such that every vertex of $G-F$ has degree $r$.
		Double counting the degrees of $G-F$ gives $k e(G-F) = rn$.
		Combining this with $e(G-F) = ((s-t) / \gcd(k,\ell)) n$ gives $r=k(s-t) / \gcd(k,\ell) = kf$, as desired.
	\end{proof}

	\section{Intermediate results}\label{sec:intermediate-results}
	
	The goal of this section is to prove \cref{thm:walecki}.
	We first introduce a few auxiliary results and then proceed with the main proof in \cref{sec:walecki-proof}.

    \subsection{General terminology}
    
    For an integer $n\geq1$, we let $[n]=\{1,\dots,n\}$ with the convention that $[0]=\es$.
    For $x,y,z \geq 0$, we write $x = y \pm z$ to mean $y - z \leq x \leq y+z$.
    We express some of the constant hierarchies in standard $\gg$-notation.
    %\footnote{
    	To be precise, we write $y \gg x$ to mean
    	that for any $y \in (0, 1]$ there exists an $x_0 \in (0,1)$
    	such that for all $x \in (0,x_0]$ the subsequent statements
    	hold. Hierarchies with more constants are defined in a
    	similar way and are to be read from left to right following the order that the constants are chosen.
    	%}

    We sometimes identify $k$-uniform paths with their vertex ordering, writing $P=(v_1,\dots,v_\ell)$ or simply $P = v_1\dotsc v_\ell$.
    
    For a family of $k$-graphs $\cF$ and a $k$-graph $G$, an \emph{$\cF$-tiling}  $\cT =(T_1,\dots,T_\ell) \subset G$ is a collection of pairwise vertex-disjoint copies $T_j$ of elements in $\cF$.
    We often abuse notation and identify $\cT$ with the union $T_1 \cup \dots \cup T_\ell$, for instance when referring to the vertices $V(\cT)$ covered by the graphs of $\cT$.
    We say that $\cT$ is an \emph{$\cF$-factor} if $V(\cT) = V(G)$.
    When $\cF$ is the family of cycles, we also speak of a \emph{cycle tiling} and \emph{cycle factor}, respectively.
    
    A \emph{packing} is a family of pairwise edge-disjoint hypergraphs, called \emph{pieces}.

    We often work with tuples.
    In these situations, we generally assume that there are no repeated elements, and explicitly mention if this is it not the case.

    A path $P$ is a $k$-graph whose vertices $v_1,\dots,v_\ell$ are linearly ordered and whose edges are the $k$-sets of consecutive vertices.
    We refer to $\mathbf s(P) = (v_1,\dots,v_{k-1})$ as the \emph{starting tuple}, and to $\mathbf t(P) = (v_{\ell-k+2},\dots,v_{\ell})$ as the \emph{ending tuple}.
    We refer to both of them as \emph{boundary tuples}.
    We use~$s(P)$ and~$t(P)$ to refer to the corresponding unordered tuples (i.e. sets of $k-1$ vertices).
    Moreover, we call the tuples $(v_{k-1},\dots,v_1)$ and $(v_{\ell-k+2},\dots,v_{\ell})$, which point in opposite directions, the \emph{terminals}.
  	The \emph{internal} vertices of a path are all vertices that are not part of the terminals.
    If $x$ is a vector, then we refer to it $i$th position as $x_i$.
    Moreover, we tend to ignore rounding errors if the context allows~it.

	\subsection{Directed hypergraph decompositions} \label{subsection:directedkeevash}

    In the following, we formulate decomposition result, which is a consequence of the work of Keevash~\cite[Theorem 7.4]{Kee19}.

    \newcommand{\Inj}{\operatorname{\mathsf{Inj}}}
    \newcommand{\Imj}{\operatorname{\mathsf{Im}}}
	\newcommand{\bi}{\mathbf{i}}

    \newcommand{\tp}{\operatorname{\mathbf{t}}}

    For sets $S$ and $V$, we denote by $\Inj(S,V)$ the set of injections from $S$ to $V$.
    A \emph{directed $k$-uniform hypergraph} (or \emph{$k$-digraph} for short) $G$ on vertex set $V(G)$ is a set $G \subset \Inj([k],V(G))$, where the elements of $G$ are called \emph{arcs}.
    We call $G$ \emph{simple} if no two distinct arcs have the same image.
    Moreover, $G$ is \emph{plain} if $G$ contains all permutations of its arcs.
    Note that there is a bijection between plain $k$-digraphs and (undirected) $k$-graphs on the same vertex set.

    Let $G$ be a $k$-digraph and with partition $\cP=(P_q,\dots,P_t)$ of $V(G)$ into non-empty parts.
    We record the parts of $\cP$ with $\kappa_G \colon V(G) \to [t]$.
    For $0 \leq \ell \leq k$, we define the \emph{type} of $\phi \in \Inj([\ell],V(G))$ by  $\tp_{\cP}(\phi) = (\kappa_G(\phi(1)), \dots, \kappa_G(\phi(\ell)))$.
    For  $\tp \in [t]^k$, denote by $G_{\tp}$ the arcs of $G$ of type $\tp$.
    Define the index $\bi(\tp)$ by setting $\bi(\tp)_j = |\{a \in [k] \colon \tp_a = j \}|$ for $j \in [t]$.
    We define $d_{\tp}(G) = |G_{\tp}| / \prod_{j \in [t]} (|P_j|)_{\bi(\tp)_j}$, where $(a)_b = a(a-1) \dots (a-b+1)$ is the falling factorial with convention that $(a)_0 = 1$.
    Moreover, set $d_{\tp}(G) = 0$ if the denominator is zero.
    For $p \in [k]$ and $\phi \in \Inj([k] - p ,V(G))$, we define the \emph{directed neighbourhood} by $G(\phi) = \{x \notin \Imj \phi \colon \phi + (p \mapsto x) \in G \}$.
    Moreover for $j \in [t]$, let the \emph{completed type} $\tp_{\cP}(\phi,j) \in [t]^k$ by setting $\tp(\phi,j)_q = j$ if $q = p$ and $\tp(\phi,j)_q = \kappa_G{\phi(q)}$ if $q \neq p$.

    Now let $H = H_1 \dot \cup H_2$ be the arc-disjoint union of a simple $k$-digraph $H_1$ and a plain $k$-digraph $H_2$ on common vertex set $[q]$.
    Let $\cQ = (Q_1,\dots,Q_t)$ be a partition of $[q]$.
    Let $G = G_1 \dot \cup G_2$ be the arc-disjoint union of a $k$-digraph $G_1$ and a plain $k$-digraph $G_2$ on common vertex set $V(G)$.
    Let $\cP = (P_1,\dots,P_t)$ be a partition of $V(G)$.
    We regard the two arc classes as colours.
    A \emph{$\cQ$-partite $H$-decomposition} of $G$ is a collection $\cD \subset \Inj([q],V(G))$ such that $\phi(Q_j) \subset P_j$ for all $j \in [t]$ and $\phi \in \cD$ and $G_c = \dot \bigcup_{\phi \in \cD} \phi(H_c)$ for both $c \in [2]$ where $\phi(H_c) = \{\phi \circ a\colon a \in H_c\}$.

    Set $I(H,\cQ) = \{(c,\tp) \colon (H_c)_{\tp} \neq \es\}$, and abbreviate $I = I(H,\cQ)$.
    We call $G$ an $(H,\cQ)$-blow-up if $(G_c)_{\tp}  = \es$ whenever $\tp \notin I$.
    For $0 \leq \ell \leq k$, let $J_\ell = I \times \Inj([\ell],[k])$.
    For $\phi \in \Inj([\ell],V(G))$, define the \emph{degree vector} $D_G(\phi) \in \NATS^{J_\ell}$ by
    \[D_G(\phi)_{c,\tp,\psi} = |\{ a \in (G_c)_{\tp} \colon a \circ \psi = \phi \}|\]
    for $(c,\tp) \in I$ and $\psi \in \Inj([\ell],[k])$.
    Define $D_H(\theta)$ analogously for $\theta \in \Inj([\ell],[q])$.
    For $\tp \in [t]^\ell$, let $L_{\tp}(H,\cQ)$ be the subgroup of $\INTS^{J_\ell}$ generated by $D_H(\theta)$ with $\theta \in \Inj([\ell],[q])$ and $\tp_{\cQ}(\theta) = \tp$.
    We say that $G$ is \emph{$(H,\cQ)$-divisible} if $D_G(\phi) \in L_{\tp_{\cP}(\phi)}(H,\cQ)$ for every $0 \leq \ell \leq k$ and $\phi \in \Inj([\ell],V(G))$.

    Finally, we call $G$ \emph{$(c,h, \cP)$-typical} if, for every $1 \leq h' \leq h$, every $j \in [t]$, every $c_i\in [2]$, $p_i \in [k]$ and $\phi_i \in \Inj([k] - p_{i},V(G))$ for $i \in [h']$ such that the images $\Imj \phi_1,\dots,\Imj \phi_{h'}$ are pairwise distinct, we have
    \[
    | P_j \cap \bigcap_{i \in [h']} G_{c_i}(\phi_i)| = (1 \pm h' c) |P_j| \prod_{i \in [h']} d_{\tp_\cP(\phi_i,j)}(G_{c_i})\,.
    \]

    \begin{theorem}\label{thm:keevash-directed}
        Let $2 \leq k \leq q$ and $1/q,d \gg 1/h,\,c \gg 1/n$.
        Let $\cQ = (Q_1,\dots,Q_t)$ be a partition of $[q]$.
        Let $H = H_1 \dot \cup H_2$ be the arc-disjoint union of a simple $k$-digraph $H_1$ and a plain $k$-digraph $H_2$ with common vertex set $V(H) = [q]$.
        Let $G = G_1 \dot \cup G_2$ be the arc-disjoint union of a $k$-digraph $G_1$ and a plain $k$-digraph $G_2$ with common vertex set $V(G)$.
        Let $\cP = (P_1,\dots,P_t)$ be a partition of $V(G)$ such that $n/h \leq |P_j| \leq n$ for every $j \in [t]$.
        Suppose that $G$ is an $(H,\cQ)$-divisible $(H,\cQ)$-blow-up with $d_{\tp}(G_c) \geq d$ for each $(c,\tp) \in I(H,\cQ)$, and that $G$ is $(c,h^q,\cP)$-typical.
        Then $G$ has $\cQ$-partite $H$-decomposition.
    \end{theorem}

	\subsection{Hypergraph decompositions} \label{subsection:keevash}
	
	\newcommand{\bj}{\mathbf{j}}
	
	\newcommand{\idxi}[4]{\bi_{#1,#2,#3}^{#4}}
	\newcommand{\idx}[3]{\bi_{#1,#2,#3}}
    
	We borrow the following notation from Keevash~\cite[Definition 3.1]{Kee19}..
	Let $G$ be a hypergraph.
	The \emph{degree} of $e \subset V (G)$ is the number of edges of $G$ containing $e$, that is the size of the \emph{neighbourhood} $G(e) = \{f \subset V (G) \sm e \colon e \cup f \in G\}$.
	
	Let $H$ be an $r$-graph on $[q]$ and 
	$\mc{P}=(P_1,\dots,P_t)$ be a partition of $[q]$.
	Let $G$ be an $r$-graph and
	$\mc{P}'=(P'_1,\dots,P'_t)$ be a partition of $V(G)$.
	We say $G$ has a $\mc{P}$-partite $H$-decomposition if 
	it has an $H$-decomposition using copies $\phi(H)$ 
	of $H$ with all $\phi(P_i) \subset P'_i$.
	
	For $S \subset [q]$, the \emph{$\mc{P}$-index} of $S$ is 
	$\bi_{\mc{P}}(S) = (|S \cap P_1|,\dots,|S \cap P_t|)$;
	similarly, we define the \emph{$\mc{P}'$-index} of subsets
	of $V(G)$, and also refer to both as the `index'.
	
	For $\bi \in \mb{N}^t$ we let $H_\bi$ and $G_\bi$ be the
	edges in $H$ and $G$ of index $\bi$.
	Let $I=I(H) = \{\bi\colon H_\bi \ne \es \}$.
	We call $G$ an \emph{$(H,\mc{P})$-blow-up} 
	if $G_\bi \ne \es \Ra \bi \in I$.
	
	For $e \subset V(G)$, we define 
	the \emph{degree vector} $G_I(e) \in \mb{N}^I$
	by $G_I(e)_\bi=|G_\bi(e)|$ for $\bi \in I$.
	Similarly, for $f \subset [q]$, we define
	$H_I(f)$ by $H_I(f)_\bi=|H_\bi(f)|$.
	For $\bi \in \mb{N}^t$ let 
	$d_\bi(G) = |G_\bi| \prod_{j \in [t]} \tbinom{|P'_j|}{\bi_j}^{-1}$.
	We call $G$ a $(c,h)$-typical $(H,\mc{P})$-blow-up 
	if for any $h' \le h$, 
	$\{ f_1,\dots,f_{h'} \} \subset \tbinom{V(G)}{r-1}$, 
	$j \in [t]$ we have
	$\bsize{P'_j \cap \bigcap_{k=1}^{h'} G(f_k)}
	= (1 \pm h'c) |P'_j| \prod_{k=1}^{h'} d_{\bi_{\cP'}(f_k)+e_j}(G)$, where $\{e_1,\dots,e_t\}$ is the standard basis of $\mb{Z}^t$.

	\subsection{Allocation}\label{sec:allocation}
	
	In this section, we embed a family of Hamilton cycles into a complete $k$-graph.
	This embedding does not yet give a decomposition, since edges may be covered multiple times.
	However, the embedding is guided by a family of nested sets called a vortex, which will later on allow us to re-embed the cycles disjointly.
	
	\begin{definition}[Vortex]\label{def:vortex}
		A \emph{vortex} $\cV = (V_1,\dots,V_{t+2})$ is a sequence of nested sets $V_1\supseteq \dots \supseteq V_{t+2}$.
		We call $\cV$ an \emph{$(\eps,N)$-vortex} if
		\begin{enumerate}[(V1)]
			\item $|V_{i+1}|=\lceil\eps|V_i|\rceil\pm k$ for every $1 \leq i < t$,
			\item $\eps N \leq |V_t| \leq N$ and
			\item $V_{t+1}$ and $V_{t+2}$ are empty.
		\end{enumerate}
		Moreover, $\cV$ is said to be \emph{$k$-divisible} if $\binom{|V_i|-1}{k-1}$ is divisible by $k$ for every $2 \leq i \leq t$.
	\end{definition}
	
	A few remarks on this definition.
	The last two parts are taken empty for notational convenience.
	We skip the first part in the divisibility condition to have enough flexibility for the divisibility conditions arising from $\ell$-cycles.
	Lastly, we note that for fixed $k,\eps, N$, we can greedily find an $(\eps,N)$-vortex for any ground set of size $n$ sufficiently large.
	
	Let $K$ be a (sufficiently large) complete $k$-graph.
	Let $\cV=(V_1,\dots,V_{t+2})$ be an $(\eps,N)$-vortex with $V_1=V(K)$.
	For $j\in[t+1]$, let $P_j=V_j\sm V_{j+1}$.
	In particular, $P_{t+1}=\emptyset$.
	For $i\in[t]$, the \emph{$i$th difference partition} of $\cV$ is $\cP_i(\cV)=(P_1,\dots,P_i,P_{i+1},V_{i+2})$.
	We often abbreviate $\cP_i=\cP_i(\cV)$.
	We denote by $I_k(\cP_i) \subset \NATSZ^{\cP_i}$ the set of all indices whose elements sum to $k$.
	
	Equivalently, $I_k(\cP_i)$ is the set of $k$-edge indices for the complete $k$-graph on the parts of $\cP_i$.
	So for a $k$-graph $F \subset K$ and $\bi \in I_k(\cP_i)$, we can write $|F_\bi|$ for the number of edges of index $\bi$.
	We call a copy $F'\subset K$ of $F$ \emph{$\cP_i$-preserving} if $|F_\bi|=|F'_\bi|$ for all $\bi\in I_k(\cP_i)$ and $|V(F)\cap P|=|V(F')\cap P|$ for all $P\in\cP_i$.
	We say that two copies of the same $k$-graph in $K$ have the same $\cP_i$-type if they are $\cP_i$-preserving copies of one another.
	
	In our proof, we only use indices with up to three consecutive non-zero entries.
	Fix $i\in[t]$ and consider $\cP_i=(P_1,\dots,P_i,P_{i+1},V_{i+2})$.
	For $j\in[i]$ and $\ell,h\geq0$ with $\ell+h\in[0,k]$, let $\bi_{{j},{\ell},{h}}\in I_k(\cP_i)$ be the index with entries $k-\ell-h$, $\ell$ and $h$ on $P_j$, $P_{j+1}$ and $V_{j+2}$, respectively.
	For $j\leq i-1$, we consider only the case $h=0$.
	We sometimes call indices with $\ell = h = 0$ \emph{pure}.
	The following definition describes the indices in $I_k(\cP_i)$ that play a special role in our proof.
	
	\begin{definition}[Permissible triples]\label{def:permissible-indices}
		A triple $(j,\ell,h)$ of integers is \emph{$(k,i,t)$-permissible} if one of the following holds:
		\begin{itemize}
			\item $j\in[i-1]$, $\ell\in[0,k-1]$ and $h=0$,
			\item $j=i$ and
			\begin{itemize}
				\item $i\in[t-2]$ and either $h,\ell\geq0$ with $\ell+h\in[0,k-1]$ or $(\ell,h)=(k,0)$,
				\item $i = t-1$, $\ell \in [0,k]$ and $h=0$,
				\item $i = t$, $\ell=0$ and $h=0$.
			\end{itemize}
		\end{itemize}
	\end{definition}
	
	To find a Hamilton decomposition in an (almost) complete hypergraph, we allocate a family of Hamilton cycles $\cC_i^{\ham}$ at each level $V_i$ of the vortex.
	Each cycle in $\cC_i^{\ham}$ will contain two well-structured paths that together cover $P_1\cup\dots\cup P_{i-1}=V_1\sm V_i$.
    We refer to these paths as pipes.

    Given a partition $\cP=(P_1,\dots,P_m)$, the \emph{$\cP$-pattern} of a $k$-tuple $t$ in $\bigcup \cP$ is the $k$-tuple $p$ with $t(i) \in \cP(p(i))$ for each $i \in [k]$.
    We say that $t$ is \emph{monotone} if its $p$ is monotone increasing.
	
	\begin{definition}[Pipe]\label{def:pipe}
		Let $K$ be a complete $k$-graph on $n$ vertices.
		Let $\cV=(V_1,\dots,V_{t+2})$ be a vortex with $V_1=V(K)$.
		Fix $i \in [t]$.
		For every $(k,i,t)$-permissible triple $(j,\ell,h)$, let $P_{j,\ell,h}^{\lang}$ and $P_{j,\ell,h}^{\short}$ be paths.
		A path $P\subset K$ formed by their union is an \emph{$(i,\cV,\beta,b)$-pipe} if it satisfies the following properties.
		\begin{enumerate}[(i)]
			\item \label{itm:pipe-1} The order of each long path $P_{j,\ell,h}^{\lang}$ is at least $\beta|V_j|$ and divisible by $2k$.
			\item \label{itm:pipe-1.5} The short paths have order at most $b$.
			
			\item \label{itm:pipe-2} We have $P_{j,\ell,h}^{\lang}\subset K_{\bi_{j,\ell,h}}$ and $P_{j,\ell,h}^{\short}\subset K[V_j]-K[V_{j+1}]$ for each $(j,\ell,h)$, except that when $i<t$ we allow $P_{i,k,0}^{\short} \subset K[V_i]-K[V_{i+2}]$.
			
			\item \label{itm:pipe-3} The internal vertex sets of all long and short paths are pairwise disjoint.
			
			\item \label{itm:pipe-4} Each short and long path has a dedicated starting and ending tuple. 
			The starting tuple of $P_{j,\ell,h}^{\lang}$ is the ending tuple of $P_{j,\ell,h}^{\short}$ for each $(j,\ell,h)$.
			Moreover, if $(j',\ell',h')$ is the $(k,i,t)$-permissible triple subsequent to $(j,\ell,h)$ in the permissible order, then the starting tuple of $P_{j',\ell',h'}^{\short}$ is the ending tuple of $P_{j,\ell,h}^{\lang}$.

            \item \label{itm:pipe-5} The vertices of the first edge of each long path $P_{j,\ell,h}^{\lang}$ form a $\cP_i(\cV)$-monotone~$k$-tuple (in the ordering of the path).
		\end{enumerate}
	\end{definition}
	
	The majority of cycles in our decomposition are described as follows.
	
	\begin{definition}[Structured cycle]\label{def:structured-cycle}
		Let $K$ be a complete $k$-graph on $n$ vertices.
		Let $\cV=(V_1,\dots,V_{t+2})$ be a vortex with $V_1=V(K)$ and put $P_q:=V_q\sm V_{q+1}$ for $q\in[t+1]$.
		For $i \in [t]$, consider $P^{\buf} \subset K[V_i] - K[V_{i+1}]$.
		If $i \in [t-1]$, let $P^{\buf}$ be a path whose two terminal $(k-1)$-tuples are contained in $P_{i+1}=V_{i+1}\sm V_{i+2}$.
		If $i=t$, let $P^{\buf}$ be a cycle.
		A cycle factor $C^{\ham} \subset K$ is \emph{$(\cV,P^{\buf},s,\beta,b,g)$-structured} if the following holds.
		\begin{enumerate}[(i)]
			\item \label{itm:structured-cycle-names} We can write $C^{\ham}=\cP^{\con}\cup\cP^{\buf}\cup\cP^{\pip}$, where the $k$-graph $\cP^{\pip}$ is the \emph{pipeline}, the $P^{\buf}$-tiling $\cP^{\buf}$ is the \emph{buffer} and the path tiling $\cP^{\con}$ consists of the \emph{connections}.
			Moreover, $\cP^{\pip}$ and $\cP^{\buf}$ are disjoint.
			
			\item\label{itm:structured-cycle-structure} The internal vertices of $\cP^{\pip}$, $\cP^{\buf}$ and $\cP^{\con}$ are disjoint.
			If $i \in [t-1]$, then $\cP^{\buf}\cup\cP^{\con}$ forms a path whose two end-tuples may be the boundary tuples shared with the terminal pipeline paths, and $\cP^{\pip} \cup\cP^{\buf} \cup \cP^{\con}$ forms a Hamilton cycle.
			Moreover, if $i=t$, then $\cP^{\pip}$ forms a cycle, $\cP^{\con}$ is empty and $\cP^{\buf}$ is a cycle tiling.
			
			\item \label{itm:structured-cycle-pipeline} The pipeline $\cP^{\pip}$ covers all vertices of $P_1\cup \dots \cup P_{i-1}=V_1\sm V_i$.
			Moreover, $\cP^{\pip}=P_1^{\pip}\cup P_2^{\pip}$ and the following holds for each $w\in[2]$.
			\begin{enumerate}[(a)]
				\item $P_w^{\pip}$ is a $(i,\cV,\beta,b)$-pipe with long paths $P_{j,\ell,h,w}^{\lang}$ and short paths $P_{j,\ell,h,w}^{\short}$ for $(k,i,t)$-permissible triples $(j,\ell,h)$.
				
				\item The starting tuples of $P_{1,0,0,1}^{\short}$ and $P_{1,0,0,2}^{\short}$ share the same vertices (in reverse order).
				Moreover, if $i=t$, then the ending tuples of $P_{t,0,0,1}^{\lang}$ and $P_{t,0,0,2}^{\lang}$ share the same vertices (in reverse order).
				
				\item $P_1^{\pip}$ and $P_2^{\pip}$ are vertex-disjoint apart from their starting tuples and, if $i=t$, their ending tuples.
			\end{enumerate}
			
			\item \label{itm:structured-cycle-buffer} The buffer $\cP^{\buf}$ consists of $s$ vertex-disjoint $\cP_i$-preserving copies of $P^{\buf}$.
			If $i<t$, then the terminal $(k-1)$-tuples of each copy are contained in $P_{i+1}$.
			If $s=0$, then $\cP^{\buf}$ is empty.
			
			\item\label{def:structuredcycle-connections} If $i<t$, the connecting paths $\cP^{\con}$ are arranged along the path in \cref{itm:structured-cycle-structure}. 
			There are $s+1$ of them when $s>0$ and one when $s=0$. Each connecting path has $g$ internal vertices. 
			These internal vertices and the boundary tuples of the connecting paths are contained in $P_{i+1}=V_{i+1}\sm V_{i+2}$. 
			Equivalently, each connecting path is contained in $K[P_{i+1}]$ after including its boundary tuples. 
			If $i=t$, then $\cP^{\con}$ is empty.
		\end{enumerate}
	\end{definition}
	Note that when~$s=0$, \cref{itm:structured-cycle-structure} implies that~$\cP^{\pip}\cup \cP^{\con}$ yields a Hamilton cycle.
	
	The following observation allows us to simplify a structured cycle by `flattening' the buffer.
	Its proof is deferred to the end of \cref{sec:structuring-cycles}.
	
	\begin{lemma}\label{lem:structured-cycle-remove-buffer}
		Let $K$ be a complete $k$-graph on $n$ vertices.
		Let $\cV = (V_1,\dots,V_{t+2})$ be a vortex on $V(K)$.
		{Fix $i \in [t-1]$, let $P^{\buf} \subset K[V_i] - K[V_{i+1}]$ be a path with terminal tuples in $P_{i+1}=V_{i+1}\sm V_{i+2}$.}
		Let $C$ be a $(\cV,P^{\buf},s,\beta,b,g)$-structured Hamilton cycle with $s$ divisible by $2k$.
		Then there is a $\cP_i$-preserving $(\cV,P^{\buf},0,\beta,b,g)$-structured copy of $C$.
	\end{lemma}
	
	The following definition describes the cycles that we use for our decomposition.
	Note that the cycles are not necessarily disjoint or even distinct at this point.
	
	\begin{definition}[Allocation]\label{def:allocation}
		Let $K$ be a complete $k$-graph on $n$ vertices.
		Let $\cV=(V_1,\dots,V_{t+2})$ be a vortex with $V_1=V(K)$.
		Let $r=(r_i)_{i\in[t]}$ and $s=(s_i)_{i\in[t]}$.
		Let $\cP^{\buf}=(P_i^{\buf})_{i\in[t]}$ be a collection of $k$-graphs.
		For each $i\in[t-1]$, suppose that $P_i^{\buf}\subset K[V_i]-K[V_{i+1}]$ is a path whose terminal tuples lie in $P_{i+1}=V_{i+1}\sm V_{i+2}$.
		Suppose that $P_t^{\buf}$ is a cycle in $K[V_t]$.
		
		A \emph{$(\cV,\cP^{\buf},r,s,\beta,b,g)$-allocation} is a tuple $(\cC_i^{\ham})_{i\in[t]}$, where $\cC_i^{\ham}=(C_{i,q}^{\ham})_{q\in[r_i]}$ for every $i\in[t]$.
		It satisfies the following properties.
		\begin{enumerate}[({A}1)]
			\item For $i \in [t-1]$ and $q \in [r_i]$, the $k$-graph $C_{i,q}^{\ham}$ is a $(\cV,P_i^{\buf},s_i,\beta,b,g)$-structured Hamilton cycle in $K$.
			
			\item For $i=t$ and $q \in [r_i]$, the $k$-graph $C_{i,q}^{\ham}$ is a $(\cV,P_i^{\buf},s_i,\beta,b,g)$-structured cycle factor in $K$.
		\end{enumerate}
	\end{definition}
	
	\begin{proposition}[Allocation]\label{pro:allocation}
		For $1/k \gg \eps \gg 1/b,1/m,1/g \gg \beta,\tau \gg 1/N \gg 1/n$ the following holds.
		Let $G$ be a $k$-graph on $n$ vertices.
		Let $K$ be the complete $k$-graph on $V(G)$.
		Let $\cV = (V_1,\dots,V_{t+2})$ be a $k$-divisible $(\eps,N)$-vortex with $V_1 = V(G)$.
		For $i \in [t]$, let $\cP_i = \cP_i(\cV)$.
		Suppose that $G$ is $kf_1$-regular for an integer $f_1$ with $kf_1 \geq \binom{n-1}{k-1} - k$ and contains all edges with at least $2$ vertices in $V_2$.
		
		Let $f_i=\tfrac1k\binom{|V_i|-1}{k-1}$ for $i\in[2,t]$, and let $f_{t+1}=0$.
		Let $r=(r_i)_{i\in[t]}$ with $r_i=f_i-f_{i+1}$ and let $s=(s_i)_{i\in[t]}$ with $s_i=2k(k-1)!\lfloor\tau|V_i|\rfloor$ for $i\in[t]$.
		Let $\cP^{\buf}=(P_i^{\buf})_{i\in[t]}$ be a collection of $m$-vertex $k$-graphs with $P_i^{\buf}\subset K[V_i]-K[V_{i+1}]$ for every $i\in[t]$.
		For each $i\in[t-1]$, suppose that $P_i^{\buf}$ is a path whose terminal $(k-1)$-tuples lie in $P_{i+1}=V_{i+1}\sm V_{i+2}$.
		Suppose that $P_t^{\buf}$ is a cycle in $K[V_t]$.
		
		Then there is a $(\cV,\cP^{\buf},r,s,\beta,b,g)$-allocation $(\cC_i^{\ham})_{i\in[t]}$, where $\cC_i^{\ham}=(C_{i,q}^{\ham})_{q\in[r_i]}$.
		Moreover, for every $i\in[t]$, $\ell,h\geq 0$ with $ \ell+h \in [k]$, writing $\bi=\bi_{i,\ell,h}\in I_k(\cP_i)$ and $\bi'=\bi_{1,0,0}\in I_k(\cP_1)$, we have
		\begin{equation}\label{equ:allocation}
			\sum_{j=i}^t\sum_{q=1}^{r_j}|(C_{j,q}^{\ham})_{\bi}|=|G_{\bi}|
			\quad\text{and}\quad
			\sum_{j=1}^t\sum_{q=1}^{r_j}|(C_{j,q}^{\ham})_{\bi'}|=|G_{\bi'}|\,.
		\end{equation}
	\end{proposition}
	
	We remark that \eqref{equ:allocation} accounts for all edges of $G$ at the level of the relevant index counts.
	Moreover, the index $\bi'$ is necessary as the sum $\sum_{j=i}^t\sum_{q=1}^{r_j}|(C_{j,q}^{\ham})_{\bi}|=|G_{\bi}|$ does not count all edges in $P_i$.
	The allocation cycles themselves are not required to be edge-disjoint.
	The proof of \cref{pro:allocation} can be found in \cref{sec:allocation-proof}.

    \subsection{Divisibility}
	
	The following definition encodes the vertex positions and terminals of an undirected path $P$, via a directed hypergraph with auxiliary sets of vertices.
	This allows us to apply \cref{thm:keevash-directed} in the proof of \cref{thm:walecki} to obtain a decomposition into $P$-tilings on prescribe vertex sets and with well-distributed endings.

    \begin{definition}[Guest setup]\label{def:guest-graph}
    	For $k\geq 3$, let $\cQ=(Q_1, Q_2, Q_3, Q_4,Q_5)$ be a partition with $Q_4$ of size $k-1$ and a singleton $Q_5$.
		Let $P$ be a $k$-uniform path spanning $Q_1 \cup Q_2 \cup Q_3$ whose terminals are contained in $Q_2$.
		The \emph{$(P,\cQ)$-guest-digraph} is the $k$-digraph $\cH = \cH_1 \dot \cup \cH_2$ on $\bigcup \cQ$ obtained by adding
		\begin{enumerate}[\upshape (G1)]
			\item \label{itm:guest-edges} for every $e \in P$, all $k!$ arcs on $e$ in $\cH_2$,
			\item \label{itm:guest-vertices} for every $v \in V(P)$, all $k!$ arcs on $Q_4 + v$ in $\cH_2$,
			\item \label{itm:guest-ending-tuples} the two arcs obtained by appending the vertex of $Q_5$ at the end of the terminals of~$P$ in $\cH_1$.
		\end{enumerate}
	\end{definition}
	
	\begin{definition}[Aperiodic]\label{def:aperiodic}
		Let $P$ be a $k$-uniform path whose vertices are partitioned by $(Q_1,Q_2,Q_3)$, where $Q_1$ and $Q_2$ are non-empty and $Q_3$ is allowed to be empty.
		Let $S = [3]^{2k}$ if $Q_3 \neq \es$ and $S = [2]^{2k}$ if $Q_3 = \es$. 
		We call $P$ \emph{aperiodic} if it contains, for every string $s \in S$ that does not contain any element of $\{2,3\}^k$ as substring, a subpath $v_1\dotsb v_{2k}$ with $v_i \in Q_{s(i)}$ that avoids the boundary tuples of $P$.
	\end{definition}

 	\begin{definition}[Host setup]\label{def:host-graph}
		For $k\geq 3$, let $\cR=(R_1,R_2,R_3,R_4,R_5)$ be a partition with $|R_2| = |R_4|$.
		Let $r = \binom{|R_2|}{k-1}$, and write $\binom{R_4}{k-1} = \{g_q\}_{q \in [r]}$.
		Let $\cY = \{Y_q\}_{q \in [r]}$ be a family of sets in $R_1\cup R_2 \cup R_3$.
		Let $G$ be a $k$-graph on $R_1 \cup R_2 \cup R_3$.
		The \emph{$(G,\cR,\cY)$-host-digraph} is the $k$-digraph $\cG = \cG_1 \dot \cup \cG_2$  on $\bigcup \cR$ obtained by adding
		\begin{enumerate}[(H1)]
			\item for every $e \in G$, all $k!$ arcs on $e$ in $\cG_2$,
			\item for every $q \in [r]$ and every $v \in Y_q$, all $k!$ arcs on $g_q + v$ in $\cG_2$,
			\item\label{itm:host-ending-tuples} for every $a \in \Inj([k-1],R_2)$ and every $v \in R_5$, the arc $a + (k \mapsto v)$ in $\cG_1$.
		\end{enumerate}
	\end{definition}

	\begin{lemma}[Divisibility]\label{lem:divisibility-keevash}
	 	Let $P$ be a path with vertex partition $(Q_1,Q_2,Q_3)$ and terminals $f_1,f_2 \subset Q_2$.
	 	Let $\cH$ be the~$(P, \cQ)$-guest-digraph with~$\cQ=(Q_1,Q_2,Q_3,Q_4,Q_5)$.
	 	Let $G$ be a $k$-graph with vertex partition $(R_1,R_2,R_3)$.
	 	Let $\cG$ be the $(G,\cR,\cY)$-host-digraph with $\cR = (R_1,R_2,R_3,R_4,R_5)$ and $\cY = \{Y_q\}_{q \in [r]}$.
	 	For $s\geq 1$ divisible by $(k-1)!$, let $r = \binom{|R_2|}{k-1}$, $|R_2| = |R_4|$,
	 	and $|R_5| = 2s/(k-1)!$.
	 	Write $\binom{R_4}{k-1} = \{g_q\}_{q \in [r]}$.
	 	Suppose that the following holds.
	 	\stepcounter{propcounter}
	 	\begin{enumerate}[label = {{\rm (\Alph{propcounter}\arabic{enumi})}}]
	 		\item \label{itm:divisibility-no-edges} $P$ has no edges in $Q_2 \cup Q_3$ and $G$ has no edges in $R_2 \cup R_3$.
	 		
	 		\item \label{itm:divisibility-aperiodic} $P - V(f_1 \cup f_2)$  is aperiodic with respect to $(Q_1,Q_2 \sm (f_1 \cup f_2),Q_3)$.
	 		
	 		\item\label{it:divisibility-Y} For each $q  \in [r]$ and $p \in [3]$, we have {$|Y_q \cap R_p| = s \,  |Q_p|$.} 
	 		
	 		\item\label{it:divisibility-edge-nonaux} We have $|G_{\bi}|= r s \, |P_{\bi}|$ for each $\bi \in I(P)$.
	 		
	 		\item \label{itm:divisibility-degree-divisibility-G} 
	 		For every~$v \in V(G)$ and $r_v = |\{q \in [r] \colon v\in Y_q\}|$, we have $|G(v)| = k r_v$ if $v \notin R_2$, and otherwise, for $r_v' = 2s \binom{ |R_2|-1 }{ k-2 }$, we have $|G(v)|  =  k \, (r_v - r_v'/2)$.
	 	\end{enumerate}
	 	Then $\cG$ is $(\cH,\cQ)$-divisible.
 	\end{lemma}
	
    The proof of \cref{lem:divisibility-keevash} can be found in \cref{sec:divisibility proofs}.
    For the last step of our covering-down procedure, we also require a variation of \cref{lem:divisibility-keevash} where~$P$ is a cycle instead of a path.

    \begin{definition}[Host setup (cycles)]\label{def:host-graph-cycle}
		For $k\geq 3$, let $\cR=(R_1,R_4)$ be a partition.
		Let $r = \binom{|R_4|}{k-1}$, and write $\binom{R_4}{k-1} = \{g_q\}_{q \in [r]}$.
		Let $\cY = \{Y_q\}_{q \in [r]}$ be a family of sets in $R_1$.
		Let $G$ be a $k$-graph on $R_1$.
		The \emph{$(G,\cR,\cY)$-host-cycle-digraph} is the $k$-digraph $\cG$ on $\bigcup \cR$ obtained by adding
		\begin{enumerate}[(H1)]
			\item for every $e \in G$, all $k!$ arcs on $e$,
			\item for every $q \in [r]$ and every $v \in Y_q$, all $k!$ arcs on $g_q + v$\,.
		\end{enumerate}
	\end{definition}

    \begin{lemma}[Divisibility (cycles)]\label{lem:divisibility-keevash-cycle}
		Let $C$ be a $k$-uniform cycle on $Q_1$ with $|Q_1|\geq 2k$, let $Q_4$ be a $(k-1)$-set disjoint from $Q_1$, and let $\cQ = (Q_1,Q_4)$.
		Let $\cH$ be the $k$-digraph on $Q_1 \cup Q_4$ with all $k!$ arcs on $e$ for every $e \in C$ and all $k!$ arcs on $Q_4 + v$ for every $v \in Q_1$.
        
		Let $\cG$ be the $(G,\cR,\cY)$-host-cycle-digraph with $\cR = (R_1,R_4)$ and $\cY = (Y_1,\dots,Y_r)$.
		Suppose that the following holds:
		\stepcounter{propcounter}
		\begin{enumerate}[label = {{\rm (\Alph{propcounter}\arabic{enumi})}}]
			\item \label{itm:divisibility-edge-densities-G-cycle} 
            $|Y_q| = s |Q_1|$ for $q \in [r]$ and an integer $s\geq1$,
			\item $|G(v)|=k r_v$ for $v \in V(G)$ and $r_v = |\{q \in [r] \colon v\in Y_q\}|$.
		\end{enumerate}
		Then $\cG$ is $(\cH,\cQ)$-divisible.
	\end{lemma}

    Note that~\cref{itm:divisibility-edge-densities-G-cycle} in particular implies that~$|G|$ is divisible by~$|C|$.
    The proof of \cref{lem:divisibility-keevash-cycle} follows along the lines of the proof of \cref{lem:divisibility-keevash}.
    We omit the details.

    \subsection{Factor connector}
    Now we introduce an auxiliary result that allows us to connect the factors found during the cover down step.
    To begin, we set out some terminology.
    We start with an object tracking $(k-1)$-tuples that need to be connected with paths, and the sets of vertices where the vertices of those paths should belong.
    
	\begin{definition}[Restricted tips]\label{def:restricted-tips}
		Given $k, r \geq 0$, a pair $(\cT,\cZ)$ is a~\emph{$(k,r)$-system of restricted tips on vertex set $V$} if
		\begin{enumerate}[(i)]
			\item $\cT=(T_1, \dots T_{r})$ and for each~$q\in[r]$, $T_q$ is a set of $2s_q$ vertex-disjoint $(k-1)$-tuples in $V$,
			\item $\cZ=(Z_1,\dots, Z_r)$ is a tuple of sets of $V$ such that $Z_q \subseteq V$ is disjoint from every tuple in $\cT_q$.
		\end{enumerate}
        Moreover, if $r = \rho \binom{n}{k-1}$, $s_q = \tau n$ and $|Z_q| = \zeta n$ for each $q \in [r]$, then we call $(\cT, \cZ)$ a \emph{$(k,n, \rho, \tau, \zeta)$-system of restricted tips}.
	\end{definition} 

    Given a $k$-graph $H$ and a $(k,r)$-system of restricted tips~$(\cT,\cZ)$ on $V(H)$ (using the same names as in \cref{def:restricted-tips}), we say that the tuple~$(C,q,t,t')$ is a \emph{connector for~$(\cT,\cZ)$} if $q \in [r]$, $t,t' \in T_q$, and $C$ is a $(3k-2)$-vertex $k$-uniform path in $H$ whose terminals are $t$ and $t'$.
	We call the inner tuple $f=C-t-t'$ the \textit{connecting tuple} of~$(C,q,t,t')$ and we say that~$C$~\textit{connects}~$(t,t')$.
    If it is not necessary to specify $C$, we simply say that $f$ is \emph{a connecting tuple} of $(q,t,t')$.
	When it is clear from the context, we say the~$k$-uniform path~$C$ is the \emph{connector}.

    In our proof, we shall work with systems of restricted tips that are `typical', which as usual means that some simple statistics resemble those of the objects if they were chosen at random.
	
	\begin{definition}[Typical tips] \label{def:typical-tips}
        Let $(\cT,\cZ)$ be a $(k,n, \rho, \tau, \zeta)$-system of restricted tips on an $n$-set $V$,
        with $\cT = (T_1,\dots,T_r)$ and $\cZ = (Z_1,\dots,Z_r)$.
        We say that $(\cT,\cZ)$ is~\emph{$c$-typical} if
        \begin{enumerate}[(i)]
			\item \label{item:nicelydistributed-setvszi} 
            for $j \in [k+1]$, every $j$-set of vertices~$D\subseteq V$ is in~$(\zeta^{j}\pm c)r$ sets~$Z_q$,
            
			\item \label{item:nd-endtuples} every~$(k-1)$-tuple in $V$ appears in a set $T_q$ for~$(2\tau \rho \pm c)n$ choices of $q\in [r]$.

		\end{enumerate}
        
	\end{definition}

    Beyond typical systems of tips, they need to be located inside a hypergraph $H$ which also satisfies `typical' behaviour with respect to the tips. This means that, for instance, the number of connectors associated to each pair of tips is what one would expect if a hypergraph with that fixed density was chosen at random.
    The specific numbers appearing in the next properties might appear puzzling at first, but they are just what one gets from simple heuristic calculations assuming everything is distributed at random.

    \begin{definition}[Typical tips in host graph]\label{def:typical-tips-host-graph}
        Let~$H$ be an $n$-vertex $k$-graph of density $d$.
        Let~$(\cT,\cZ)$ be a $(k,n, \rho, \tau, \zeta)$-system of restricted tips on an $n$-set $V(H)$ with $\cT = (T_1,\dots,T_r)$ and $\cZ = (Z_1,\dots,Z_r)$.
		We say that~$(\cT, \cZ,H)$ is~\emph{$c$-typical} if
        \begin{enumerate}[(i)]
            \item \label{item:nicelydistributed-verticesvsconnectors} for every~$q\in [r]$ and every~$v\in Z_q$,~$v$ appears in the connecting tuple of\[(2 k \tau^2 d^{2k-1} \zeta^{k-1} \pm c)n^{k+1}\] many connectors $(C,q,t,t')$ with $t,t' \in T_q$, 
            
            \item \label{item:nicelydistributed-edgesvsconnectors} every edge of $H$ is in the path $C$ of \[( 2 k (2k-1) \tau^2 \rho d^{2k-2} \zeta^k \pm c_1)n^{k+1}\]  connectors $(C,q,t,t')$ with $q \in [r]$ and $t,t' \in T_q$ for $(\cT,\cZ)$ in total, and

            \item \label{item:nicelydistributed-edgesvsconnectors-pairs} every pair of edges of $H$ is in the path $C$ of at most $n^k$ connectors $(C,q,t,t')$ with $q \in [r]$ and $t,t' \in T_q$ for $(\cT,\cZ)$ in total.
        \end{enumerate}
    \end{definition}

    We introduce another type of typicality, which bears some similarities with the terminology introduced in \cref{subsection:keevash}.
	
	\begin{definition}\label{def:typical-wrt-N}
		Let $H$ be a~$k$-graph of density $d$, and let $\cN$ be a family of vertex sets.
		We say that~$H$ is~\emph{$(c,{\hk})$-typical with respect to~$\cN$} if for any~$h'\leq {\hk}$ and $\{f_1, \dots, f_{h'}\} \subseteq \binom{V(H)}{k-1}$, we have
        \begin{equation*}
            \Big|\bigcap_{i\in [h']} N(f_i) \cap N \Big| = (d^{h'}(H)\pm h'c)|N|
        \end{equation*}
		for every~$N\in \cN$.
		
		Similarly, if~$H$ is~$\cP$-partite with~$\cP=(P_1,\dots, P_t)$, we say that~$H$ is \textit{$(c,{\hk}, \cP)$-typical with respect to~$\cN$} if for any~$h'\leq {\hk}$ and $\{f_1, \dots, f_{h'}\} \subseteq \binom{V(H)}{k-1}$, we have
        \begin{equation*}
            \Big|\bigcap_{i\in [h']} P_j \cap N(f_i) \cap N \Big| = \bigg(\prod_{r=1}^{h'}d_{\bi(f_r)+e_r}(H)\pm h'c\bigg)|N\cap P_j|
        \end{equation*}
		for every~$N\in \cN$ and~$j\in [t]$.
	\end{definition}
	
	Now we can state our Factor Connector proposition, which takes as an input a sufficiently typical system of tips, living inside a typical hypergraph, and outputs spanning paths connecting the given tips in pairs.
	
	\begin{proposition}[Factor Connector] \label{pro:factor-connector-packing}
		Let $ 1/k,d \gg  \upsilon, \zeta \gg \tau \gg c_3 \gg c_2 \gg c_1 \gg 1/n$, $1/{\hk} \gg 1/n$, $\zeta\geq \upsilon$,
        $r = \binom{n}{k-1}$ and $\rho =1$. 
		Let~$H$ be an $n$-vertex $k$-graph with density~$d$.
        Let~$(\cT,\cZ)$ be a $(k,n, \rho, \tau, \zeta)$-system of restricted tips on $V(H)$ with $\cT = (T_1,\dots,T_r)$ and $\cZ = (Z_1,\dots,Z_r)$.
        Let $\cM=(M_1,\dots,M_r)$ be a family of matchings with $V(M_q) = T_q$ for each $q \in [r]$.
		Let $\cN$ be a family of vertex-sets.
        Suppose that
        \stepcounter{propcounter}
		\begin{enumerate}[label = {{\rm (\Alph{propcounter}\arabic{enumi})}}]
            \item \label{itm:factor-connector-packing-in-1} $(\cT,\cZ)$ is~$c_3$-typical, and $(\cT, \cZ,H)$ is $c_3$-typical,
            \item \label{itm:factor-connector-packing-in-2} the family $\cN$ has at most $n^{{\hk}k}$ vertex-sets, each of size at least $\upsilon n$, with $\cZ \subset \cN$,
            and
            \item \label{itm:factor-connector-packing-in-3} $H$ is~$(c_1,{\hk})$-typical with respect to~$\cN$.
        \end{enumerate}
        Then there is a family of matchings $\cM' = (M_1',\dots,M_r')$ with $V(M_q') \subset T_q$ and a packing of path tilings $\cQ_1,\dots,\cQ_r \subset H$ such that for $\cQ = \bigcup_{q\in [r]} \cQ_q$ and for each $q \in [r]$,
		\begin{enumerate}[label = {{\rm (\Alph{propcounter}\arabic{enumi})}}, resume]
            \item \label{itm:factor-connector-packing-out-1} $M_q\cup M_q'$ forms a Hamilton cycle on $T_q$,
        
            \item \label{itm:factor-connector-packing-out-2} for each $tt' \in M_q'$, there is a path in $\cQ_q$ with terminals $t$ and $t'$, 

            \item \label{itm:factor-connector-packing-out-3} we have $V(\cQ_q) \sm V(T_q) = Z_q$, and
            
			\item \label{itm:factor-connector-packing-out-4}  $H-\cQ$ is~$(c_2,{\hk})$-typical with respect to~$\cN$. 
		\end{enumerate}
	\end{proposition}
    A few remarks about this statement are necessary.
    First, the rôle of the matchings $\cM = (M_1, \dotsc, M_r)$ is to indicate which pairs of tips are the endpoints of some tight paths in our given factor. That is, if $e, f$ are $(k-1)$-tuples joined by an edge of $M_q$, it means that there is a path in the $q$th path factor whose endpoints are precisely the reverse of $e$ and $f$. When joining those paths with tight paths to form a cycle, we cannot put a connector between $e$ and $f$; but instead all the tips must be collectively joined in a cyclical way. This is tracked by the output matchings $\cM' = (M'_1, \dotsc, M'_r)$, where $tt'$ belong to the matching if we put a path connecting tips $t$ and $t'$. The fact that $M_q \cup M'_q$ form a (graph) Hamilton cycle on $T_q$ ensures that indeed we get the desired cyclic shape as an output.
    
    Secondly, note that there are three parameters $c_1, c_2, c_3$ measuring the error in the `typicality' properties, where the smaller, the better. Not all objects have the same level of typicality, here the tips have error $c_3$, the host hypergraph has error $c_1$, and the output has error $c_2$. The reason for this is that, in the cover down process, the tips will be obtained as the final object after completely covering some level of the vortex; and the Factor Connector builds the required object using elements from the next level. To make this approach work, one needs some kind of `regularity boosting' to make sure the error terms do not increase without control in the iterative applications of the cover down; and this is precisely what is achieved with this proposition.

	\section{Proof of the main result}\label{sec:walecki-proof}
	
	In this section, we derive our main result.
	
	\begin{proof}[Proof of \cref{thm:main-preprocessed}]
		
		Given $k$, we introduce constants $\eps,\,b,\, g,\, m,\,\tau, \beta,\, c_2,\, \hk,\, c_1,\, c_0, \, N,\, n$ and
		\begin{align*}
			\frac{1}{k} \gg \eps \gg \frac{1}{b},\frac{1}{g},\frac{1}{m} \gg   \tau, \beta \gg \frac{1}{\hk}, c_3 \gg c_2 \gg  c_1  \gg c_0 \gg \frac{1}{N} \gg \frac{1}{n}\,.
		\end{align*}
		Let $G$ be $k$-graph on $n$ vertices.
		Let $V_1 = V(G)$.
		Let $V_2 \subset V(G)$ be a set with $|V_2| = \lceil\eps n\rceil\pm k$ such that $k$ divides $|V_2|$.
		Suppose that $G$ is $kf$-regular and contains all edges with at least $2$ vertices in $V_2$.
        Let $K$ be the complete $k$-graph on $V(G)$.
		Let $\cV = (V_1,\dots,V_{t+2})$ be a $k$-divisible $(\eps,N)$-vortex of $V(G)$.
		Greedily select nested sets $V_2 \supseteq V_3 \supseteq \dots \supseteq V_t$ such that $\cV = (V_1,\dots,V_{t+2})$ is a $k$-divisible $(\eps,N)$-vortex of $V(G)$.
		For $i \in [t]$, let $P_i = V_i \sm V_{i+1}$ and $\cP_i = \{P_1, \dots, P_i,P_{i+1}, V_{i+2}\}$.
		We have to show that $G$ has a decomposition into Hamilton cycles.

		\subsection{Allocation}
		
		Let ${f}_1 = f$, ${f}_i = \tfrac{1}{k} \binom{|V_i|-1}{k-1}$  for $i \in [2,t]$ and ${f}_{t+1} = 0$.
		Moreover, let $r'_t = f_t$, $r'_0 = N^{2k} r'_t$, $r'_1 = {f}_1 - {{f}_{2}} - r'_0$  and $r'_i = {f}_i - {{f}_{i+1}}$ for $i \in [2,t-1]$.
		(We define $r'_0$ with some special purpose in mind in Step 3.)
		{Set $s_i= 2k (k-1)! \lfloor \tau |V_i| \rfloor$ for  $i \in [t]$.}
		For every $i \in [t-1]$, fix an $m$-vertex $k$-uniform path  $P_{i}^{\buf} \subset K[V_i] - K[V_{i+1}]$ with terminal tuples in $f,f'$ in $P_{i+1}$.
		We also fix an (arbitrary) $m$-vertex $k$-uniform cycle  $P_{t}^{\buf} \subset K[V_t]$.
		Set $Q_{i,1} = P_i \cap V(P_{i}^{\buf})$, $Q_{i,2} = P_{i+1} \cap V(P_{i}^{\buf})$ and $Q_{i,3} = V_{i+2} \cap V(P_{i}^{\buf})$.
		We choose $P_{i}^{\buf}$ such that $P_{i}^{\buf} - V(f \cup f')$ is aperiodic for $(Q_{i,1},Q_{i,2},Q_{i,3})$.
		
		By \cref{pro:allocation} applied with $r'_0+r'_1$ playing the role of $r_1$ the following holds.
		(To avoid confusion about $t=0$, see the remark afterwards.)
        There is a {$(\cV,\cP^{\buf},r,s,\beta,b,g)$-allocation} $(\hat \cC_1^{\ham},\cC_2^{\ham},\dots,\cC_t^{\ham})$.
        We split $\hat \cC_1^{\ham}$ arbitrarily into $r_0'$ cycles $  \cC_0^{\ham}$ and $r_1'$ cycles $  \cC_1^{\ham}$.
        For $i \in [0,t]$, denote $\cC_i^{\ham} = (C_{i,q}^{\ham})_{q \in {[r'_i]}}$.
        We write $C_{i,q}^{\ham} = \cP_{i,q}^{\con} \cup \cP_{i,q}^{\buf} \cup \cP_{i,q}^{\pip}$ as the union of a path $\cP_{i,q}^{\pip}$ {(pipeline)}, a $P_{i}^{\buf}$-tiling $\cP_{i,q}^{\buf}$ {(buffer)} and a path tiling $\cP_{i,q}^{\con}$ {(connections)}.
        For every $i \in [t]$ and $\ell, h \geq 0$ with $\ell+h \leq k$, let  $\bi=\bi_{i,\ell,h}$.
        Counting all indices with respect to $\cP_i$, we have
        \begin{equation}\label{itm:edge-counts}
        	|G_{\bi}| = \sum_{j=0}^{t} \sum_{q=1}^{r'_j} |(C_{j,q}^{\ham})_{\bi}|\,.
        \end{equation}
        Indeed, for $\ell+h>0$ use \eqref{equ:allocation} of \cref{pro:allocation} at level $i$.
        For $(\ell,h)=(0,0)$ and $i=1$, use the separate identity in \cref{pro:allocation}.
        For $(\ell,h)=(k,0)$ and $i\geq2$, use \eqref{equ:allocation} at level $i-1$.
        Whenever the original first family occurs in these sums, it contributes both $\cC_0^{\ham}$ and $\cC_1^{\ham}$ after splitting them.

        For later reference, let us record the following fact.
        By \cref{def:allocation,def:pipe,def:structured-cycle}, we have for each $i \in  [1,t-1]$ and $q \in [r'_i]$,
        \begin{equation}\label{eq:pipe+buf+tips}
        	|V_i| = |V(\cP_{i,q}^{\pip})\cap V_i| +s_i|V(P_{i}^{\buf})| + (s_{i}+1)g \,.
        \end{equation}
        Moreover, for $i=t$ and $q \in [r'_t]$,
        \begin{equation}\label{eq:pipe+buf+tips-last}
        	|V_t| = |V(\cP_{t,q}^{\pip})\cap V_t| +s_t|P_{t}^{\buf}|  \,.
        \end{equation}
         
		\subsection{Switchers}
		
		Our plan is to pack the Hamilton cycles of $\cC_1^{\ham},\dots,\cC_{t-1}^{\ham}$ and the cycle factors of $\cC_t^{\ham}$ into $G$ preserving the edges counts of~\eqref{itm:edge-counts}.
		We then turn the cycle factors of $\cC_t^{\ham}$ into Hamilton cycles using that some of the Hamilton cycles of $\cC_1^{\ham}$ have been packed in a special way that allows to switch edges.
		In the following we set up this switching mechanism.
		
		Recall that $r'_0 = N^{2k} r'_t$, and note that there are $(|V_t|)_{2k-2} \leq N^{2k}$ (ordered) paths in $G[V_t]$ with $2(k-1)$ vertices.
		
		\begin{claim}[Switcher]\label{cla:switcher}
			There is a $\cP_1$-preserving packing of the Hamilton cycles of $\cC_0^{\ham}$ (keeping the names for convenience) with the following properties.
            For each $q \in [r'_t]$ and disjoint $Y,Y'$ $(k-1)$-tuples in $V_t$, there is a unique $p = p(q,Y,Y') \in [r'_0]$ and a cycle $C_{0,p}^{\ham} \in \cC_0^{\ham}$ such that the following holds for the path $P=YY' \subset G[V_t]$.
			\begin{enumerate}[\upshape(1)]
                \item \label{itm:switcher-1-out} there is a path $XX'$ of order $2(k-1)$ in $G[V_1 \sm V_2]$,
				\item \label{itm:switcher-2-out} $C_{0,p}^{\ham}$ has subpaths $X  \hat{Y}$ and $\hat{X'} Y'$, where $\hat{X'}$ and $\hat{Y}$ are obtained from $X'$ and $Y$ by reversing the order,
			\end{enumerate}
			Let $\cB_q$ be the family that contains for each $P = YY' \subset G[V_t]$ the path $XX'$ that corresponds to $p(q,Y,Y')$.
            The elements of $\cB_q$ are pairwise vertex-disjoint.
		\end{claim}
		\begin{proof}
			We can place the cycles one after another greedily, avoiding all edges used before.
            More precisely, for given $q \in [r'_t]$ and disjoint $Y,Y'$ $(k-1)$-tuples in $V_t$, we select an unused $p = p(q,Y,Y') \in [r'_0]$ arbitrarily.
            Recall that $C_{0,p}^{\ham}$ contains a copy of the aperiodic path $P_{1}^{\buf}$.
            Moreover, $G$ is nearly complete, that is, missing at most $k$ edges at every vertex.
            Furthermore, in previous steps, we have used at most $kr'_0 \leq N^{k-1}$ edges at every vertex.
            Since $|V_1| -|V_2| \geq n/2$, we may therefore re-embed $C_{0,p}$ greedily, disjointly, and $\cP_1$-preservingly from the rest, while satisfying properties~\ref{itm:switcher-1-out} and~\ref{itm:switcher-2-out}.
		\end{proof}

		Suppose that $\cC_0^{\ham}$ is the packing from \cref{cla:switcher}.
		We remark that $G-\cC_0^{\ham}$ is still $kf'$-regular with $kf' \geq \binom{n-1}{k-1} - N^{4k}$.
    
        The following (self-contained) lemma shows the main property we will use of the cycles~$C_{0,p}^{\ham}$ found in Claim~\ref{cla:switcher}.

        \begin{lemma}[Fusion]\label{lem:fusion}
            Let $C,C',D$ be edge-disjoint cycles, where $C$ and $C'$ are vertex-disjoint.
            Let $X,X'$ be consecutive $(k-1)$-vertex subpaths of $C$.
            Let $Y,Y'$ be consecutive $(k-1)$-vertex subpaths of $C'$.
            Suppose that $D$ admits a cyclic ordering $R X \hat{Y} Q \hat{X'} Y'$, where $\hat{X'}$ and $\hat{Y}$ are obtained from $X'$ and $Y$ by reversing the order.
            Then there are cycles $\overline C$ and $\overline D$ such that $V(\overline C) = V(C) \cup V(C')$,  $V(\overline D) = V(D)$ and $E(\overline C) \cup E(\overline D) = E(C) \cup E(C') \cup E(D)$.
        \end{lemma}
        \begin{proof}
            We denote $C = R'   X   X'$ and $C' = Q'  Y   Y'$.
			Let $\hat{Q}$ and $\hat{Q'}$ be the paths obtained from $Q$ and $Q'$ by reversing the order.
			From this we obtain two new cycles:
			\begin{align*}
				\overline  C &= R'\, X\, \hat{Y}\, \hat{Q'}\, \hat{Y'}\, X'  
				\\ \overline D &= R\, X\,  X'\, \hat{Q}\,  Y\,  Y'
			\end{align*}
            In particular, for $\overline C$, we use the edges indicated as follows:
            \begin{align*}
                \overline  C &= \overset{1.}{\overrightarrow{R'  X}} +  \overset{2.}{\overrightarrow{X  \hat{Y} }} + \overset{3.}{\overrightarrow{\hat Y \hat{Q'}  \hat{Y'} }} + \overset{4.}{\overrightarrow{\hat{Y'}  X'}} + \overset{5.}{\overrightarrow{ X'R'}} \\
                C &= \overset{1.}{\overrightarrow{R'  X}}    \overset{5.}{\overrightarrow{ X' R' }}\\
                C' &= \overset{3.}{\overleftarrow{ Y' Q' Y}}   Y' \\ 
                D &= R  \overset{2.}{\overrightarrow{X  \hat{Y}  }} Q  \overset{4.}{\overleftarrow{\hat{X'}  Y'}} R\,.
            \end{align*}
            Moreover, for $\overline D$, we use the edges indicated as follows:
            \begin{align*}
                \overline  D &= \overset{1.}{\overrightarrow{R  X}} + \overset{2.}{\overrightarrow{ X X'}} + \overset{3.}{\overrightarrow{X' \hat{Q} Y }}  +   \overset{4.}{\overrightarrow{ Y   Y'}} +\overset{5.}{\overrightarrow{ Y' R}}\\
                C &=  R'  \overset{2.}{\overrightarrow{X     X'}} R' \\
                C' &=   Y' Q' \overset{4.}{\overrightarrow{ Y    Y '}}\\ 
                D &= \overset{1.}{\overrightarrow{R   X}} \overset{3.}{\overleftarrow{ \hat{Y}   Q    \hat{X'} }} \overset{5.}{\overrightarrow{ Y'   R }}\,.
            \end{align*}
            It is easy to check that this gives the desired decomposition.
        \end{proof}
		 
        Let
        \begin{equation}\label{equ:def-G0}
            G_0 = G - \cC_0^{\ham}
        \end{equation}
        and observe that~$G_0[V_i]$ is~$(c_0,{\hk})$-typical since~$\cC_0^{\ham}$ does not have any edge fully contained in~$V_3$ and~$\Delta(\cC_0^{\ham})\leq kr_0' \leq (N!)^2 \ll c_0 |V_3|$.

		\subsection{Pipeline}
        For each $i \in [t]$, let $\cP_i^{\pip} = \{\cP_{i,q}^{\pip} \colon q \in [r'_i]\}$.
        In the following, we re-embed the paths and cycles of $\cP_i^{\pip}$ in a~$\cP_i$-preserving way in~$G_0$, which in particular preserves the edge counts of \eqref{itm:edge-counts}.
        To this end, we introduce a few additional parameters and objects.
        
        For $i \in [t-1]$, let $r_i = \binom{|P_{i+1}|}{k-1}$ and take $r_t = f_t$.
        Recall that $Q_{i,1} = P_i \cap V(P_{i}^{\buf})$, $Q_{i,2} = P_{i+1} \cap V(P_{i}^{\buf})$ and $Q_{i,3} = V_{i+2} \cap V(P_{i}^{\buf})$.
        For each $i \in [t]$, let $R_{i,1} = P_i$, $R_{i,2} = P_{i+1}$ and $R_{i,3} = V_{i+2}$.
        For every~$i \in [t-1]$ let~$r_i = \binom{P_{i+1}}{k-1}$, let~$r_t= r_t'$, and for each $q \in [r_i]$ and~$p\in [3]$, let
        \begin{equation*} 
        	\chi_{i, p} = \frac{|V(\cP_{i,q}^{\pip}) \cap R_{i,p}|}{|R_{i,p}|}\,,
            \quad
            \upsilon_{i, p} = \frac{s_i|Q_{i,p}|}{|R_{i,p}|}\,,
            \quad
            \tau_i  = \frac{s_{i}+1}{|R_{i,2}|}
            \quad \text{and}  \quad
        	\zeta_i  = \frac{(s_{i}+1) g}{|R_{i,2}|}   \, .
        \end{equation*}
		
	\begin{claim}[Pipeline]\label{cla:pipeline}
		For every $i \in [t]$, there are families $\cX_i = \{X_{i,q}\}_{q \in [r_i]}$, $\cY_i = \{Y_{i,q}\}_{q \in [r_i]}$ and $\cZ_i = \{Z_{i,q}\}_{q \in [r_i]}$ with $Z_{i,q} \subset P_{i+1}$ such that for every $ q\in [r_i]$,  $\cV_{i,q} = \{X_{i,q},Y_{i,q},\,Z_{i,q}\}$ is a partition of $V_i$.
		Moreover, for every $i \in [t-1]$, $q \in [r_i]$ and for every $  p \in [3]$,
		\begin{enumerate}[\upshape (P1)] 
			\item \label{itm:cla-pipeline-XYZ-out-1} $|X_{i,q} \cap R_{i,p}| = \chi_{i,p}|R_{i,p}|$, $|Y_{i,q} \cap R_{i,p}| = \upsilon_{i,p}|R_{i,p}|$, and $|Z_{i,q}| = \zeta_{i}|R_{i,2}|$.
			\item \label{itm:cla-pipeline-XYZ-out-2} $|X_{t,q} \cap R_{t,1}| = \chi_{t,p}|R_{t,1}|$ and $|Y_{t,q} \cap R_{i,1}| = \upsilon_{i,1}|R_{i,1}|$.
			\item \label{itm:cla-pipeline-XYZ-out-3} for all~$D_p\subseteq R_{i,p}$ for $p\in[3]$ with~$|D_1|+|D_2|+|D_3|=k+1$, we have
			\begin{align*}
				|\{q\in [r_i] \colon D_1\cup D_2\cup D_3\subseteq X_{i,q}\}| 
				&=
				\big(\prod_{p\in [3]}\chi_{i,p}^{|D_p|} \pm c_2\big) r_i\,,\\
				|\{q\in [r_i] \colon D_1\cup D_2\cup D_3\subseteq Y_{i,q}\}| 
				&=
				\bigg(\prod_{p\in [3]}\upsilon_p^{|D_p|} \pm c_2\bigg)r_i
				\,, \qquad\text{ and }\\
				|\{q\in [r_i] \colon D_2 \subseteq Z_{i,q}\}| 
				&=
				(\zeta_p^{|D_2|} \pm c_2)r_i,
			\end{align*}
		\end{enumerate}
	
	For every $i \in [t]$ and $q \in [r_i']$, there is a $\cP_i$-preserving re-embedding of the pipeline $\cP_{i,q}^{\pip}$ into $G$ if $q \in [r_i]$ and a $\cP_i$-preserving embedding of $\cC_{i,q}^{\ham}$ into $G$ for $r \in [r_i+1,r_i']$.
	Moreover, the following holds.
	\begin{enumerate}[\upshape (P1),resume]
		\item \label{itm:cla-pipeline-XYZ-out-4}
		The embedded~$k$-graphs pack as follows:
		\begin{align*}
			\fP^{\pip} = \bigdcup_{i=1}^{t} \bigg(\bigdcup_{q=1}^{r_i} \cP_{i,q}^{\pip} 
			\dcup \bigdcup_{q=r_i+1}^{r_i'} C_{i,q}^{\ham} \bigg)\subset G_0 = G - \cC_0^{\ham}\,.
		\end{align*}
		\item\label{itm:cla-pipeline-correct-sets} We have $V(\cP_{i,q}^{\pip}) = X_{i,q}\cup \bigcup_{j = 1}^{i-1} P_{j}$ for every $q \in[r_i]$ and $i \in [t]$.
		\item \label{itm:pipeline-degree-divisibility-G} For every~$i\in[t]$ and~$q\in [r_i]$, let~$t_{i,q,1}$ and $t_{i,q,2}$ be the terminals of the pipeline~$\cP_{i,q}$.
		Then the multiset~$\displaystyle\bigcup_{q\in [r_i]} \{t_{i,q,1}\} \cup \{t_{i,q,2}\}$ is degree-conforming,
		Moreover, for each $(k-1)$-tuple in $P_{i+1}$, there are at most $c_1 r_i$ many $q \in [r_i]$ such that $t$ is a reversed terminal of $P_{i,q}^{\pip}$.
		\item \label{itm:pipeline-fusion} for every~$q\in [r_t]$, the pipeline~$\cP_{t,q}^{\pip}$ contains the paths of~$\cB_q$ as subpaths (see~\cref{cla:switcher}).
	\end{enumerate} 

	Furthermore, let~$G' = G - (\fP^{\pip}  \cup \cC_0^{\ham})$, then
	\begin{enumerate}[\upshape (P1), resume]
		\item \label{itm:pipeline-typical-out} for every~$i\in [t]$, the hypergraph~$G'[V_{i}] - G'[V_{i+1}]$ is $(c_1, \hk,\cR_i)$-typical with respect to
		\[ 
		\cN_i = \{X_{i,q}\}_{q\in [r_i]} \cup \{Y_{i,q}\}_{q\in [r_i]} \cup \{Z_{i,q}\}_{q\in [r_i]} \cup \{V_{i}, R_{i,1}, R_{i,2}, R_{i,3}\}\,.
		\]
		\item \label{itm:pipeline-degree} 
		For every $i \in [t-1]$ and $v \in V_i$,
		\begin{itemize}[-]
			\item let $r_{i,v,Y}$ count the $q \in [r_i]$ with $v \in Y_{i,q}$,
			\item let~$r_{i,v,Z}$ count the~$q\in [r_{i}]$ with~$v\in Z_{i,q}$ (with $r_{0,v,Z}=0$),
			\item let~$r_{i,v,P}$ count the~$q\in [r_{i}]$ such that~$v$ is in a terminal of the pipeline~$\cP_{i,q}^{\pip}$ (with~$r_{0,v,P}=0$).
		\end{itemize}
		Then for every $i \in [t-1]$, the following holds.
		If $v \in V_i \setminus V_{i+1}$, then
		\begin{equation*}
			|G'[V_i](v)| = k \left(r_{i,v,Y} + r_{i-1,v,Z} + \frac{r_{i-1,v,P}}{2} + \frac{s_{i-1}}{k-1}\binom{|R_{i,2}|-1}{k-2} \right) \,.
		\end{equation*}
		Moreover, if $v \in V_{i+1} \setminus V_{i+2}$, then
		\begin{equation*}
			|(G'[V_i]-G'[V_{i+1}])(v)| = k\left(r_{i,v,Y} -\frac{s_{i}}{(k-1)!}\binom{|R_{i,2}|-1}{k-2} \right)\,. 
		\end{equation*}
		Finally, if $v \in V_{i+2}$, then
		\begin{equation*}
			|(G'[V_i]-G'[V_{i+1}])(v)| = k r_{i,v,Y}\,. 
		\end{equation*}                
	\end{enumerate}         
	Finally, for $i=t$ we have
	\begin{enumerate}[\upshape (P1), resume]
		\item \label{itm:pipeline-degree-divisible-t} For every $v \in V_t$, let $r_{t,v,Y}$ count the $q \in [r_t]$ with $v \in Y_{t,q}$.
		Then
		\begin{equation*}
			|G'[V_t](v)| = k\left(r_{t,v,Y} + r_{t-1,v,Z} + r_{t-1,v,P}/2 + \frac{s_{t-1}}{k-1}\binom{|R_{i,2}|-1}{k-2} \right) \,.
		\end{equation*}
	\end{enumerate}
\end{claim}
		
		The proof of \cref{cla:pipeline} can be found in \cref{sec:pipeline-proof}.
        We apply \cref{cla:pipeline} to obtain families $\cX_i = \{X_{i,q}\}_{q \in [r_i]}$, $\cY_i = \{Y_{i,q}\}_{q \in [r_i]}$ and $\cZ_i = \{Z_{i,q}\}_{q \in [r_i]}$ as well as a $\cP_i$-preserving re-embedding of the pipeline $\cP_{i,q}^{\pip}$ into $G$ if $q \in [r_i]$ and a $\cP_i$-preserving embedding of $\cC_{i,q}^{\ham}$ into $G$ for $r \in [r_i+1,r_i']$ with the properties as detailed in the claim.
        The following definition, helps us to restore the picture in which each $C_{i,q}^{\ham}$ is a Hamilton cycle.
                
        \begin{definition}[Allocation-preserving]\label{def:allocation-preserving}
            For $i \in [t-1]$ and $q \in [r_i]$, a re-embedding of $C_{i,q}^{\ham}$ is \emph{allocation-preserving} if
            \begin{enumerate}[(1)]
                \item the re-embedding is~$\cP_{i}$-preserving,
                \item $\cP_{i,q}^{\pip}$ is re-embedded as in \cref{cla:pipeline} with terminals $t, t'$,
                \item $\cP_{i,q}^{\buf}$ is embedded such that $V(\cP_{i,q}^{\buf}) = Y_{i,q}$ with terminals $\{t_1,t_1',\dots,t_{s_i},t_{s_i'}\}$,
                \item $\cP_{i,q}^{\con}$ is embedded such that $V(\cP_{i,q}^{\con}) \sm V( T_{i,q}) = Z_{i,q} $ and the reversed terminals of each path of $\cP_{i,q}^{\con}$ are in $T \cup \{t,t'\}$.
            \end{enumerate}
            Similarly, for $q \in [r_t]$, a re-embedding of $C_{t,q}^{\ham}$ is \emph{allocation-preserving} if
            \begin{enumerate}[(1),resume]
            	\item the re-embedding is~$\cP_{t}$-preserving,
            	\item $\cP_{t,q}^{\pip}$ is re-embedded as in \cref{cla:pipeline},
            	\item the cycle tiling $\cP_{t,q}^{\buf}$ is embedded such that $V(\cP_{t,q}^{\buf}) = Y_{t,q}$.
            \end{enumerate}
        \end{definition}
        
        For each $i \in [t]$ and $q \in [r_i]$, we re-embed $C_{i,q}^{\ham}$ to be {allocation-preserving}.
        Note that this can be done trivially, as we do not aim for a decomposition at this point.
        We then set $\fP_i^{\pip} = \bigcup_{q=1}^{r_i} \cP_{i,q}^{\pip} \cup \bigcup_{q=r_i+1}^{r_i'}C_{i,q}^{\ham}$ for $1 \leq i < t$ and  $\cP_t^{\pip} = \bigcup_{q=1}^{r_t} \cP_{t,q}^{\pip}\cup \bigcup_{q=r_t+1}^{r_t'}C_{t,q}^{\ham}$.
         
		\subsection{Cover down}\label{sec:cover-down}
		
		In the following, we pack the remainder of the $k$-graphs $\cC_{i}^{\ham}$ into $G'$ in a $\cP_i$-preserving way.
		For each $i \in [t]$, we first embed the path tilings $\cP_{i}^{\buf}$ using \cref{thm:keevash-directed} and then the path tilings $\cP_{i}^{\con}$ using \cref{pro:factor-connector-packing}.
		Put $\fP_{>i}^{\pip} = \fP_{i+1}^{\pip} \cup \dots \cup \fP_{t-1}^{\pip} \cup \cC_t^{\pip}$ for $i \in [0,t-2]$ and $\fP_{>t-1}^{\pip} = \cC_t^{\pip}$.
		Set $\cP_{>t}^{\pip} = \es$.
	 
		\begin{claim}[Cover down]\label{cla:cover-down}
			Let $i \in [t]$.
            Suppose that the cycles of $\cC_0^{\ham},\cC_1^{\ham},\dots,\cC_{i-1}^{\ham}$ have been re-embedded in an allocation preserving way, so that the following holds:
			\begin{enumerate}[\upshape (1)]
				\item \label{itm:cover-down-packing-in} $\cL_{i-1} = \cC_0^{\ham} \cup \dots \cup \cC_{i-1}^{\ham} \cup \fP_{>i-1}^{\pip}$ is a packing in $G$ and covers the edges of $G - G[V_{i}]$, 
				\item  \label{itm:cover-down-typical-in} $G'[V_{i}]- \cL_{i-1}$ is $(c_2, \hk)$-typical with respect to $\cN_i$.
			\end{enumerate}
            Then there is an allocation-preserving re-embedding of the cycles of $\cC_{i}^{\ham}$ such that the following holds:
			\begin{enumerate}[\upshape (i)]
				\item \label{itm:cover-down-packing-out} $\cL_{i} = \cC_0^{\ham} \cup \dots \cup \cC_{i}^{\ham} \cup \fP_{>i}^{\pip}$ is a packing that covers the edges of $G - G[V_{i+1}]$, 
				\item \label{itm:cover-down-typical-out} if $i < t$, then $G'[V_{i+1}]- \cL_{i}$ is $(c_2, \hk)$-typical with respect to $\cN_{i+1}$.
			\end{enumerate}
		\end{claim}
		
		\begin{proofclaim}
            The argument proceeds in two steps.
            Recall from \cref{def:structured-cycle} that each cycle of $\cC_i^{\ham}$ takes the form $C^{\ham} = \cP^{\con} \cup \cP^{\buf} \cup P^{\pip}$.
            Moreover, in \cref{cla:pipeline} we already embedded $P^{\pip}$.
			We first use \cref{thm:keevash-directed} to re-embed $\cP^{\buf}$ edge-disjointly and $\cP_i$-preservingly, which results in the updated $\cL_{i-1}$ decomposing the edges of~$G-G[V_{i+1}]$.
            To finish, we re-embed $\cP^{\con}$ edge-disjointly and $\cP_i$-preservingly using \cref{pro:factor-connector-packing} using some edges of $G[P_{i+1}]$.

            Set $G_i'' = G'[V_i] - G'[V_{i+1}] - \cL_{i-1}$.
            We begin with the case~$i\leq t-1$.
            
			\subsubsection{Setting up the path tiling decomposition}
            
            To apply \cref{thm:keevash-directed}, we need to verify the corresponding divisibility conditions.
            Set $s_i' = 2s_i/(k-1)!$ and note that $s_i'$ is an integer by definition of $s_i$.
            Let $\cR = (R_1,\dots,R_5)$ be a partition with $R_1 = P_i$, $R_2 = P_{i+1}$, $R_3 = V_{i+2}$, an $|P_{i+1}|$-set $R_4$ and a $s_i'$-set $R_5$.
            Since $r_i = \binom{|P_{i+1}|}{k-1}$, we can write $\binom{R_4}{k-1} = \{g_q\}_{q \in [r_{i+1}]}$.
            Let $\cG = \cG_1 \dot \cup \cG_2$ be the {$(G''_i,\cR,\cY_i)$-host-digraph} as in \cref{def:host-graph}.
            Let $P$ be a copy of $P_{i}^{\buf}$ with partition $(Q_1,Q_2,Q_3) = (Q_{i,1},Q_{i,2},Q_{i,3})$.
            Let $\cQ = (Q_1, \dots, Q_5)$ be a partition with $(k-1)$-set $Q_4$ and a singleton $Q_5$.
            Let $\cH = \cH_1 \dot \cup \cH_2$ be the {$(P,\cQ)$-guest-digraph} as in \cref{def:guest-graph}.
            The next claim is a straightforward conclusion from the outcome of \cref{cla:pipeline}.
            We omitt the details.
            
            \begin{claim}\label{cla:typical-keevash}
            	$\cG$ is $(c,h,\cQ)$-typical $(\cH,\cQ)$-blow-up.
            \end{claim}
            
			 \begin{claim}\label{cla:divisible-keevash}
			 	$\cG$ is a $(\cH,\cQ)$-divisible $(\cH,\cQ)$-blow-up.
			 \end{claim}
			 
			\begin{proofclaim}[Proof of \cref{cla:divisible-keevash}]
            	Recall that $G_i'' = G'[V_i] - G'[V_{i+1}] - \cL_{i-1}$.
				Let $I = I(G''_i)$.
				Our goal is to apply \cref{lem:divisibility-keevash} with $(G,P,r,s,\cY) = (G_i'',P,r_i,s_i,\cY_i)$. 
                Note that assumptions~\ref{itm:divisibility-no-edges}, \ref{itm:divisibility-aperiodic} follow directly by definition of $P$ and $G_i''$.
                Moreover, assumption~\ref{it:divisibility-Y} follows from \cref{cla:pipeline}~\ref{itm:cla-pipeline-XYZ-out-1}.
    				
                For assumption~\ref{it:divisibility-edge-nonaux}, we recall \cref{def:structured-cycle,def:allocation}.
                Let us denote by $\cP_{i,q}^{\buf}$ the $P_i^{\buf}$-tiling from \cref{def:structured-cycle}\ref{itm:structured-cycle-buffer}.
                In addition, recall the edge-count~\eqref{itm:edge-counts} obtained in the allocation step.
                Fix $\bi \in I(P_{i}^{\buf})$ with respect to $(Q_{i,1},Q_{i,2},Q_{i,3})$.
                In the allocation, the only cycles with edges of type~$\bi$ are those of $\cL_{i-1} = \cC_0^{\ham} \cup \dots \cup \cC_{i-1}^{\ham} \cup \fP_{>i-1}^{\pip}$ and the $P_i^{\buf}$-tilings $\cP_{i,q}^{\buf}$ for $q \in [r_i]$.
                Since $G_i'' = G'[V_i] - G'[V_{i+1}] - \cL_{i-1}$, we only need to consider edges in~$P_{i,q}^{\buf}$.
                Recall that each tiling contains $s_i$ paths.
                It follows by the edge-count~\eqref{itm:edge-counts} that $|({G_i''})_{\bi}| = r_i s_i \cdot |{(P_i^{\buf})}_{\bi}|$.

				It remains to show \cref{itm:divisibility-degree-divisibility-G}.
				Let $G_i^\ast = G'[V_i] - G'[V_{i+1}]$ and $r_{v} = r_{i,v,Y} = |\{q \in [r] \colon v\in Y_q\}|$ for $v \in V_i$.
				Recall that $R_1 = P_i$, $R_2 = P_{i+1}$, $R_3 = V_{i+2}$ and $G_i'' = G_i^\ast - \cL_{i-1}$.
				
				First let $v\in R_1$.
				By \cref{itm:cover-down-packing-in}, every edge of $G$ through $v$ that is not covered by $\cL_{i-1}$ lies in $G_i''$.
				The packing $\cL_{i-1}$ contains one piece for each of the $\sum_{j=0}^t r'_j = f_1$ allocated factors.
				Recall that the pipelines $\cP_{i,q}^{\pip}$ with $q \in [r_i]$ end in $Y_{i,2} \subset R_2$.
				Exactly $r_i - r_v$ of these pipelines contain $v$ and thus contain $v$ internally.
				Each of the pipelines $\cP_{i',q'}^{\pip}$ with $i'\geq i$ also contains $v$ internally.
				The remaining pieces of $\cL_{i-1}$ come from cycle factors $\cC_0^{\ham},\cC_1^{\ham},\dots,\cC_{i-1}^{\ham}$.
				As $G$ is $kf_1$-regular, it follows that
				\begin{equation*}
					|G_i''(v)| = k f_1 -k (f_1 - r_i) - k (r_i - r_v) = k r_v \,.
				\end{equation*}
				
				Now let $v \in R_2 \cup R_3 = V_{i+1}$.
				Recall that $G' = G - (\fP^{\pip}  \cup \cC_0^{\ham})$.
				This implies that the buffers and connections used in $\cC_0^{\ham},\cC_1^{\ham},\dots,\cC_{i-1}^{\ham}$ to not use any edge that contains $v$.
				Hence $|G_i''(v)| = |G_i^\ast(v)|$ for every $v\in V_{i+1}$.
				 
				For $v\in R_2$, let $r'_v$ be the number of arcs of $\cG_1$ containing $v$.
				There are $\binom{|R_2|-1}{k-2}$ choices for the underlying $(k-1)$-set $f \subset R_2$ that contains $v$.
				Each of the $(k-1)!$ orderings of $f$ extends to an arc in $\cG_1$ with the last vertex in $R_5$.
				It follows that
				\begin{equation*}
					r'_v = \binom{|R_2|-1}{k-2}  (k-1)!   |R_5| 	= 2 s_i \binom{|R_2|-1}{k-2} \,.
				\end{equation*}
				So by \cref{itm:pipeline-degree} of \cref{cla:pipeline}, we obtain $|G_i''(v)| = k (r_v - r'_v/2)$ for $v \in R_2$ and $|G_i''(v)| = k r_v$ for $v \in R_3$.
				Together this gives \cref{itm:divisibility-degree-divisibility-G}.
      
                We have thus satisfied all assumptions of \cref{lem:divisibility-keevash}.
                Applying it then finishes the proof of the claim.
            \end{proofclaim}

            \subsubsection{Decomposing}

            The next allows us to re-embedd the tilings of $\cP_i^{\buf}$ in a controlled way.

            \begin{claim}\label{cla:keevash}
                There is a decomposition $\cD$ of $\cG$ into $\cQ$-partite copies of $\cH$.
                Let $\cP^{\buf} = \{\cP_{i,q}^{\buf}
                \}_{q \in [r_i]}$ be the re-embedding of the tilings of $\cP_i^{\buf}$.
                Denote by $\cT_i = \{T_q\}_{q \in [r_i]}$ the $(k,n,\rho,\tau,\zeta)$-system of restricted tips, where $T_q$ is generated by the reversed terminals of $\{P_{i,q}^{\buf}\}_{q \in [r_i]}$.
                Then $(\cT_i,\cZ_i,G'[V_{i+1} - \cL_{i-1}])$ is $c_3$-typical.
            \end{claim}

            The proof of \cref{cla:keevash} is a standard application of \cref{thm:nibbleEGJ,thm:keevash-directed}.
            We first apply \cref{thm:nibbleEGJ} to decompose all but $c_2/2$ of the edges such that the leftover and the tips are $c_1$-typical.
            We then finish the decomposition using \cref{thm:keevash-directed}.
            We omit the details.
 
			By construction of $\cG$ and $\cH$, we can view the decomposition returned by \cref{thm:keevash-directed} as a packing $\cP_{i,1}^{\buf}, \dots, \cP_{i,r_i}^{\buf} \subset G''_i$ such that for each $q \in [r_i]$, we have $V(\cP_{i,q}^{\buf}) = Y_{i,q}$ and~$\cP_{i,q}^{\buf}$ consists of $s_i$ vertex-disjoint copies of $P_i^{\buf}$.
            We re-embed the cycles $\cC_{i,q}^{\ham}$ according to this re-embedding of $\cP_{i,q}^{\buf}$ in an allocation-preserving way.
            We also denote by $\cT_i = \{T_q\}_{q \in [r_i]}$ the $(k,n,\rho,\tau,\zeta)$-system of restricted tips, where $T_q$ is generated by the reversed terminals of $\{P_{i,q}^{\buf}\}_{q \in [r_i]}$.

			\subsubsection{Connections}
			
			Our plan is to apply \cref{pro:factor-connector-packing} to connect up each of the path tilings obtained in the last step to a Hamilton cycle.
			For each $q \in [i]$, let $T_i$ bet the set of reversed terminals of each path of $\cP_{i,q}^{\buf}$ and also of $P_{i,q}^{\pip}$.
			Let $\cT_i = (T_{i,1},\dots,T_{i,r_{i}})$.

			Set $\cM_i=(M_1,\dots,M_r)$ to be a family of matchings with $V(M_q) = T_q$ for each $q \in [r]$, where the edges of $M_q$ encodes the pairing of terminals induced by the paths of $\cP_{i,q}^{\buf}$, which we obtained in the last step.
			Set $H_i = G_i'[P_{i+1}]$, and denote its density by $d_i$.
			Let $\cN_i'$ be obtained from $\cN_i$ by adding the elements of $\cY_{i+1}$.
			We want to apply \cref{pro:factor-connector-packing} with
			\begin{center}
				\begin{tabular}{ c  *{5}{|c} }
					object & $H_i$  & $ \cT_i$ & $\cZ_i$ & $\cM_i$ & $\cN_i'$   \\
					\hline
					playing the rôle of & $H$  & $ \cT  $ & $\cZ$  & $\cM$  &  $\cN$    
				\end{tabular}
				
				\vspace{1em}
				
				\begin{tabular}{ c  *{10}{|c} }
					parameter & $d_i$  & $\upsilon $ & $1$ & $\zeta_i$ & $\tau_i$ & $c_1$ & $c_2/2$ & $c_3$ &  $n$ & $\zeta$     \\
					\hline
					playing the rôle of & $d$  & $\upsilon $ & $\rho$ & $\zeta$ & $\tau$ &  $c_1$ & $c_2$ & $c_3$ &  $n$ & $\zeta$ 
				\end{tabular}
			\end{center}
			We need to check the assumptions of \cref{pro:factor-connector-packing}.
			To begin, recall from \cref{itm:pipeline-degree-divisibility-G} that for each $(k-1)$-tuple $t$ in $P_{i+1}$, there are at most $c_1 r_i$ many $q \in [r_i]$ such that $t$ is a reversed terminal of $P_{i,q}^{\pip}$.
			Moreover, $t$ is a reversed terminal of exactly $2s_i$ paths of $\cP_{i,q}^{\buf}$.
			Thus $(\cT_i,\cZ_i)$ is a $c_1$-typical $(k,|P_{i+1}|, 1, \tau_i, \zeta_i)$-system of restricted tips on $P_{i+1}$.
			{Hence, \cref{itm:factor-connector-packing-in-1} follows.}
			Moreover, \cref{itm:factor-connector-packing-in-2} follows by definition of $\cN_i$.
			Lastly, \cref{itm:factor-connector-packing-in-3} follows by \cref{itm:pipeline-typical-out}.
			
			We may t hus use \cref{pro:factor-connector-packing} to find a family of path tilings $\cQ_{i,1},\dots,\cQ_{i,r_i}$ such that for $\cQ_i = \bigcup_{q \in [r_i]} \cQ_q$ \cref{itm:factor-connector-packing-out-1,itm:factor-connector-packing-out-2,itm:factor-connector-packing-out-3,itm:factor-connector-packing-out-4} holds.
			Note that \cref{itm:factor-connector-packing-out-1} implies in particular that $\cP_{i,q}^{\pip} \cup \cQ_{i,q} \cup \cP_{i,q}^{\buf}$ forms a Hamilton cycle and thus an allocation-preserving re-embedding of of $\cC_{i,q}^{\ham}$ for each $q \in [r_i]$.
			Denote this packing of Hamilton cycles by $\cC_{i}^{\ham}$.
			
			To finish, we argue that \cref{itm:cover-down-packing-out,itm:cover-down-typical-out} are satisfied.
			Put $\cL_{i} = \cC_0^{\ham} \cup \dots \cup \cC_{i}^{\ham} \cup \fP_{>i}^{\pip}$
			Observe that $\cC_{i}^{\ham}$ satisfies \cref{itm:cover-down-packing-out} by choice of $\cP_{i,q}^{\buf}$.
		 	We also argue that then $G'[V_{i+1}] - \cL_{i}$ is $(c_2, \hk)$-typical with respect to $\cN_{i+1}$.
		 	This is because $G'[V_{i+1}]$ is $(c_1, \hk)$-typical by \cref{itm:pipeline-typical-out} and by removing $\cL_{i}$ the error is affected by at most $c_2/2$.
			This confirms \cref{itm:cover-down-typical-out} and concludes the case when $i\leq t-1$.

            \subsubsection{Cycle tilings}
                    
            Finally, when~$i=t$ we finish the proof of the claim with an application of Lemma~\ref{lem:divisibility-keevash-cycle} together with Theorem~\ref{thm:keevash-directed}.
            More precisely, to apply Theorem~\ref{thm:keevash-directed} we prove the following claims (analogous to \cref{cla:typical-keevash,cla:typical-keevash})

            To apply \cref{thm:keevash-directed}, we need to verify the corresponding divisibility conditions.
            Set $s_i' = 2s_i/(k-1)!$ and note that $s_i'$ is an integer by definition of $s_i$.
            Let $\cR = (R_1,\dots,R_5)$ be a partition with $R_1 = P_i$, $R_2 = P_{i+1}$, $R_3 = V_{i+2}$, an $|P_{i+1}|$-set $R_4$ and a $s_i'$-set $R_5$.
            Since $r_i = \binom{|P_{i+1}|}{k-1}$, we can write $\binom{R_4}{k-1} = \{g_q\}_{q \in [r_{i+1}]}$.
            Let $\cG = \cG_1 \dot \cup \cG_2$ be the {$(G''_i,\cR,\cY_i)$-host-digraph} as in \cref{def:host-graph}.
            Let $P$ be a copy of $P_{i}^{\buf}$ with partition $(Q_1,Q_2,Q_3) = (Q_{i,1},Q_{i,2},Q_{i,3})$.
            Let $\cQ = (Q_1, \dots, Q_5)$ be a partition with $(k-1)$-set $Q_4$ and a singleton $Q_5$.
            Let $\cH = \cH_1 \dot \cup \cH_2$ be the {$(P,\cQ)$-guest-digraph} as in \cref{def:guest-graph}. 
            
            \begin{claim}\label{cla:typical-keevash-cycle}
            	$\cG$ is $(c,h,\cQ)$-typical $(\cH,\cQ)$-blow-up.
            \end{claim}
             
            \begin{claim}\label{cla:divisible-cycle}
				$\fG_t'$ is $(\cW_t^{\buf},\cQ_t)$-divisible. 
			\end{claim}

            Since the arguments are quite similar (and even simpler), we omit the proofs of \cref{cla:typical-keevash-cycle,cla:divisible-cycle}.
            Now \cref{cla:divisible-cycle} together with the induction hypothesis tells us that $\fG_t'$ is $(\fW_t^{\buf},\cQ_t)$-divisible and a $(c_2,{\hk})$-typical $(\fW_t^{\buf},\cQ_t)$-blow-up with respect to $\cR_t$.
			It follows by \cref{thm:keevash-directed} that $\fG_t'$ can be decomposed into $s_tr_t$ copies of $\fW_t^{\buf}$.
            
			By construction of $\fG_t'$, we can view the decomposition returned by \cref{thm:keevash-directed} as a packing $\cP_{t,1}^{\buf}, \dots, \cP_{t,r_t}^{\buf} \subset G''_t$ such that for each $q \in [r_t]$, we have $V(\cP_{t,q}^{\buf}) = Y_{t,q}$ and~$\cP_{t,q}^{\buf}$ consists of $s_t$ vertex-disjoint copies of $P_t^{\buf}$.
            This proves \cref{cla:cover-down}.
		\end{proofclaim}

        Observe that for $i=1$, \cref{cla:cover-down}\ref{itm:cover-down-packing-in} is trivially satisfied.
        Moreover, \cref{cla:cover-down}\ref{itm:cover-down-typical-in} follows even with $c_1$ in place of $c_2$ from \cref{cla:pipeline}.
        Hence, we may apply \cref{cla:cover-down} inductively to obtain re-embeddings of $\cC_0^{\ham},\cC_1^{\ham},\dots,\cC_{t}^{\ham}$ that together decompose $G$.
		
		\subsection{Fusion}

        Among the cycle factors $\cC_0^{\ham},\cC_1^{\ham},\dots,\cC_{t}^{\ham}$, the only ones that are not Hamilton cycles are $C_{i,q}^{\ham}\in\cC_{t}^{\ham}$ with $q \in [r_t]$.
        Fix $q \in [r_t]$, and denote~$C = \cP^{\pip}_{t,q}$ and fix one cycle $C'$ from the cycle tiling~$\cP^{\buf}_{t,q}$.
        Let $YY' \subset C'$ be an arbitrary subpath with $Y,Y'$ of order $k-1$ each.
        By choice of $C_{0}^{\ham}$, there are a unique $p \in [r_0]$ and $(k-1)$-tuples $X,X'$ such that $D = C_{0,p}^{\ham}$ satisfies the outcome of \cref{cla:switcher}.
        Moreover, we are guaranteed that $XX' \subset C$ by \cref{cla:pipeline}~\ref{itm:pipeline-fusion}.
        By \cref{lem:fusion}, we can find a cycle $\overline C$ and a Hamilton cycle $\overline D$ that decompose $C \cup C' \cup D$ such that $V(\overline C) = V(C) \cup V(C')$.
        We repeat this~$s_t$ times until all cycles of the tiling $\cP_{t,q}^{\pip} \cup \cP_{t,q}^{\buf}$ have been fused.
        
        Iterating this fusion for all $q \in [r_q]$ gives the desired decomposition of $G$ into Hamilton cycles.
	\end{proof}

\section{Allocation proofs}
\label{sec:allocation-proof}

In this section, we show \cref{pro:allocation}.
The proof is based on the following two intermediate lemmas.
The first result provides an allocation with fewer requirements.

\begin{lemma}[Simple allocation]\label{lem:allocation-simple}
	For $1/k \gg \eps \gg \beta \gg 1/g \gg \tau \gg 1/N \gg 1/n$ the following holds.
	Let $G$ be a $k$-graph on $n$ vertices.
	Let $K$ be the complete $k$-graph on $V(G)$.
	Let $\cV = (V_1,\dots,V_{t+2})$ be a $k$-divisible $(\eps,N)$-vortex with $V_1 = V(G)$.
	For $j\in[t]$, let $\cP_j=\cP_j(\cV)=(P_1,\dots,P_j,P_{j+1},V_{j+2})$.
	Suppose that $G$ is $kf_1$-regular for an integer $f_1$ with $kf_1\geq\binom{n-1}{k-1}-k$ and contains all edges with at least $2$ vertices in $V_2$.
	Let $f_j=\tfrac1k\binom{|V_j|-1}{k-1}$ for $j\in[2,t]$ and let $f_{t+1}=0$.
	Let $r_j=f_j-f_{j+1}$ for $j\in[t]$.
	Suppose that for a (fixed) $i \in [t]$, there are cycle factors $S_1,\dots,S_{f_{i+1}}\subset K$ with the following properties.
	\begin{enumerate}[\upshape (a)]
		\item \label{itm:allocation-assumptions-spanning-P_j}
		For each $q\in[f_{i+1}]$, the vertices of each cycle of $S_q$ are contained in one of $P_1,\dots,P_i,V_{i+1}$.
		
		\item \label{itm:allocation-assumptions-edge-sum}
		For each $\bi=\bi_{i,\ell,h}\in I_k(\cP_i)$ with $h,\ell\geq0$ and $h+\ell=k$, we have $\sum_{q=1}^{f_{i+1}}|(S_q)_\bi|=|G_\bi|$. 
	\end{enumerate}
	
	Then there are cycle factors $F_q\subset K$ for $q\in[r_i]$ with the following properties.
	\begin{enumerate}[\upshape (i)]
		\item \label{itm:allocation-naive-containment}
		Each cycle $C \subset F_q$ is of order between $2k$ and $3k$.
		If $C$ has length $2k$, then there is a $(k,i,t)$-permissible triple $(j,\ell,h)$ such that $C \subset (F_q)_{\bi_{j,\ell,h}}$.
		If $C$ has length above $2k$, there is a $j\in[i]$ such that $C\subset K[V_j]-K[V_{j+1}]$, and $C$ has an edge contained in $P_j$.
		Moreover, the vertices of each cycle of $F_q$ are contained in one set of $P_1,\dots,P_{i-1},V_i$.
		
		\item \label{itm:allocation-naive-reservoir}
		The subgraph $(F_q)_{\bi_{j,\ell,h}}$ contains at least $\beta|V_j|$ cycles of length $2k$ for each $\bi_{j,\ell,h}\in I_k(\cP_i)$ such that either
		\begin{itemize}[-]
			\item $j\in[i-1]$ and $(j,\ell,h)=(j,0,0)$, or
			\item  $j=i$, the triple $(j,\ell,h)$ is $(k,i,t)$-permissible and $(j,\ell,h)\neq(i,k,0)$.
		\end{itemize}
		Moreover, $(F_q)_\bi$ is empty for all other indices $\bi\in I_k(\cP_i)$.
		
		\item \label{itm:allocation-naive-edge-type}
		For each $\bi=\bi_{i,\ell,h}\in I_k(\cP_i)$ with $\ell+h \in [0,k-1]$, we have
		\[
		\sum_{q=1}^{f_{i+1}} |(S_q)_\bi|+\sum_{q=1}^{r_i}|(F_q)_\bi|=|G_\bi|\,.
		\] 
	\end{enumerate}
\end{lemma}

The second result turns the simple cycle factors of \cref{lem:allocation-simple} into structured ones.

\begin{lemma}[Structuring cycles]\label{lem:structuring-cycles}
	For $1/k \gg \eps \gg 1/b,1/m,1/g,\beta' \gg \beta,\tau \gg 1/N \gg 1/n$ the following holds.
	Let $K$ be the complete $k$-graph on $n$ vertices.
	Let $\cV=(V_1,\dots,V_{t+2})$ be an $(\eps,N)$-vortex with $V_1=V(K)$.
	Let $\cP_j=\cP_j(\cV)$ for $j\in[t]$.
	Fix $i\in[t]$, and set $s=2k\lfloor\tau|V_i|\rfloor$.
	Let $P^{\buf}\subset K[V_i]-K[V_{i+1}]$ be an $m$-vertex $k$-graph.
	If $i<t$, suppose that $P^{\buf}$ is a path whose two terminal $(k-1)$-tuples lie in $P_{i+1}=V_{i+1}\sm V_{i+2}$.
	If $i=t$, suppose that $P^{\buf}$ is a cycle in $K[V_t]$.
	Let $F \subset K$ be a cycle factor with the following properties.
	\begin{enumerate}[\upshape (i)]
		\item \label{itm:structuring-cycles-1-in}
		Each cycle $C \subset F$ is of order between $2k$ and $3k$.
		If $C$ has length $2k$, then there is a $(k,i,t)$-permissible triple $(j,\ell,h)$ such that $C \subset (F)_{\bi_{j,\ell,h}}$.
		If $C$ has length above $2k$, there is a $j\in[i]$ such that $C\subset K[V_j]-K[V_{j+1}]$, and $C$ has an edge contained in $P_j$.
		Moreover, the vertices of each cycle of $F$ of length greater than $2k$ are contained in one set of $P_1,\dots,P_{i-1},V_i$.
		
		\item \label{itm:structuring-cycles-3-in}
		The subgraph $(F)_{\bi_{j,\ell,h}}$ contains at least $\beta'|V_j|$ cycles of length $2k$ for each $\bi_{j,\ell,h}\in I_k(\cP_i)$ such that the triple $(j,\ell,h)$ is $(k,i,t)$-permissible.
		Moreover, $(F)_\bi$ is empty for all other indices $\bi\in I_k(\cP_i)$.
	\end{enumerate}
	
	Then there is a $(\cV,P^{\buf},s,\beta,b,g)$-structured cycle factor $C\subset K$ with $|C_\bi|=|F_\bi|$ for every $\bi\in I_k(\cP_i)$.
	Moreover, $|V(C)\cap P|=|V(F)\cap P|$ for every part $P$ of $\cP_i$.
\end{lemma}

The proofs of these two results can be found in \cref{sec:naive-allocation,sec:structuring-cycles}, respectively.
We now prove the main result of this section.

\begin{proof}[Proof of \cref{pro:allocation}]
	Choose $\beta_3,\beta_2,\beta_1$ such that $\eps \gg \beta_3 \gg 1/b,1/m,1/g,\beta_2 \gg \beta_1 \gg \beta,\tau$.
	Given the setup from the statement, we apply \cref{lem:allocation-simple} iteratively for $i$ from $t$ down to $1$ with $\beta_3$ playing the role of $\beta$.
	More explicitly, at the step with parameter $i$, the factors $S_1,\dots,S_{f_{i+1}}$ in \cref{lem:allocation-simple} are the factors already constructed at levels $i+1,\dots,t$.
	(The last part of property~\ref{itm:allocation-naive-containment} gives the required spanning assumption for the next step.)
	
	During this construction, we maintain the following stronger property:
	\begin{equation}\label{equ:allocation-1217}
	\begin{minipage}[c]{0.8\textwidth}\em
			 After the levels $i',i'+1,\dots,t$ have been constructed, for every $j'\in[i',t]$ and every index $\bi=\bi_{j',\ell,h}\in I_k(\cP_{j'})$ with $0\leq \ell+h\leq k$, we have
			 %	\[
			 $\sum_{j=j'}^t\sum_{q=1}^{r_j}|(F_{j,q})_{\bi}|=|G_{\bi}|$.
			 %	\]
	 \end{minipage}\ignorespacesafterend 
	 \end{equation}
	When level $i$ is added, property~\ref{itm:allocation-naive-edge-type} gives property~\eqref{equ:allocation-1217} for $j'=i$ and $\ell+h\leq k-1$.
	The identities for $j'>i$ remain unchanged.
	For $i<t$, the edge-count assumption required by \cref{lem:allocation-simple} for an index $\bi_{i,\ell,h}$ with $\ell+h=k$ follows from this property~\eqref{equ:allocation-1217} by summing over all finer indices at later levels that refine $\bi_{i,\ell,h}$.
	This gives cycle factors $F_{i,1},\dots,F_{i,r_i}\subset K$ for each $i\in[t]$ with the following properties:
	\begin{enumerate}[\upshape (a)]
		
		\item \label{itm:proof-allocation-edge-type}
		For every level $i'\in[t]$ and every $\bi=\bi_{i',\ell,h}\in I_k(\cP_{i'})$ with $1\leq \ell+h\leq k$, and for $\bi'=\bi_{1,0,0}\in I_k(\cP_1)$, we have
		\[
		\sum_{j=i'}^t \sum_{q=1}^{r_j}|(F_{j,q})_{\bi}|=|G_{\bi}|\quad\text{and}\quad
		\sum_{j=1}^t \sum_{q=1}^{r_j}|(F_{j,q})_{\bi'}|=|G_{\bi'}|.
		\]
		
		\item \label{itm:allocation-cycle-places}
		Each cycle $C \subset F_{i,q}$ is of order between $2k$ and $3k$.
		If $C$ has length $2k$, then there is a $(k,i,t)$-permissible triple $(j,\ell,h)$ such that $C \subset (F_{i,q})_{\bi_{j,\ell,h}}$.
		If $C$ has length above $2k$, there is a $j\in[i]$ such that $C\subset K[V_j]-K[V_{j+1}]$, and $C$ has an edge contained in $P_j$.
		Moreover, the vertices of each cycle of $F_{i,q}$ are contained in one set of $P_1,\dots,P_{i-1},V_i$.
		
		\item \label{itm:proof-allocation-containment}
		The subgraph $(F_{i,q})_{\bi_{j,\ell,h}}$ contains at least $\beta_3 |V_j|$ cycles of length $2k$ for each $\bi_{j,\ell,h}\in I_k(\cP_i)$ such that either
		\begin{itemize}[-]
			\item $j\in[i-1]$ and $(j,\ell,h)=(j,0,0)$, or
			\item  $j=i$, the triple $(j,\ell,h)$ is $(k,i,t)$-permissible and $(j,\ell,h)\neq(i,k,0)$.
		\end{itemize}
		Moreover, $(F_{i,q})_\bi$ is empty for all other indices $\bi\in I_k(\cP_i)$.
		
	\end{enumerate}
	
	Our plan is to exchange edges between these cycle factors until the requirements of \cref{lem:structuring-cycles} are met.
	We carry out the following exchange procedure successively for $i=1,\dots,t-1$.
	Fix $i \in [t-1]$.
	Consider $q,j,p$ with $q\in[r_i]$, $j\in[i+1,t]$, $p\in[r_j]$ and $\ell\in[k-1]$.
	Applying property~\ref{itm:proof-allocation-containment}, we find cycle tilings $X$, $A$ and $B$, where $A$ and $B$ are vertex-disjoint, such that
	\begin{itemize}
		\item $X\subset (F_{i,q})_{\bi}$, where $\bi=\bi_{i,\ell,0}\in I_k(\cP_i)$, consists of $k$ cycles of length $2k$,
		\item $A\subset (F_{j,p})_{\bj}$, where $\bj=\bi_{i,0,0}\in I_k(\cP_j)$, consists of $k-\ell$ cycles of length $2k$, and
		\item $B\subset (F_{j,p})_{\hat\bj}$, where $\hat\bj=\bi_{i+1,0,0}\in I_k(\cP_j)$, consists of $\ell$ cycles of length $2k$.
	\end{itemize}
	We remark that $\hat\bj=\bi_{i+1,0,0}\in I_k(\cP_j)$ corresponds to $\bi_{i,k,0}$ when viewed in $I_k(\cP_i)$.
	Note that the two configurations use the same number of vertices in each part of $\cP_i$.
	We may therefore exchange in the tiling $F_{i,q}$ the cycles of $X$ with a $\cP_i$-preserving copy of $A\cup B$ located on $V(X)$.
	Analogously, we may exchange in the tiling $F_{j,p}$ the cycles of $A\cup B$ with a $\cP_i$-preserving copy of $X$.
	Keeping all names for convenience, the exchange has the following effects:
	\begin{itemize}
		\item The factor $F_{j,p}$ gains $2k^2$ edges of index $\bi_{i,\ell,0}$ in $I_k(\cP_j)$, while $F_{i,q}$ loses the same number of edges of index $\bi_{i,\ell,0}$ in $I_k(\cP_i)$.
		\item The factor $F_{j,p}$ loses $2k(k-\ell)$ edges of index $\bi_{i,0,0}$ in $I_k(\cP_j)$, while $F_{i,q}$ gains the same number of edges of index $\bi_{i,0,0}$ in $I_k(\cP_i)$.
		\item The factor $F_{j,p}$ loses $2k\ell$ edges of index $\bi_{i+1,0,0}$ in $I_k(\cP_j)$, while $F_{i,q}$ gains the same number of edges of index $\bi_{i,k,0}$ in $I_k(\cP_i)$.
	\end{itemize}
	The properties~\ref{itm:proof-allocation-edge-type}~and~\ref{itm:allocation-cycle-places} are preserved under this exchange operation, except for the last part of~\ref{itm:allocation-cycle-places}, that vertices of each cycle of $F_{i,q}$ are contained in one set of $P_1,\dots,P_{i-1},V_i$.
	(The vertices of new cycles of $F_{j,p}$ of length $2k$ may cross lower parts $P_i$ and $P_{i+1}$.
	Cycles of length greater than $2k$ remain contained in one set of $P_1,\dots,P_{i-1},V_i$.)
	
	We repeat the exchanges for every $j\in[i+1,t]$, $p\in[r_j]$ and $\ell\in[k-1]$, using varying indices $q\in[r_i]$ so that each $(F_{i,q})_{\bi_{i,\ell,0}}$ loses approximately the same number of cycles of length $2k$, until
	\begin{equation}\label{equ:edge-count-j-p-ell-h}
		\text{there are between $\beta_2|V_i|$ and $2\beta_2|V_i|$ cycles of length $2k$ in $(F_{j,p})_{\bi_{i,\ell,0}}$}
	\end{equation}
	for each $\ell \in [k-1]$.
	To be precise, for fixed $i$ and $\ell$, at most $2\beta_2 |V_i| f_{i+1}$ exchanges are needed in total.
	Recall that $|V_{i+1}| = \Theta(\eps|V_i|)$.
	Since $f_{i+1}=\Theta(\eps^{k-1}f_i)$ and $r_i=f_i-f_{i+1}$, we have $f_{i+1}/r_i=\Theta(\eps^{k-1})$.
	Hence, after distributing the exchanges evenly among the $r_i$ factors $F_{i,q}$, each $(F_{i,q})_{\bi_{i,\ell,0}}$ loses at most $O_k(\beta_2\eps^{k-1}|V_i|)$ cycles, which is negligible compared with $\beta_3|V_i|$ by the constant hierarchy.
	During these exchanges, each fixed factor $F_{j,p}$ loses at most $O_k(\beta_2|V_i|)$ cycles from each of the reservoirs $\bi_{i,0,0}$ and $\bi_{i+1,0,0}$. These losses are negligible compared with $\beta_3|V_i|$ and $\beta_3|V_{i+1}|$, respectively, by the hierarchy.
	For $2\leq w\leq j-1$, the reservoir $(F_{j,p})_{\bi_{w,0,0}}$ is used only in rounds $w-1$ and $w$. The reservoir with $w=1$ is used only in round $1$, while the reservoir with $w=j$ loses cycles only in round $j-1$. Thus the total loss is $O_k(\beta_2|V_{w-1}|+\beta_2|V_w|)$ for $2\leq w\leq j-1$, $O_k(\beta_2|V_1|)$ for $w=1$, and $O_k(\beta_2|V_{j-1}|)$ for $w=j$. Each of these quantities is much smaller than $\beta_3|V_w|$ by the hierarchy and the vortex size relations.
	We may therefore perform these exchange operations for all $j$, $p$ and $\ell$ until \eqref{equ:edge-count-j-p-ell-h} holds.
	As a by-product, $(F_{i,q})_{\bi_{i,k,0}}$ contains at least $\beta_1|V_i|$ cycles of length $2k$ after the exchanges.
	For each $\ell\in[k-1]$, the number of exchanges is $\Omega_k(\beta_2|V_i|f_{i+1})$.
	Distributing these changes evenly among the $r_i$ source factors gives $\Omega_k(\beta_2\eps^{k-1}|V_i|)$ participations for every $q$.
	When $\ell=1$, each participation creates one new cycle of length $2k$ of index $\bi_{i,k,0}$ in $F_{i,q}$.
	Hence $(F_{i,q})_{\bi_{i,k,0}}$ contains $\Omega_k(\beta_2\eps^{k-1}|V_i|)\geq\beta_1|V_i|$ cycles of length $2k$, as desired.
	
	After carrying out this procedure for every $i=1,\dots,t-1$, we obtain the following updated versions of properties~\ref{itm:allocation-cycle-places} and~\ref{itm:proof-allocation-containment} for every $i\in[t]$ and $q\in[r_i]$.
	\begin{enumerate}[label=($\hat{\text{\alph*}}$)]\addtocounter{enumi}{1}
		
		\item \label{itm:allocation-cycle-places-update}
		Each cycle $C \subset F_{i,q}$ is of order at most $3k$.
		If $C$ has length at most $2k$, then $C$ has length exactly $2k$ and there is a $(k,i,t)$-permissible triple $(j,\ell,h)$ such that $C \subset (F_{i,q})_{\bi_{j,\ell,h}}$.
		If $C$ has length at least $2k+1$, then there is some $j \in [i]$ such that $C \subset K[V_j]-K[V_{j+1}]$ and $C$ has an edge contained in $P_j$.
		Moreover, the vertices of each cycle of $F_{i,q}$ of length greater than $2k$ are contained in one set of $P_1,\dots,P_{i-1},V_i$.
		
		\item \label{itm:proof-allocation-containment-update}
		For every $(k,i,t)$-permissible triple $(j,\ell,h)$ with $\bi_{j,\ell,h}\in I_k(\cP_i)$, the subgraph $(F_{i,q})_{\bi_{j,\ell,h}}$ contains at least $\beta_1|V_j|$ cycles of length $2k$.
		Moreover, $(F_{i,q})_\bi$ is empty for all other $\bi\in I_k(\cP_i)$.
		
	\end{enumerate}
	
	We now apply \cref{lem:structuring-cycles} separately to each pair $i\in[t]$ and $q\in[r_i]$, using the $i$th difference partition $\cP_i$, with $\beta'=\beta_1/2$ and $P^{\buf}=P_i^{\buf}$. For $i<t$, this turns $F_{i,q}$ into a Hamilton cycle. For $i=t$, it turns $F_{i,q}$ into a cycle factor. Together these objects form the desired $(\cV,\cP^{\buf},r,s,\beta,b,g)$-allocation.
	Let $C_{i,q}^{\ham}$ denote the resulting cycle or cycle factor.
	By \cref{lem:structuring-cycles}, passing from $F_{i,q}$ to $C_{i,q}^{\ham}$ preserves all $\cP_i$-index counts. 
	Therefore the identities in property~\ref{itm:proof-allocation-edge-type} survive the structuring step and give exactly the desired outcome~\eqref{equ:allocation}.
\end{proof}

\subsection{Simple allocation}\label{sec:naive-allocation}

Throughout this subsection, we work in the setting of \cref{lem:allocation-simple}. Thus $i\in[t]$ is fixed and $\cP_i=(P_1,\dots,P_{i+1},V_{i+2})$ is the $i$th difference partition of $\cV$.

\begin{definition}[Special cycle]\label{def:special-cycle}
	For $\ell,h\geq0$ such that $(i,\ell,h)$ is $(k,i,t)$-permissible and $ \ell+h \in [k-1]$, choose pairwise disjoint tuples of vertices $X,Y,Z,X',Y',Z'$ such that
	\begin{itemize}
		\item
		\begin{itemize}[-]
			\item If $\ell = 0$, then $X$ and $X'$ are empty.
			\item If $\ell \geq 1$ and $(\ell,h) = (1,1)$, let $X$ have $1$ vertex in $P_{i+1}$ and $X'$ be empty.
			\item If $\ell \geq 1$ and $(\ell,h) \neq (1,1)$, then $X$ and $X'$ have $\ell-1$ and $1$ vertices in $P_{i+1}$.
		\end{itemize}
		\item
		\begin{itemize}[-]
			\item If $h = 0$, then $Y$ and $Y'$ are empty.
			\item If $h \geq 1$ and $(\ell,h) = (1,1)$, let $Y$ be empty and $Y'$ have $1$ vertex in $V_{i+2}$.
			\item If $h \geq 1$ and $(\ell,h) \neq (1,1)$, then $Y$ and $Y'$ have $h-1$ and $1$ vertices in $V_{i+2}$, respectively.
		\end{itemize}
		\item $Z$ and $Z'$ have $k-\ell-h$ and $k+\ell+h$ vertices in $P_i$, respectively.
	\end{itemize}
	Let $C_{i,\ell,h}^{\ast}$ be a $(2k+\ell+h)$-vertex cycle with vertex ordering $XYZX'Y'Z'$.
\end{definition}

We remark that if $\ell + h \geq 2$, then $C_{i,\ell,h}^{\ast}$ contains a single edge $e$ of index $\bi_{i,\ell,h}$ in $I_k(\cP_i)$, where $e$ consists of the vertices of $X$, $Y$, $Z$, $X'$ and $Y'$.
Moreover, all other edges of $C_{i,\ell,h}^{\ast}$ have fewer than $\ell+h$ vertices in $V_{i+1}$.
Finally, if $\ell+h = 1$, then $C_{i,\ell,h}^{\ast}$ contains exactly $k$ edges of index $\bi_{i,\ell,h}$, and all other edges are contained in $P_i$.

\begin{proof}[Proof of \cref{lem:allocation-simple}]
	
	In the following, all indices $\bi_{{\cdot}, {\cdot}, {\cdot}}$ are taken in $I_k(\cP_i)$.
	Put $e_{i,\ell,h} = |G_{\bi_{i,\ell,h}}|$ for all $\ell,h \geq 0$ with $ \ell+h \in [k]$.
	Let $F'\subset K$ be a cycle tiling obtained by taking $\lceil \beta|V_i| \rceil$ cycles of length $2k$ in $K_{\bi_{i,\ell,h}}$ for each $(k,i,t)$-permissible triple $(i,\ell,h)$ with $(\ell,h)\neq (k,0)$.
	Denote by $t_i$, $t_{i+1}$ and $t_{i+2}$ the number of vertices covered by $F'$ in the parts $P_i$, $P_{i+1}$ and $V_{i+2}$, respectively.
	
	Recall that since $\cV$ is an $(\eps,N)$-vortex (\cref{def:vortex}), we have $|V_{i+2}| \leq 2\eps |V_{i+1}|\leq 4\eps^2 |V_i|$.
	Since there are at most $k^2$ choices for $\ell$ and $h$, we may bound each of $t_i$, $t_{i+1}$ and $t_{i+2}$ by $O_k(\beta|V_i|)$.
	If $i\leq t-2$, then $|P_{i+1}| = \Theta(\eps|V_i|)$ and $|V_{i+2}| = \Theta(\eps^2|V_i|)$. If $i=t-1$, then $|P_{i+1}| = \Theta(\eps|V_i|)$ and $V_{i+2} = \emptyset$.
	If $i = t$, then $P_{i+1} = V_{i+2} = \emptyset$.
	Together with $t_i, t_{i+1}, t_{i+2} = O_k(\beta|V_i|)$, the constant hierarchy shows that $F'$ occupies only a small proportion of every non-empty relevant part.
	We obtain a cycle tiling $F \subset K$ from $F'$ by adding a cycle tiling of $P_j$ in $K[P_j]$ for every $j\in[i-1]$.
	We choose each tiling so that all its cycles have lengths between $2k$ and $3k$, and all but at most two have length exactly $2k$.
	Since $|P_j| \geq (1-2\eps) |V_j|$, each such tiling contains at least $\beta|V_j|$ cycles of length $2k$.
	We extend $F$ to a cycle factor as follows.
	
	\begin{claim}\label{cla:F-x-construction}
		Let $\ell,h \geq 0$ be such that $(i,\ell,h)$ is $(k,i,t)$-permissible and $\ell+h\in[2,k-1]$.
		Let $x$ be an integer with $0 \leq hx \leq |V_{i+2}| - t_{i+2}$ if $h \geq 1$, and with $  0\leq \ell x \leq |P_{i+1}| - t_{i+1}$ if $h = 0$.
		Then there is a cycle factor $F^x_{\ell,h}$ of $K-V(F)$ with
		\begin{enumerate}[\upshape (1)]
			\item \label{itm:F-x-a} exactly $x$ edges of index $\bi_{i,\ell,h}$,
			\item \label{itm:F-x-b} at most $3kx$ edges of each index $\bi_{i,\ell',h'}$ with
			$\ell'+h' \in [2,k-1]$,
			\item \label{itm:F-x-c} at most $k|P_{i+1}|$ edges of index $\bi_{i,1,0}$ and at most $k|V_{i+2}|$ edges of index $\bi_{i,0,1}$,
			\item \label{itm:F-x-d} no edges of index $\bi_{i,\ell',h'}$ with $\ell'+h' \geq \ell+h$ and $(\ell',h') \neq (\ell,h)$.
		\end{enumerate}
	\end{claim}
	\begin{proofclaim}
		Let $C_{\ell,h}^\ast = C_{i,\ell,h}^\ast \subset K[V_i]$ be the cycle from \cref{def:special-cycle}, and note that $C_{\ell,h}^\ast$ has $\ell$ vertices in $P_{i+1}$, $h$ vertices in $V_{i+2}$ and $2k$ vertices in $P_i$.
		The construction of $F^x_{\ell,h}$ differs slightly depending on whether $h \geq 1$ or $h = 0$.
		
		For $h \geq 1$, we have $|V_{i+2}|-t_{i+2}-hx \geq 0$ by assumption.
		Since $ \ell x \leq   k|V_{i+2}| \leq  4\eps k|P_{i+1}| = O(\eps^2|V_i|)$, we also have $|P_{i+1}|-t_{i+1}-\ell x \geq 0$.
		This allows us to obtain a cycle factor $F^x_{\ell,h}$ of $K-V(F)$ by taking
		\begin{itemize}
			\item \label{itm:cycle-building-block-a} $x$ copies of $C_{\ell,h}^\ast$ to partially cover $V_{i+2}$ and $P_{i+1}$, 
			\item \label{itm:cycle-building-block-b} $z = |V_{i+2}|-t_{i+2}-hx$ copies of $C_{i,0,1}^\ast$ to finish covering $V_{i+2}$, 
			\item $z' = |P_{i+1}|-t_{i+1}-\ell x$ copies of $C_{i,1,0}^\ast$ to finish covering $P_{i+1}$, and
			\item a tiling with cycles of length between $2k$ and $3k$ in $K[P_i]$ on $|P_i|-t_i-2k(x+z+z')$ vertices to finish covering $P_i$.
		\end{itemize}
		For the last step, note that the remainder of $P_i$ is still large enough to admit such a tiling since $x+z+z' = O_k(\eps|V_i|)$ and $F'$ is small.
		
		For $h = 0$, we proceed similarly.
		By assumption, we have $0 \leq \ell x   \leq |P_{i+1}|-t_{i+1}$.
		We may therefore obtain the cycle factor $F^x_{\ell,h}$ by taking
		\begin{itemize}
			\item $x$ copies of $C_{\ell,h}^\ast$ to partially cover $P_{i+1}$, 
			\item $z = |P_{i+1}| - t_{i+1}-\ell x$ copies of $C_{i,1,0}^\ast$ to finish covering $P_{i+1}$, 
			\item $z' = |V_{i+2}|- t_{i+2}$ copies of $C_{i,0,1}^\ast$ to cover $V_{i+2}$ if $i \leq t-2$, and no such copies if $i=t-1$,
			\item a cycle tiling with cycles of length between $2k$ and $3k$ in $K[P_i]$ on $|P_i| - t_i-2k(x+z+z')$ vertices to finish covering $P_i$.
		\end{itemize}
		
		It remains to verify properties~\ref{itm:F-x-a},~\ref{itm:F-x-b},~\ref{itm:F-x-c} and~\ref{itm:F-x-d}.
		Properties~\ref{itm:F-x-a} and~\ref{itm:F-x-d} follow by choice of $C_{\cdot,\cdot}^\ast$ as discussed after \cref{def:special-cycle}.
		Property~\ref{itm:F-x-c} follows because every edge of index $\bi_{i,1,0}$ or $\bi_{i,0,1}$ has at least one vertex in $P_{i+1}$ or $V_{i+2}$, respectively.
		Property~\ref{itm:F-x-b} follows because the $x$ copies of $C_{\ell,h}^\ast$ have at most $3k$ edges each and all other cycles have edges of type $\bi_{i,0,0}$, $\bi_{i,1,0}$ or $\bi_{i,0,1}$.
	\end{proofclaim}
	
	The cycle factor $F^x_{\ell,h} \cup F$ is our basic building block.
	In the following, we explain how to combine these factors to obtain the desired result.
	Recall that $r_j = f_j-f_{j+1}$ for $j\in[t]$.
	We begin with the case $i = t$.
	Here, we take a cycle factor $H$ of $K[V_t]-V(F')$ whose cycles have orders between $2k$ and $3k$, and set $F_q = F\cup H$ for every $q\in[r_t]$.
	Note that $F\cup H$ satisfies properties~\ref{itm:allocation-naive-containment} and~\ref{itm:allocation-naive-reservoir}.
	We then take $F_1,\dots,F_{r_t}$ to be copies of $F \cup H$.
	By definition of $r_t$ and since $G[V_t]$ is complete (as $t \geq 2$), this gives property~\ref{itm:allocation-naive-edge-type}.
	In the following, we may therefore assume that $i \leq t-1$.
	
	\begin{claim}\label{cla:find-F-lhq}
		There are cycle factors $F_1,\dots,F_{r_i}\subset K$ with the following properties.
		\begin{enumerate}[\upshape (I)]
			\item \label{itm:allocation-naive-cover-P}
			For every $q\in[r_i]$, we have $F\subseteq F_q$ and $F_q-F$ is a cycle factor of $K[V_i]-V(F)$.
			Moreover, the factors $F_q$ satisfy properties~\ref{itm:allocation-naive-containment} and \ref{itm:allocation-naive-reservoir}.
			\item \label{itm:vec-prop-3}
			For every $(k,i,t)$-permissible triple $(i,\ell,h)$ with $(\ell,h) \neq (k,0)$ and $\ell+h \in [k-1]$, we have
			$
			\sum_{q=1}^{r_i}|(F_q)_{\bi_{i,\ell,h}}| = e_{i,\ell,h}\,.
			$
		\end{enumerate}
	\end{claim}
	\begin{proofclaim}
		Let $\mathcal I_i$ be the set of pairs $(\ell,h)$ for which $(i,\ell,h)$ is $(k,i,t)$-permissible and $1 \leq \ell + h \leq k-1$.
		We first construct auxiliary cycle factors $H_{\ell,h,q}$ of $K[V_i]-V(F)$ for every $(\ell,h)\in\mathcal I_i$ with $\ell+h \geq 2$.
		We proceed by descending induction on $m=\ell+h$, starting with $m=k-1$.
		More precisely, before treating the pairs of weight $m$, we assume that for every $(\ell',h')\in\mathcal I_i$ with $\ell'+h'>m$, a family
		\[
		H_{\ell',h',1}, \dots, H_{\ell',h',f_{\ell',h'}}
		\]
		has already been constructed with the following properties:
		\begin{enumerate}[(a)]
			\item \label{itm:induction-a} We have
			\[
			\sum_{\substack{(\hat \ell,\hat h) \in \mathcal I_i \\ \hat \ell+\hat h > \ell'+h'}}
			\sum_{q=1}^{f_{\hat \ell,\hat h}} |(H_{\hat \ell,\hat h,q})_{\bi_{i,\ell',h'}}|
			+\sum_{q=1}^{f_{\ell',h'}} |(H_{\ell',h',q})_{\bi_{i,\ell',h'}}|
			+r_i|F'_{\bi_{i,\ell',h'}}|
			 = e_{i,\ell',h'}
			\,.
			\]
			\item \label{itm:induction-b} No $H_{\ell',h',q}$ contains an edge of index $\bi_{i,\hat \ell ,\hat h }$ with $\hat \ell +\hat h \geq \ell'+h'$ and $(\hat \ell ,\hat h )\neq(\ell',h')$.
			\item \label{itm:induction-c} For every $(\hat \ell ,\hat h)\in\mathcal I_i$ with $\hat \ell + \hat h < \ell'+h'$, we have
			\[
			\sum_{q=1}^{f_{\ell',h'}} |(H_{\ell',h',q})_{\bi_{i,\hat \ell , \hat h}}|
			 = O_k(\eps e_{i,\hat\ell,\hat h})\,.
			\]
		\end{enumerate}
		For $m=k-1$, this induction hypothesis is vacuous.
		Now fix $(\ell,h)\in\mathcal I_i$ with $\ell+h=m$, and put
		\begin{equation}\label{equ:e-prime-case-one}
			e_{i,\ell,h}'
			 =  e_{i,\ell,h}
			-\sum_{\substack{(\ell',h')\in\mathcal I_i\\ \ell'+h'>m}}
			\sum_{q=1}^{f_{\ell',h'}}
			|(H_{\ell',h',q})_{\bi_{i,\ell,h}}|
			-r_i|F'_{\bi_{i,\ell,h}}|\,.
		\end{equation}
		By part~(c) of the induction hypothesis, applied to each previously constructed pair $(\ell',h')$ with the lower pair $(\ell,h)$, we have
		\[
		\sum_{\substack{(\ell',h')\in\mathcal I_i\\ \ell'+h'>m}}
		\sum_{q=1}^{f_{\ell',h'}} |(H_{\ell',h',q})_{\bi_{i,\ell,h}}| = O_k(\eps e_{i,\ell,h})\,,
		\]
		since there are only $O_k(1)$ possible pairs $(\ell',h')$.
		Moreover, $r_i|F'_{\bi_{i,\ell,h}}|$ is much smaller than  $e_{i,\ell,h}$ by the constant hierarchy.
		Consequently,
		\begin{equation}\label{equ:e-prime-lower-bound}
			e_{i,\ell,h}' \geq \frac12e_{i,\ell,h}\,.
		\end{equation}
		
		Next, we pick integers $x$ and $v$ by distinguishing between the cases $h\geq 1$ and $h = 0$.
		If $h \geq 1$, choose $x \geq 1$ and $0 \leq v < h$ with
		\[
		|V_{i+2}|-t_{i+2} = hx+v \,.
		\]
		Note that $|V_{i+2}| - t_{i+2} \geq h$ by the preceding discussion.
		If $h=0$, choose $x \geq 1$ and $0 \leq v < \ell$ with
		\[
		|P_{i+1}|-t_{i+1} = \ell x+v \,.
		\]
		Now, write
		\[
		e_{i,\ell,h}' = ux+e
		\quad\text{with}\quad u \geq 0\quad\text{and}\quad 0 \leq e<x\,.
		\]
		Take $u$ copies of $F^x_{\ell,h}$ and, if $e>0$, one copy of $F^e_{\ell,h}$. Denote the resulting family by
		\[
		H_{\ell,h,1},\dots,H_{\ell,h,f_{\ell,h}}\,.
		\]
		Here and below, the remaining vertices in $P_i$ are completed by a tiling with cycles of orders between $2k$ and $3k$.
		By \cref{cla:F-x-construction},
		\begin{equation}\label{equ:case-one-exact-count}
			\sum_{\substack{(\ell',h')\in\mathcal I_i\\ \ell'+h'>m}}
			\sum_{q=1}^{f_{\ell',h'}}
			|(H_{\ell',h',q})_{\bi_{i,\ell,h}}|
			+\sum_{q=1}^{f_{\ell,h}}|(H_{\ell,h,q})_{\bi_{i,\ell,h}}|
			+r_i|F'_{\bi_{i,\ell,h}}|
			 = e_{i,\ell,h}\,,
		\end{equation}
		and no member of this family contains an edge of index $\bi_{i,  \ell', h'}$ with $\ell'+ h' \geq m$ and $(\ell', h')\neq(\ell,h)$.
		This gives properties~\ref{itm:induction-a} and \ref{itm:induction-b}.
		
		It remains to show property~\ref{itm:induction-c}.
		First, suppose that $(  \ell' ,  h')\notin\{(1,0),(0,1)\}$.
		Such edges arise only in the copies of $C_{i,\ell,h}^{\ast}$.
		They are absent unless $\ell' \leq h$ and $h' \leq h$.
		In the latter case, the vortex size relations (\cref{def:vortex}) give
		\begin{equation}\label{equ:allocation-1419}
			e_{i,\ell,h} = O_k \bigl(\eps^{(\ell- \ell' )+2(h-  h' )}e_{i, \ell ',  h '}\bigr) = O_k(\eps e_{i, \ell' ,  h' })\,,
		\end{equation}
		while the total number of such edges contributed by the family is $O_k(e_{i,\ell,h})$.
		
		It remains to consider $(1,0)$ and $(0,1)$, which may also arise from the cycles of type $C_{i,1,0}^\ast$ and $C_{i,0,1}^\ast$.
		Since
		\[
		f_{\ell,h}=\begin{cases}
			O_k(e_{i,\ell,h} / |V_{i+2}|),&\text{if } h \geq 1\,,\\
			O_k(e_{i,\ell,0} / |P_{i+1}|),&\text{if } h = 0\,,
		\end{cases}
		\]
		while each factor contains $O_k(|P_{i+1}|)$ edges of index $\bi_{i,1,0}$ and $O_k(|V_{i+2}|)$ edges of index $\bi_{i,0,1}$, the estimate~\eqref{equ:allocation-1419} follows for these two indices from $\ell+h \geq 2$ and the vortex size relations.
		For the case $i=1$, note that the values of $e_{1,\cdot,\cdot}$ are comparable to those of a complete $k$-graph, since the complement of $G$ has maximum degree at most $k$.
		This gives property~\ref{itm:induction-c}.
		
		This completes the construction of the cycle factors $H_{\ell,h,q}$ for every $(\ell,h)\in\mathcal I_i$ with $\ell+h \geq 2$.
		We record that all cycle factors constructed so far satisfy property~\ref{itm:allocation-naive-cover-P}.
		
		It remains to handle the two indices of weight one, when $\ell+h=1$.
		Let
		\[
		b =\sum_{\substack{(\ell,h)\in\mathcal I_i\\ \ell+h \geq 2}}f_{\ell,h}
		\]
		be the number of auxiliary factors constructed so far, and define
		\begin{align*}
			e_{i,1,0}'
			&= e_{i,1,0}
			-\sum_{\substack{(\ell,h) \in \mathcal I_i\\ \ell+h \geq 2}}
			\sum_{q=1}^{f_{\ell,h}} |(H_{\ell,h,q})_{\bi_{i,1,0}}| - r_i |F'_{\bi_{i,1,0}}|\,,\\
			e_{i,0,1}'
			&= e_{i,0,1}
			-\sum_{\substack{(\ell,h) \in \mathcal I_i\\ \ell+h \geq 2}}
			\sum_{q=1}^{f_{\ell,h}} |(H_{\ell,h,q})_{\bi_{i,0,1}}| - r_i|F'_{\bi_{i,0,1}}|\,,
		\end{align*}
		where the second quantity is zero when $i=t-1$.
		By property~\ref{itm:induction-c} and the hierarchy, these quantities are non-negative.
		The cycles taken in this round have, by nature, a multiple of $k$ edges of types $\bi_{i,1,0}$ and $\bi_{i,0,1}$.
		The following claim attests that this does not pose a problem for the global edge count.
		
		\begin{claim}\label{cla:divisibility-strong}
			Put $y = r_i-b$.
			Then $y\in\NATSZ$ and
			\[
			e_{i,1,0}' = ky\bigl(|P_{i+1}|-t_{i+1}\bigr)
			\quad\text{and}\quad
			e_{i,0,1}' = ky\bigl(|V_{i+2}|-t_{i+2}\bigr)\,.
			\]
		\end{claim}
		\begin{proofclaim}
			Consider the signed $k$-graph
			\[
			R = G[V_i]
			-\sum_{q=1}^{f_{i+1}} S_q[V_i]
			-\sum_{\substack{(\ell,h) \in \mathcal I_i \\ \ell+h \geq 2}}
			\sum_{q=1}^{f_{\ell,h}} H_{\ell,h,q}
			-r_iF'\,.
			\]
			The graph $G[V_i]$ is $kf_i$-regular.
			This is an assumption when $i=1$, while for $i \geq 2$ we have $G[V_i] = K[V_i]$.
			Moreover, every $S_q[V_i]$ is a cycle factor of $V_i$, every $H_{\ell,h,q}$ is a cycle factor of $V_i-V(F')$, and $F'$ is a cycle tiling.
			It follows that every vertex of $V(F')$ has degree
			\[
			kf_i-kf_{i+1} - kr_i = 0
			\]
			in $R$, whereas every vertex of $V_i-V(F')$ has degree
			\[
			kf_i-kf_{i+1} - kb = k(r_i-b) = ky \,.
			\]
			
			By \eqref{equ:case-one-exact-count}, the total multiplicity in $R$ of every index $\bi_{i,\ell,h}$ with $2 \leq \ell+h \leq  k-1$ is zero.
			The same holds for the indices with $\ell+h = k$ by assumption~\ref{itm:allocation-assumptions-edge-sum}.
			The auxiliary factors and $F'$ contain no such edges.
			Moreover, assumption~\ref{itm:allocation-assumptions-spanning-P_j} implies that every edge of every $S_q[V_i]$ has weight either $0$ or $k$ with respect to $\cP_i$.
			Thus, summing degrees in $R$ over $P_{i+1}$ gives
			\[
			e_{i,1,0}' = ky\bigl(|P_{i+1}| - t_{i+1}\bigr) \,,
			\]
			and summing over $V_{i+2}$ gives
			\[
			e_{i,0,1}' = ky\bigl(|V_{i+2}| - t_{i+2}\bigr) \,.
			\]
			Since $e_{i,1,0}' \geq 0$ and $|P_{i+1}| - t_{i+1} > 0$, we obtain $y \geq 0$.
		\end{proofclaim}
		
		Set $p = |P_{i+1}|-t_{i+1}$ and $p' =|V_{i+2}| - t_{i+2}$.
		Let $H^+$ be the cycle factor of $K[V_i]-V(F)$ obtained by taking $p$ copies of $C_{i,1,0}^{\ast}$, together with $p'$ copies of $C_{i,0,1}^{\ast}$ when $i \leq  t-2$, and covering the remaining vertices of $P_i$ by cycles of orders between $2k$ and $3k$.
		Then $|(H^+)_{\bi_{i,1,0}}| = kp$ and $|(H^+)_{\bi_{i,0,1}}| = kp'$,
		and $H^+$ has no edge of any other index $\bi_{i,\ell',h'}$ with $\ell' +h' > 1$.
		Take $y$ copies of $H^+$.
		Together with the $b$ auxiliary factors constructed above, these form exactly $b+y = r_i$ cycle factors of $K[V_i]-V(F)$.
		Enumerate them as $H_1,\dots,H_{r_i}$, and put $F_q = F\cup H_q$ for $q \in [r_i]$.
		Note that property~\ref{itm:allocation-naive-cover-P} follows directly from the construction and the definition of $F$.
		Finally, equality~\eqref{equ:case-one-exact-count} and \cref{cla:divisibility-strong} give property~\ref{itm:vec-prop-3}.
	\end{proofclaim}
	
	Fix cycle factors as in \cref{cla:find-F-lhq}, which satisfy property~\ref{itm:allocation-naive-cover-P} and thus properties~\ref{itm:allocation-naive-containment} and \ref{itm:allocation-naive-reservoir}.
	Note moreover that \cref{cla:find-F-lhq}\ref{itm:vec-prop-3} implies in particular property~\ref{itm:allocation-naive-edge-type} for all indices except $\bi_{i,0,0}$.
	
	It remains to show property~\ref{itm:allocation-naive-edge-type} for index $\bi_{i,0,0}$.
	Including the factors $S_1,\dots,S_{f_{i+1}}$ from the assumption, there are $f_{i+1}+r_i = f_i$ factors in total. The restriction of each factor to $V_i$ is a cycle factor of $V_i$ and hence contains exactly $|V_i|$ edges. Moreover, $G[V_i]$ is $kf_i$-regular. This is an assumption when $i=1$, while for $i \geq 2$ we have $G[V_i] = K[V_i]$. Consequently, 
	$|G[V_i]| = f_i|V_i|$.
	The required edge counts have already been verified for all non-pure indices. For weights $1,\dots,k-1$, this follows from \cref{cla:find-F-lhq}\ref{itm:vec-prop-3}. For weight $k$, it follows from assumption~\ref{itm:allocation-assumptions-edge-sum} and the emptiness assertion in property~\ref{itm:allocation-naive-reservoir}. Therefore the remaining number of edges of index $\bi_{i,0,0}$ is exactly $|G_{\bi_{i,0,0}}|$, proving property~\ref{itm:allocation-naive-edge-type} also for the pure index.
\end{proof}

\subsection{Structuring cycles}\label{sec:structuring-cycles}

In this section, we prove \cref{lem:structuring-cycles}.
We use the following simple observation about cycles several times throughout the proof.

\begin{observation}[Cycle merging]\label{rem:cycle-merge}
	Consider $k$-uniform tight cycles $X$, $Y$ and $Z$ on vertices in $V= \cup \cP$, written as
	\begin{align*}
		X&= (x_1,\dots,x_n), \quad Y = (y_1,\dots,y_m),\quad\text{and}\quad
		Z= (x_1,\dots,x_n,y_1,\dots,y_m)\,,
	\end{align*}
	where $X$ and $Y$ are vertex-disjoint.
	Suppose that the starting $(k-1)$-tuples of $X$ and $Y$ are {$\cP$-similar}.
	Then $|X_{\bi}| + |Y_{\bi}| = |Z_{\bi}|$ for every $\bi \in I_k(\cP)$.
\end{observation}

\cref{rem:cycle-merge} allows us to merge two cycles if their trajectories through a partition are synchronised.
A similar remark can be made for paths.

\begin{observation}[Path merging]\label{obs:path-merge}
	Suppose $P$ is a path and $C$ is a (vertex-disjoint) cycle on $ V= \cup \cP$ such that $C$ (possibly after shifting its cyclic order) has a starting $(k-1)$-tuple that is $\cP$-similar to a boundary $(k-1)$-tuple of $P$.
	Then $P$ can be replaced by a tight path $P'$ on $V(P)\cup V(C)$ with the same terminal tuples as $P$ and with $|P'_{\bi}|=|P_{\bi}|+|C_{\bi}|$ for every $\bi\in I_k(\cP)$.
\end{observation}

The next observation allows us to fix a default ordering of cycles with respect to the partition $\cP=(P_1,\dots,P_t)$.
Let $C$ be a cycle of length $k\ell$, all of whose edges have index $\bi \in I_k(\cP)$.
Then we can write the cyclic ordering of $C$ as $v_1,\dots,v_{\ell k}$ and find a string $s\in[t]^k$ such that, for its $\ell$-fold concatenation $\bar s=s\cdots s$, we have $v_i\in P_{\bar s(i)}$ for every $i\in[k\ell]$.
We call $s$ the \emph{$\cP$-profile} of $C$.
We require the following simple observation:

\begin{observation}[Monotonicity]\label{obs:monotone}
	In the context of \cref{lem:structuring-cycles}, let $C$ be a cycle of length $k\ell$, all of whose edges have the same index $\bi\in I_k(\cP_i)$.
	Then there is a $\cP_i$-preserving copy of $C$ whose profile is monotone increasing.
\end{observation}

It is not hard to see that for each choice of $k,i,t$, there is an order of the $(k,i,t)$-permissible indices, starting with $(1,0,0)$ and ending with $(i,k,0)$ if $i<t$ and with $(t,0,0)$ if $i=t$, such that the monotone profiles associated with two consecutive triples can be cyclically shifted to have $\cP_i$-similar starting $(k-1)$-tuples.
More explicitly, we define the \emph{$(k,i,t)$-permissible order} as follows:

For each $j \in [i]$, list
\begin{equation}\label{equ:allocation-1546}
	(j,0,0),(j,1,0),\dots,(j,k-1,0)\,.
\end{equation}
Complete the order as follows.
For $s \in [0,k-1]$, denote the \emph{$s$-diagonal} by
\[
D_k = \big((i,0,s),\, (i,1,s-1),\, \dots,\, (i,s,0) \big)\,.
\]
Let $\hat D_k$ be obtained from $D_k$ by reversing its order.
Assuming that $i \leq t-2$, we go through the $s$-diagonals in a zigzag pattern (with $s$ increasing) such that the final diagonal runs from $(i,0,k-1)$ to $(i,k-1,0)$.
More precisely, if $k$ is even, we take $ \hat D_0  D_1 \hat D_2     \dots   D_{k-1}$.
Finally, append $(i,k,0)$ and if $k$ is odd, we take $  D_0 \hat D_1 D_2  \dots D_{k-1}$.
So for example, for $k=4$, the ordering would be
\[
\overbrace{(i,0,0)}^{\hat D_0},\, \overbrace{(i,0,1),\, (i,1,0)}^{D_1},\, \overbrace{(i,2,0),\, (i,1,1),\, (i,0,2)}^{\hat D_2},\, \overbrace{(i,0,3) ,\, (i,1,2),\, (i,2,1),\, (i,3,0)}^{D_3} \,.
\]
If $i=t-1$, instead append $(i,0,0),\dots,(i,k,0)$ to \eqref{equ:allocation-1546}.
Finally, if $i=t$, just append $(t,0,0)$ to \eqref{equ:allocation-1546}.
We remark that the monotone profiles of two consecutive triples in this ordering differ in exactly one position and may be cyclically shifted so that they agree in their first $k-1$ positions.

\begin{proof}[Proof of \cref{lem:structuring-cycles}]
	\newcommand{\hFB}{\hat F^{\buf}}
	\newcommand{\hFP}{\hat F^{\pip}}
	\newcommand{\hFE}{\hat F^{\exc}}
	\newcommand{\hFtoB}{\hat F^{\buf}}
	\newcommand{\hFR}{\hat F^{\rem}}
	
	For this proof, call a $k$-graph $F'\subset K$ \emph{faithful} if $|F'_\bi| = |F_\bi|$ for every $\bi\in I_k(\cP_i)$ and $|V(F')\cap P| = |V(F)\cap P|$ for every part $P$ of $\cP_i$.
	
	By \cref{obs:monotone}, we may assume that for every $\bi \in I_k(\cP_i)$ all cycles of $F_\bi$ of length $2k$ are monotone.
	We use this without explicit mention when applying \cref{rem:cycle-merge} to merge these types of cycles (with each other or with suitable paths).
	
	We begin by setting up a unified notion of buffer cycles.
	If $P^{\buf}$ is a path, let $C^{\buf}$ be a cycle obtained from $P^{\buf}$ by a path $P^{\con}\subset K[P_{i+1}]$ with $g$ internal vertices in $P_{i+1}$.
	This is possible since both terminals of $P^{\buf}$ lie in $P_{i+1}$.
	If $P^{\buf}$ is a cycle, simply set $C^{\buf} = P^{\buf}$.
	For each $\bi\in I_k(\cP_i)$, let $b_\bi = |C^{\buf}_\bi|$.
	Note that all indices $\bi$ with $b_\bi>0$ are of the form $\bi_{i,\ell,h}$ for a $(k,i,t)$-permissible triple $(i,\ell,h)$.
	
	Let $\hFtoB\subset F$ contain, for every $\bi \in I_k(\cP_i)$ with $b_\bi>0$, exactly $b_\bi\lfloor\tau|V_i|\rfloor$ cycles of length $2k$ whose edges have index $\bi$.
	This is possible by \cref{itm:structuring-cycles-3-in}, since $b_\bi \leq |C^{\buf}| \leq m+g$ and the hierarchy gives $(m+g)\tau\ll\beta'$.
	Put $\hFR = F-\hFtoB$.
	For every $\bi\in I_k(\cP_i)$, the cycles of $\hFtoB$ contain $2kb_\bi\lfloor\tau|V_i|\rfloor = sb_\bi$ edges of index $\bi$ and use $2b_{\bi}\lfloor\tau|V_i|\rfloor\sum_{\bi}  \bi(P) = s|V(C^{\buf})\cap P|$ vertices of each part $P \in \cP_i$.
	This allows us to replace $\hFB$ by a cycle tiling, keeping the name for convenience, on the same vertex set consisting of $s = 2k\lfloor\tau|V_i|\rfloor$ $\cP_i$-preserving copies of $C^{\buf}$.
	If $P^{\buf}$ is a path, these copies are chosen to respect the parts corresponding to the fixed decomposition $C^{\buf} = P^{\buf}\cup P^{\con}$.
	Thus $\hFR \cup \hFB$ is faithful.
	
	Next, we modify only $\hFR$, keeping $\hFB$ fixed. After the modification, every cycle $C\subset\hFR$ of length greater than $2k$ has fewer than $2k$ $\cP_i$-preserving copies in $\hFR$,
	This can be done as follows.
	If $\hFR$ contains at least $2k$ $\cP_i$-preserving copies of a cycle $C$ of length greater than $2k$, choose $2k$ of them. Replace their union with a tiling of monotone cycles of length $2k$, each having all its edges in one index of $I_k(\cP_i)$.
	We repeat this operation until every $\cP_i$-type contains fewer than $2k$ cycles of length greater than $2k$.
	Note that assumption~\ref{itm:structuring-cycles-1-in} continues to hold for the cycles of $\hFR$.
	Moreover, the lower bounds in assumption~\ref{itm:structuring-cycles-3-in} still hold with $(\beta'/2)|V_j|$ in place of $\beta'|V_j|$.
	
	Denote by $\hFE\subset\hFR$ the tiling containing the cycles of length greater than $2k$.
	By assumption~\ref{itm:structuring-cycles-1-in}, every cycle of $\hFR-\hFE$ has length exactly $2k$ and all of its edges have one common permissible index.
	Let $\hFP = \hFR-\hFE$.
	For each $\bi=\bi_{j,\ell,h}\in I_k(\cP_i)$ corresponding to a $(k,i,t)$-permissible triple $(j,\ell,h)$, the tiling $\hFP_\bi$ contains at least $(\beta'/2)|V_j|$ cycles of length $2k$.
	We iteratively apply \cref{rem:cycle-merge} to merge the cycles of each $\hFP_{\bi}$ into one cycle on the same vertex set, keeping the name of $\hFP$ for convenience.
	Clearly, $\hFB\cup\hFP\cup\hFE$ is still faithful.
	
	Now, we merge the cycles of $\hFP$ along the permissible order (as defined after \cref{obs:monotone}).
	Denote by $\sigma_1 = (1,0,0),\sigma_2,\dots,\sigma_r$ the $(k,i,t)$-permissible triples for $j \in [i]$ in this order.
	We have $\sigma_r = (i,k,0)$ if $i<t$ and $\sigma_r=(t,0,0)$ if $i=t$.
	For each $q\in[r]$, let $C_{\sigma_q}$ denote the cycle obtained by merging the cycles of length $2k$ of $\hFP_{\bi_{\sigma_q}}$.
	We may then merge $C_{\sigma_1},\dots,C_{\sigma_r}$ along the permissible order using \cref{rem:cycle-merge}.
	More precisely, put $D_1 = C_{\sigma_1}$.
	For $q = 1,\dots, r-1$, merge $D_q$ with $C_{\sigma_{q+1}}$ using as junction a $\cP$-similar tuple $t_q$ of $D_q$ lying in the interval corresponding to what has become of $C_{\sigma_q}$.
	(It might be necessary to shift the monotone profile of $C_{\sigma_{q+1}}$.)
	For $q \geq 2$, we can chose $t_q$ at distance at least $2\beta|V_j|+(b+g)100^k$ from the tuple $t_{q-1}$ through which $C_{\sigma_q}$ was merged to $D_{q-1}$.
	As a result the interval corresponding to each $C_{\sigma_{p}}$ with  $p \in [2,r-1]$ is split into two `arcs' of length at least $2\beta|V_j|+(b+g)100^k$, where $j$ is the smallest index with $P_j \cap V(C_{\sigma_p}) \neq \es$.
	Let $\hFP$ be replaced by this cycle, keeping the name for convenience.
	
	We now separate the merged cycle into two paths and construct $(i,\cV,\beta,b/2)$-pipes $P_w^{\pip}$ for $w \in[2]$.
	Consider first the case when $i=t$.
	For each $q\in[r]$ and $w\in[2]$, choose a path $P^{\lang}_{\sigma_q,w}$ satisfying~\ref{itm:pipe-1} inside the interval corresponding to $\bi_{\sigma_q}$.
	Choose also an adjacent transition path $P^{\short}_{\sigma_q,w}$ of order at most $b/2$, so that
	\[
	P_w^{\pip} = P^{\short}_{\sigma_1,w}\, P^{\lang}_{\sigma_1,w} \,
	P^{\short}_{\sigma_2,w}\, P^{\lang}_{\sigma_2,w} \, \cdots \,
	P^{\short}_{\sigma_r,w}\, P^{\lang}_{\sigma_r,w} \,
	\]
	is an $(i,\cV,\beta,b/2)$-pipe as in \cref{def:pipe}.
	If $i<t$, we use the same construction with the following modification.
	Before splitting the part of the merged cycle that comes from $C_{\sigma_r}$, where $\sigma_r = (i,k,0)$, into the two pipe pieces, we reserve a set $X^\ast\subset P_{i+1}$ of $g$ vertices as follows.
	Inside the interval corresponding to $C_{\sigma_r}$ in the merged cycle, choose a subpath $R^\ast \subset K[P_{i+1}]$ with exactly $g$ internal vertices that at distance at least $100k$ from the junction $t_{r-1}$ of $C_{\sigma_r}$.
	Let $X^\ast$ be its internal vertex set and use the two boundary tuples of $R^\ast$ as the terminal boundary tuples of the two pipe sides.
	Remove only the internal vertices $X^\ast$ from the pipeline and count $R^\ast$ as the formal placeholder for $P^\ast$.
	So in particular, this block is set aside for the connecting path $P^\ast$ and is not part of any short path.
	
	We comment further on the properties of \cref{def:pipe} for each $P_w^{\pip}$.
	For~\ref{itm:pipe-1} and~\ref{itm:pipe-1.5}, the well-separated junction $t_q$ allow us to choose the paths $P^{\lang}_{\sigma_q,w}$ with the required lengths while leaving transition paths $P^{\short}_{\sigma_q,w}$ of order at most $b/2$.
	In the first block $C_{\sigma_1}$, we also choose a common starting tuple that is at distance at least $2\beta|V_j|$ from $t_1$.
	In the final block use a common ending tuple when $i=t$ or the two boundary tuples of $R^\ast$ when $i<t$.
	We more over choose each long path to end at the prescribed terminal tuple and move its initial cut by fewer than $2k$ vertices so that the order of the long path is divisible by $2k$ and \cref{itm:pipe-5} is satisfied.
	Cover the discarded vertices and the bounded merge segment into the preceding short path.
	Since $\beta'\gg\beta$ and $N$ is sufficiently large, every long path has order at least $\beta|V_j|$, while every short path has order $O_k(1)$, which is bounded by $b/2$.
	Moreover, the paths are internally disjoint by construction.
	  
	For~\ref{itm:pipe-2}, each $P^{\lang}_{\sigma_q,w}$ consists entirely of edges of index $\bi_{\sigma_q}$, while the  assertion for the short paths follows immediately from the construction.
	Part~\ref{itm:pipe-3} also follows trivially.
	For~\ref{itm:pipe-4}, note that merging in the permissible order of the $\sigma_q$ makes the starting tuple of $P^{\lang}_{\sigma_q,w}$ coincide with the ending tuple of $P^{\short}_{\sigma_q,w}$, and the starting tuple of the subsequent short path $P^{\short}_{\sigma_{q+1},w}$ coincide with the ending tuple of $P^{\lang}_{\sigma_q,w}$.
	
	Note that may choose these paths so that the starting tuples of $P^{\short}_{\sigma_1,1}$ and $P^{\short}_{\sigma_1,2}$ have the same vertex set in reverse order, as required by \cref{def:structured-cycle}\ref{itm:structured-cycle-pipeline}. If $i=t$, we may also arrange that the ending tuples of $P^{\lang}_{\sigma_r,1}$ and $P^{\lang}_{\sigma_r,2}$ have the same vertex set in reverse order.
	(We remark that at this point the bookkeeping remains faithful if, when $i<t$, the reserved segment with internal vertex set $X^\ast$ is counted as a formal placeholder for the future path $P^\ast$.
	After $P^\ast$ is realized below, the actual $k$-graph will again be faithful.)
	
	Note that $\cP^{\pip} = P_1^{\pip}\cup P_2^{\pip}$ satisfies \cref{def:structured-cycle}\ref{itm:structured-cycle-pipeline}, except that it does not cover the vertices of the exceptional cycles $\hFE$.
	To address this, we merge each $C \subset \hFE$ into $P_1^{\pip}$ as follows.
	By assumption~\ref{itm:structuring-cycles-1-in}, since $C$ has length greater than $2k$, there is some $j\in[i]$ such that $C\subset K[V_j]-K[V_{j+1}]$ and $C$ has an edge contained in $P_j$.
	Choose such an edge and cyclically shift $C$ so that a starting $(k-1)$-tuple of $C$ lies in $P_j$.
	Note that this tuple is $\cP_i$-similar to a boundary tuple of the bounded short path $P^{\short}_{(j,0,0),1}$.
	By \cref{obs:path-merge}, we may replace $P^{\short}_{(j,0,0),1}$ by a path that traverses $C$ and preserves all $\cP_i$-indices.
	For each fixed $j$, assumption~\ref{itm:structuring-cycles-1-in} gives at most $O_k(1)$ $\cP_i$-types of exceptional cycles in $K[V_j]-K[V_{j+1}]$.
    After the preceding reduction, fewer than $2k$ cycles remain of each type.
    Since every exceptional cycle has order at most $3k$, these mergers add in total only $O_k(1)$ vertices to $P^{\short}_{(j,0,0),1}$.
	(Here we used that by \cref{itm:structuring-cycles-1-in} only $O_k(1)$ possible orders occur.)
	By the hierarchy, this is at most $b/2$.
	After performing all mergers and replacing $P_1^{\pip}$ with the modified path, the short paths have order at most $b$. Thus $\cP^{\pip}$ satisfies \cref{def:structured-cycle}\ref{itm:structured-cycle-pipeline}.
	
	It remains to deal with the cycles $\hFB$.
	If $P^{\buf}$ is a cycle, then $i=t$, and we are done by setting $\cP^{\con}$ to be empty.
	Thus we may assume that $i<t$, so $P^{\buf}$ is a path and $s>0$.
	Write $\hFB = C^{\buf}_1 \cup \dots \cup C^{\buf}_s$, where each $C^{\buf}_q = P^{\buf}_q \cup Q^{\con}_q$ is the union of a $\cP_i$-preserving copy $P^{\buf}_q$ of $P^{\buf}$ and a connecting path $Q^{\con}_q$ with $g$ internal vertices in $P_{i+1}$.
	All terminal tuples of the paths $P^{\buf}_q$ and all vertices of the paths $Q^{\con}_q$ lie in $P_{i+1}$.
	We may rearrange these connecting paths, preserving their orders and all $\cP_i$-indices, as paths $P^{\con}_1,\dots,P^{\con}_s$ such that $P^{\con}_q$ connects the terminal tuple of $P^{\buf}_q$ to the initial tuple of $P^{\buf}_{q+1}$ for $q<s$, while $P^{\con}_s$ connects the terminal tuple of $P^{\buf}_s$ to the initial tuple of $\overline{P^{\lang}_{i,k,0,2}}$.
	The reserved path $P^\ast$ is realized, again inside $K[P_{i+1}]$, so that it connects the ending tuple of $P^{\lang}_{i,k,0,1}$ to the initial tuple of $P^{\buf}_1$ and has internal vertex set $X^\ast$.
	These rearrangements preserve the vertex set and all index counts.
	We then merge the buffer paths with $\cP^{\pip}$ so that the newly obtained Hamilton cycle has as a subpath
	\[
	P^{\lang}_{i,k,0,1} P^\ast P^{\buf}_1 P^{\con}_1 \dots P^{\buf}_s P^{\con}_s \overline{P^{\lang}_{i,k,0,2}}\,
	\]
	where $\overline{P^{\lang}_{i,k,0,2}}$ denotes the path $P^{\lang}_{i,k,0,2}$ in reverse order.
	Let $\cP^{\con}$ contain the paths $P^\ast,P^{\con}_1,\dots,P^{\con}_s$.
	Set $\cP^{\buf} = P^{\buf}_1\cup\cdots\cup P^{\buf}_s$.
	This gives \cref{def:structured-cycle}\ref{itm:structured-cycle-structure}.
	It follows that $\cP^{\pip}$, $\cP^{\buf}$ and $\cP^{\con}$ form the desired $(\cV,P^{\buf},s,\beta,b,g)$-structured cycle factor.
	Since $\cP^{\pip}\cup\cP^{\buf}\cup\cP^{\con}$ is still faithful, we are done.
\end{proof}

It remains to show the following earlier observation.

\begin{proof}[Proof of \cref{lem:structured-cycle-remove-buffer}]
	Reconnect $s$ of the $s+1$ connections so that each buffer copy is closed into a cycle $D_\ell$, retaining the last connection between the two terminal pipeline paths.
	The cycles $D_q$ have the same number of edges of each index of $\cP_i$, and all edges have permissible types.
	Divide the cycles $D_q$ into groups of size $2k$, which is possible as $s$ is divisible by $2k$.
    For each such group $B$ and every permissible $\bi$ with $b  |B_{\bi}| > 0$, choose a designated long path $L_{\bi}$ and take $|B_{\bi}|$ cycles of length $2k$ whose profile agrees with that of $L_{\bi}$.
	Merge the new cycles into the corresponding $L_{\bi}$ using~\cref{obs:path-merge}.
	Every insertion adds $2k$ vertices to one long path and preserves its terminal tuples and index, so all pipe conditions remain valid.
	The retained connection then yields the required structured cycle with empty buffer.
\end{proof}

	\section{Divisibility proofs}\label{sec:divisibility proofs}

    In this section, we show \cref{lem:divisibility-keevash}.
 
	\begin{proof}[Proof of \cref{lem:divisibility-keevash}]
		Recall that $\cH = \cH_1 \cup \cH_2$, where $\cH_2$ are the plain edges.
		Identify $V(\cH)$ with $[t]$ and set $I = I(\cH, \cQ)$.
		For~$0\leq \ell\leq k$, let~$J_\ell=I\times \Inj([\ell], [k])$.
		Recall that for every~$\phi \in \Inj([\ell], V(\cG))$ and every~$\theta \in \Inj([\ell],[t])$ the degree vectors~$D_{\cG}(\phi),D_{\cH}(\theta)\in \mathds N^{J_\ell}$ are defined by
        \begin{equation*}
         D_{\cG}(\phi)_{c,\tp, \psi} = |\{a\in (\cG_c)_{\tp}\colon a\circ \psi = \phi\}| 
         \qand
         D_{\cH}(\theta)_{c,\tp, \psi} = |\{a\in (\cH_c)_{\tp}\colon a\circ \psi = \theta\}|
        \end{equation*}
        for~$(c,\tp, \psi) \in J_{\ell}$ (with~$(c,\tp)\in I$ and~$\psi\in \Inj([\ell],[k])$).
        Set $\tp_5 = (2,\dots, 2, 5)$,
        We need to show that for~$0\leq \ell\leq k$ and~$\phi\in \Inj([\ell], V(\cG))$, every vector~$D_{\cG}(\phi)\in \mathds Z^{J_\ell}$ can be generated by vectors $D_{\cH}(\theta)$ with $\theta\in \Inj([\ell],[t])$ and $\tp_{\cQ}(\theta) = \tp_{\cR}(\phi)$.
        To see this, let~$\phi\in \Inj([\ell],V(\cG))$,  and set $e = \Imj \phi$ and~$\tp' = \tp_{\cR}(\phi)$.
        Note that if no arc of $\cG$ contains $e$, then $D_\cG(\phi) = 0 \in L_{\tp'}$.
		We may therefore assume that some arc of $\cG$ contains $e$.
        We proceed in cases depending on~$\tp'$.

		\medskip
		\textbf{Case: $\tp' = \emptyset$.}
        Note that this means~$\ell=0$,~$\phi = \emptyset$, and~$J_0 = I$.
        Since for every arc~$a\in \cG$ we have~$a\circ \emptyset = \emptyset$, the vectors~$D_{\cG}(\emptyset)$ and~$D_{\cH}(\emptyset)$ at coordinate~$(c,\tp)$ simply count the number of arcs of type~$\tp$ in the hypergraphs~$\cG_c$ and~$\cH_c$ respectively.
        It is easy to see that~$D_{\cG}(\emptyset)$ is a multiple of~$D_{\cH}(\emptyset)$. 
        Indeed, note that~$D_{\cG}(\emptyset)_{1,\tp} = D_{\cH}(\emptyset)_{1,\tp} = 0$ unless~$\tp = \tp_5$, i.e.\ the edges described in \cref{itm:guest-ending-tuples} for the guest-setup and in~\cref{itm:host-ending-tuples} for the host setup.
        For $\tp = \tp_5$, we have~$D_{\cH}(\emptyset)_{1,\tp} = 2$ while~$D_{\cG}(\emptyset)_{1,\tp} = (|R_2|)_{k-1} |R_5| = 2rs$. 
        For~$c=2$ and~$\tp \not\ni 4,5$, \cref{it:divisibility-edge-nonaux} yields that~$D_{\cG}(\emptyset)_{2,\tp} = rs D_{\cH}(\emptyset)_{2,\tp}$.
        Finally, for~$c=2$ and~$\tp\ni 4$, note that all coordinates in~$\tp$ are~$4$ except for one coordinate in which its value is~$p\in [3]$. 
        We have $D_{\cH}(\emptyset)_{2,\tp} =|Q_p|(k-1)!$ while~\cref{it:divisibility-Y} yields $D_{\cG}(\emptyset)_{2,\tp} = \sum_{q \in [r]}|Y_q\cap R_p|(k-1)! = rs|Q_p|(k-1)!$.

		\medskip
		\textbf{Case: $4\in \tp'$.} 
        Every arc of $\cG$ that touches on $R_4$ has exactly $k-1$ vertices in $R_4$ and one vertex in either $R_1$, $R_2$ or $R_3$.
        The same holds for the guest setup with $Q_p$ in place of $R_p$.
        First assume that~$\phi([\ell]) \subseteq R_4$ and therefore~$\tp' = (4, \dots, 4)$, and note that the degree vector~$D_{\cG}(\phi)_{c,\tp,\psi} = 0$ unless
        \begin{itemize}
            \item $c=2$, 
            \item there is a~$j\in [k]$ such that~$\tp_i=4$ for all~$i\in [k]\sm \{j\}$ and $\tp_j = p$ for some $p \in[3]$,
            \item and~$\psi\in \Inj([\ell], [k])$ such that~$\psi(\ell') \neq j$ for every~$\ell'\in [\ell]$.
        \end{itemize}
        For the non-zero coordinates~$(c,\tp,\psi)$, we have
        \[
        D_{\cG}(\phi)_{2,\tp,\psi} =  (k-1-\ell)! \sum_{q \in [r]\colon e \subset g_q}  |Y_q\cap R_p| =  (|R_2|-\ell)_{k-1-\ell} s\,|Q_p|\,,
        \]
        due to~\cref{it:divisibility-Y}.
        We conclude by noticing that in the guest setup we have~$D_{\cH}(\theta)_{2,\tp,\psi} = (k-1-\ell)! |Q_p|$ for the same coordinates and every $\theta \in \Inj([\ell],Q_4)$.
        Thus $D_{\cG}(\phi) = s\binom{|R_2|-\ell}{k-1-\ell}D_{\cH}(\theta)$.

        Suppose now that~$|\phi([\ell])\cap R_p| = 1$ for some~$p\in [3]$, and write $v = \phi (h)$ for the unique vertex in $e \sm R_4$.
        Observe that~$D_{\cG}(\phi)_{c,\tp,\psi} = 0$ for every coordinate~$(c,\tp,\psi)$, except for
        \begin{itemize}
            \item $c=2$,
            \item there is a~$j\in [k]$ such that~$\tp(i)=4$ for all~$i\in [k]\sm \{j\}$ and $\tp(j) = p$ 
            \item and~$\psi\in \Inj([\ell], [k])$ such that $\psi(h) = j$,
        \end{itemize}
        and note that these are exactly~$(k)_\ell$ coordinates, one for each choice of positions for the tuple $\phi$.
        Since every edge in~$\cG_2$ appears in all possible orderings, $D_{\cG}(\phi)_{c,\tp,\psi}$ has the same value in each of the non-zero coordinates, namely $(k-\ell)! |\{ q \in [r]\colon e \cap R_4 \subset g_q,~v \in Y_q \}|$ 
        Moreover, in the guest setup, it is easy to see that~$D_{\cH}(\theta)_{c,\tp,\psi} = (k-\ell)!$ in the same coordinates for any guest tuple $\theta$ of type $\tp'$.
        Thus $D_\cG(\phi) \in L_{\tp'}$, as desired.

		\medskip
		\textbf{Case: $e \cap  R_5 \neq \es$.}
		Denote by $v_5^\ast$ the unique vertex of $Q_5$.
		By assumption~\ref{itm:host-ending-tuples}, every arc containing $e$ has colour $1$ and type $\tp_5$.
		We consider two cases.
		First assume that $e  \cap R_2 \neq \es$.
		Fix one of the two guest arcs $a_5$ of type $\tp_5$.
		For each host arc $a$ containing $e$, let $\psi_a$ be the unique injection with $a \circ \psi_a = \phi$, and set $\theta_a = a_5 \circ \psi_a$.
		So $\theta_a$ has type $\tp '$, and its image contains both $v_5^\ast$ and a vertex of $a_5$.
		Thus the only guest arc containing $\Imj \theta_a$ is $a_5$.
		Moreover, $D_\cH (\theta_a)$ is the unit vector at $(1,\tp_5,\psi_a)$.
		It follows that $D_\cG(\phi) = \sum_{a \in \cG_1 \colon e \subset \Imj a} D_\cH(\theta_a)$ is in the lattice $L_{\tp'}$.
		
		Now assume that $e  \cap R_2 = \es$.
		So $e = \{x\}$ for some $x \in R_5$.
		The only non-zero coordinates are those counting arcs ending in $x$ in $\cG$ and in $v_5^\ast$ in $\cH$.
		Hence  $D_{\cG} (x) = ((|R_2|)_{k-1} /2) D_{\cH}(v_5^\ast) \in L_{\tp'}$, where we used that the $(|R_2|)_{k-1}$ ordered $(k-1)$-tuples are paired reversedly.

		\medskip
		\textbf{Case: $|e|=1$ and~$e\subseteq R_1 \cup R_2 \cup R_3 $.}
		In this case, we have~$e=\{v\}$ for a $v\in R_p$ with~$p\in [3]$, and thus $\tp' = (p)$.
        (These objects are fixed for the rest of the case.)
		Write $\mathbbm 1_\bi$ for the contribution to $D_{\cG}(\phi)$ of all orderings of a $k$-set $f$ of index $\bi$ containing $e$ such that $f$ is supported by an arc of $\cG_2$.
        Let $I' \subset I(P)$ consists of the indices $\bi$ for which $\bi(p) > 0$.
        Let $\bi_4$ be the index with $k-1$ vertices in $R_4$ and one in part $R_p$.
        Define $\bi_1$ analogously with $k-1$ vertices in $R_1$.
        By \cref{def:host-graph}, the $\bi_4$-coordinate of $D_{\cG}(v)$ is $r_v = \{q \in [r]\colon v \in Y_q\}$.
        For $p=2$ and $j \in [k-1]$, let $\mathbbm 1_{5,j} \in \INTS^{J_1}$ be $1$ at $(1,\tp_5,1 \mapsto j)$ and zero otherwise.
        Set $r_v'$ to be the number of arcs in $\cG_1$ that contain $v$.
        So $r_v' = 2s \binom{|R_2|-1}{k-2}$ if $v \in R_2$ and $r_v' = 0$ otherwise.
		Let $M_v$ be the matching on the arcs of $\cG_1(v)$ obtained by pairing each arc with the arc formed by reversing its first $k-1$ entries.
		For $m \in M_v$, write $j_m$ and $k-j_m$ for the positions of $v$ in the two matched arcs.
		Then $|M_v| = r_v' /2$, and $M_v = \es $ if $p \neq 2$.
		Note that by aperiodicity of $P-V(f_1 \cup f_2)$, every edge of $G$ has an index occurring in $P$.
		By \cref{def:host-graph} and \cref{it:divisibility-edge-nonaux}, there are indices $\bj_1,\dots ,\bj_{|G(v)|} \in I'$ (repetitions allowed) such that
        \begin{equation}\label{itm:divisibility-1657}
        	D_\cG(v) = \sum_{h=1}^{|G(v)|} \mathbbm 1_{\bj_h}  + r_v \mathbbm 1_{\bi_4} + \sum_{m \in M_v} (\mathbbm 1_{5,j_m} + \mathbbm 1_{5,k-j_m} )\,.
        \end{equation}
		The first term accounts for the edges of $G$ incident to $v$, and the second term accounts for the edges going from $v$ to $R_4$.
		These terms cover all edges if $v \in R_1 \cup R_3$.
		 
        \begin{claim}\label{cla:divisibiliyt-key-properties}
        	The lattice $L_{\tp'}$ contains the vectors
		\begin{enumerate}[\upshape (i)]
			\item \label{itm:divisibility-vertex-1} $k\cdot \mathbbm 1_{\bi_1} + \mathbbm 1_{\bi_4} $,

            \item \label{itm:divisibility-vertex-2} $2\mathbbm 1_{\bi_4} + k\mathbbm 1_{\bi_{1}} + \mathbbm 1_{5,j} + \mathbbm 1_{5,k-j}$ for $p=2$ and $j \in [k-1]$, and 
            
			\item \label{itm:divisibility-vertex-3} $\mathbbm 1_{\bi} - \mathbbm 1_{\bi_1} $  for every $\bi\in I'$.
		\end{enumerate}
        \end{claim}

        \begin{proofclaim}
            Recall that $f_1,f_2$ are the terminals of $P$.
            Recall the concept of aperiodicity (\cref{def:aperiodic}).
            Since  $P - V(f_1 \cup f_2)$  is aperiodic with respect to $(Q_1,Q_2,Q_3)$, there is a vertex~$u\in Q_p$ of degree $k$, which is not in $f_1$ and $f_2$  such that every $f \in P(u)$ satisfies $f \sm \{u\} \subset Q_1$.
            (Just take the $k$th vertex of the subpath with part sequences $1^{k-1}p1^k$.)
    		We thus have~$D_\cH(u)  = k\cdot \mathbbm 1_{\bi_1} + \mathbbm 1_{\bi_4} \in L_{\tp'}$ by \cref{def:guest-graph}, which gives part~\ref{itm:divisibility-vertex-1}.
    		
    		Next, we show part~\ref{itm:divisibility-vertex-3}.
    		Given an index~$\bi\in I ' $, we know that $\bi(1)$ is nonzero, since $P$ has no edges inside $Q_2 \cup Q_3$.
            Let us first assume that $\bi(3) > 0$.
            We also assume that $p = 2$.
    		Let $s_1$, $s_2\in [3]^{2k-1}$ be strings defined as follows:
    		\begin{align*}
    			s_1 &= 
    			\underbrace{3\dots 3}_{\bi(3)}
    			\quad \underbrace{2\dots 2}_{\bi(2)-1}
    			\quad \underbrace{1\dots 1}_{\bi(1)}
    			\, p \, 
    			\underbrace{1\dots 1}_{(k-1)}\, \text{and} \\
    			s_2 &= 
    			\underbrace{3\dots 3}_{\bi(3)-1}
    			\quad \underbrace{2\dots 2}_{\bi(2)-1}
    			\quad \underbrace{1\dots 1}_{\bi(1)+1}
    			\, p \, 
    			\underbrace{1\dots 1}_{(k-1)}\,.
    		\end{align*}
            Note that neither of $s_1,s_2$ contains an element of $\{2,3\}^k$ as a substring, since $\bi(1)\neq 0$.
    		Since  $P - V(f_1 \cup f_2)$  is aperiodic with respect to $(Q_1,Q_2,Q_3)$, there are subpaths~$P_1=(v_1,\dots v_{2k-1})$ and $P_2=(u_1,\dots, u_{2k-1})$ in $P- V(f_1 \cup f_2)$ with~$v_i\in Q_{s_1(i)}$ and~$u_i\in Q_{s_2(i)}$. 
    		In particular~$v_{k}, u_{k}\in Q_p$, and therefore $D_\cH(v_k),D_\cH(u_k) \in L_{\tp'}$.
			Note that for $j  \in [k-1]$, the edges $v_{j+1} \dots v_{j+k}$ of $P_1$ and  $u_{j} \dots u_{j+k-1}$ of $P_2$ have the same index.
			Cancelling out these terms yields
			\begin{equation*}
				D_\cH(v_k) - D_\cH(u_k) = (\mathbbm 1_{\bi} + \mathbbm 1_{\bi_4}) - (\mathbbm 1_{\bi_{1}} + \mathbbm 1_{\bi_4}) = \mathbbm 1_{\bi} - \mathbbm 1_{\bi_1} \in L_{\tp'}\,,
			\end{equation*}
			as desired.
            This finishes the proof of part~\ref{itm:divisibility-vertex-3} in the case where $\bi(3) > 0$ and $p = 2$.
            The other cases follow analogously by defining slightly modified versions of $s_1$ and $s_2$.
    
            To finish, we show part~\ref{itm:divisibility-vertex-2}.
            Here, we can assume that $p=2$.
			Write $w_1 \dots w_{2k-2}$ for the subpath of $P$ that leads to the terminal $f_1 = (w_k,\dots,w_{2k-2})$.
			For $h \in [k-1]$, let $ {\bi'_h} \in I'$ be the index with respect to $\cQ$ of the edge $w_h\dots w_{h+k-1}$.
			For $j \in [k-1]$, it follows for $f_1(j) = w_{k+j-1}$ that
			\begin{equation*}
				D_\cH(f_1(j)) = \mathbbm 1_{\bi_4} + \sum_{h=j}^{k-1} \mathbbm 1_{\bi'_h }+ \mathbbm 1_{5,j}\,.
			\end{equation*}
			It follows that $D_\cH(f_1(j)) + D_\cH(f_1(k-j))$ contain $k-j$ and $j$ ``ordinary'' edge terms, respectively.
			This gives $2\mathbbm 1_{\bi_4} + k\mathbbm 1_{\bi_1} + \mathbbm 1_{5,j} + \mathbbm 1_{5,k-j} \in L_{\tp'}\,.$
        \end{proofclaim}
		
		Given \cref{cla:divisibiliyt-key-properties}, it is easy to see that $L_{\tp'}$ contains~$D_\cG(v)$.
        Indeed, recall that there are ${r_v'}/{2}$ pairs in $M_v$.
        Hence, combining part~\ref{itm:divisibility-vertex-1} with coefficient $r_v - r_v'$ and part~\ref{itm:divisibility-vertex-2} once for each pair in $M_v$, we get
        \begin{equation*}
        	k(r_v - r_v'/2) \mathbbm 1_{\bi_1} + r_v \mathbbm 1_{\bi_4} + \sum_{m \in M_v} (\mathbbm 1_{5,j_m} + \mathbbm 1_{5,k-j_m}) \in L_{\tp'}\,.
        \end{equation*}
        Recall that by assumption~\ref{itm:divisibility-degree-divisibility-G}, we have $|G(v)| = k(r_v - r_v'/2)$.
        So by applying \cref{itm:divisibility-vertex-3}, we may exchange the terms $\mathbbm 1_{\bi_1}$ in this expression for $\mathbbm 1_{\bj_1}, \dots, \mathbbm 1_{\bj_{|G(v)|}}$ to arrive at the expression in \eqref{itm:divisibility-1657}.

		\smallskip
		\textbf{Case: $|e|\geq 2$ and~$e\subseteq R_1 \cup R_2 \cup R_3$.}
		Let $I_{e}$ contain all $\bi \in I(P)$ that are pointwise at least $\bi' = (e \cap R_{p'})_{p' \in [5]}$ with $\bi(4) = \bi(5) = 0$.
		We shall first prove that $\mathbbm 1_{\bi} \in L_{\tp'}$ for every $\bi \in I_e$.
		
		Write $e=\{v_1,\dots, v_j\}$ in the order obtained from $\phi$. 
        We construct a string using the following characters.
        For each $i \in [j]$, set $s_i = p$ where $v_i\in R_p$.
		Given~$\bi\in I_e$ consider the string
        \begin{equation*}
            s = s_1\,\dots \, s_{j-1}
		\,\underbrace{1\dots 1}_{\bi(1)-\bi'(1)}\,\,
		\underbrace{2\dots 2}_{\bi(2)-\bi'(2)}\,\,
		\underbrace{3\dots 3}_{\bi(3)-\bi'(3)}\,
		s_j\,.
        \end{equation*}
		Since~$|e| = \bi'(1)+\bi'(2)+\bi'(3)$, the length of~$s$ is $\bi(1) + \bi(2) + \bi(3) = k$.
        Moreover, $s$ contains the character~$1$ at least once.
		Since  $P - V(f_1 \cup f_2)$  is aperiodic with respect to $(Q_1,Q_2,Q_3)$, there is an subpath~$(u_1,\dots, u_k)$ of~$W- V(f_1 \cup f_2)$ such that~$u_i\in Q_{s(i)}$. 
		Let~$f=\{u_1,\dots, u_{j-1}, u_k\}$ and let $\theta = (u_1,\dots,U_{j-1},u_k)$.
		Since $u_1,u_k \in f$, the only edge of $P$ containing $f$ is $u_1 \dots u_k$.
		Moreover, $\theta$ has type $\bj'$.
		Hence $D_\cH(\theta) = \mathbbm 1_\bi \in L_{\tp'}$.
		Hence, we obtain the standard basis of~$\mathbb Z^{I_e}$.
		By assumption~\ref{it:divisibility-edge-nonaux}, these account for all plain edges through $e$.
		
		It remains to consider the coordinates of $\cG_1$ when $e \subset R_2$ and $j \leq k-1$.
		Write $f_1\colon [k-1] \to Q_2$ for the terminal $f_1$ of $P$.
		For each $\psi \in \Inj([j],[k-1])$, the tuple $\phi = f_1 \circ \psi$ has type $\tp'$.
		The only directed arc containing its image is $(f_1,v_5^\ast)$.
		We may thus subtract from $D_\cH(\theta)$ the vectors $\mathbbm 1_{\bi}$ for its incident ordinary edges to obtain the unit vector at $(1,\bi_5,\psi)$.
		In other words, $L_{\tp'}$ contains every directed coordinate vector needed for $D_\cG(\phi)$ as well.
		This finishes the proof.
	\end{proof}

	\section{Pipeline proofs}\label{sec:pipeline-proof}

    \subsection{Partite Hamilton path packing}

    We introduce a variation of the `system of restricted tips' definition (\Cref{def:restricted-tips}) which is tailored what we need in the partite setting.
    Recall that, given a partition $\cP=(P_1,\dots,P_m)$, the {$\cP$-pattern} of a $k$-tuple $t$ in $\bigcup \cP$ is the $k$-tuple $p$ with $t(i) \in \cP_{p(i)}$ for each $i \in [k]$; and that $t$ is {monotone} if its $p$ is monotone increasing.
    Note that monotone tuples with the same $\cP$-index have the same $\cP$-pattern.

    \begin{definition}[Partite restricted tips]\label{def:partite-restricted-tips}
    
    Given $k, r \geq 0$, a partition $\cR=(R_1,R_2,R_3)$ and vector $\bi = (k-\ell-h,\ell,h)$, a pair $(\cT,\cX)$ is an~\emph{$(\cR,\bi)$-partite $(k,r)$-system of restricted of tips on} if
        \begin{enumerate}[(i)]
            \item $(\cT, \cX)$ is a~$(k,r)$-system of restricted tips on~$V = R_1\dcup R_2 \dcup R_3$,
            \item for every~$q\in [r]$, we have $T_q = \{t_q,t_q'\}$ such that $t_q$ is $(k-1)$-prefix of an $\cR$-monotone $k$-tuple of index $\bi$ and $t_q'$ is $(k-1)$-suffix of an $\cR$-monotone $k$-tuple of index $\bi$.
            \item for every $q \in [r]$, there is an $m_q\geq 2$ such that $|(X_q \cup t_q \cup t_q') \cap R_p| = \bi(p) m_q$ for each $p \in [3]$.
        \end{enumerate}
    \end{definition} 

    \begin{definition}[Partite well-distributed]\label{def:partite-well-distributed}
        For a partition $\cR = (R_1,R_2,R_3)$ and $\bi \in \NATS_0^3$, we say that a tuple of sets~$\cX = (X_1,\dots, X_r)$ is \emph{$(\cR,\bi)$-partite $(\beta, c)$-well-distributed} if the following holds. 
        For every~$q\in [r]$ and~$p\in [3]$, put~$\chi_{q,p} = \frac{|X_q\cap R_p|}{|R_p|}$.
        Then, for every~$q\in [r]$ and~$p\in [3]$,
        \begin{itemize}[-]
            \item if $\bi(p) = 0$, then $\chi_{q,p} = 0$, 
            \item if $\bi(p) > 0$, then~$\beta \leq \chi_{q,p}$, and
            \item for all~$D_p\subseteq R_p$ for $p\in[3]$ with~$|D_1|+|D_2|+|D_3|= k + 1$ and $k = \sum_{p \in [3]}\bi(p)$, we have 
            \[
                    |\{q\in [r] \colon D_1\cup D_2\cup D_3\subseteq X_q\}| 
                    =
                    \sum_{q\in [r]}\prod_{p\in [3]}\chi_{q,p}^{|D_p|} \pm cr.
            \]
        \end{itemize}
    \end{definition} 

    Finally, a~$k$-graph~$H$ whose vertex set~$V(H)$ has a partition~$\cR$ is~\emph{$(\cR,\bi)$-partite} if all its edges have $\cR$-index~$\bi$.

    \begin{lemma}[Partite Hamilton path packing] \label{lem:partite-Hamilton-path-packing}
        Let $ 1/k,d \gg \upsilon, \lambda, \beta \gg c_2 \gg c_1 \gg 1/n$, $1/{\hk} \gg 1/n$, $\chi\geq \upsilon$.
        Let $\ell,h \in [0,k]$ with $ \ell+h \leq k$, and let $\bi = (k-\ell-h, \ell,h)$.

        For a partition~$\cR=(R_1,R_2,R_3)$, let~$H$ be an $n$-vertex $(\cR,\bi)$-partite $3$-graph with $d_{\bi}(H) \geq d$.
        Let~$(\cT,\cX)$ be an $(\cR,\bi)$-partite $(k,r)$-system of restricted tips on $V(H)$ with $\cT = (T_1,\dots,T_r)$ and $\cX = (X_1,\dots,X_r)$.
        Let $\cN$ be a family of vertex-sets.
        Suppose that
         \stepcounter{propcounter}
        \begin{enumerate}[label = {{\rm (\Alph{propcounter}\arabic{enumi})}}]
            \item \label{itm:part-Hamilton-path-packing-in-k-1} every~$(k-1)$-set~$S$
            is contained in $T_q$ for at most $c_1 n$ choices of $q$, 
            \item \label{itm:part-Hamilton-path-packing-in-space} for each $q \in [r]$, we have $ \sum_{q \in [r]} |X_q| \leq (d_{\bi}(H)-\lambda) \prod_{p \in [3]} \binom{|R_p|}{\bi(p)}$,
            \item \label{itm:part-Hamilton-path-packing-in-cN}the family $\cN$ has at most $n^{{\hk}k}$ vertex-sets, each of size at least $\upsilon n$, with~$V(H) \in \cN$ and $X_q\cap R_p \in \cN$ for every~$q\in [r]$ and~$p\in [3]$,
            \item \label{itm:part-Hamilton-path-packing-in-k+1-sets}
            $\cX$ is $(\cR,\bi)$-partite $(\beta, c)$-well-distributed,
            \item \label{itm:part-Hamilton-path-packing-in-H-typical} $H$ is~$(c_1,{\hk}, \cR)$-typical with respect to~$\cN$,
        \end{enumerate}
        Then there is a packing of paths $P_1,\dots,P_r \subset H$ such that for $\cP = \bigcup_{q\in [r]} P_q$ and for each $q \in [r]$,
        \begin{enumerate}[label = {{\rm (\Alph{propcounter}\arabic{enumi})}}, resume]
            \item \label{itm:part-Hamilton-path-packing-out-1} the path $P_q$ has terminals $T_q$,
        
            \item \label{itm:part-Hamilton-path-packing-out-2} $V(P_q) \sm V(T_q) = X_q$,
            
            \item \label{itm:part-Hamilton-path-packing-out-3}  $H-\cP$ is~$(c_2,{\hk},\cR)$-typical with respect to~$\cN$.
        \end{enumerate}
    \end{lemma}	

    \subsection{Proof of the claim}\label{sec:proof-pipe}

    \begin{proof}[Proof of \cref{cla:pipeline}]

    We start the proof by taking the sets~$X_{i,q}\subseteq V_i$ for every~$i\in[t]$ and~$q\in[r_i']$, proceeding differently depending on whether~$q\in [r_i]$ or~$q\in [r_i+1,r_i']$. 
    When~$q\in [r_i]$ take the sets~$X_{i,q}\subseteq V_i$ for every~$i\in[t]$ of size given by~\cref{itm:cla-pipeline-XYZ-out-1} and \cref{itm:cla-pipeline-XYZ-out-2}, chosen independently and uniformly at random among all subsets with $|X_{i,q}\cap R_{i,p}|=|V(\cP^{\pip}_{i,q})\cap R_{i,p}|= \chi_{i,p}|R_{i,p}|$ for $p\in[3]$. 
    For $q\in[r_i+1,r'_i]$ we simply set $X_{i,q}=V_i$, which is consistent with \cref{itm:cla-pipeline-XYZ-out-1}, that only concerns $q\in[r_i]$. 
    This choice will be clearer after the modifications listed in the next subsection. 
    With high probability, for all~$D_p\subseteq R_{i,p}$ for $p\in[3]$ with~$|D_1|+|D_2|+|D_3|\leq k + 1$ we have 
            \begin{align}\label{eq:X-random}
                \begin{split}
                    |\{q\in [r_i] \colon D_1\cup D_2\cup D_3\subseteq X_{i,q}\}| 
                    &=
                    \big(\prod_{p\in [3]}\chi_{i,p}^{|D_p|} \pm c_1\big) r\,. \\|\{q\in [r_i] \colon D_1\cup D_2\cup D_3\subseteq V_i\sm X_{i,q}\}| 
                    &=
                    \big(\prod_{p\in [3]}(1-\chi_{i,p})^{|D_p|} \pm c_1\big) r\,.
                \end{split}
            \end{align}
    For each~$i\in [t]$, we fix such a choice of the sets $\cX_i = (X_{i,q})_{q\in [r_i']}$ for the rest of the proof.

    \medskip
    Our proof proceed in four parts. 
    First, in \S \ref{subsec:pipes-modification}, we modify the paths given by the allocation so that they are suitable for the re-embedding. 
    Then, in~\S\S~\ref{subsec:pipes-short} and~\ref{subsec:pipes-long} we re-embed the short and long paths respectively. 
    Finally, in~\S \ref{subsec:balancing} we arrange some final details and collect crucial facts to show items~\ref{itm:cla-pipeline-XYZ-out-1}-\ref{itm:pipeline-degree-divisible-t}.

 \subsection{Modifying the structured cycles}\label{subsec:pipes-modification}
    Recall from our application of~\cref{pro:allocation} there are collections of cycles~$(\cC_1,\dots, \cC_t)$ forming a~$(\cV, P^{\buf}, r, s, \beta, b,g)$-allocation. 
    For each $(\cV,P^{\buf},s,\beta,b,g)$-structured cycle~$C_{i,q}^{\ham}$ denote by~$P_{i,q,w}^{\pip}$ for~$w\in [2]$ the two pipes in the pipeline~$\cP_{i,q}^{\pip}$.
    Furthermore, recall that each such pipe~$P_{i,q,w}^{\pip}$ is composed of paths tilings~$P_{i,q,j,\ell,h,w}^{\lang}$ and~$P_{i,q,j,\ell,h,w}^{\short}$ for each~$i\in [t]$, $q\in [r_i']$, and every~$(k,i,t)$-permissible tuple~$(j,\ell,h)$ and~$w\in[2]$ (see~\cref{def:permissible-indices}). 
    We append the tuple~$(i+1,0,0)$ at the end of the permissible order and say that a tuple~$(j,\ell,h)$ is~$(k,i,t)^+$-\textit{permissible} if it is~$(k,i,t)$-permissible or we have~$(j,\ell,h) = (i+1,0,0)$.
    
    Listed below are four modifications to the paths given in the allocation. 
    
    \begin{enumerate}[label=\RMlabel]
        \item \label{modification:path-to-cycle}\textit{Completing some paths into cycles.}
        For every~$i\in [t-1]$, fix~$q\in [r_i+1, r_i']$ we apply Lemma~\ref{lem:structured-cycle-remove-buffer} to obtain~$\cP_i$-preserving~$(\cV,P^{\buf},0,\beta,b,g)$-structured Hamilton cycles. 
        
        \item \label{modification:last-paths} \textit{Adding the `last' short path}. 
        Given~$i\in[t-1]$ we proceed differently for~$q\in[r_i+1,r_i']$ and for~$q\in [r_i]$.

        Due to modification~\ref{modification:path-to-cycle}, for~$q\in [r_i+1,r_i']$ the cycle $C_{i,q}^{\ham} = \cP_{i,q}^{\con}\cup \cP_{i,q}^{\pip}$, and the collection~$\cP_{i,q}^{\con}$ contains only \emph{one} path, which lies completely in $K[P_{i+1}]$ and connects the two pipes~$P_{i,q,w}^{\pip}$, $w\in [2]$ (see \cref{def:structuredcycle-connections} from~\cref{def:structured-cycle}).
        We orient this path so that it starts with the ending tuple of $P^{\lang}_{i,q,i,k,0,2}$ and ends with the reverse of the ending tuple of $P^{\lang}_{i,q,i,k,0,1}$, and we write~$P_{i,q,i+1,0,0}^{\short}$ to refer to it (no `$w$' in this notation).
        It will still be convenient to write~$P_{i,q,i+1,0,0,1}^{\short}$ to refer to this connecting path and treat it as the last short path of the pipe~$P_{i,q,1}^{\pip}$. 
        Similarly, we denote the reverse of this connecting path by~$P_{i,q,i+1,0,0,2}^{\short}$ and treat it as the last short path of the pipe~$P_{i,q,2}^{\pip}$.

        For~$q\in [r_i]$ and $w\in[2]$ we let $P_{i,q,i+1,0,0,w}^{\short}$ be the \emph{degenerate} path (of length zero) consisting of the ending tuple of $P_{i,q,i,k,0,w}^{\lang}$ and no edges. 
        The path itself and its starting tuple refer to the same ordered set of $(k-1)$ vertices.  
        In this way, the terminals of the pipeline $\cP^{\pip}_{i,q}$ are the ending tuples of $P_{i,q,i+1,0,0,1}^{\short}$ and $P_{i,q,i+1,0,0,2}^{\short}$.

        Finally, for~$i=t$,~$q\in [r_t]$, and~$w\in [2]$, similarly to the previous case, we let $P_{t,q,t,0,0,w}^{\short}$ be the \emph{degenerate} path consisting of the ending tuple of $P_{t,q,t,0,0,w}^{\lang}$ and no edges. 
        Again the path is simple an ordered set of $(k-1)$ vertices and the same set for $P_{t,q,t,0,0,2}^{\short}$ and $P_{t,q,t,0,0,2}^{\short}$

        Note that in all cases the ending tuple of~$P_{i,q,i,k,0,w}^{\lang}$ is the starting tuple of (the respective orientation of) $P_{i,q,i+1,0,0,w}^{\short}$ for~$w\in [2]$. 
        The long paths are not changed in this modification.

        \item \label{modification:glued-paths}\textit{Merging the first short paths.}
        For every $i\in[t]$ and $q\in[r'_i]$, the starting tuples of $P^{\short}_{i,q,1,0,0,1}$ and $P^{\short}_{i,q,1,0,0,2}$ consist of the same $k-1$ vertices in reverse order (see \cref{def:structured-cycle}).
        Consequently, these paths can be merged into a single path of length at most $2b-k+1$ and we orient it from the reverse of the ending tuple of $P^{\short}_{i,q,1,0,0,2}$ to the ending tuple of $P^{\short}_{i,q,1,0,0,1}$. 
        We write~$P^{\short}_{i,q,1,0,0}$ for it (no `$w$' in this notation).
        It will still be convenient to write~$P^{\short}_{i,q,1,0,0,1}$ to refer to this merged path and treat it as the first short path of the pipe~$P_{i,q,1}^{\pip}$. 
        Similarly, we denote the reverse of this merged path by~$P^{\short}_{i,q,1,0,0,2}$ and treat it as the first short path of the pipe~$P_{i,q,2}^{\pip}$.
    \end{enumerate}
    
    Note, that modifications~\ref{modification:path-to-cycle}-\ref{modification:glued-paths} we roughly keep the relevant properties of the allocation. 
    In particular for $i \in [t-1]$ and $q \in [r_i]$, the $k$-graph $C_{i,q}^{\ham}$ is a $(\cV,P_i^{\buf},s_i,\beta, 2b,g)$-structured Hamilton cycle and for~$i=t$ the~$k$-graph $C_{t,q}^{\ham}$ is $(\cV,P_i^{\buf},s_i,\beta,b,g)$-structured cycle factor. 
    In both cases the merged path $P^{\short}_{i,q,1,0,0}$ plays the role of the two first short paths.    
    Moreover, since the modifications only re-name or glue paths and since gluing preserves the $\cP_i$-type, the edge counts \eqref{itm:edge-counts} remain valid for the modified cycles.

  \subsection{Re-embedding the short paths}\label{subsec:pipes-short}

    We call the paths $P^{\short}_{i,q,i+1,0,0,w}$ with $q\in[r_i]$ \emph{degenerate}, the paths $P^{\short}_{i,q,i+1,0,0,w}$ with $q\in[r_i+1,r'_i]$ \emph{connecting}, and all other short paths are called \emph{regular}.
    Let~$\cP_{i,q}^{\short} = \bigcup_{j,\ell,h,w} P_{i,q,j,\ell,h,w}^{\short}$, where the union goes through every~$(j,\ell,h)$ forming a~$(k,i,t)^+$-permissible tuple and~$w\in [2]$ (this union counts degenerate, connecting, and regular paths). 
       
    We re-embed the short paths vertex by vertex.
    In other words, if~$v_1,\dots, v_L$ is a short path in the clique~$K$ obtained after the modifications in~\S\ref{subsec:pipes-modification}, we find a re-embedding~$v_1',\dots, v_L'$ in~$G_0$ so that~$v_i' \in V_j\sm V_{j+1}$ if and only if~$v_i' \in V_j\sm V_{j+1}$ for every~$i\in [L]$. 
    In this way the re-embedded path is clearly~$\cP_i$-preserving.
    \begin{claim}[Placement of the short paths]\label{cla:placement-short}
        For every~$i\in [t]$ and~$q\in [r_i']$ there is an edge-disjoint re-embedding of~$\cP_{i,q}^{\short}$ in $G_0$ such that 
        \begin{enumerate}[label=\alabel]
            \item\label{it:shortpath-rightsets} each tiling $\cP_{i,q}^{\short}$ is embedded $\cP_i$-preservingly into $G_0[X_{i,q}\cup\bigcup_{j \in [i-1]} P_{j}]$,
            
            \item\label{it:shortpath-degree-conforming} 
            the starting tuples of the following families of paths form degree-conforming families of~$(k-1)$-tuples (with respect to the ordering given by the re-embedding)
            \begin{itemize}[leftmargin=0cm, label=-]
                \item for a fixed~$j\in [t]$ the family~$\{P^{\short}_{i,q,j,0,0,w} \colon i\geq j, q\in [r_i'], w\in [2]\}$, 
                \item for a fixed~$j\in [t-1]$ the family~$\{P^{\short}_{j,q,j,k,0,w} \colon q\in [r_i'], w\in [2]\}$, and
                \item for each~$j\in [t-1]$ the family of degenerate paths~$\{P^{\short}_{j,q,j+1,k,0,w} \colon q\in [r_i], w\in [2]\}$,
            \end{itemize}

            \item \label{it:shortpath-switchers} the path~$P_{i,q,1,0,0}^{\short}$ contains~$\cB_q$ as a subpath (see \cref{cla:switcher}),
            
            \item\label{it:shortpath-codeg} for each~$j\in [t]$ we have~$\Delta_{k-1}\Big(\bigcup_{i,q, \ell,h,w}E(\cP_{i,q,j,\ell,h,w}^{\short})\Big)\leq \log(|P_j|)^2$, where the union goes through all~$i\geq j-1$, $q\in [r_i']$, $h, \ell\in [k]$ such that~$(j,\ell,h)$ forms a~$(k,i,t)^+$-permissible tuple, and~$w\in [2]$, 
            
            \item \label{it:shortpath-vertex-disjoint} and for fixed~$i\in[t]$ and~$q\in [r_i']$, the paths $P^{\short}_{i,q,1,0,0}$, $P^{\short}_{i,q,i+1,0,0}$, and $P^{\short}_{i,q,j,\ell,h,w}$ with $w\in[2]$ and $(j,\ell,h)$ forms a~$(k,i,t)$-permissible tuple with~$(j,\ell,h)\neq (1,0,0)$, are all pairwise vertex-disjoint. 
	\end{enumerate}         
    \end{claim}
    \begin{proofclaim}
        For fix~$j\in [t]$ and~$\ell,h\in [k]$ define
        \begin{multline*}
            {\mathfrak P}_{(j,\ell,h)} =\Big\{P_{i,q,j,\ell,h,w}^{\short} \colon \text{ for every~$i\geq j-1$,~$q\in [r_i']$ and~$w\in [2]$}\\ \text{such that~$(j,\ell,h)$ is a~$(k,i,t)^+$-permissible.}\Big\}\,.
        \end{multline*}
        Moreover, suppose that we have already re-embed all paths in~${\mathfrak P}_{j',\ell',h'}$ for all triples~$(j',\ell',h')$ that appear before~$(j,\ell,h)$ in the permissible order. 
        Denote this set of already re-embedded paths by~${\mathfrak P}_{<(j,\ell,h)}$.
        We shall re-embed the paths in~${\mathfrak P}_{(j,\ell,h)}$ satisfying the properties of the claim.

        We will re-embed the paths~${\mathfrak P}_{(j,\ell,h)}$ edge by edge. 
        Before that, some preparatory steps are needed. 

        \subsubsection{Step 1: Dividing the vertex sets.}
        To ensure that the paths~$P_{i,q,j,\ell,h,1}^{\short}$ and~$P_{i,q,j,\ell,h,2}^{\short}$ are vertex disjoint we define random bipartitions of the sets~$P_{j}$,~$P_{j+1}$, and~$V_{j+2}$.
        More precisely, for every~$j-1\leq i\leq t$ and~$q\in[r_i']$ take random bipartitions
        \begin{align*}
            P_j &= P_{i,q,j,1} \dcup P_{i,q,j,2} && \text{ if }j<i\\
            P_j \cap X_{i,q} &= P_{i,q,j,1} \dcup P_{i,q,j,2} && \text{ if }j = i, i+1\\ 
            V_{j} \cap X_{i,q} &= P_{i,q,j,1} \dcup P_{i,q,j,2} && \text{ if }j = i+2\,.
        \end{align*}
            Since the bipartitions above are chosen uniformly at random, standard concentrations show
            \begin{align}\label{eq:pipe-proof-typicality-w-partition-1}
                    |P_{i,q,j+p,w}| &\geq (1\pm c_0) \frac{1}{2}\eps^{2}\chi \cdot |P_j|\,,
            \end{align}
            where 
                \[
                \chi = \min\Big\{\tfrac{|X_{i,q}\cap R_{i,p}|}{|R_{i,p}|}\colon i\in[t],\ q\in[r'_i],\ p\in[3]\Big\}\geq \tfrac12\,,
                \]
            where the last inequality follows from the allocation.
            We want to bound the size of the neighbourhoods of~$(k-1)$-sets~$f\subseteq V$. 
            Define the constants
            \begin{align*}
                d_j 
            &= \min \bigg\{\chi_p\eps^p d_{i(f)+e_{j+p}}(G_0)\colon f\in \binom{V_j}{k-1} \text{ and } p\in \{0,1,2\}\bigg\} 
            \qquad \text{ and } \\
            D_j 
            &= \max \left\{\eps^p d_{i(f)+e_{j+p}}(G_0)\colon f\in \binom{V_j}{k-1} \text{ and }  p\in \{0,1,2\}\right\}\,.
            \end{align*}
            We highlight that since~$G_0$ is almost complete,~$d_{i(f)+e_{j+p}}(G_0) \geq 1-c_0$ for every~$f\in V_j$ of size~$k-1$ and every~$p\in\{0,1,2\}$.
            Then, again by standard concentration inequalities, we have
            \begin{align}\label{eq:pipe-proof-typicality-w-partition-2}
                    d_j|P_j| \leq \big|N(f)\cap P_{i,q,j,w}\big| \leq D_j |P_j|\,.
            \end{align}
            Finally, we shall estimate the size of intersections of different sets of these partition. 
            In particular, for~$i,i'\in [t]$, $q\in [r_i']$, $q'\in [r_{i'}']$, and~$w,w'\in[2]$ so that~$(i,q)\neq (i',q')$ or~$w=w'$ we have
            \begin{equation*}
                \begin{aligned}
                    |P_{i,q,j,w} \cap P_{i',q',j,w'}| 
                    &\geq
                    \frac{1}{4}(1\pm c_0)|P_j|  &&\text{for~$i,i'>j$}\\ 
                    |P_{i,q,j+1,w} \cap P_{i',q',j+1,w'}| 
                    &\geq
                    \frac{1}{4}(1\pm c_0)\eps|P_j| &&\text{for~$i,i'>j$} \\ 
                    |P_{i,q,j,w} \cap P_{j,q',j,w'}| 
                    &\geq
                    \frac{1}{4}(1\pm c_0)\chi_0|P_j| &&\text{for~$i>j$ and~$i'=j$}\\
                    |P_{i,q,j+1,w} \cap P_{j,q',j+1,w'}| 
                    &\geq
                    \frac{1}{4}(1\pm c_0)\chi_1\eps|P_j| &&\text{for~$i>j$ and~$i'=j$} \\
                    |P_{i,q,j,w} \cap P_{j,q',j,w'}| 
                    &\geq
                    \frac{1}{4}(1\pm c_0)\chi_0^2\eps|P_j| &&\text{for~$i,i'=j$ and} \\
                    |P_{j,q,j+1,w} \cap P_{j,q',j+1,w'}| 
                    &\geq
                    \frac{1}{4}(1\pm c_0)\chi_1^2\eps|P_j| &&\text{for~$i,i'=j$}\,.
                \end{aligned}
            \end{equation*}
            In conclusion this entails for every~$p\in \{0,1\}$
            \begin{equation}\label{eq:shortpaths-set-for-degree-conforming}
                |P_{i,q,j+p,w} \cap P_{i',q',j+p,w'}| \geq \frac{1}{8}\chi^2\eps |P_j|\,.
            \end{equation}
        
        We will place the paths in~${\mathfrak P}_{(j,\ell,h)}$ inductively, vertex by vertex.
        We first have to embed the starting tuples of these paths so that they lie in their respective~$P_{i,q,j,w}\cup P_{i,q,j+1,w}\cup P_{i,q,j+2,w}$.

        \subsubsection{Step 2: Assigning the starting tuples.}
        In order to satisfy~\cref{it:shortpath-switchers} the paths~$P_{t,q,1,0,0}^{\short}$ for~$q\in r_{t}'$ will be omitted for this step. 
        For those, we will directly include the paths in~$\cB_q$ and use them as a the starting tuples for the short paths.
        Thus, for this step we let
        \[
        \hat {\mathfrak P}_{(j,\ell,h)} = {\mathfrak P}_{(j,\ell,h)} \setminus \{P_{t,q,1,0,0}^{\short}\}_{q\in r_t'}\,.
        \]
        Note that this paths are very few compared with the size of~$V_1\setminus V_2$.

        For a path~$P_{i,q,j,\ell,h,w}^{\short}\in \hat {\mathfrak P}_{(j,\ell,h)}$ we say a~$(k-1)$-set~$e \subseteq V_j$ is a \textit{suitable start for~$P_{i,q,j,\ell,h,w}^{\short}$} if
        \begin{align*}
            |e \cap P_{i,q,j,w}| &= |s(P_{i,q,j,\ell,h,w}^{\short}) \cap P_{j}|\,,\\
            |e \cap P_{i,q,j+1,w}| &= |s(P_{i,q,j,\ell,h,w}^{\short}) \cap P_{j+1}|\,, \text{ and} \\ 
            |e \cap P_{i,q,j+2,w}| &= |s(P_{i,q,j,\ell,h,w}^{\short}) \cap V_{j+2}b|\,,
        \end{align*}
        Recall from~\cref{def:pipe}~\cref{itm:pipe-5} the starting tuple of every long path is~$\cP_i(\cV)$-monotone. 
        In particular, since the long path are divisible by~$k$, then the ending tuples are also monotone. 
        
        Let~$\cS_{(j,\ell,h)}$ be the set that contains all~$(k-1)$-sets which are suitable starts for paths in~${\mathfrak P}_{(j,\ell,h)}$. 
        More precisely, 
        \[
        \cS_{(j,\ell,h)} = \{e\subseteq V_j \colon \text{$e$ is suitable start for~$P_{i,q,j,\ell,h,w}^{\short}\in {\mathfrak P}_{(j,\ell,h)}$}\}\,,
        \]
        where the definition consider paths from~$\mathfrak P_{(j,\ell,h)}\setminus \hat{\mathcal P}_{(j,\ell,h)}$ as well, as we will use this set again for the next step. 
        
        Our goal is to assign to each path in~$\hat{\mathfrak P}_{(j,\ell,h)}$ a~$(k-1)$-set in~$\cS_{(j,\ell,h)}$ to use as a starting tuple.
        Moreover, when~$(\ell,h) \in \{(0,0),(k,0)\}$ then we need to `pair' the starting tuples of the paths so that they are degree conforming.

        The following two cases are very similar, but we need to proceed differently in order to obtain~\cref{it:shortpath-degree-conforming}. 

        \smallskip
        \textit{Case 1: $(\ell,h) \notin \{(0,0),(k,0)\}$ or~$j=1$ 
        }
        \medskip
        
        Define~$B_0$ as the following auxiliary bipartite graph.
        The vertex classes of~$B_0$ are~$\hat {\mathfrak P}_{(j,\ell,h)}$ and~$\cS_{(j,\ell,h)}$ and its edges are given by
        \[
        (P_{i,q,j,\ell,h,w}^{\short}, e)\in E(B_0) \Longleftrightarrow \begin{cases}
            \text{$e$ is a suitable for~$P_{i,q,j,\ell,h,w}^{\short}$ and}\\
            e\cap P_{i,q,j',\ell',h',w'} = \emptyset  \text{ for all }P_{i,q,j',\ell',h',w'}\in {\mathfrak P}_{<(j,\ell,h)}\,.
        \end{cases}
        \]
        
        We want to bound the minimum degree of~$B_0$ for the vertices in~$\hat {\mathfrak P}_{j,\ell,h}$ and the maximum degree for vertices in~$\mathcal S(j,\ell,h)$. 
        For every~$P_{i,q,j,\ell,h,w}^{\short}\in \hat{\mathfrak P}_{(j,\ell,h)}$, all paths $P_{i,q,j',\ell',h',w'}\in \hat{\mathfrak P}_{<(j,\ell,h)}$ together span at most~$4bk^2$ vertices in~$V_j$.
        Moreover, the number of suitable starts for~$P_{i,q,j,\ell,h,w}^{\short}$ which avoid these at most~$4bk^2$ vertices is at lest
        \begin{align*}
            \min_{p_0+p_1+p_2 = k-1} (|P_{i,q,j,w}|-4bk^2)^{p_0}(|P_{i,q,j+1,w}|-4bk^2)^{p_1}(|P_{i,q,j+2,w}|-4bk^2)^{p_2} 
            &\overset{\eqref{eq:pipe-proof-typicality-w-partition-1}}{\geq}
            \bigg(\frac{\eps^{2}\chi|P_j|}{4}\bigg)^{k-1}\,.
        \end{align*}
        Hence, $\delta(B_0) \geq \big(\frac{1}{4}\eps^{2}\chi\big)^{k-1}|P_j|^{k-1}$.
        Set $\kappa:=2^{k}/(k!\,\eps^{k-1})$ and observe that, since $|V_{j-1}|\le 2|P_j|/\eps$, we have
        \begin{equation}\label{eq:number-short-paths}
            |{\mathfrak P}_{(j,\ell,h)}|\le 2\sum_{j-1\le i\le t} r'_i \le 2 f_{j-1}\le \frac{2|V_{j-1}|^{k-1}}{k!}\le \kappa |P_j|^{k-1}\,.
        \end{equation}
        Now, for vertices on~$\cS_{(j,\ell,h)}$, the other class of~$B_0$, we have that every $e\in \cS_{(j,\ell,h)}$ satisfies
        \[
            d_{B_0}(e)\leq |{\mathfrak P}_{(j,\ell,h)}| \overset{\eqref{eq:number-short-paths}}{\leq} \kappa|P_j|^{k-1}\,.
        \]

        Let~$B_0'$ be obtained by blowing up~$\cc_0'=\kappa(\frac{1}{4}\eps^{2}\chi)^{1-k}$ times the vertices in the class~$\cS_{(j,\ell,h)}$. 
        Thus, given~$S\subseteq {\mathfrak P}_{(j,\ell,h)}$, the number of edges between~$S$ and~$N_{B_0'}(S)$ is bounded as
        \[
            |S| \bigg(\frac{1}{4}\eps^{2}\chi\bigg)^{k-1}\cdot \cc_0' = {\kappa}|S| |P_j|^{k-1}  
            \leq e_{B_0'}\big(S,N_{B_0'}(S))\big) \leq 
            {\kappa}|N_{B_0'}(S)||P_j|^{k-1}\,.
        \]
        Thus,~$|S|\leq |N_{B_0'}(S)|$, and therefore, Hall's theorem yields a matching in~$B_0'$ covering all vertices in~$\hat {\mathfrak P}_{(j,\ell,h)}$.
        Such matching corresponds to assigning a set in~$\cS_{(j,\ell,h)}$ to each path~$P_{i,q,j,\ell,h,w}^{\short}\in \hat {\mathfrak P}_{(j,\ell,h)}$.
        Observe that at most~$\cc_0'$ paths are assigned to the same starting tuple.

        Observe that this only assign the vertex-set of the starting tuple, but not the order in which the vertices are traversed.
        Suppose the set~$S\in \cS_{(j,\ell,h)}$ was assigned to the path~$P_{i,q,j,\ell,h,w}^{\short}$, then we define the starting tuple of $P_{i,q,j,\ell,h,w}^{\short}$ for the re-embedding by taking an arbitrary monotone ordering of~$S$.

        \smallskip
        \textit{Case 2: $(\ell,h) \in \{(0,0),(k,0)\}$ and~$j>1$}
        \medskip
        
        For this case note that~$h=0$, and hence the paths lie in~$P_j\cup P_{j+1}$.
        Furthermore, they contain the sets in~$\cS_{(j,\ell,h)}$ are completely contained in~$P_j$ or $P_{j+1}$.
        
        Let~${\mathfrak P}_{(j,\ell,h)}^\star$ to be an arbitrary perfect matching\footnote{The number of regular paths in~${\mathfrak P}_{(j,\ell,h)}$ is $2\sum_{i\geq j}r'_i$ and the number of degenerate paths is $2r_{j-1}$, both of them even.} of the regular and degenerate paths in~${\mathfrak P}_{(j,\ell,h)}$ which pairs regular paths with regular paths and degenerate paths with degenerate paths, so that for every pair~$\{P_{i,q,j,\ell,h,w)}^{\short}, P_{i',q',j,\ell,h,w'}^{\short}\} \in {\mathfrak P}_{(j,\ell,h)}^{\star}$ we have~$(i,q) \neq (i',q')$ or~$w= w'$. 
        It is not hard to show that such a matching exists. 
        In particular, the equations in~\eqref{eq:shortpaths-set-for-degree-conforming} are valid for the indices of pairs of paths in~${\mathfrak P}_{(j,\ell,h)}^{\star}$.
        Now, in this case we define the auxiliary graph~$B_0$ with vertex classes~${\mathfrak P}_{(j,\ell,h)}^\star$ and~$\cS_{(j,\ell,h)}$ and its edges are given by all ordered pairs $(\{P_{i,q,j,\ell,h,w}^{\short},P_{i',q',j,\ell,h,w'}^{\short}\}, e) \in E(B_0)$ such that
        \begin{itemize}
            \item $e$ is suitable for both~$P_{i,q,j,\ell,h,w}^{\short}$ and $P_{i',q',j,\ell,h,w'}^{\short}$ and 
            \item $e\cap P_{i,q,j'',\ell'',h'',w''} = \emptyset  \text{ for all }P_{i,q,j'',\ell'',h'',w''}\in {\mathfrak P}_{<(j,\ell,h)}\,.            $
        \end{itemize}
        Similarly to the previous case, for every~$P_{i,q,j,\ell,h,w}^{\short}\in {\mathfrak P}_{(j,\ell,h)}$, the paths $P_{i,q,j'',\ell'',h'',w''}\in{\mathfrak P}_{<(j,\ell,h)}$ span at most~$4bk^2$ vertices all together.
        Moreover, excluding these vertices, the number of suitable starts for both~~$P_{i,q,j,\ell,h,w}^{\short}$ and $P_{i',q',j,\ell,h,w'}^{\short}$ is at least
        \[
        \min_{p \in \{0,1\}} (|P_{i,q,j+p,w} \cap P_{i',q',j+p,w'}|-8bk^2)^{k-1}
        \overset{\eqref{eq:shortpaths-set-for-degree-conforming}}{\geq}
        \bigg(\frac{1}{16}\chi^2\eps |P_j|\bigg)^{k-1}\,.
        \]
        Hence,~$\delta(B_0)\geq \big(\frac{1}{16}\chi^2\eps |P_j|\big)^{k-1}$.
        As before, let~$B_0'$ be obtained by blowing up~$\cc_0''=\kappa(\frac{1}{16}\chi^2\eps)^{1-k}$ times the vertices in the class~$\cS_{(j,\ell,h)}$. 
        Thus~$\delta(B_0')\geq \kappa|P_j|^{k-1}$
        
        For vertices on the other class, we have the same bound as before. 
        For every (copy of) $e\in \cS_{(j,\ell,h)}$ we have
        \[
            d_{B_0'}(e)\leq |{\mathfrak P}^\star_{(j,\ell,h)}|\overset{\eqref{eq:number-short-paths}}{\leq} \kappa P_j|^{k-1}\,.
        \]
        Thus, given~$S\subseteq {\mathfrak P}_{(j,\ell,h)}^\star$, the number of edges between~$S$ and~$N_{B_0'}(S)$ is bounded as
        \[
            \kappa|S| |P_j|^{k-1} 
            \leq e_{B_0'}\big(S,N_{B_0'}(S))\big) \leq 
            \kappa|N_{B_0'}(S)||P_j|^{k-1}\,.
        \]
        Therefore,~$|S|\leq |N_{B_0'}(S)|$, and thus Hall's theorem yields a matching in~$B_0'$ covering all vertices in~${\mathfrak P}_{(j,\ell,h)}^\star$.
        Such matching corresponds to assigning a set in~$\cS_{(j,\ell,h)}$ to each pair of paths~$\{P_{i,q,j,\ell,h,w}^{\short}, P_{i',q',j,\ell,h,w'}^{\short}\} \in {\mathfrak P}_{(j,\ell,h)}^{\star}$.
        To define the starting tuple of $P_{i,q,j,\ell,h,w}^{\short}$ for the re-embedding take an arbitrary ordering of the assigned~$(k-1)$-set in~$\cS_{(j,\ell,h)}$ and take the opposite ordering for~$P_{i',q',j,\ell,h,w'}^{\short}$.
        Observe that in this case for each set~$e\in \cS_{(j,\ell,h)}$ we have~$e\subseteq P_{j}$ or~$e\subseteq P_{j+1}$, so any orderings of~$S$ is monotone.
        This is precisely what is needed for \cref{it:shortpath-degree-conforming}. 

        \smallskip

        Finally, recall that the starting tuples for paths in~$\mathfrak P_{(j,\ell,h)}\setminus \hat {\mathfrak P}_{(j,\ell,h)}$, we assign the starting tuple by simply taking the paths from~$\cB_q$. 
        Since these paths are vertex disjoint each set of size~$(k-1)$ is contained in at most one path from~$\cB_q$ for every~$q\in Q_0$. 
        For further reference, we remark that in each case, if~$\cc_0 = \max\{\cc_0',\cc_0''\}+1$ we have that
        \begin{equation}\label{eq:shortpaths-ending-tuples}
             \text{each set in~$\cS_{(j,\ell,h)}$ is assigned to at most~$\cc_0$ paths in~${\mathfrak P}_{(j,\ell,h)}$\,.}
        \end{equation}

        Now that the starting tuples are assigned, we are ready to start the re-embedding of edges.

        \subsubsection{Step 3: Re-embedding the paths}
        Let~$a\geq 0$ and suppose we already have embedded~$a$ edges in each path. 
        Let~${\mathfrak P}_{(j,\ell,h)}^a$ be a $\cP_i$-preserving re-embedding of the first~$a$ edges of each paths from~${\mathfrak P}_{(j,\ell,h)}$.
        Note that the structures of these paths might vary significantly, therefore, some paths might require their next vertex to be added in either~$P_{i,q,j,1}$, $P_{i,q,j+1,1}$, $P_{i,q,j+2,1}$, $P_{i,q,j,2}$, $P_{i,q,j+1,2}$, or $P_{i,q,j+2,2}$ to keep them~$\cP_i$-preserving. 
        For a path~$P\in {\mathfrak P}_{(j,\ell,h)}^a$, corresponding to a re-embedding of the first~$a$ edges of~$P_{i,q,j,\ell,h,w}^{\short}$, we say that an edge~$e\in E(G_0)$ is an \textit{extension of~$P$} if~$P\cup e$ is a~$\cP_i$-preserving re-embedding of the first~$a+1$ edges of~$P_{i,q,j,\ell,h,w}^{\short}$.

        We now embed one more edge to each path in~$\mathfrak P_{(j,\ell,h)}^a$ to construct the next set~$\mathfrak P_{(j,\ell,h)}^{a+1}$. 
        We shall do this while satisfying \eqref{it:shortpath-vertex-disjoint}, this is, avoiding previously embeded vertices in the same pipe.
    
        For every~$0\leq a\leq 2b$ we define iteratively the following constants.     
        For~$a\geq 1$, 
        \[
             p_a = d_j^{-1}\cdot\max\left\{{100k}, {10k\cc_a} \right\} \qand \cc_{a+1}= p_{a}D_j\,.
        \]
        Note that 
        \begin{align}\label{eq:short-paths-cts}
        \frac{p_ad_j}{100}>k-1\,,
        \quad
         \frac{8k\cc_a}{p_ad_j} \leq 1\,,   \qand
         \frac{2p_aD_j}{3} \leq \cc_{a+1}\,.   
        \end{align}
    
        We shall prove that for~$a\geq 1$ we have
        \begin{equation}\label{eq:a-stepdegree}
            \Delta({\mathfrak P}_{(j,\ell,h)}^{a}) \leq \cc_a\log(|P_j|)
        \end{equation}
        Suppose that for~$0\leq a\leq 2b-1$ we have already re-embedded~${\mathfrak P}_{(j,\ell,h)}^{a}$ so that~\cref{eq:a-stepdegree} holds.
        Let~$G_a'$ be random sparsification of~$G_0-E(\mathfrak P_{(j,\ell,h)})$ where we keep every edge with probability
        $p_a \log(|P_j|)/|P_j|$. 
        Due to equations~\eqref{eq:pipe-proof-typicality-w-partition-2} for every sets~$f\subseteq  V_j$ of size~$k-1$ and every~$p\in \{0,1,2\}$ we have    
        \[
            \frac{p_a}{3}d_j\log(|P_j|)
            \leq 
            \mathds E\big(|N_{G_a'}(f)\cap P_{i,q,j+p,w}|\big) \leq \frac23p_aD_j\log(|P_j|)\,,
        \]
        where we already subtracted the small degree coming from~${\mathfrak P}_{(j,h,\ell)}^{a}$, which is bounded as in equation~\eqref{eq:a-stepdegree}.

        Using Chernoff bound we obtain that for any~$(k-1)$-set~$f\subseteq V_j$ and any set~$P_{i,q,j+p,w}$ from the partitions defined in step 1 we have
        \begin{equation}\label{eq:shortpaths-sparse-degree-1}
            \frac{p_a}{4}d_j\log(|P_j|) 
            \leq 
            |N_{G_a'}(f)\cap P_{i,q,j+p,w}|
            \leq 
            p_aD_j \log(|P_{j}|) 
        \end{equation} with high probability. 
        Moreover, using union bound , there is a choice of~$G_a'$ that satisfies \eqref{eq:shortpaths-sparse-degree-1} for all~$o(n^{k})$ possible~$f\subseteq V_j$ and all sets~$P_{i,q,j+p,w}$.
        For the union bound we used the definitions in~\eqref{eq:short-paths-cts}.

        We construct an auxiliary bipartite graph~$B_a$ with vertex classes~${\mathfrak P}_{(j,\ell,h)}^{a}$ and~$G_a'$ and edges given by the pairs~$(P_{i,q,j,\ell,h,w)}^{\short},e)$ where~$e$ is an edge in~$G_a'$ extending the path~$P_{i,q,j,\ell,h,w}^{\short}$ into the respective vertex-class~$P_{i,q,j,w}$, $P_{i,q,j+1,w}$, or $P_{i,q,j+2,w}$.
        Due to the estimation of the degree of~$G_a'$ in~\eqref{eq:shortpaths-sparse-degree-1} the ending tuple of any path in~${\mathfrak P}_{(j,\ell,h)}^{a}$ has at least
        \[
        \frac{p_a}{4}d_j\log(|P_j|) - (a+k-1) - 3ak^2 \geq \frac{p_a}{8}d_j\log(|P_j|)
        \]
        possible extensions into its respective class, avoiding vertices already used by the same pipe~$\cP_{i,q}^{\pip}$. 
        More precisely, for a path~$P_{i,q,j,\ell,h,w} \in {\mathfrak P}_{(j,\ell,h)}^{a}$ the same short path uses at most~$a+k-1$ vertices and the re-embedded short paths in the pipe~$\cP_{i,q}^{\pip}$ uses at most~$3ak^2$ vertices in the same vertex class~$P_{i,q,j,w}$, $P_{i,q,j+1,w}$, or $P_{i,q,j+2,w}$.
        This bounds the degree of every path~$P_{i,q,j,\ell,h,w}^{\short}$ as a vertex of~$B_a$ in~${\mathfrak P}_{(j,\ell,h)}$.
        
        We now need to bound the degree of every~$e\in G_a'$ as a vertex of~$B_a$. 
        When~$a=0$, recall that, as mentioned in~\eqref{eq:shortpaths-ending-tuples}, each~$(k-1)$-set in~$\cS_{(j,\ell,h)}$ is the starting tuple of at most~$\cc_0$ paths in~${\mathfrak P}_{(j,\ell,h)}^{a}$.  
        Therefore, each edge~$e\in G_a'$ is the starting tuple of at most~$k\cc_0$ paths. 
        For~$a\geq 1$, we use equation~\eqref{eq:a-stepdegree} to argue that every edge is ending tuple of at most~$k\cdot\cc_a\cdot\log(|P_j|)$ paths in~${\mathfrak P}_{(j,\ell,h)}^{a}$.
        In both cases we have for every~$S\subseteq {\mathfrak P}_{(j,\ell,h)}^{a}$
        \[
        |S|\frac{p_a}{8}d_j\log(|P_j|) \leq e_{B}(S,N_{B}(S)) \leq |N_{B}(S)| k\cc_a\log(|P_j|)\,.
        \]
        Due to~\eqref{eq:short-paths-cts}, this implies~$|S|\leq |N_{B}(S)|$. 
        Therefore, Hall's theorem yields a matching in~$B_a$ covering all vertices from~${\mathfrak P}_{(j,\ell,h)}^{a}$.
        This corresponds to an assignation of every path in~${\mathfrak P}_{(j,\ell,h)}^{a}$ to an extension in the respective class~$P_{i,q,j+p,w}$ for~$p\in \{0,1,2\}$, always using different edges, without repeating vertices, and avoiding vertices from the same pipe.
        In other words, we determine~${\mathfrak P}_{(j,\ell,h)}^{a+1}$.
        Moreover, due to the inequality in~\eqref{eq:shortpaths-sparse-degree-1} and~\eqref{eq:short-paths-cts}, we have that
        \[
            \Delta({\mathfrak P}_{(j,\ell,h)}^{a+1}) 
            \leq 
            \frac{2p_a}{3}D_j \log(|P_{j}|) 
            \leq  
            \cc_{a+1} \log(|P_{j}|) 
        \]
        meaning that \eqref{eq:a-stepdegree} holds for~$a+1$.

        After at most~$2b$ steps, we re-embed the full set of paths~${\mathfrak P}_{(j,\ell,h)}$, so that~
        \[\Delta\big({\mathfrak P}_{(j,\ell,h)}\big) \leq \cc_b\log(|P_j|)\,.\]
        This concludes the proof of the claim, and it is easy to check that items~\ref{it:shortpath-rightsets}-\ref{it:shortpath-vertex-disjoint} hold.
    \end{proofclaim}

    \subsection{Re-embedding the long paths}\label{subsec:pipes-long}

    Throughout this subsection we fix the re-embedding of the short paths given by \cref{cla:placement-short}, we write $\fP^{\short}$ for the union of all re-embedded short paths , and we set
    \[
        G_1 = G_0 - \fP^{\short}\,.
    \]
    \begin{remark}\label{rem:reconnect-long}
    Recall that the long paths from the allocation are embedded in~$K_n^{(k)}$ with possible edge repetition.
    After re-embedding the short paths we modify the long paths so that that~$\cP_{i,q}$ is a pipe according to~\cref{def:pipe} for every~$i\in [t]$ and~$q\in [r_i']$.        
    \end{remark}

    In this subsection we re-embed these long paths into $G_1$.

    \subsubsection{Preliminaries}

    We use the following quantities, all of which are determined by $k,\eps,\rho,\hk,\tau$, and $\beta$, and hence may be used to choose $c_2,c_1,c_0$ afterwards.
    Let $M_1=M_1(k,\eps)$ and $\rho_0=\rho_0(k,\eps)$ be given.
    Let
    \begin{equation}\label{eq:dstar}
        d_\star = \frac{\rho\tau}{4(k-1)!}\Big(\frac{\eps^2}{2k}\Big)^{k}\,,\qquad \hk' = 2\hk+1\,, \qquad \upsilon_\star = \frac{\eps^2}{16}\,d_\star^{\hk}\qand \kappa' = \frac{2^{k+1}}{k\,\eps^{k-1}}\,,
    \end{equation}
    and let $\rho_{\star}\le \min\{\rho_0,\upsilon_\star\}$ be small enough for an application of \cref{lem:partite-Hamilton-path-packing} with $d=d_\star$, $\upsilon=\upsilon_\star$ and $\beta/(2k)$ in the role of $\beta$ (recall that $\upsilon_\star,\rho_\star \ll d_\star,1/k$ is required there).
    We set
    \begin{equation}\label{eq:M2}
        M_2 = \Big\lceil \frac{2\kappa'}{\rho_1} \Big\rceil + 2M_1
    \end{equation}
    and we choose constants
    \[
        c_0 \le  \hat c_0 \ll \hat c_1 \ll \dots \ll \hat c_{M_2} \ll c_1
    \]
  
    For $j\in[2,t-1]$ recall that $\cR_j=(R_{j,1},R_{j,2},R_{j,3})=(P_j,P_{j+1},V_{j+2})$ and let
    \[
        \LH_j=\{(\ell,h)\in \NATSZ^2 \colon \ell+h\le k-1\}\quad\text{for $j\le t-2$}\qand \LH_{t-1}=\{(\ell,0)\colon \ell\in[0,k-1]\}\,.
    \]
    Recall that for $(\ell,h)\in \LH_j$ the index $\bi_{j,\ell,h}$ has entries $k-\ell-h\geq 1$, $\ell$, and $h$. 
    We call these \textit{the indices of level~$j$}.
    The~$k$-graph $K_{\bi_{j,\ell,h}}$ contains all edges of $K[V_j]-K[V_{j+1}]$ of $\cR_j$-index $\bi_{j,\ell,h}$, and note that $K[V_j]-K[V_{j+1}]=\bigcup_{(\ell,h)\in\LH_j}K_{\bi_{j,\ell,h}}$.
    The index $\bi_{j,0,0}$ coincides with $\bi_{j-1,k,0}$ and will be sometimes treated separately.

    Recall that by~\ref{itm:pipe-2} all edges of a long path have the same index. 
    For~$j=1$ and~$(\ell,h)\in \LH_j$ or~$j\in [2,t-1]$ and~$(\ell,h)\in \LH_j\sm\{(0,0)\}$ let $\mathfrak L^{j}_{\ell,h}$ be the family of all long paths $P^{\lang}_{i,q,j,\ell,h,w}$ with $i\in[t]$, $q\in[r'_i]$, $w\in[2]$ and $(j,\ell,h)$ being $(k,i,t)$-permissible. 
    For~$j\in [2,t-1]$ and~$\ell = h = 0$ let~$\mathfrak L^{j}_{0,0}$ be defined as before plus the paths~$P^{\lang}_{j-1,q,j-1,k,0,w}$ with $q\in [r'_{j-1}]$ and $w\in[2]$.
    By \cref{itm:pipe-2,itm:pipe-5}, every path in $\mathfrak L^{j}_{\ell,h}$ has all its edges in $K_{\bi_{j,\ell,h}}$ and all its vertices in~$V_j$.
    Moreover, every long path of the allocation with at least one edge in $K[V_j]-K[V_{j+1}]$ belongs to exactly one of the families $\mathfrak L^{j}_{\ell,h}$.
    Since the number of cycles at levels $i\geq j-1$ is $\sum_{i\geq j-1}r'_i\le f_{j-1}$, we have
    \begin{equation}\label{eq:number-long-paths}
        |\mathfrak L^{j}_{\ell,h}| \le 2f_{j-1} \le \frac{2|V_{j-1}|^{k-1}}{k!}\le \frac{2^{k}|V_{j}|^{k-1}}{k!\,\eps^{k-1}}\le \kappa' \binom{|V_j|}{k-1}\,.
    \end{equation}

    \subsubsection{Choosing the vertex sets}
    Fix $i\in[t]$ and $q\in[r'_i]$.
    Recall from \cref{itm:cla-pipeline-XYZ-out-1,itm:cla-pipeline-XYZ-out-2} and from the choice of $X_{i,q}$ at the beginning of \cref{sec:proof-pipe} that $|X_{i,q}\cap R_p| = |V(\cP^{\pip}_{i,q})\cap R_p|$ for every~$p\in [3]$ 
    (for $q\in[r_i+1,r'_i]$ this holds with $X_{i,q}=V_i$), 
    and that $V(\cP^{\pip}_{i,q})\supseteq P_1\cup\dots\cup P_{i-1}$.
    Let
    \[
        U_{i,q} = \Big(X_{i,q}\cup \bigcup_{j'<i}P_{j'}\Big)\sm V(\cP^{\short}_{i,q})\,,
    \]
    that is, the target set of vertices for the long paths of the pipe~$\cP_{i,q}$ except for the vertices in their terminals (which are in $V(\cP^{\short}_{i,q})$).
    For a long path $P$ of the cycle $C^{\ham}_{i,q}$ let $\inter P$ be the path obtained from~$P$ by deleting the vertices on its terminals.
    In particular we have~$|V({\inter {P}})|=|V(P)|-2(k-1)$.
    In this way, in the allocation, the vertex set of the pipeline $\cP^{\pip}_{i,q}$ is the disjoint union of the vertex sets of its short paths (which contain all terminals of its long paths, see \cref{itm:pipe-4} and \cref{subsec:pipes-modification}) and of the sets $V({\inter {P}})$ over all its long paths $P$.
    Since the re-embedding of the short paths is~$\cP_i$-preserving, we obtain for every part $R\in\cP_i$
    \begin{equation}\label{eq:U-count}
        |U_{i,q}\cap R| = |V(\cP^{\pip}_{i,q})\cap R| - |V(\cP^{\short}_{i,q})\cap R| = \sum_{P} |{V(\inter {P})}\cap R|\,,
    \end{equation}
    where the sum runs over all long paths $P$ of $C^{\ham}_{i,q}$.

    For every part $R\in\cP_i$ we will choose independently and uniformly at random a partition of $U_{i,q}\cap R$ into sets $X_P\cap R$ with $|X_P\cap R| = |{V(\inter {P})}\cap R|$, where $P$ ranges over all the long paths of $C^{\ham}_{i,q}$. 
    Note that this partition is consistent with~\eqref{eq:U-count}. 
    The choices for different pairs $(i,q)$ are independent and we set $X_P=\bigcup_{R\in\cP_i}(X_P\cap R)$.
    Let~$(\ell,h)\neq (0,0)$, by \cref{itm:pipe-5}, a long path $P=P^{\lang}_{i,q,j,\ell,h,w}\in \mathfrak L^{j}_{\ell,h}$
    \begin{align}\label{eq:XP-sizes}
        \begin{split}
            |X_P\cap R_{j,1}| &= \bigg(\frac{|V(P)|}{k}-2\bigg)(k-\ell-h) + 1\,, \\
            |X_P\cap R_{j,2}| &= \bigg(\frac{|V(P)|}{k}-2\bigg)\ell + a_{2}(\ell,h)\,, \quad\text{and} \\
            |X_P\cap R_{j,3}| &= \bigg(\frac{|V(P)|}{k}-2\bigg)h + a_{3}(\ell,h)\,,
        \end{split}
    \end{align}
    where~$a_{2}(\ell,h)=1$ if~$h=0$ and~$a_2(\ell,h)=0$ otherwise. 
    Similarly, $a_{3}(\ell,h) = 1$ if~$h\neq 0$ and~$a_{3}(\ell,h) = 0$ otherwise.
    Moreover, for~$(\ell,h) = (0,0)$, then for a path~$P\in \mathfrak L_{0,0}^{j}$ we have~$|X_P\cap R_{j,1}| = {|V(P)|} - 2(k-1)$ and~$|X_P\cap R_{j,2}| = 0$ for~$p\in \{2,3\}$.
    In particular, $X_P\cap R_{j,p}=\emptyset$ if the $p$th entry of $(k-\ell-h,\ell,h)$ is $0$ and otherwise $|X_P\cap R_{j,p}|\geq |V(P)|/k-2\geq \beta n_j/(2k)$ due to~\cref{itm:pipe-1}.
    For $P\in\mathfrak L^{j}_{\ell,h}$ and $p\in[3]$ let
    \[
        \chi_{P,p} = \frac{|X_P\cap R_{j,p}|}{|R_{j,p}|}
    \]
    and note that either~$\chi_{P,p} = 0$ or 
    \begin{equation}\label{eq:group-chi}
        \frac{\beta}{2k}\le \chi_{P,p}\,.
    \end{equation}
        
    Recall that~\eqref{eq:number-long-paths} yields $\mathfrak L^{j}_{\ell,h} \leq \kappa' \binom{|V_j|}{k-1}$ and~$\kappa'$ is a large constant depending on~$k$ and~$1/\eps$.

    Finally, in the following claim we take the desired random partition.
    The proof follows from a standard concentration analysis and we omit the details.

    \begin{claim}\label{cla:XP-random}
        For every~$i\in [t]$ and~$q\in [r_i']$ there is a family of sets
        \[
        \{X_P \subset U_{i,q} \colon  \text{$P$ is a long path of~$C_{i,q}^{\ham}$}\}
        \] 
        which partitions~$U_{i,q}$ with $|X_P\cap R| = |{V(\inter {P})}\cap R|$ for every~$R\in \cP_i$.
        Moreover, the following holds for every $j\in[t-1]$ and every $(\ell,h)\in\LH_j$.
        For all $D_p\subseteq R_{j,p}$, $p\in[3]$, with $|D_1|+|D_2|+|D_3|=k+1$ we have
        \begin{equation}\label{eq:XP-well-distributed}
            |\{P\in \mathfrak L^{j}_{\ell,h} \colon D_1\cup D_2\cup D_3\subseteq X_P\}| = \sum_{P\in\mathfrak L^{j}_{\ell,h}}\prod_{p\in[3]}\chi_{P,p}^{|D_p|} \pm c_0\kappa' n^{k-1}\,.
        \end{equation}
        Moreover, if for every $j\in[t]$ we let
        \begin{multline*}
        \cM_j = \{X \colon X=X_P \text{ or } X=V_j\sm X_P \text{ for } (\ell,h)\in LH_j \text{ and }P\in \mathfrak L_{\ell,h}^{j}\} \\
        \cup \{X_{j,q}, V_j \sm X_{j,q}\}_{q\in [r_j]} \cup \{R_{j,1},R_{j,2},R_{j,3}\}\,,
        \end{multline*}
        then the hypergraph~$G_1[V_j]$ is~$(2c_0, 2\hk, \cR_j)$-typical with respect to~$\cM_j$. 
    \end{claim}

    Note that Claim~\ref{cla:XP-random} together with~\eqref{eq:group-chi} yields that for every~$j\in [t-1]$ and every~$(\ell,h)\in \LH_{j}$ the family~$\{X_P \colon P \in \mathfrak L_{\ell,h}^j\}$ is~$(\cR, \bi_{j,\ell,h})$-partite $(\beta/2k,c_0)$-well distributed.

    \subsubsection{The terminals.}
    Observe that due to~\cref{rem:reconnect-long}, the terminals of~$P=P^{\lang}_{i,q,j,\ell,h,w}$ are already fixed and they satisfy~\cref{itm:pipe-4} from~\cref{def:pipe}.
    Let $P=P^{\lang}_{i,q,j,\ell,h,w}$ be a long path and let $S$ and $S'$ be the (re-embedded) short paths of $C^{\ham}_{i,q}$ such that, in the sense of \cref{subsec:pipes-modification}(iii) and (iv), the ending tuple of $S$ is the starting tuple of $P$ and the starting tuple of $S'$ is the ending tuple of $P$.
    We let $\mathbf s_P=\mathbf t(S)$, $\mathbf t_P=\mathbf s(S')$, and 
    \[
        T_P = \{\overleftarrow{\mathbf s_P},\ \mathbf t_P\}\,,
    \]
    where $\overleftarrow{\mathbf s_P}$ denotes the reverse of $\mathbf s_P$.
    Given~$j\in [t-1]$ and~$(\ell,h)\in \LH_{j}$, let~
    \[
    (\cT_{\ell,h}^j,\cX_{\ell,h}^j) = ((T_P)_{P\in \mathfrak L_{\ell,h}^j}, (X_P)_{P\in \mathfrak L_{\ell,h}^j}).
    \]
    \begin{fact}\label{fact:terminals}
        Given~$j\in [t-1]$ and~$(\ell,h)\in \LH_{j}$ then $(\cT_{\ell,h}^j,\cX_{\ell,h}^j)$ is a partite system of restricted tips over~$\cR_j$.
        Moreover every $(k-1)$-set is contained in $T_P$ for at most $c_0n_j$ paths~$P\in \mathfrak L_{\ell,h}^j$.
    \end{fact}
    To see this, observe that the following properties are satisfied.
    \begin{enumerate}[label=\alabel]
        \item \label{it:tips-parts} Suppose that~$P\in \mathfrak L_{\ell,h}^j$. 
        Since the re-embedding of the short paths is $\cP_i$-preserving and due to~\cref{itm:pipe-5}, we have that~$\mathbf s_P$ is monotone with respect to the partition~$\cR_j$. 
        In particular, the~$\cR_j$-index of~$\mathbf s_P$ is the same for every~$P\in \mathfrak L_{\ell,h}^j$. 
        Similarly, since $V(P)$ is divisible by~$k$, the~$\cR_j$-index of~$\mathbf t_P$ does not depend on~$P$. 
        \item \label{it:tips-disjoint} Since the tuples $\overleftarrow{\mathbf s_P}$ and $\mathbf t_P$ lie in they lie in $V(\cP^{\short}_{i,q})$) they are vertex-disjoint from $X_P$. 
        Moreover, due to~\cref{it:shortpath-vertex-disjoint} in~\cref{cla:placement-short} they are vertex-disjoint from each other.
        \item \label{it:tips-index} Given a path~$P\in \mathfrak L_{\ell,h}^j$, since~$P$ is divisible by~$k$ and all its edges are of index~$\bi_{j,\ell,h}$ with respect to~$\cR_j$, then there is an~$m = m(P)\in \mathds N$ such that 
        \[|(X_P\cup s_P\cup t_P)\cap R_{j,p}| = m
        \cdot \bi(p)\,.\]
        Note that for~$\ell=h=0$ the indices~$\bi_{j,0,0} = \bi_{j-1,k,0}$. 
        
    \end{enumerate}

    \subsubsection{An observation about typicality.}
    
    The following definition will be convenient. 
    Let~$\cR = (R_1,R_2, R_3)$ be a partition of a vertex set~$V$ and let~$\cM$ be a family of subsets of~$V$. 
    Moreover, let~$\bi^{(1)},\dots, \bi^{(t)}$ be distinct indices and~$H_1,\dots, H_t$ be~$(\cR,\bi_s)$-partite hypergraphs. 
    Then for~$H=\bigcup_{s\in [t]} H_s$ and~$s\leq t$ we define~$\cM^{(s)} = \cM^{(s)}(H_1,\dots, H_{s-1})$ to be the \textit{families of neighbourhoods of~$H_1,\dots, H_s$ with respect to~$\cM$} as
    \begin{multline*}
         \cM^{(s)}
         = 
         \Big\{ R_p\cap \bigcap_{r\in[h']}N_H(f_r)\cap N\colon N\in\cM,\ p\in[3],\ 0\le h'\le \hk,\\ 
         f_1,\dots,f_{h'}\in\tbinom{V}{k-1}\text{ with } 
         \bi(f_r)+e_p \in I(H_{s_r}),\ s_r<s\Big\}\,,
    \end{multline*}
    where for~$h'=0$ we assume~$\bigcap_{r\in \emptyset}N_H(f_r) = V$.

    \begin{lemma}\label{cla:joint-typicality}
        Let~$c, d \in (0,1]$ with~$d\gg c$ and let~$\hk\in \mathds N$ with $\hk c\le \tfrac{1}{4}d^{\hk}$.
        Let $\cR=(R_1,R_2,R_3)$ be a partition of a set $V$,~$\cM$ be a family of subsets of $V$, and let
        \[
        m=\min\{|N\cap R_p|\colon N\in\cM,\ p\in[3],\ N\cap R_p\neq\es\}\,.
        \]
        Suppose that for each~$s\in [t]$ there is an index~$\bi^{(s)}$ and $(\cR,\bi_s)$-partite hypergraph~$H_s$ on $V$ with $d_{\bi}(H_s)\geq d$ and with all~$\bi^{(1)}, \dots, \bi^{(t)}$ being distinct.
         Let $H=H_1\cup\dots\cup H_t$ and suppose that, for every $s\in[t]$, $H_s$ is $(c,\hk,\cR)$-typical with respect to the sets in families of neighbourhoods $\cM^{(s)}$ of size at least $\tfrac12 d^{s\hk}m$.
        Then
        \begin{enumerate}[label=\alabel]
            \item \label{it:size-bound-tipicalityfact} every set of $\cM^{(s)}$ is of size at least~$\tfrac12 d^{s\hk}m$ and
            \item \label{it:tipicality-tipicalityfact}the hypergraph $H$ is $(2c,\hk,\cR)$-typical with respect to $\cM$.
        \end{enumerate}

    \end{lemma}
    
    \begin{proofclaim}
        We first show~\cref{it:size-bound-tipicalityfact} by induction.
        Indeed, let~$N_s\in \cM^{{s}}$ with~$N\neq \emptyset$. 
        Then there is an~$N\in \cM$, $h'\le\hk$, $f_1,\dots,f_{h'}\in\binom{V}{k-1}$, and $p\in[3]$ such that~$\bi(f_r) + e_p \in I(H_{s_r})$ with $s_r<s$ and
        \[
            N_s = R_p\cap \bigcap_{r\in[h']}N_H(f_r)\cap N\,.
        \]
        Observe that if~$s=1$ we have~$s_r<1$, which obviously entails that there are no tuple~$f$ and that we simply have~$N_1 = R_p\cap N$. 
        Then~$|N_1| = |R_p\cap N| \geq m \geq \tfrac12 d^{\hk} m$. 
        For~$s>1$ let~
        \[
        A=\{r\in [h'] \colon \bi(f_r) + e_p \in I(H_{s}) \text{ with } s_r<s-1\} \subseteq [h']\,,
        \]
        and observe that if we define~$N_{s-1} = R_p\cap \bigcap_{r\in A}N_H(f_r) \cap N$ then we have~$N_{s-1}\in \cM^{(s-1)}$ and~
        \[
            N_s = R_p\cap \bigcap_{r\in [h']\sm A}N_H(f_r) \cap N_{s-1}\,.
            \]
        Thus, by induction, we have~$|N_{s-1}|\geq \frac12d^{(s-1)\hk}m\geq \frac12d^{s\hk}m$. 
        Moreover, note that if~$|A| = \hk$, then~$N_{s} = N_{s-1}$ and the conclusion follows from the induction. 
        When~$|A| < \hk$, note that~$\bi(f_r) + e_p \in I(H_{s-1})$ for~$r\in [h']\sm A$ and therefore we have~$N_{H_{s^{(v)}}}(f_r)\cap R_p=N_H(f_r)\cap R_p$ and $d_{\bi(f_r)+e_p}(H_{s^{(v)}})=d_{\bi(f_r)+e_p}(H)$. 
        Thus, the typicality of~$H_s$ yields
        \[
            |N_s| = \Big(\prod_{r\in [h']\sm A}d_{\bi(f_r)+e_p}(H_s)\pm (h'-|A|)c\Big)|N_{s-1}|\,, 
        \]
        meaning that~$|N_s| \geq (d^{h'-|A|} - (h'-|A|) c)\frac12 d^{(s-1)\hk}m \geq \frac12 d^{s\hk}m$. 

        For the~\cref{it:tipicality-tipicalityfact} we proceed very similarly. 
        Let~$N\in \cM$.
        We shall estimate the size of the intersection of~$N$ together with the common neighbourhood  in~$R_p$ of given~$(k-1)$-sets~$f_1,\dots, f_{h'}$.
        More precisely, we need to show that
        \begin{equation}\label{eq:toprove-typicalityfact}
        |R_p\cap \bigcap_{r\in [h']}N_H(f_r) \cap N| 
        =
        \Big(\prod_{r\in [h']}d_{\bi(f_r)+e_p}(H)\pm 2h'c\Big)|N\cap R_p|
        \,.    
        \end{equation}
        Let $\hat N = R_p\cap \bigcap_{r\in [h']}N_H(f_r) \cap N$ and observe that we may assume that~$N\cap R_p\neq \emptyset$. 
        Moreover, if for some~$r\in [h']$ we have~$\bi(f_r)+e_p\notin I(H)$, then $N_H(f_r)\cap R_p=\es$ and $d_{\bi(f_r)+e_p}(H)=0$ and we are trivially done. 
        Thus we may assume that for each $r\in [h']$ we have~$\bi(f_r)+e_p\in I(H)$.
        In particular, for each~$r\in [h']$ there is a (unique) subindex~$s_r\in [t]$ such that $\bi(f_r)+e_p\in I(H_{s_r})$. 
        Let~$\hat s= \max_{r\in [h']} s_r$, and we show~\eqref{eq:toprove-typicalityfact} by induction on~$\hat s$. 
        Note that when~$\hat s=1$ the result follows from the typicality of~$H_1$ and \cref{it:size-bound-tipicalityfact}. 
        Suppose~$\hat s>1$ and let
        \[
        B=\{r\in [h'] \colon \bi(f_r) + e_p \in I(H_{s}) \text{ with } s_r<\hat s\} \subseteq [h']\,.
        \]
        Observe that if we define~$N_{<} = R_p\cap \bigcap_{r\in B}N_H(f_r) \cap N$ then, since the~$\max_{r\in B} s_r<\hat s$, the induction hypothesis states that
        \begin{equation}\label{eq:HI-typicalityfact}
            |N_<| = \Big(\prod_{r\in B}d_{\bi(f_r)+e_p}(H)\pm h'c\Big)|N\cap R_p| \,.   
        \end{equation}
        Moreover, we have~$N_{<}\in \cM^{(\hat s)}$ and~$\hat N = R_p\cap \bigcap_{r\in [h']\sm B}N_H(f_r) \cap N_{<}$ and due to \cref{it:size-bound-tipicalityfact} and since~$N_<\neq \es$ it holds that~$|N_<| \geq \frac12d^{\hat s \hk}m$.
        Thus, as before~$\bi(f_r) + e_p \in I(H_{s-1})$ for every~$r\in [h']\sm B$ and therefore~$N_{H_{s^{(v)}}}(f_r)\cap R_p=N_H(f_r)\cap R_p$ and $d_{\bi(f_r)+e_p}(H_{s^{(v)}})=d_{\bi(f_r)+e_p}(H)$. 
        Therefore we can use the typicality of~$H_{\hat s}$, which implies 
        \[
        |\hat N| = \Big(\prod_{r\in [h']\sm B}d_{\bi(f_r)+e_p}(H)\pm (h'-|B|)c\Big)|N_{<}|\,. 
        \]
        Combining this with~\eqref{eq:HI-typicalityfact} we obtain the desired result.
    \end{proofclaim}

    \subsubsection{Embedding the paths}

    We are finally ready to re-embed the long paths. 

    \begin{claim}[Placement of the long paths of level $j$]\label{cla:placement-long}
        Let $j\in[
        t-1]$.
        There is a $\cP_i$-preserving re-embedding of the paths $\{\hat P\colon P\in \bigcup_{(\ell,h)\in\LH_j}\mathfrak L^{j}_{\ell,h}\}$ in $G_1[V_j]-G_1[V_{j+1}]$ such that the following holds.
        \begin{enumerate}[label=\alabel]
            \item \label{it:long-typical-level} Let $G'_j = G_1[V_j]-G_1[V_{j+1}] - \bigcup_{P}\hat P$, where the union is over all $P\in\bigcup_{(\ell,h)\in\LH_j}\mathfrak L^{j}_{\ell,h}$.  Then $G'_j$ is $(2\hat c_{M_2},\hk,\cR_j)$-typical with respect to $\cM_j$.
            \item \label{it:long-packing} the paths~$\{\hat P\colon P\in \bigcup_{(\ell,h)\in\LH_j}\mathfrak L^{j}_{\ell,h}\}$ are edge-disjoint and $V(\hat P) = X_p \cup V(T_P)$ for every~$P\in \mathfrak L_{\ell,h}^j$. 
            \item \label{it:long-terminals} The terminals of~$\hat P$ are exactly~$T_P$ for every~$P\in \mathfrak L_{\ell,h}^j$.
        \end{enumerate}
    \end{claim}
    \begin{proofclaim}
        We go through the families of long paths~$\mathfrak L_{\ell,h}^j$ according to an arbitrary order.
        Let~$\bi^{(1)}, \dots, \bi^{(L)}$ be an arbitrary ordering of the indices of the form~$\bi_{j,\ell,h}$ for~$\ell,h \in LH_j$ with~$L\leq \binom{k+1}{2}$ such that~$\bi^{(1)} = \bi_{j,0,0}$. 
        Moreover, let~$\mathfrak L^{(s)}$ corresponds to the long paths with index~$\bi^{(s)}$, i.e.\ $\mathfrak L_{\ell,h}^j$ with~$\bi_{j,\ell,h} = \bi^{(s)}$. 
        
        Suppose that the paths from families~$\mathfrak L^{(1)},\dotsm \mathfrak L^{(s-1)}$ have already been re-embedded and for every~$s'<s\leq s'' \leq L$ let 
        \[
        H_{s'}=(G_1)_{\bi^{(s')}}-\bigcup_{P\in\mathfrak L^{(s')}}\hat P\,,
        \quad
        H_{<s} = \bigcup_{s'<s} H_{s'}\,, \text{ and}
        \quad
        G_{s''} = (G_1)_{\bi^{s''}}
        \]
        Moreover, suppose that the re-embedding satisfies~\ref{it:long-packing},~\ref{it:long-terminals}, and for~$s' < s \leq  s'' \leq  L$ we have
        \begin{enumerate}[label=\alabel, start=4]
            \item\label{it:embedding-longpath-Nsets} $|N|\geq d_{\star}^{s\hk}\upsilon_{\star}n_j/2$ for every~$N\in \cM^{(s)}(H_1,\dots, H_{s-1})$,
            \item\label{it:embedding-longpath-past} $H_{s'}$ is~$(c_{s-1},\hk,\cR_j)$-typical with respect to~$\cM_j^{(s')}(H_1,\dots, H_{s'-1})$, and
            \item \label{it:embedding-longpath-future} $G_{s''}$ is~$(\hat c_{s-1},\hk,\cR_j)$-typical with respect to~$\cM_j^{(s'')}(H_1,\dots, H_{s-1}, G_s, \dots, G_{s''-1})$. 
        \end{enumerate}
        Observe that this follows directly for~$s=1$ due to \cref{cla:XP-random}. 
        We need to embed~$\mathfrak L^{(s)}$.

        Let~$d_s$ be the relative density of the long paths in~$\mathfrak L^{(s)}$ relative to~$(G_1)_{i^{(s)}}$, that is
        \[
        d_s = {|(G_1)_{i^{(s)}}|}^{-1}\sum_{P\in \mathfrak L^{(s)}}|P|\,.
        \]
        Observe that~$G_1$ is almost complete and that the equation in \eqref{itm:edge-counts} and modification~\ref{modification:path-to-cycle} mean that the pipes~$\cP_{i,q}$ for~$i\geq j-1$ and~$q\in [r_i']$ cover all edges of type~$\bi^{(s)}$ except for those in~$\cP_{j,q}^{\buf}$ for~$q\in [r_j]$ and~$\cP_{j-1,q}^{\con}$ for~$q\in [r_{j-1}]$ when~$s=1$.
        Recall that~$|\cP_{i,q}^{\buf}| = s_i |P_i^{\buf}|$ and that~$|\cP_{i,q}^{\con}| = g(s_{i}+1)$ for every~$q\in [r_i]$ and the latter only use edges fully contained in~$V_{i+1}\sm V_{i+2}$.
        Thus, since~$s_i= 2k(\tau \pm c_0)|V_i|$,~$r_i = \binom{|P_{i+1}|}{k-1}$, and~$|V_{j+2}| = \eps |V_{j+1}| \pm c_0|V_j| = \eps^2 |V_{j}| \pm c_0|V_j|$ we have
        \[
        d_s \cdot |(G_1)_{i^{(s)}}| =
        \begin{cases}
            |K_{\bi^{(s)}}| - (2k\tau\eps(1-\eps)|(P_i^{\buf})_{\bi^{(s)}}|\pm 2c_0)|V_j|^k &\text{if }s\neq 1\\
            |K_{\bi^{(s)}}| - (2k\tau\eps(1-\eps)|(P_i^{\buf})_{\bi^{(s)}}|- 2gk\tau \eps^2(1-\eps) \pm 3c_0)|V_j|^k &\text{if }s= 1\,,
        \end{cases} 
        \]
        which in either case entails~$d_s \geq d_{\star} \gg \hat c_0$.
        
        Take a random subgraph~$G_s'\subseteq (G_1)_{\bi^{(s)}}$ where every edge is kept with probability~$d_s + 3 \hat c_0$.
        Let~$H_s'  = G_s- G_s'$ and~$H_{\leq s}' = \bigcup_{s'<s}H_{s'} \cup H_{s}'$. 
        The following statement follows from a standard application of Chernoff's inequality and we omit its proof. 
        \begin{claim}
            For~$h'\leq h$, and given a set of vertices~$N\subseteq R_{j,p}$ and subsets~$f_1,\dots, f_{h'} \in \binom{V_j}{h}$ such that $\bi(f_r)+e_p = \bi^{(s)}$ for~$r\in [h']$ then we have 
            \begin{align*}
            \mathds P\bigg(
            \Big|N\cap \bigcap_{r\in [h']}N_{G_s'}(f_r)\Big| &= (1\pm c_0))(d_s + 3\hat c_0)\Big|N\cap \bigcap_{r\in [h']}N_{G_s'}(f_r)\Big| 
            \bigg)
            &\leq 
            2e^{-c_0^3 n_j} \\
            \mathds P\bigg(
            \Big|N\cap \bigcap_{r\in [h']}N_{H_s'}(f_r)\Big| &= (1\pm c_0))(1 - d_s - 3\hat c_0)\Big|N\cap \bigcap_{r\in [h']}N_{G_s'}(f_r)\Big| 
            \bigg)
            &
            \leq
            2e^{-c_0^3 n_j}
            \end{align*}
        \end{claim}\qed
        
        Using total probabilities and~\cref{it:embedding-longpath-future}, with high probability we get 
        \begin{enumerate}[(i)]
            \item\label{it:present} $H_s'$ is~$(2\hat c_{s-1}, \hk, \cR_j)$-typical with respect to~$\cM_j^{(s)}(H_1,\dots, H_{s-1})$ and
            \item\label{it:future} for every~$s''>s$ the hypergraph~$G_{s''}$ is~$(2\hat c_{s-1}, \hk, \cR_j)$-typical with respect to the family~$\cM_j^{(s'')}(H_1, \dots, H_{s-1}, H_{s}',G_{s+1}, \dots,  G_{s''-1})$. 
        \end{enumerate}
        Moreover, with high probability we have
        \begin{equation}\label{eq:embedding-longpath-edgecount}
            |E(G_s')| \geq \sum_{P\in \mathfrak L^{(s)}} |P| + 2\hat c_0 |V_j|^k\,,
        \end{equation}
        and in particular~$d_{\bi^{(s)}}(G_s')\geq d_s + \hat c_0$.

        We embed the paths in~$\mathfrak L^{(s)}$ in~$(G_1)_s'$.
        Let~$\ell,h\in LH_j$ be such that~$i_{j,\ell,h}= i^{(s)}$ and apply \cref{lem:partite-Hamilton-path-packing} with 
        \begin{center}
        \begin{tabular}{ c *{11}{|c} }
            object/parameter & $k$ & $d_\star$ & $\upsilon_\star$ & $\gamma$ & $\beta/(2k)$ & $c_{s}/2$ & $c_{s-1}$ & $\hk'$ & $n_j$ & $\ell$ & $h$ \\
            \hline
            playing the rôle of & $k$ & $d$ & $\upsilon$ & $\tau\cdot \rho$ & $\beta$ & $c_2$ & $c_1$ & $\hk$ & $n$ & $\ell$ & $h$
        \end{tabular}
        \end{center}

        \begin{center}
        \begin{tabular}{ c *{4}{|c} }
        object/parameter & $G_s'$ & $\cR_j$ & $(\cT_{\ell,h}^j,\cX_{\ell,h}^j)$ & $\cM^{(s)}$ \\
        \hline
        playing the rôle of & $H$ & $\cR$ & $(\cT,\cX)$ & $\cM$
        \end{tabular}
        \end{center}
        Since we already note that~\cref{itm:part-Hamilton-path-packing-in-H-typical} holds, we only need to check that~\cref{itm:part-Hamilton-path-packing-in-k-1}-\ref{itm:part-Hamilton-path-packing-in-k+1-sets} are satisfied. 
        Item \ref{itm:part-Hamilton-path-packing-in-k-1} follows from~\cref{fact:terminals}. 
        To check~\cref{itm:part-Hamilton-path-packing-in-space} note first that each long path~$P\in \mathfrak L^{(s)}$ contains~$|X_P|+k-1$ many edges which together with~\cref{eq:embedding-longpath-edgecount} yields 
        \begin{align*}
            \sum_{P\in \mathfrak L^{(s)}} |X_P| 
            &= \sum_{P\in \mathfrak L^{(s)}} |P| - k+1\\
            &\leq  |E(G_s')| - 2 \hat c_0 |V_j|^k \leq d_{\bi^{(s)}}(G_s')\prod_{p\in [3]}\binom{|R_p|}{\bi^{(s)}(p)} - 2 \hat c_0 |R_{j,p}|^k\,.
        \end{align*}

        Item~\ref{itm:part-Hamilton-path-packing-in-cN} follows from~\cref{it:embedding-longpath-Nsets} and~\cref{itm:part-Hamilton-path-packing-in-k+1-sets} from \cref{cla:XP-random} and \eqref{eq:group-chi}.
        Hence \cref{lem:partite-Hamilton-path-packing} yields a collections of paths~$\cP^{(s)}= \{\hat P 
        \colon P\in \mathfrak L^{(s)}\}$ satisfying for every~$P\in \mathfrak L^{(s)}$ 
        \begin{enumerate}[
        label = (C\arabic*), start = 6
        ]
            \item the path $\hat P$ has terminals $T_P$,
        
            \item $V(\hat P) \sm V(T_P) = X_P$,
            
            \item $\Delta(G_s'-\cP^{(s)})\leq c_s|V_j|/2$.
        \end{enumerate}
        In particular, these paths satisfy~\ref{it:long-packing} and~\ref{it:long-terminals}.
        If~$H_s = G_s - \cP^{(s)}$ then~$\Delta(H_s - H_s') = \Delta(G_s'-\cP^{(s)})\leq c_s|V_j|/2$. 
        Therefore~\cref{it:present} and~\cref{it:future} imply~\cref{it:embedding-longpath-past} and~\cref{it:embedding-longpath-future} are satisfied for~$s' < s+1\leq s''\leq L$.
        To see~\cref{it:embedding-longpath-Nsets}, observe that we can apply~\cref{cla:joint-typicality} and use its~\cref{it:size-bound-tipicalityfact} to deduce
        \[
        |N| \geq \frac{d_{\star}^{s\hk}}{2} \min_{X\in \cM_j} |X| \geq  \frac{d_{\star}^{s\hk}}{2}\upsilon_{\star}n_j\,.
        \]
        where we are using the definition of~$\cM_j$ in~\cref{cla:XP-random}.
        
        Finally after~$L$ steps we have a collection of paths~$\{\hat P\colon P\in \mathfrak L^{(s)} \text{ and} s\in [L]\}$ such that \ref{it:long-packing} and~\ref{it:long-terminals} hold. 
        Moreover, these paths also satisfy items~\ref{it:embedding-longpath-Nsets} and~\ref{it:embedding-longpath-past} (note that~\cref{it:embedding-longpath-future} is empty for~$s=L$).
        Therefore, an application of~\cref{cla:joint-typicality} entails~\cref{it:long-typical-level}.
        \end{proofclaim}

    \subsection{Last set selection and re-balancing}\label{subsec:balancing}

    After the placement of all long and short paths we obtain~ the full pipes~$\fP^{\pip}\subseteq G -\cC_0^{\ham}$. 
    Let~$G' = G - (\fP^{\pip} \cup \cC_0^{\ham})$. 
    By construction Items~\ref{itm:cla-pipeline-correct-sets}, \ref{itm:pipeline-degree-divisibility-G}, and~\ref{itm:pipeline-fusion} hold. 
    Moreover, for every~$i\in [t]$ \cref{it:long-typical-level} we have that~$G'[V_{i}] - G'[V_{i+1}]$ is $(\hat c_{M_2}, \hk, \cR_i)$-typical with respect to~$\cM_i$, as defined in Claim~\ref{cla:XP-random}. 
    In particular, $G'[V_{i}] - G'[V_{i+1}]$ is $(\hat c_{M_2}, \hk, \cR_i)$-typical with respect to~$\hat \cN_i$, where
    \[
        \hat \cN_i = \{X_{i,q}, V_i\sm X_{i,q}\}_{q\in [r_i]} \cup \{V_i, R_{i,1}, R_{2,i}, R_{3,i}\}\,.
    \]

    \begin{remark}\label{rem:reconnect-pipes}
    Recall that beside the pipes, the allocation embed~$\cP_{i,q}^{\buf}$ and~$\cP_{i,q}^{\con}$ for every structured cycle~$C_{i,q}^{\ham}$.
    After re-embedding the pipes we update both ~$\cP_{i,q}^{\buf}$ and~$\cP_{i,q}^{\con}$ so that they form a cycle in~$K_n^{(k)}$ for every~$i\in [t-1]$ and~$q\in [r_i]$ and a cycle factor for~$i=t$ and~$q\in [r_t]$ as in the Definition~\ref{def:structured-cycle}. 
    This can be done greedily as the edges of~$\cP^{\buf}$ and~$C_{i,q}^{\ham}$ lie in~$K_n^{(k)}$ and can be used multiple times. 
    \end{remark}

    \subsubsection{Vertex-degree identities}
    Here we prove two identities needed for the proof. 
    For the current subsection let~$\cG = \bigcup_{i\in [t]} \bigcup_{q\in [r_i']} C_{i,q}^{\ham}$ be the multigraph given by the allocation. 
    
    For every~$v\in V$
    \begin{itemize}[-]
        \item let~$\deg_0(v) = |\{ e\in \cC_0^{\ham} \colon v\in e\}|$
        \item let $\deg_{i}^{\pip}(v) = |\{e\in \cP_{i,q}^{\pip} \colon v\in e \text{ and }q\in [r_i]\}|$, 
        \item let $Q_{i,v}^{\buf} = \{q\in [r_i]\colon v\in V(\cP_{i,q}^{\buf})\}$, and
        \item let $Q_{i,v}^{\con} = \{q\in [r_i]\colon v\in V(\mathring{\cP}_{i,q}^{\con})\}$,
    \end{itemize}
    where~$V(\mathring{\cP}_{i,q}^{\con})$ refers to the interior vertices of the paths in~$\cP_{i,q}^{\con}$.

    We obtain two different kind of vertex degree identities. 
    First, for~$G'[V_{i}](v)$ directly and second the aggregation of many degrees of the form~$\sum G'[V_{i}](v)$.

    For the first type of identity let~$i\in [t]$ and let~$v\in V_{i+1}\setminus V_{i+2}$. 
    Note first that the pipelines with edges in~$V_{i}$ containing $v$ are~$\cP_{j, q}^{\pip}$ with~$j\geq i$ and~$q\in [r_{j}]$. 
    Observe that every element in~$Q_{i,v}^{\buf}$, $Q_{i,v}^{\con}$, and $Q_{i+1,v}^{\buf}$ contributes with~$k$ edges to~$\cG[V_{i}](v)$ not counted in the previous pipe-degree .
    Finally, the only edges not counted yet are those connecting from~$\cP_{i,q}^{\con}$ with the pipeline.
    Thus, we have for every vertex~$v\in V_{i+1}\setminus V_{i+2}$
    \[
    \cG[V_{i}](v)= \deg_0(v) + \sum_{j\geq i}\deg_{j}^{\pip}(v) + k \Big(|Q_{i,v}^{\buf}| + |Q_{i,v}^{\con}| + |Q_{i+1,v}^{\buf}| +\tfrac{r_{i,v,P}}{2}\Big)\,,
    \]
    where~$r_{i,v,P}$ is defined in~\cref{itm:pipeline-degree} and we use the fact that the terminals of the pipes are degree-conforming.  
    
    Note that any~$\cP_i$-preserving reallocation of the cycles in the allocation preserves the vertex degree by level.
    In other words, for every~$i\in [t]$ and for every~$v\in V_i$ we have $G[V_i](v) = \cG[V_i](v)$. 
    Then,~\cref{rem:reconnect-pipes} entails our firs identity for every vertex~$v\in V_{i+1}\sm V_{i+2}$
    \begin{equation}\label{eq:balancing-per-vertex-1}
        G'[V_{i}](v)=  k \Big(|Q_{i,v}^{\buf}| + |Q_{i,v}^{\con}| + |Q_{i+1,v}^{\buf}| +\tfrac{r_{i,v,P}}{2}\Big)\,.   
    \end{equation}

    From a similar, but simpler analysis we obtain for every~$i\in[t]$ and every vertex~$v\in V_{i+2}$
    \begin{equation}\label{eq:balancing-per-vertex-2}
        (G'[V_{i}]-G'[V_{i+1}])(v)=  k|Q_{i,v}^{\buf}|\,. 
    \end{equation}

    The second kind of identities follow from~\eqref{equ:allocation}.
    Let
    \[
    E^{\pip}_{i} = \{e\in \cP_{j,q}^{\pip}\colon e\subseteq V_{i}, e\cap V_{i}\sm V_{i+1}\neq \emptyset, \text{ and } j\in [t], q\in [r_j]\}\,,
    \]
    and note that
    \begin{align*}
        \sum_{v\in V_{i}\setminus V_{i+1}} \cG[V_{i}](v) 
        &= |\{e\in \cG[V_i] \colon e\cap V_{i}\setminus V_{i+1} \neq \emptyset\}| \\ 
        &= E^{\pip}_{i} 
        + 
       k\bigg(\sum_{v\in V_i\sm V_{i+1}} \Big(|Q_{i-1,v}^{\con}| + |Q_{i,v}^{\buf}|\Big) + r_{i-1}(s_i+1)\bigg) \\ 
        &= E^{\pip}_{i} 
        + |V_{i}\sm V_{i+1}| \Big(\zeta_{i-1}r_{i-1} + \upsilon_{2,i}r_i\Big) +  r_{i-1}(s_i+1)\bigg) 
    \end{align*}
    Therefore, we deduce the following, which is the second identity we need in this subsection
    \begin{equation}\label{eq:balancing-class-1}
        \sum_{v\in V_{i}\setminus V_{i+1}} G'[V_{i}](v) 
        = 
         |V_{i}\sm V_{i+1}| \Big(\zeta_{i-1}r_{i-1} + \upsilon_{2,i}r_i\Big) +  r_{i-1}(s_i+1)\bigg)
    \end{equation}

    Lastly with a similar analysis we obtain 
    \begin{align}\label{eq:balancing-class-2}
        \sum_{v\in V_{i+1}\setminus V_{i+2}} |(G'[V_i]- G'[V_{i+1}])(v)| 
        &= k(\upsilon_{i,2}|V_{i+1}\setminus V_{i+2}| - r_is_i)\,,
    \end{align}
    we omit the details of its proof.

    \subsubsection{Bipartition of $R_{i,q}\sm X_{i,q}$}
    In this last section we choose the sets~$\cZ_i$ and~$\cY_i$ so that~$\cV_{i,q} = \{X_{i,q}, Y_{i,q}, Z_{i,q}\}$ forms a partition of~$V_i$ for every~$q\in [r_i]$. 
    We will start with a preliminary random partition, which we shall locally modify so~\ref{itm:pipeline-degree} holds. 
    
    Note that since the sets~$Z_{i,q}$ are contained in~$R_{i,2}$ we take~$Y_{i,q}\cap R_{i,p} = R_{i,q}\sm X_{i,q}$ for~$p=1,3$.
    Due to \eqref{eq:X-random} they satisfy~\cref{itm:cla-pipeline-XYZ-out-3}.
    For~$p=2$,~$i\in [t-1]$ and every~$q\in [r_i]$ we need to find a bipartition of~$R_{i,2}\sm X_{i,q} = Y_{i,q}\dcup  Z_{i,q}$ that satisfies~\cref{itm:cla-pipeline-XYZ-out-1}, \cref{itm:cla-pipeline-XYZ-out-3} and~\cref{itm:pipeline-degree}. 
    In fact parts \ref{itm:cla-pipeline-XYZ-out-1} and~\ref{itm:cla-pipeline-XYZ-out-3} will be easy to obtain from a simple random partition.
    Most of the work focus on obtaining~\cref{itm:pipeline-degree}.

    We say that families of sets~$\cY=\{Y_{i,q}\colon {i\in [t-1],q\in [r_i]}$ and~$\cZ=\{Z_{i,q}\colon {i\in [t-1],q\in [r_i]}$ are \textit{suitable partitions} if 
    \begin{itemize}
        \item for every~$i\in [t-1]$ and~$q\in [r_i]$ we have $R_{i,2}\sm X_{i,q} = Y_{i,q}\dcup  Z_{i,q}$ and 
        \item they satisfy the size restrictions in~\cref{itm:cla-pipeline-XYZ-out-1}. 
    \end{itemize}
    We start by determining a few properties of suitable partitions.
    Observe that for~$i\in [t]$ and~$v\in V_{i+2}$ equation~\eqref{eq:balancing-per-vertex-2} directly yields
    \begin{equation}\label{eq:balancing-firstidentity}
        |(G'[V_{i}] - G'[V_{i+1}])(v)| = kr_{i,v,Y}\,, 
    \end{equation}
    which is the last inequality required for~\cref{itm:pipeline-degree}.
    
    The other two inequalities in~\cref{itm:pipeline-degree} are not necessarily satisfied by all suitable partitions, and we define two different errors for every vertex~$v\in V_{i}\sm V_{i+1}$ 
    \begin{align*}
    \err^{1}_{\cY, \cZ}(v) 
    &= G'[V_{i}](v) - k\bigg(r_{i,v,Y} + r_{i-1,v,Z} + \frac{r_{i-1,v,P}}{2} + \frac{s_{i-1}}{k-1}\binom{|V_{i}\sm V_{i+1}|-1}{k-2}\bigg)\,, \\
    \err^2_{\cY, \cZ}(v) 
    &= 
    (G'[V_{i-1}] - G'[V_i])(v) 
        - 
        k\bigg(r_{i-1,v,Y} 
        - \frac{s_{i-1}}{k-1}\binom{|V_{i}\sm V_{i+1}|-1}{k-2}
        \bigg)
        \,, \quad \text{and}\\
    \err_{\cY, \cZ}(v) &= \big|\err^{1}_{\cY, \cZ}(v) \big|+ \big|\err^2_{\cY, \cZ}(v) \big|\,.
    \end{align*}    
    The average of the first error over vertices in~$V_{i}\sm V_{i+1}$ is zero. 
    Indeed, since
    \begin{multline*}
        \sum_{v\in V_i\sm V_{i+1}}  r_{i,v,Y} +  r_{i-1,v,Z} + \frac{r_{i-1,v,P}}{2} + \frac{s_{i-1}}{k-1}\binom{|V_{i}\sm V_{i+1}|-1}{k-2}
       \\
       = |V_{i}\sm V_{i+1}| (\zeta_{i-1}r_{i-1} + \upsilon_{2,i}r_i + r_{i-1}(s_i+1))
    \end{multline*}
    equation~\eqref{eq:balancing-class-1} yields that 
    \begin{equation}\label{eq:balancing-zero-error1}
    \sum_{v\in V_i\sm V_{i+1}} \err_{\cY,\cZ}^1(v) = 0    
    \end{equation}
    Similarly, the sum of the two types of error for each vertex is also zero. 
    Indeed, for every vertex~$v\in V_i\sm V_{i+1}$ equation~\eqref{eq:balancing-per-vertex-1} with~$i-1$ instead of~$i$ implies
    \begin{align}\label{eq:balancing-zero-error-vertex}
        \begin{split}
            \err_{\cY,\cZ}^1(v) + \err_{\cY,\cZ}^2(v) 
            = 
            G'[V_{i-1}](v) - 
            k\Big( r_{i,v,Y} + r_{i-1,v,Z} + r_{i-1,v,Y} + \frac{r_{i-1,v,P}}{2}\Big)
            \Big) 
            = 0
        \end{split}
    \end{align}
    where we used~$|Q_{i,v}^{\buf}| = r_{i,v,Y}|$ and~$|Q_{i,v}^{\con}| = r_{i,v,Z}$, and analogous identities for~$i-1$. 

    Now we randomly take preliminary suitable partitions.
    The following claim follows from standard probabilistic arguments. 
     \begin{claim}\label{cla:YZ-random}
        For every~$i\in [t-1]$ and~$q\in [r_i']$ there are suitable partitions~$\cY$ and~$\cZ$ such that for all sets $D\subseteq R_{i,2}$, $p\in[3]$ with $|D|\leq k+1$ we have
        \begin{align*}
                |q\in [r_i] \colon D \subseteq  \hat Z_{i,q}| &= \Big(\zeta_i^{|D|}\pm  \hat c_{M_2}\Big)r_i \\
                |q\in [r_i] \colon D \subseteq  \hat Y_{i,q}| &= \Big(\upsilon_{i,2}^{|D|}\pm  \hat c_{M_2}\Big)r_i\,.
        \end{align*}
        Moreover,~$G'[V_i]$ is~$(\hat c_{M_2}/2,\hk, \cR_i)$-typical with respect to~$\cN_i$. \qed
    \end{claim}
    In particular,~$\hat \cY$ and~$\hat \cZ$ satisfy parts~\cref{itm:cla-pipeline-XYZ-out-1} and \cref{itm:cla-pipeline-XYZ-out-3}.
    To obtain partitions satisfying~\cref{itm:pipeline-degree} as well, we need to locally modify these initial partitions~$\hat \cY$ and~$\hat \cZ$. 

    We first, note that $\err_{\cY,\cZ}^1(v)$ in every vertex is small. 
    Indeed, recall that~$r_i= \binom{R_{i,2}}{k-1}$ and observe that \cref{cla:YZ-random}, equation~\eqref{eq:X-random}, and~\cref{it:shortpath-codeg} of \cref{cla:placement-short} entail for every~$v\in V_{i}\sm V_{i+1}$ and~$i\in [2,t-1]$.
    \[
    r_{i,v,Y} =\upsilon_{i,2}r_i \pm \hat c_{M_2} |V_i|^{k-1} , \quad 
    r_{i,v,Z} =\zeta_{i}r_i  \pm \hat c_{M_2} |V_i|^{k-1} , \quad \text{and} \quad
    r_{i,v,P} \leq |V_i|^{k-2}\log |V_j|\,.
    \]  
    In particular, none of these values depend on~$v$ up to an error term.
    Similarly, since~$G'[V_i]-G'[V_{i+1}]$ is~$(\hat c_{M_2}, \hk,\cR_i)$-typical with respect to~$\hat \cN_i$, all vertices have almost the same degree. 
    More precisely, for every~$v\in V_{i}\sm V_{i+1}$ we have
    \begin{equation*}
    G'[V_i](v) = \sum_{\ell + h \leq k-2}\sum_{p\in [3]} \binom{R_{i,1}-1}{k-2-\ell-h}\binom{R_{i,2}}{\ell}\binom{R_{i,3}}{h}|R_{i,p}| d_{\bi_{i,\ell,h}}(G') \pm \hat c_{M_2} |V_i|^{k-1}\,,
    \end{equation*}
    which does not depend on~$v$, up to the error term.     
    Hence, \eqref{eq:balancing-zero-error1} yields
    \begin{equation}\label{eq:balancing-error1-small}
        \big|\err_{\cY,\cZ}^1(v)\big| \leq 10 \hat c_{M_2} |V_{i}|^{k-1}\,.
    \end{equation}

    Let~$i\in[t-1]$.
    For suitable partitions~$\cY$ and~$\cZ$ define
    \begin{align*}
    \phi_i(\cY,\cZ) &= \{v\in V_i\sm V_{i+1} \colon \err_{\cY,\cZ}^1(v) = 0\} \text{ and}\\
    \change_{\cY,\cZ}(v) &= |\{q\in[r_i] \colon v\in Y_{i,q}\}\mathbin{\triangle}\{q\in[r_i]\colon v\in \hat Y_{i,q}\}|
    \end{align*}
    and let~$\cY$ and~$\cZ$ be the suitable partitions that minimise~$\max_{v\in V_{i}\sm V_{i+1}}\err_{\cY,\cZ}(v)$ under the following conditions
    \begin{enumerate}[(i)]
        \item\label{it:balancing-suitablepart-vertexdeg} For all~$v\in V_{i}\sm V_{i+1}$ we have
        \[
        \change_{\cY,\cZ}(v) \leq \err_{\hat \cY, \hat \cZ}(v) - \err_{\cY, \cZ}(v)\,,
        \]
        \item\label{it:balancing-suitablepart-local-error} for every~$q\in [r_i]$ we have~$|\hat Y_{i,q} \mathbin{\triangle} Y_{i,q}| \leq \lceil\hat c_{M_2+1} |\phi_{i}(\cY,\cZ)|\rceil$ and
        \item\label{it:balancing-suitablepart-global-error} $\sum_{q\in [r_i]} |\hat Y_{i,q} \mathbin{\triangle} Y_{i,q}| \leq 20 \hat c_{M_2} |\phi_i(\cY,\cZ)||V_{i}|^{k-1}$. 
    \end{enumerate}
    Obviously~$\hat \cY$ and~$\hat \cZ$ satisfy these conditions. 
    
    \begin{claim}
        $\max_{v\in V_{i}\sm V_{i+1}}\err_{\cY,\cZ}(v)=0$. 
    \end{claim}
    \begin{proofclaim}
    Suppose for a contradiction that~$\max_{v\in V_{i}\sm V_{i+1}}\err_{\cY,\cZ}(v)>0$ and note that without loss of generality we may assume that $0<\err_{\cY,\cZ}^1(v) \leq 10\hat c_{M_2} |V_i|^{k-1}$ for some vertex~$v\in V_{i}\sm V_{i+1}$.
    Observe that~\eqref{eq:balancing-zero-error-vertex} yields that~$\err_{\cY,\cZ}^2(v) = -\err_{\cY,\cZ}^1(v)$. 
    Moreover, equation \eqref{eq:balancing-zero-error1} yields a set~$U\in V_{i}\sm V_{i+1}$ with~$\err_{\cY,\cZ}^1(u) < 0$ and
    \[
    \sum_{u\in U} \err_{\cY,\cZ}^1(u) \leq - \err_{\cY,\cZ}^1(v)\,,
    \]
    and for each~$u\in U$, equation~\eqref{eq:balancing-zero-error-vertex} entails $\err_{\cY,\cZ}^1(u) = -\err_{\cY,\cZ}^2(u)$.
    Due to~\cref{cla:YZ-random} for every~$u\in U$ we have 
    \begin{equation*}
        |\{q\in [r_i] \colon v\notin Y_{i,q} \text{ and } u\in Y_{i,q}\}| > (\upsilon_{i,2} - \upsilon_{i,2}^2 \pm 2\hat c_{M_2})r_i > \frac{\upsilon_{i,2}r_i}2
    \end{equation*}
    Moreover, due to~\cref{it:balancing-suitablepart-global-error} the number of values of~$q\in [r_i]$ such that~$|\hat Y_{i,q} \mathbin{\triangle} Y_{i,q}| = \lceil\hat c_{M_2+1} |\phi_{i}(\cY,\cZ)|\rceil$ is at most
    \[
     \frac{\sum_{q\in [r_i]} |\hat Y_{i,q} \mathbin{\triangle} Y_{i,q}|}{\lceil\hat c_{M_2+1} |\phi_{i}(\cY,\cZ)|\rceil} \leq \frac{20 \hat c_{M_2}|V_{i}|^{k-1}}{\hat c_{M_2+1} } < \hat c_{M_2+1}\cdot r_i\,.
    \]
    Since~$\upsilon_{i,2}/2\geq \hat c_{M_2+1}$ we can straightforwardly take a set~$Q\subseteq [r_i]$ such that 
    \begin{itemize}
        \item $|Q|=\err_{\cY,\cZ}^1(v)$,
        \item $|\hat Y_{i,q} \mathbin{\triangle} Y_{i,q}| < \lceil\hat c_{M_2} |\phi_{i}(\cY,\cZ)|\rceil$, 
        \item for every~$q\in Q$ there is a vertex~$u=u(q)\in U$ such that~$v\notin Y_{i,q}$ and~$u\in Y_{i,q}$, and
        \item for each~$u\in U$ we have $|\{q\in Q\colon u(q)= u\}|\leq -\err_{\cY,\cZ}^1(u)$.
    \end{itemize}
    Let~$\widetilde \cY$ and~$\widetilde \cZ$ be defined by
    \[
        \widetilde Y_{i,q} = \begin{cases}
            Y_{i,q} &\text{if }q\notin Q \\
            (Y_{i,q}\setminus \{u(q)\})\cup \{v\} &\text{if }q\in Q
        \end{cases}
        \quad\text{and}\quad 
        \widetilde Z_{i,q} = \begin{cases}
            (Z_{i,q}\setminus \{v\})\cup \{u(q)\}  &\text{if }q\notin Q \\
            Z_{i,q} &\text{if }q\in Q\,,
        \end{cases}
    \]
    and note that they are suitable partitions.
    It is easy to see from the definitions that~$\max_{v\in V_{i}\sm V_{i+1}}\err_{\widetilde \cY,\widetilde\cZ}(v) < \max_{v\in V_{i}\sm V_{i+1}}\err_{\cY,\cZ}(v)$.  
    We will get a contradiction by checking items~\ref{it:balancing-suitablepart-vertexdeg}, \ref{it:balancing-suitablepart-local-error}, and~\ref{it:balancing-suitablepart-global-error} hold for~$\widetilde\cY$ and~$\widetilde\cZ$.

    Note that~$\err_{\widetilde \cY,\widetilde \cZ}^1(v) = \err_{\widetilde \cY,\widetilde \cZ}^2(v) =0$ and that $ \change_{\widetilde\cY,\widetilde\cZ}(v) \leq \change_{\cY,\cZ}(v) + \err_{\cY, \cZ}(v)$ which yields~\cref{it:balancing-suitablepart-vertexdeg} for~$v$. 
    For~$u\in V_{i}\sm V_{i+1}$ with~$u\neq v$, note that we have~
    \[\err_{\widetilde \cY,\widetilde \cZ}(u)= \err_{\cY,\cZ}(u) - |\{q\in Q \colon u(q) = u\}|\,.\]
    Hence
    \begin{align*}
    \change_{\widetilde\cY,\widetilde\cZ}(u) &\leq \change_{\cY,\cZ}(u) + |\{q\in Q \colon u(q) = u\}| \\
    &\leq 
    \err_{\hat \cY, \hat \cZ}(u) - \err_{\cY, \cZ}(u) +  |\{q\in Q \colon u(q) = u\}| 
    \leq \err_{\hat \cY, \hat \cZ}(u) - \err_{\widetilde \cY, \widetilde \cZ}(u)\,,
    \end{align*}
    which means that~\cref{it:balancing-suitablepart-vertexdeg} for every vertex.    
    
    Indeed, note that item~\ref{it:balancing-suitablepart-local-error} follows directly by the properties of~$Q$.
    To see item~\ref{it:balancing-suitablepart-global-error}, note that 
    \begin{align*}
         \sum_{q\in [r_i]} |\hat Y_{i,q} \mathbin{\triangle} \widetilde Y_{i,q}|
         &= 
          \sum_{q\in [r_i]} |\hat Y_{i,q} \mathbin{\triangle} Y_{i,q}| + 2\err_{\cY,\cZ}^1(v)\\
          &\leq 
          20\hat c_{M_2} |\phi_i(\cY,\cZ)||V_{i}|^{k-1} + 20\hat c_{M_2}|V_{i}|^{k-1}\\
          &\leq 20\hat c_{M_2} |\phi_i(\widetilde \cY,\widetilde \cZ)||V_{i}|^{k-1}\,,
    \end{align*}
    where we use the fact that~$|\phi_i(\widetilde \cY,\widetilde \cZ)|\geq |\phi_i(\cY,\cZ)|+1$.
    \end{proofclaim}

    It is easy to check that \ref{it:balancing-suitablepart-vertexdeg} implies that~\ref{itm:cla-pipeline-XYZ-out-3} still holds. Moreover, \ref{it:balancing-suitablepart-local-error} entails that the typicality is preserved.
    Finally, the preceding claim together with~\eqref{eq:balancing-firstidentity} imply that~\cref{itm:pipeline-degree} holds.

    \end{proof}

	\section{Factor connector proofs}
    
	\label{sec:factor-connector-proof}
    In this section, we prove \cref{pro:factor-connector-packing}.
    The proof will follow from two main lemmata, the Tips Connector (\Cref{lem:connecting-tips}) and Hamilton Path Packing (\Cref{lem:Hamilton-path-packing}).
    The section is organised as follows.
    First, in \cref{ssection:fc-proofmodulo} we prove \cref{pro:factor-connector-packing} modulo those lemmas. In \Cref{ssection:fc-tools} we gather some results in hypergraphs matchings and decompositions we need as tools. In  \cref{section:connectingtips-proof} and \cref{section:hampathpacking-proof} we prove the two lemmas we need, the Tips Connector and the Hamilton Path Packing.
    The latter lemma is more involved and its proof requires two main parts to its argument, which are done in the next subsections \cref{section:almosthampathpack-proof} and \cref{section:spannificator-proof}.

    \subsection{Proof modulo lemmas} \label{ssection:fc-proofmodulo}

    In this section, we prove \cref{pro:factor-connector-packing}.
    The result follows from the following two lemmata.
    The first lemma equips the restricted tips of a given collection with edge-disjoint connectors. 

    \begin{lemma}[Tips connector]\label{lem:connecting-tips}
        Let $ 1/k,d \gg \upsilon, \rho, \zeta \gg \tau \gg c_2 \gg c_1 \gg 1/n$, and $1/{\hk} \gg 1/n$, and $\zeta\geq \upsilon$, and $r = \rho \binom{n}{k-1}$.
        Let~$H$ be an $n$-vertex $k$-graph with density~$d$.
        Let~$(\cT,\cZ)$ be a~$(k,n, \rho, \tau, \zeta)$-system of restricted tips on $V(H)$ with $\cT = (T_1,\dots,T_r)$ and $\cZ = (Z_1,\dots,Z_r)$.
        Let $\cM=(M_1,\dots,M_r)$ be a family of matchings with $V(M_q) = T_q$ for each $q \in [r]$.
		Let $\cN$ be a family of vertex-sets.
        Suppose that
        \stepcounter{propcounter}
		\begin{enumerate}[label = {{\rm (\Alph{propcounter}\arabic{enumi})}}]
            \item \label{itm:connecting-tips-in-1} $(\cT,\cZ)$ is~$c_1$-typical, and $(\cT, \cZ,H)$ is {$c_1$-typical},
            \item \label{itm:connecting-tips-in-2} the family $\cN$ has at most $n^{{\hk}k}$ vertex-sets, each of size at least $\upsilon n$, with $\cZ \subset \cN$ and $V(H) \in \cN$, and
            \item \label{itm:connecting-tips-in-3} $H$ is~$(c_1,{\hk})$-typical with respect to~$\cN$.
        \end{enumerate}
        Then there is a family of matchings $\cM' = (M_1',\dots,M_r')$ with $V(M_q') \subset T_q$ and a packing of path tilings $\cQ_1,\dots,\cQ_r \subset H$ such that for $\cQ = \bigcup_{q\in [r]} \cQ_q$ and for each $q \in [r]$,
    	\begin{enumerate}[label = {{\rm (\Alph{propcounter}\arabic{enumi})}}, resume]
            \item \label{itm:connecting-tips-out-1} $M_q\cup M_q'$ forms a Hamilton cycle on $T_q$,
            
            \item \label{itm:connecting-tips-out-2} the path tiling $\cQ_q$ consists of exactly one connector $(C, q, t, t')$  
            for each $tt' \in M_q'$, 
                
    		\item \label{itm:connecting-tips-out-4}  $H-\cQ$ is~$(c_2,{\hk})$-typical with respect to~$\cN$,
    
            \item \label{itm:connecting-tips-out-5} 
            for $j \in [k+1]$, every $j$-set~$D\subseteq V(H)$ is in~$((\zeta-k\tau)^{j} \pm c_2)r$ sets~$Z_{q'} \sm V(\cQ_{q'})$ with $q' \in [r]$.
    	\end{enumerate} 
    \end{lemma}

    The second lemma packs a collection of Hamilton paths with specified terminals.

    \begin{lemma}[Hamilton path packing] \label{lem:Hamilton-path-packing}
        Let $ 1/k,d \gg \upsilon, \rho, \zeta \gg c_2 \gg c_1 \gg 1/n$, and $1/{\hk} \gg 1/n$, and $\zeta\geq \upsilon$, and $r = \rho \binom{n}{k-1}$. 
        Let~$H$ be an $n$-vertex $k$-graph with density~$d$.
        Let~$(\cT,\cZ)$ be a $(k,r)$-system of restricted tips on $V(H)$ with $\cT = (T_1,\dots,T_r)$ and $\cZ = (Z_1,\dots,Z_r)$.
        Let $\cN$ be a family of vertex-sets.
        Suppose that
         \stepcounter{propcounter}
        \begin{enumerate}[label = {{\rm (\Alph{propcounter}\arabic{enumi})}}]
            \item \label{itm:Hamilton-path-packing-in-T} $T_q$ has two $(k-1)$-tuples and $|Z_q| = \zeta n$ for each $q \in [r]$,
            
            \item \label{itm:Hamilton-path-packing-in-cN} the family $\cN$ has at most $n^{{\hk}k}$ vertex-sets, each of size at least $\upsilon n$, with $\cZ \subset \cN$ and $V(H) \in \cN$,
            
            \item \label{itm:Hamilton-path-packing-in-k+1-sets} 
            for $j \in [k+1]$, every $j$-set of vertices~$D\subseteq V(H)$ is in~$(\zeta^{j}\pm c_1)r$ sets~$Z_q$,
            
            \item \label{itm:Hamilton-path-packing-in-H-typical} $H$ is~$(c_1,{\hk})$-typical with respect to~$\cN$,
            \item \label{itm:Hamilton-path-packing-in-tipswelldistributed} for every $j$-set $S$ with $j \in [k-1]$, there are at most $c_1 n^{k-j}$ indices $q \in [r]$ so that $S$ is covered by a $(k-1)$-tuple in $T_q$.
        \end{enumerate}
        Then there is a packing of paths $P_1,\dots,P_r \subset H$ such that for $\cP = \bigcup_{q\in [r]} P_q$ and for each $q \in [r]$,
        \begin{enumerate}[label = {{\rm (\Alph{propcounter}\arabic{enumi})}}, resume]
            \item \label{itm:Hamilton-path-packing-out-1} the path $P_q$ has terminals $T_q$,
        
            \item \label{itm:Hamilton-path-packing-out-2} $V(P_q) \sm V(T_q) = Z_q$,
            
            \item \label{itm:Hamilton-path-packing-out-3}  $H-\cP$ is~$(c_2,{\hk})$-typical with respect to~$\cN$.
        \end{enumerate}
    \end{lemma}	

We defer the proof of \cref{lem:connecting-tips,lem:Hamilton-path-packing} to \Cref{section:connectingtips-proof} and \Cref{section:hampathpacking-proof} and continue with the proof of the main result of this section.

\begin{proof}[Proof of \cref{pro:factor-connector-packing}]
    We introduce $c_{1.5}$, $c_{1.75}$ with $c_2 \gg c_{1.75} \gg c_{1.5} \gg c_{1}$.
    We apply \cref{lem:connecting-tips} with $c_{1.5}$ playing the role of $c_{2}$ to obtain a family of matchings $\cM' = (M_1',\dots,M_r')$ with $V(M_q') \subset T_q$ and a packing of path tilings $\cQ_1,\dots,\cQ_r \subset H$ such that for $\cQ = \bigcup_{q\in [r]} \cQ_q$ and for each $q \in [r]$,
    \begin{enumerate}[label = {\rm (\roman{enumi})}]
        \item \label{itm:connecting-tips-out-1-local} $M_q\cup M_q'$ forms a Hamilton cycle on $T_q$,
        
        \item \label{itm:connecting-tips-out-2-local} the path tiling $\cQ_q$ consists of exactly one connector $(C, q, t, t')$ 
        for each $tt' \in M_q'$,

        \item \label{itm:connecting-tips-out-4-local}  $H-\cQ$ is~$(c_{1.5},{\hk})$-typical with respect to~$\cN$, and

        \item \label{itm:connecting-tips-out-5-local}
        for $j \in [k+1]$, every $j$-set~$D\subseteq V(H)$ is in~$((\zeta-\tau)^{j} \pm c_{1.5})r$ sets~$Z_{q'} \sm V(\cQ_{q'})$ with $q' \in [r]$.
    \end{enumerate}

    Let $(\cT',\cZ')$ with $\cT' = (T_1',\dots,T_r')$ and $\cZ' = (Z_1',\dots,Z_r')$ be obtained from $(\cT,\cZ)$ as follows.
    For each $q \in [r]$, select $tt' \in M_q'$ uniformly at random.
    Let $\cQ' = \bigcup \cQ_q'$, where $\cQ_q'$ is obtained from $\cQ$ by removing the connector corresponding to $tt'$.
    Then set $T_q'= \{t,t'\}$ and $Z_q' = Z_q \sm V(\cQ_q')$.
    \begin{claim}\label{cla:typical-gap}
        With positive probability, 
        $\Delta_{k-1}(\cQ - \cQ') \leq 2 k n^{2/3}$. 
    \end{claim}
    \begin{proofclaim}
        For every $(k-1)$-set $S$ of $V(H)$, let $I(S) \subseteq [r]$ be the set of indices~$q \in [r]$ such that $S$ is contained in an edge of $\cQ_q$.
        Since $\cQ_1, \dotsc, \cQ_r$ is a packing of path-tilings, we have $|I(S)| \leq n$.
        Let $I'(S) \subseteq [r]$ be the (random) set of indices $q \in [r]$ such that $S$ is contained in an edge of $\cQ'_q$.
        Each $(k-1)$-set has degree at most $k$ in a path.
        So $\Delta_{k-1}(\cQ - \cQ') \leq k |I'(S)|$.
        In the following, we prove that for $S$ fixed, we have $|I'(S)| \leq 2 n^{2/3}$ with failure probability $o(n^{-k+1})$.
        Hence, we are done by taking the union bound over the choices of $S$.
        
        Fix a $(k-1)$-set $S$.
        Recall that, for each $q \in [r]$, we uniformly select $tt' \in \cM_q'$, where~$\cM_q'$ has $\rho n$ elements.
        Note that we can identify a unique connector from $\cQ_q$ with this choice.
        For every $q \in I(S)$, there is at most one connector in $\cQ_q$ that can contain $S$.
        Hence, the expected value of $|I'(S)|$ is at most $|I(S)|/(\rho n) \leq \rho^{-1}$.
        A change in the choice of connector does not change $|I'(S)|$ if $q \notin I(S)$, and changes $|I'(S)|$ by at most one if $q \in I(S)$.
        Hence, an application of McDiarmid's inequality shows that $|I'(S)| \geq 2 n^{2/3} \geq n^{2/3} + \Exp[|I'(S)|]$ happens with probability at most $\exp(-8n^{4/3}/|I(S)|) \leq \exp(-4n^{1/3})$, as desired.
    \end{proofclaim}
    
    Fix a choice of $(\cT',\cZ')$ such that the outcome of \cref{cla:typical-gap} is satisfied.
    Set $H' = H - \cQ'$.
    Let $d'$ be the density of $H'$.
    Note that we use at most $\tau n$ connectors for each $T_q$ with $q \in [r]$.
    Since each connector has at most $k$ edges, and $r \leq \rho \binom{n}{k-1}$, we have $d' \geq d - k^2 \rho \tau \geq d/2$, where the additional factor of $k$ comes from the binomial coefficient.
    Note that for every $q \in [r]$, we have $|Z'_q| = (\zeta - \tau)n + 1$.
    Let us write $|Z_q'| = \zeta' n$.
    Then we have $1/k,d' \gg  \zeta' \gg c_2$.

    Note that for every set $S$ of $j \in [k-1]$ vertices, the number of indices $q$ where $S$ is covered by a tip from $T'_q$ is at most its degree in $\cQ - \cQ'$, because each edge in $\cQ - \cQ'$ corresponds to a removed connector.
    As a consequence of \cref{cla:typical-gap}, we have that for every such set $S$, there are at most $c_1 n^{k-j}$ indices $q \in [r_i]$ such that $S$ is covered by $T_q'$.
    (This follows from the (general) fact that maximum relative $j$-degrees are monotone increasing in $j$.)
    
    Note that $H'$, $(\cT',\cZ')$ satisfy the assumptions of \cref{lem:Hamilton-path-packing} with $d', \zeta', c_{1.75}$ playing the role of $d, \zeta, c_{1}$.
    Here, \ref{itm:connecting-tips-out-5} implies \ref{itm:Hamilton-path-packing-in-k+1-sets}, and the last paragraph gives \ref{itm:Hamilton-path-packing-in-tipswelldistributed}.
    
    We obtain a packing of paths $P_1,\dots,P_r \subset H'$ such that for $\cP = \bigcup_{q\in [r]} P_q$ and for each $q \in [r]$,
    \begin{enumerate}[label = {\rm (\roman{enumi})}, resume]
        \item \label{itm:Hamilton-path-packing-1-local} the path $P_q$ has terminals $T_q'$,
        \item \label{itm:Hamilton-path-packing-2-local} $V(P_q) \sm V(T_q') = Z_q'$,
        \item \label{itm:Hamilton-path-packing-3-local}  $H'-\cP$ is~$(c_2,{\hk})$-typical with respect to~$\cN$.
    \end{enumerate}
    The desired output is then $M'_q$ and $\cQ'_q \cup \{ P_q\}$ for each $q \in [r]$.
\end{proof}

	\subsection{Tools} \label{ssection:fc-tools}
    
	We need the following nibble-type result.
    It follows from the work of Alon and Yuster~\cite[Theorem 1.2]{AY05}, and guarantees a large matching with quasi-random properties in a (nearly) regular hypergraph with small codegrees.
    Given a hypergraph~$H$, let~$g(H)=\Delta_1(H)/\Delta_2(H)$.
	
	\begin{theorem}\label{thm:nibbleEGJ}
		For $\delta, 1/k, \gamma \gg 1/\Delta, \eps$, let $H$ be a $k$-graph, let~$U_1,\dots, U_{t} \subseteq V(H)$ be subsets of vertices.
		Moreover, suppose that
		\begin{enumerate}[label={\upshape{(\roman*)}}]
			\item \label{itm:nibbleEGJ-1-in} $(1 - \eps) \Delta \leq \delta_1(H) \leq \Delta_1(H) \leq \Delta$,
			\item \label{itm:nibbleEGJ-2-in} $g(H) \geq \Delta^\delta$\,,
			\item \label{itm:nibbleEGJ-3-in} $\max \{ |H|, t  \} \leq \exp(\Delta^{\eps^2})$\,,\text{ and}
			\item \label{itm:nibbleEGJ-4-in} $|U_i| \geq k \Delta^\delta$ for all $i \in [t]$\,.
		\end{enumerate}
		Then there is a matching $M \subseteq H$ such that at most $\gamma |U_i|$ vertices in $U_i$ are uncovered for all $i \in [t]$.
	\end{theorem}

    For some applications we will need a version of this result ensuring even stronger pseudorandom properties due to Ehard, Glock and Joos~\cite[Theorem 1.3]{EGJ20}.
    A \emph{weight function on~$E(H)$} is a function $\omega\colon E(H)\to \mathbb{R}_{\ge 0}$.
    For a subset $F \subset E(H)$, we define $\omega(F) = \sum_{f\in F}\omega(f)$.
    We say that a subset of pairs of edges $\Omega \subset \binom{H}{2}$ is \emph{clean} if it does not contain two intersecting edges.
	We wish to select a matching in $H$ that contains as many pairs of edges of $\Omega$ as those predicted by a random heuristic.
	Given an edge $e \in H$, let $\Omega_e \subseteq H$ be the set of edges $f \in E(H)$ such that $\{e, f\} \in \Omega$.
	For a matching $M \subseteq E(H)$, let $\Omega_M \subseteq \Omega$ be the number of pairs in $\Omega$ that are also contained in $M$.

    \begin{theorem}\label{thm:nibbleEGJ-new}
		For $\delta, 1/k, \gamma \gg 1/\Delta, \eps$, let $H$ be a $k$-graph, let~$\omega_1,\dots, \omega_{t_1}$ be weight functions on $E(H)$,
        and let $\Omega_1, \dotsc, \Omega_{t_2} \subseteq \binom{H}{2}$ be clean subsets of pairs of edges of $H$.
		Moreover, suppose that
		\begin{enumerate}[label={\upshape{(\roman*)}}]
			\item \label{itm:nibbleEGJ-1-in-new} $(1 - \eps) \Delta \leq \delta_1(H) \leq \Delta_1(H) \leq \Delta$,
			\item \label{itm:nibbleEGJ-2-in-new} $g(H) \geq \Delta^\delta$,
			\item \label{itm:nibbleEGJ-3-in-new} $\max \{ |H|, t_1+ t_2 \} \leq \exp(\Delta^{\eps^2})$,
			\item \label{itm:nibbleEGJ-4-in-new} $\omega_i(E(H)) \geq \max_{e \in E(H)} \omega_i(e) \Delta^{1+\delta}$ for all $i \in [t_1]$,
			\item \label{itm:nibbleEGJ-5-in-new} $|\Omega_i| \geq \Delta^{1+\delta} \max_{e \in H} | \Omega_{i,e}| $ for all $i \in [t_2]$, and
			\item \label{itm:nibbleEGJ-6-in-new} $|\Omega_i| \geq \Delta^{2+\delta}$ for all $i \in [t_2]$.
		\end{enumerate}
		Then there is a matching $M \subseteq H$ such that $\omega_i(M) = (1 \pm \gamma) \omega_i(E(H))/\Delta$ for all $i \in [t_1]$,
        and $|\Omega_{i, M}| = (1 \pm \gamma) |\Omega_i|/\Delta^2$ for all $i \in [t_2]$.
	\end{theorem}

    The statement we wrote here is a corollary of~\cite[Theorem 1.3]{EGJ20}.
	Using their language, we set $L = 2$ and obtain \Cref{thm:nibbleEGJ-new} by using the $1$-tuple weight functions $\omega_i$ for $i \in [t_1]$, 
    and for each $i \in [t_2]$, we also consider the $\{0,1\}$-valued $2$-tuple weight functions $\omega_{\Omega_i}$ which indicate if a pair $\{e,f\} \in \Omega_i$ or not.
    Note that we can recover \Cref{thm:nibbleEGJ} by setting the weight functions $\omega_i$ where $\omega_i(e) = \omega_{U_i}(e) = |e \cap U_i|$ for each subset $U_i$.

\medskip

We also need the following concentration inequality, which is a consequence of Freedman's inequality for martingales (see \cite[Lemma 3.3]{JKS23}).

\begin{lemma}\label{lem:freedman}
	Suppose~$X_1,\dots, X_n$ are (not necessarily independent) Bernoulli random variables and let~$\mu >0$ such that~$\sum_{i\in[n]}\Exp(X_i \mid X_1,\dots, X_{i-1})\leq \mu$.
	Then
	\[ \Prob \bigg( \sum_{i\in[n]} X_i\geq 2\mu \bigg) \leq e^{-\mu/6} \,.\]
\end{lemma}

We shall use a result by Joos and Kühn~\cite[Theorem 1.4]{JK22}, which provides fractional cycle decompositions in suitably connected hypergraphs.
The following corollary in terms of typicality is tailored to our needs.

\begin{theorem} \label{theorem:fraccycle}
	Let $d,\mu, 1/k, \gg c, 1/\ell \gg 1/n$ with $\mu < 1/3$.
	Suppose $H$ is an $n$-vertex $k$-graph of density $d$ which is $(c, k)$-typical.
    Let $F$ be a $k$-uniform cycle of length $\ell$.
	Then there is a fractional $F$-decomposition $\omega$ of $H$ with
	\[ (1 - \mu) \frac{2 e(H)}{\Delta(H)^\ell} \leq \omega(F) \leq (1 + \mu) \frac{2 e(H)}{\delta(H)^\ell}\]
	for all copies of $F$ in $H$.
\end{theorem}

Finally, we need some quick observations about typicality and how it is preserved under some alterations. The first observation we need ensures typicality after random subsampling of edges.

\begin{lemma} \label{lemma:typical-subsample}
Let $p, d, 1/h, 1/r, \eps \gg 1/n$ and $1/h \gg c$.
Let $H$ be an $n$-vertex $(c, h)$-typical $r$-graph with density $d$.
Let $H' \subseteq H$ be chosen so that edge is included with probability $p$.
With probability at least $1 - \exp(\Omega(n))$, $H'$ is $(c+\eps, {\hk})$-typical with density $d' = pd \pm \eps$.
\end{lemma}

\begin{proof}
Let $h' \leq h$, and let $\{f_1, \dotsc, f_s\} \subseteq \binom{V(G)}{r-1}$.
By $(c, {\hk})$-typicality, we have that
\[ N := \left| \bigcap_{j \in [h']} N_{H}(f_i) \right| = (1 \pm h'c) d^{h'} n. \]
Then $N' := \left| \bigcap_{j \in [h']} N_{H'}(f_i) \right|$ is a binomial random variable with parameters $N$ and $p^{h'}$, and thus $\mathbb{E}[N'] = Np^{h'}$.
By the usual concentration inequalities for binomials, we have that $N' = (1 \pm h'(c+\eps)) (pd)^{h'} n$ fails with probability at most $\exp( - \Omega(n))$, where we used $p, d, \eps, 1/h \gg 1/n$. 
A similar argument gives that the density is $d' = pd \pm \eps$ with failure probability at most $\exp( - \Omega(n))$.
\end{proof}

The final observation we need ensures typicality after small modifications on the vertex or edge set.

\begin{lemma} \label{lemma:typicalityafterremoval}
Let $d, 1/h, c_2 \gg \eta$.
Let $H$ be an $n$-vertex $(c_1, h)$-typical $r$-graph with density $d$.
Let $H'$ be an $r$-graph on $V(H)$ such that for every $(r-1)$-set $X$, we have $|d_{H}(X) - d_{H'}(X)| \leq \eta n$.
Let $Z \subseteq V(H)$ with $|Z| \geq (1 - \eta )n$.
Then $H'[Z]$ is a $(c_1 + c_2, h)$-typical $r$-graph with density $d$.
\end{lemma}

\begin{proof}
Given $1 \leq h' \leq h$ and~$(r-1)$-sets~$a_1,\dots, a_{h'}\subseteq V(H)^{(k-1)}$, we have
\begin{align*}
	\left| \bigcap_{i\in [h']}N_{H'}(a_i) \right| 
	& = \left| \bigcap_{i\in [h']}N_{H}(a_i) \right| \pm \sum_{i=1}^{h'} |d_{H}(a_i) - d_{H'}(a_i)|
	= (1 \pm h' c_1)d^{h'}n \pm h' \eta n
\end{align*}
Further restricting the neighbourhood to $Z$ removes at most extra $\eta n$ vertices.
Hence the common neighbourhood of $a_1, \dotsc, a_{h'}$ in $H'[Z]$ is
\begin{equation*}
	(1 \pm h' c_1)d^{h'}n \pm (h'+1)\eta n = (1\pm h' (c_1 + c_2))d^{h'}|Z|,
\end{equation*}	
where the last equality uses $d, 1/h, c_2 \gg \eta$.
This means that~$H'[Z]$ is~$(c_1 + c_2,h)$ typical with density~$d$, as desired.
\end{proof}

\subsection{Connecting tips} \label{section:connectingtips-proof}

In this section, we prove \cref{lem:connecting-tips}.
We need the following preliminary connecting lemma, where the main difference is that number of paths that need to be connected is small. 

\begin{lemma}[Connecting few tips]\label{lem:connectfew}
	Let $1/k, 1/h \gg \rho, \zeta, \kappa \gg c_2 \gg c_1 \gg 1/n$ and $r=\rho \binom{n}{k-1}$.
    Let~$H$ be a $n$-vertex $k$-graph.
    Let~$(\cT,\cZ)$ be a $(k,r)$-system of restricted tips on $V(H)$ with $\cT=(T_1,\dots,T_r)$ and $\cZ = (Z_1,\dots,Z_r)$.
    Let $\cM=(M_1,\dots,M_r)$ be a family of matchings with $V(M_q) = T_q$ for each $q \in [r]$.
     
	Moreover, suppose that
	\stepcounter{propcounter}
	\begin{enumerate}[label = {{\rm (\Alph{propcounter}\arabic{enumi})}}]
        \item \label{item:connectingsmall-in0} $|T_q| \leq 2c_1 n$ and~$|Z_q|=(\zeta\pm c_1)n$ for every~$q\in [r]$,
		\item \label{item:connectingsmall-in1} for each $q \in [r]$ and $tt' \in M_q$, there are at least $\kappa n^k$ many connectors $(C, q, t, t')$,
		\item \label{item:connectingsmall-in2} \label{item:connectfew-k-1active} {for every ordered $(k-1)$-tuple~$S \in V(H)^{k-1}$, there are at most~$c_1n$ indices~$q \in [r]$ such that $S \in T_q$.}
	\end{enumerate}

    Then there is a collection~$\cC_1,\dots,\cC_r$ where each~$\cC_q = \{(C_{q,tt'},q,t,t')\}_{tt'\in M_q}$ is a vertex-disjoint family of connectors for $T_q$ such that for $\cQ_q = \bigcup_{tt'\in M_q} C_{q,tt'}$,
	\stepcounter{propcounter}
	\begin{enumerate}[label = {{\rm (\Alph{propcounter}\arabic{enumi})}}]
        \item \label{item:connectingsmall-path} $(C_{q,tt'},q,t,t')$ is a connector for each $q \in [r]$ and $tt' \in M_q$,
		\item \label{item:connectingsmall-pack} $\cQ = \bigcup_{q\in [r]} \cQ_q$ packs, and
		\item  \label{item:connectingsmall-typical} $\Delta_{k-1}(\cQ) \leq c_2 n$.
	\end{enumerate}
\end{lemma}

We are now ready to prove Lemma~\ref{lem:connecting-tips}.
\newcommand{\pvx}{p_{\mathrm{vx}}}
\newcommand{\psigm}{p_{\sigma}}

\begin{proof}[Proof of Lemma~\ref{lem:connecting-tips}]
	Choose $\eta_1, \eta_2$ so that
	\[ c_2 \gg \eta_2 \gg \eta_1 \gg c_1. \]
	Define
	\[ \xi = (k \tau)^{3k-1} ((2k-1) \rho)^{2k-1}, \quad p = \frac{k(2k-1) \tau \rho}{d}, \quad {\pvx} = \frac{k\tau}{\zeta}, \quad {\psigm} = \frac{1}{2(\tau n-1)} \,, \]
	and note that $\xi, p, {\pvx} < 1$. 
    Also observe that $\xi = (k \tau)^k (dp)^{2k-1}$.
    Recall that $M_q$ contains $2s = 2\tau n$ many $(k-1)$-tuples by \cref{def:restricted-tips}. 
    
    Our proof proceeds in three steps.
    We first pass to a random subgraph $H' \subseteq H$ such that a suitable auxiliary hypergraph $G$ is almost regular with small codegrees.
    The auxiliary hypergraph $G$ codifies the edges in $H'$ and the connectors we can use, so that a matching in $G$ corresponds to an edge-disjoint choice of connectors.
    In the second step, we establish most of the connections by applying \cref{thm:nibbleEGJ} to this auxiliary subgraph.
    In the third step, we finish adding the last few connections with \cref{lem:connectfew}.
    \medskip

    \noindent 
    \emph{Step 1: Passing to a regular subgraph.}
	Let~$H'\subseteq H$ be a random subgraph where every edge is kept independently with probability~$p$.
	For every every~$q \in [r]$, we take a random subset~$Z_q'\subseteq Z_q$ where each vertex is kept with probability~${\pvx}$.
    We also take a random (cyclical) ordering $\sigma_q$ of $V(M_q) = T_q$ such that the vertices of edges in $M_q$ are consecutive.
    In the following, we aim to connect tuples $t$ and $t'$ with $tt' \notin M_q$ such that $t$ and $t'$ are consecutive in $\sigma_q$.
	Let $(\cT, \cZ')$ be the collection of tips obtained by restricting each $Z_i$ to $Z'_i$. 
    We call a connector $(C,q,t,t')$ for $(\cT,\cZ')$ with connecting tuple $f$ \emph{suitable} if $C \subset H'$, $f \subseteq Z'_q$, $tt' \notin M_q$ and $t,t'$ are consecutive in the ordering $\sigma_q$.
    
    Let $(C,q,t,t')$ be a fixed connector.
    We note that, conditional on $C \subset H'$, $f \subseteq Z'_q$, $tt' \notin M_q$, then the connector is suitable with probability $\psigm$.
    Indeed, if $f \in M_q$ contains $t$, $f' \in M_q$ contains $t'$ and we condition on the position of $f$ in $\sigma$ and the position of $t$ within $f$, then the probability that $f'$ is to the correct side of $f$ and $t'$ is on the correct side of $f'$ is $\tfrac{1}{\tau n -1 } \tfrac{1}{2}$.

    In the following, we also have to track the degrees into $Z_q'$ and $Z_q \setminus Z_q'$.
    We therefore set $\cN ' = \cN \cup \bigcup_{q \in [r]} \{ Z_q', Z_q \setminus Z_q'\}$.
    
	\begin{claim} \label{claim:tipsconnector-checking}
		The following hold simultaneously with positive probability:
		\stepcounter{propcounter}
		\begin{enumerate}[label = {{\rm (\Alph{propcounter}\arabic{enumi})}}]
            \item \label{item:connectingtips-sizes} for every $q \in [r]$, $|Z'_q| = (k \tau \pm \eta_1)n$,
        
			\item \label{item:connectingtips-typical} $H'$ and $H - H'$ are each~$(\eta_1/\hk,{\hk})$-typical with respect to~$\cN'$.
			\item \label{item:connectingtips-edgeconnectors} every edge in~$H'$ is in {$(\xi\pm\eta_1)n^k$} suitable connectors,

            \item \label{item:connectingtips-edgeconnectors-pairs} every pair of edges in~$H'$ is in at most {$n^{k-1/2}$} suitable connectors,

			\item \label{item:connectingtips-connectors-vi}
			for every~$ q \in [r]$ and every vertex~$v\in Z_q'$, $v$ appears in
            $(\xi \pm \eta_1)n^k$ many suitable connectors $(C,q,t,t')$,
            
			\item \label{item:connectingtips-connectors-ij}
			for every consecutive $t,t'$ in $\sigma_q$ with $tt' \notin M_q$, there are {$ (\xi \pm \eta_1)n^k$} suitable connectors $(C,q,t,t')$, and
            
			\item \label{it:Dsets}
            for $j \in [k+1]$, every $j$-set~$D\subseteq V(H)$ is contained in $Z_q\setminus Z_q'$ for~{$((\zeta-k\tau)^{j} \pm \eta_1)r$} choices of $q \in [r]$.
		\end{enumerate}
	\end{claim}

	\begin{proofclaim}
		All the properties follow from standard concentration inequalities applied to the expectations of the relevant random variables.
        For instance part~\ref{item:connectingtips-sizes} holds with high probability by Chernoff's bound, because $\Exp [|Z'_q|] = \pvx |Z_q| = k \tau |Z_q|/\zeta = k \tau n$.
		We give a brief explanation on the calculations required to estimate the required expected values for the other properties.

        Let us continue with \cref{item:connectingtips-typical}.
        We only prove the statement for $H'$ as the case $H - H'$ follows analogously.
        Recall that by assumption~\ref{itm:connecting-tips-in-3}, we have that $H$ is~$(c_1,{\hk})$-typical with respect to~$\cN$.
        We first argue that $H$ is $(2c_1,{\hk})$-typical with respect to~$\cN'$.
        Note that the difference between $\cN$ and $\cN'$ are the sets $Z_q'$ and $Z_q \sm Z_q'$ for $q \in [r]$.
        For fixed $q \in [r]$, by assumption we have that $H$ has density $d$ is $(c_1, {\hk})$-typical with respect to $\{Z_q\}$, meaning that for any~$h'\leq {\hk}$ and $\{f_1, \dots, f_{h'}\} \subseteq \binom{V(H)}{k-1}$, we have
        \begin{equation*}
            \big| N(f_i) \cap Z_q \big| = (d^{h'}\pm h' c_1)|Z_q|\,.
        \end{equation*}
        Note that the expected value of $|Z'_q|$ is $\pvx |Z_q|$, and
        \begin{equation*}
           \Exp \big| N(f_i) \cap Z_q' \big| = (d^{h'}\pm h' c_1) \pvx |Z_q|\,.
        \end{equation*}
        Moreover, the analogous bounds hold for $Z_q \sm Z_q'$.
        This (together with a concentration analysis) shows that $H$ is $(2c_1,{\hk})$-typical with respect to~$\cN'$ with high probability.
        It follows by \cref{lemma:typical-subsample} that $H'$ is $(4c_1,{\hk})$-typical with respect to~$\cN'$ with density $dp$, giving \cref{item:connectingtips-typical} with high probability.
        		 
		To see \ref{item:connectingtips-edgeconnectors}, note that by \ref{itm:connecting-tips-in-1} we have that $(\cT, \cZ,H)$ is $c_1$-typical.
        By \cref{def:typical-tips-host-graph}\ref{item:nicelydistributed-edgesvsconnectors}, every edge of $H$ is in the path $C$ of $( 2 k (2k-1) \tau^2 \rho d^{2k-2} \zeta^k \pm c_1)n^{k+1}$ connectors $(C,q,t,t')$ with $q \in [r]$ and $t,t' \in T_q$ for $(\cT,\cZ)$ in total.
		Each connector $(C,q,t,t')$ containing a fixed edge $e$ survives in $(\mathcal{P}, \mathcal{Z})$ if each of the other $2k-2$ edges of $C$ survive, if its connecting tuple belongs to $Z'_q$ and it is suitable with respect to $\sigma_q$.
        So the probability of survival is $p^{2k-2}{\pvx^k} \psigm$.
		Hence, the expected number of connectors in $(\mathcal{P}, \mathcal{Z}')$ containing a given edge is $p^{2k-2}{\pvx^k}\psigm \cdot ( 2 k (2k-1) \tau^2 \rho d^{2k-2} \zeta^k \pm c_1) n^{k+1} = (\xi\pm 2c_1)n$, where the additional error of $c_1$ accounts for the difference in $\tau n$ and $\tau n-1$.
		The error term is much smaller than $\eta_1$ by $\eta_1 \gg c_1$.

        To see \ref{item:connectingtips-edgeconnectors-pairs}, we argue similarly as in the previous paragraph, but now using \cref{def:typical-tips-host-graph}\ref{item:nicelydistributed-edgesvsconnectors-pairs}.
        Consequently, for a given pair of intersecting edges $e, e' \in H$, the expected number of suitable connectors containing both of them is $O(n^{k-1})$.
        The $n^{k-1/2}$ in the statement holds for $n$ sufficiently large.
		
		Now we argue about \ref{item:connectingtips-connectors-vi}.
		By \cref{def:typical-tips-host-graph}\ref{item:nicelydistributed-verticesvsconnectors}, we have, for every~$q\in [r]$ and every~$v\in Z_q$,~$v$ appears in the connecting tuple of~$(2 k \tau^2 d^{2k-1} \zeta^{k-1} \pm c_1)n^{k+1}$ many connectors for $T_q$.
		Assuming $v \in Z'_q$, each of those connectors survives if each of its $2k-1$ edges survive, which happens with probability $p^{2k-1}$; each of the other $k-1$ vertices in the connecting tuple survive in $Z'_q$, which happens with probability $\pvx^{k-1}$; and given this, the connector becomes suitable, this happens with probability $\psigm$.
        Then the expected number of such connectors is $p^{2k-1} \psigm \pvx^{k-1} \cdot (2 k \tau^2 d^{2k-1} \zeta^{k-1} \pm c_1)n^{k+1} = (\xi \pm 2c_1 )n^k$.

        Next, consider consecutive $t,t'$ in $\sigma_q$ with $tt' \notin M_q$.
        Recall from the first step that $H'$ is $(4c_1,{\hk})$-typical the density of $H'$ is $dp \pm c_1$ with high probability.
		Then property~\ref{item:connectingtips-connectors-ij} follows by counting the number of connectors in $Z'_q$.
        Counting vertex by vertex, we add $k$ vertices and $2k-1$ edges, meaning that the number of connectors is $((dp)^{2k-1} \pm (2k-1)(8c_1)) |Z'_q|^k$.
        Since $(dp)^{2k-1}|Z'_q|^k = \xi n^k$, again we can conclude using $c_1 \ll \eta_1$.
        
		Finally, \ref{it:Dsets} follows from \Cref{def:typical-tips}\ref{item:nicelydistributed-setvszi} and the fact that for $j \in [k+1]$ and a given $j$-set in $Z_q$ to be contained in $Z'_q \setminus Z_q$, all of its $j$ vertices must have been deleted from $Z_q$, which happens with probability $(1-{\pvx})^{j}$.
        It follows that every~$j$-set~$D\subseteq V(H)$ is contained, in expectation, in $Z_q\setminus Z_q'$ for~{$(\zeta ^{j}(1-{\pvx})^{j}\pm c_1)r = ((\zeta-k \tau)^{j} \pm c_1)r$} choices of $q \in [r]$.
	\end{proofclaim}
  \medskip
  
    \noindent \emph{Step 2: Connecting almost everything with an auxiliary matching.}
	Now assume that $H', \{Z'_q\}_{q \in [r]}, \{\sigma_q\}_{q \in [r]}$ are fixed such that \ref{item:connectingtips-typical}--\ref{it:Dsets} hold.
    Let $M_q'$ contain the pairs $tt'$ such that there is a suitable connector $(C,q,t,t')$.
    We call $t'$ the successor of $t$ in $\sigma_q$, note that $tt' \notin M_q$.
    Note that $|M'_q| = s = \tau n$.
    
	Let~$G$ be an auxiliary~$3k$-graph with vertex set
    \[V(G) = \{(v,q) \in V(H)\times [r]\colon v\in Z_q'\} \cup E(H') \cup \{(q,tt') \colon q \in [r], \,tt' \in M'_q\}\,.\]
    Each suitable connector $(C, q, t, t')$ in $(\mathcal{P}, \mathcal{Z}')$ with connecting tuple $f \subseteq Z'_q$ yields an edge with $3k$ vertices, given by
	\[\{(v,q) \colon v \in f \}\cup E(C) \cup \{(q,tt')\}\,.\]
    (It is helpful to recall in this context, $C \subset H$ is a path with $2k-1$ edges, and the connecting tuple has $k$ vertices.)
	
	We want to apply Theorem~\ref{thm:nibbleEGJ} to~$G$. 
	Properties \ref{item:connectingtips-connectors-vi}, \ref{item:connectingtips-edgeconnectors} and \ref{item:connectingtips-connectors-ij} imply that for every~$(v,q)\in \{(v,q) \in V(H)\times [r]\colon v\in Z_q'\}$, every $e\in E(H')$, and every $(q,tt') \in \{(q,tt') \colon q \in [r], \,tt' \in M'_q\}$, we have
	\begin{equation}\label{equ:degree-G-connecting-tips}
		d_{G}\big((v,q)\big),\,
		d_{G}(e),\,
		d_{G}\big((q,tt')\big)
		= (\xi \pm \eta_1)n^k\,.
	\end{equation}
    The next claim bounds the codegrees.
    \begin{claim}\label{cla:codegree-connecting-tipes}
        We have~$\Delta_2(G) \leq n^{k-1/2}$.
    \end{claim}
    \begin{proofclaim}
        First consider $(v,q) \in V(H) \times [r]$ and an edge $e \in H'$.
        Edges $\{(v,q)\colon v \in f\}\cup E(C) \cup \{(q,tt')\}$ in $G$ containing $\{(v,q), e\}$, are determined by their connecting path $C$ or, equivalently, by the connecting tuple $f \subseteq Z'_q$ and the tips $tt' \in M'_q$.
        If $f = e$, then there are at most $\tau n$ choices for the $tt' \in M'_q$.
        If $f \neq e$, then $e$ intersects in at least one vertex outside $Z'_q$, and at least one vertex inside $Z'_q$.
        This leaves exactly one possibility for $t t' \in M'_q$; and leaves at most $n^{k-1}$ choices for the other vertices of $f$.
        In total, the number of possible choices is at most $\tau n + n^{k-1}$, so $\deg((v,q),e) \leq n^{k - 1/2}$.

        Next, consider $(v,q) \in V(H) \times [r]$ and $(q,tt')$ with $q \in [r]$ and $tt' \in M_q'$.
        Here, since $q$ and $tt'$ are fixed, it only remains to count the possibilities for the connecting tuple $f$.
        Since $v \in Z'_q$ is given and must be contained in $f$, there are only at most $n^{k-1}$ choices for the other vertices of $f$.
        Hence $\deg\big((v,q), (q,tt')\big) \leq n^{k-1}$.

        Next, consider $(v,q), (v', q') \in V(H) \times [r]$.
        If $q \neq q'$ then no edge can contain both $(v,q)$ and $(v', q')$, so $\deg((v,q),(v', q')) = 0$.
        Assume, then, that $q = q'$.
        A connector containing both $v$ and $v'$ is specified by choosing $t t' \in M'_q$ (at most $\tau n$ choices), the at most $k^2$ possible positions for $v$ and $v'$ in the connecting tuple, and the remaining $k-2$ choices for vertices in the connecting tuple.
        In total, there are at most $(\tau n) k^2|Z'_q|^{k-2} \leq n^{k-1}$ choices, so $\deg((v,q),(v', q)) = 0$.

        Next, let $e, e' \in H'$.
        There are at most $n^{k - 1/2}$ suitable connectors $(C,q,t,t')$ that contain $e$ and $e'$, by \ref{item:connectingtips-edgeconnectors-pairs}.

        Next, let $(q,tt')$ with $q \in [r]$ and $tt' \in M_q'$ and an edge $e \in H'$.
        If $e$ has any vertex outside of $tt'$ or $Z'_q$, they clearly cannot be together in a suitable connector of the form $(C, q, t, t')$, and in this case $\deg(e,(q, tt')) = 0$.
        Because of the same reason, we can assume that $e$ does not intersect $t$ and $t'$ simultaneously.
        Therefore, we have that there is at least one vertex in $e \cap Z'_q$.
        To specify a suitable connector we need to fix the remaining $k - |e \cap Z'_q| \leq k-1$ other vertices in the connecting tuple, thus giving $\deg(e,(q, tt')) \leq n^{k - 1}$.

        Finally, let $(q, tt'), (q', \hat{t}\hat{t}')$ be distinct.
        If $q \neq q'$ then no edge can contain both $(q, tt')$ and $(q', \hat{t}\hat{t}')$, so assume $q = q'$.
        A connector of the form $(C, q, t, t')$ must contain an edge covering $t$ and one extra vertex of $Z'_q$.
        If such an edge is also present in a connector $(C', q, \hat{t} \hat{t}')$, then we would have $tt' = \hat{t} \hat{t}'$, a contradiction.
        We deduce $\deg((q, tt'), (q', \hat{t}\hat{t}')) = 0$.
    \end{proofclaim}
    
	For every~$S\in V(H)^{k-1}$, $q\in[r]$, and~$v\in V(H)$, define the sets
	\begin{align*}
		U &=E(H')\,, \\ 
		U_{S} &= \{e\in E(H') \colon S\subseteq e\}\,, \\
		U_q\,\, &= \{(q,tt') \colon   tt' \in M_q' \}\,, \\
		U_q' &= \{(w,q) \in V(H)\times [r] \, \colon w\in Z_q'\}\,,\\
		U_v &= \{(v,q') \in V(H)\times [r] \, \colon v\in Z_{q'}' \}\,, \\  
        U'_S & = \{ (q, tt') : q \in [r], tt' \in M'_q, S \in \{t, t'\} \}.
	\end{align*}
    
    Let $\cU$ be the collection of the above sets restricted to those of size at least $\sqrt{n}$, and note that $|\cU| = O(n^k)$.
    We apply \cref{thm:nibbleEGJ} with
    \begin{center}
        \begin{tabular}{ c  *{7}{|c} }
            object/parameter & $1/(3k)$  & $3k$ & $\eta_2$ & $(\xi + \eta_1) n^k$ & $k\eta_1/\xi$ & $G$ & $\cU$  \\
            \hline
            playing the rôle of & $\delta$  & $k$ & $\gamma$  & $\Delta$ & $\eps$ &   $H$  &  $\{U_1,\dots,U_{t_1}\}$ .
        \end{tabular}
    \end{center}
    Let us check the necessary conditions \ref{itm:nibbleEGJ-1-in}--\ref{itm:nibbleEGJ-4-in} of \cref{thm:nibbleEGJ}.
    Note that condition~\ref{itm:nibbleEGJ-1-in} follows by \cref{equ:degree-G-connecting-tips}.
    Condition~\ref{itm:nibbleEGJ-2-in} follows as~$g(G) = \Delta_1(G)/\Delta_2(G) \geq (\xi - \eta_1)\sqrt{n} \geq \Delta^{1/(3k)}$ by \cref{cla:codegree-connecting-tipes}.
    Condition~\ref{itm:nibbleEGJ-3-in} follows as $|\cU| = O(n^k)$.
    Finally, Condition~\ref{itm:nibbleEGJ-4-in} follows by definition of $\cU$.
    
	This yields a matching~$\cL$ in~$G$ with $r'$ edges, that covers all vertices in each of the sets in $\cU$, except for at most an~$\eta_2$ proportion in each case.
	Such a matching corresponds to a collection~$\cC_1',\dots, \cC_{r}'$ of connectors such that~$\cC'=\bigcup_{q\in [r]} \cC_q'$ packs, where each connector $(C,q,t,t')$ is included as $\{(v,q) : v \in f\}\cup E(C) \cup \{(q,tt')\} \in \cL$, where $f$ is the connecting tuple of $C$.
    For each $q \in [r]$, denote by $M_q'' \subset M_q'$ the collection of $tt' \in M_q'$ such that $(C,q,t,t')$ is in $\cC_q'$.
    We also define $Z''_q \subseteq Z'_q$ as the set corresponding to the union of connecting tuples of the connectors in $\cC_q'$.
	Moreover, the following holds.
	\stepcounter{propcounter}
	\begin{enumerate}[label = {{\rm (\Alph{propcounter}\arabic{enumi})}}]
		\item \label{it:maxcodeg} Since~$|U_S\setminus V(\cL)|\leq \eta_2 n$ for every~$S\in V(H)^{(k-1)}$, we have~$\Delta(H' - \cC')\leq \eta_2 n$.
        
		\item \label{item:connectingtips-k+1} Since~$|U_v\sm V(\cL)|\leq \eta_2 |U_v| \leq \eta r$ for every~$v\in V(H)$, there are at most~$\eta_2 r$ indices~$q\in [r]$ for which $v \in Z'_q$ but $(v,q) \notin V(\cL)$.
        Equivalently, for every $v \in V(H)$, there are at most $\eta_2 r$ indices $q \in [r]$ such that $v \in Z'_q \setminus Z''_q$.
		Due to~\ref{it:Dsets}, we get that 
        for $j \in [k+1]$ and every $j$-set $D\subseteq V(H)$,
        there are~$((\zeta-k \tau)^{j} \pm (k+2)\eta_2)r$ indices $q \in [r]$ such that $D \subseteq Z_q\setminus Z''_q$.
		
        \item \label{item:connectingtips-Ui} For every~$q\in [r]$, since~$|U_q\setminus V(\cL)|\leq \eta_2 n$, we have $|M_q' \sm M_q''| \leq \eta_2 n$.
		
        \item \label{item:connectingtips-ziprime}  For every~$q\in [r]$, since~$|U_q'\setminus V(\cL)|\leq \eta_2 n$, we have~$|Z_q'\setminus Z''_q|\leq \eta_2 n$.

        \item \label{itm:connecting-tips-usprime} Note first that for each $S \in V(H)^{(k-1)}$, the set $U'_S$ corresponds with the set of $q \in [r]$ where $S$ appears as a tip of $T_q$; and therefore $|U'_S| = (2 \tau \rho \pm n)n \leq n$, by  the definition of `typical tips' (\cref{def:typical-tips}\ref{item:nd-endtuples}).
        Since~$|U'_S\setminus V(\cL)|\leq \eta_2 |U'_S| \leq \eta_2 n$, there are at most $\eta_2 n$ indices $q \in [r]$ such that $S$ is a tip in $T_q$ but was not joined to a connector in $\cC'_q$.
	\end{enumerate}
    To summarise our efforts so far, there is a family of matchings $\cM'' = (M_1'',\dots,M_r'')$ with $V(M_q'') \subset T_q$ and a packing of path tilings $\cQ_1',\dots,\cQ_r' \subset H$ (obtained from the connectors $\cC'_1,\dots,\cC_r'$) such that for $\cQ' = \bigcup_{q\in [r]} \cQ_q'$ and for each $q \in [r]$, the following preliminary versions of our desired outcome properties~\ref{itm:connecting-tips-out-1} to \ref{itm:connecting-tips-out-5} hold:
    \begin{enumerate}[label = {{\rm (\Alph{propcounter}\arabic{enumi})}}, resume]
        \item \label{itm:connecting-tips-out-1-prelim} $M_q\cup M_q'$ forms a Hamilton cycle on $T_q$,
        
        \item \label{itm:connecting-tips-out-2-prelim} the path tiling $\cQ_q$ consists of exactly one connector $(C, q, t, t')$  for each $tt' \in M_q'' \subset M_q'$, 
            
        \item \label{itm:connecting-tips-out-4-prelim}  $H-\cQ'$ is~$(2\eta_2,{\hk})$-typical with respect to~$\cN' \supseteq \cN$,
        
        \item \label{itm:connecting-tips-out-5-prelim}
        for $j \in [k+1]$, every $j$-set~$D\subseteq V(H)$ is in~$((\zeta-k \tau)^{j} \pm \eta_2)r$ sets~$Z_{q'} \sm V(\cQ_{q'}')$ with $q' \in [r]$, and

        \item \label{itm:connecting-tips-out-6-prelim}
        for each ordered $(k-1)$-tuple $S \in V(H)^{k-1}$, there are at most $\eta_2 n$ indices $q \in [r]$ such that $S$ is covered by $M_q' \sm M_q''$.
	\end{enumerate}
    Indeed, \cref{itm:connecting-tips-out-1-prelim,itm:connecting-tips-out-2-prelim} are immediate.
    By \ref{item:connectingtips-typical}, $H-H'$ is~$(\eta_1/\hk,{\hk})$-typical with respect to~$\cN'$.
    So together with \cref{it:maxcodeg}, we arrive at \cref{itm:connecting-tips-out-4-prelim} after an application of \Cref{lemma:typicalityafterremoval}.
    Lastly, \cref{item:connectingtips-k+1} implies \cref{itm:connecting-tips-out-5-prelim}, and \cref{itm:connecting-tips-usprime} implies \cref{itm:connecting-tips-out-6-prelim}.

    \medskip
	
	\noindent \emph{Step 3: The last few connections.}
    To finish, we need to extend the path tilings $\cQ_q'$ of \cref{itm:connecting-tips-out-2-prelim} by paths that correspond to the connectors $(C, q, t, t')$ of the edges $tt' \in M_q' \sm M_q'' $.
    
	For every~$q\in[r]$, let $T_q'$ be the vertex set of $M_q' \sm M_q''$, and set $\cT' = (T_1',\dots,T_q')$; and let $\cM'' = (M_1' \sm M_1'', \dotsc, M_r' \sm M_r'')$.
    We apply \cref{lem:connectfew} with
    \begin{center}
        \begin{tabular}{ c  *{9}{|c} }
            object/parameter & $H-\cC'$  & $Z_q\sm Z_q'$ & $\cT'$ & $\cM'''$ & $c_2 / 2$ & $3\eta_1/\xi$ & $2\eta_2$ &$\zeta - k \tau$ & $(\zeta-k \tau) d^k/2$\\
            \hline
            playing the rôle of & $H$  & $Z_q$ & $\cT$ & $\cM$ & $c_2$ & $\eps$ &   $c_1$ & $\zeta$ & $\kappa$ .
        \end{tabular}
    \end{center}
    Let us control for the requirements \ref{item:connectingsmall-in0} to \ref{item:connectingsmall-in2} of \cref{lem:connectfew}.
    By \ref{item:connectingtips-Ui}, we have $|T'_q| \leq \eta_2 n$ for each $q \in [r]$, and from \cref{item:connectingtips-sizes} we have $|Z_q \sm Z'_q| = (\zeta - k \tau \pm \eta_1)n$, which gives \cref{item:connectingsmall-in0}.
    To see \cref{item:connectingsmall-in1}, fix $q \in [r]$. We note that by \cref{itm:connecting-tips-out-4-prelim} in particular we get that $H - \cQ'$ is $(2 \eta_2, \hk)$-typical with respect to $Z_q \setminus Z'_q$, so we can find the required number of connectors for each $t t' \in M'_q \setminus M''_q$ just by looking at the common neighbourhood of the corresponding $(k-1)$-sets inside $Z_q \setminus Z'_q$.
    By \cref{itm:connecting-tips-out-6-prelim}, we obtain \cref{item:connectingsmall-in2}.
	
	The application of \Cref{lem:connectfew} yields, for each $q \in [r]$, vertex-disjoint connectors $\cC''_q$ such that $\cC''_q$ contains a unique connector $(C,q,t,t')$ with connecting vertex in $Z_q \setminus Z'_q$ for each $tt' \in M_q''$.
    For each $q \in [r]$, let $\cQ''_q $ be the path tiling obtained from the connectors $\cC''_q$.
    Then the $k$-graphs $\cQ''_1,\dots,\cQ''_r$ pack.
    Moreover, for $\cQ'' = \bigcup_{q\in [r]} \cQ_q''$, we have $\Delta_{k-1}(\cQ'') \leq (c_2/2)n$.

    Let $\cQ_q = \cQ'_q \cup \cQ''_q$ for each $q \in [r]$.
    Together with  \cref{itm:connecting-tips-out-1-prelim,itm:connecting-tips-out-2-prelim}, this gives  \cref{itm:connecting-tips-out-1,itm:connecting-tips-out-2}.
    Note that since $\Delta_{k-1}(\cQ'')$ is bounded, we obtain \cref{itm:connecting-tips-out-4,itm:connecting-tips-out-5} from  \cref{itm:connecting-tips-out-4-prelim,itm:connecting-tips-out-5-prelim}.
\end{proof}

It remains to show \cref{lem:connectfew}. 

\begin{proof}[Proof of \cref{lem:connectfew}]
	We find the required connectors through a random greedy process that picks one connector at a time avoiding previously used edges.
	To describe the process, we first observe that after deleting a bounded codegree graph from $H$, the remainder has still many connectors.
    More precisely, given a subgraph~$F\subseteq H$,~$q\in [r]$, and~$tt' \in M_q$, let~$\fC_{q,tt'}(F)$ be the set of connectors $(C,q,t,t')$ with $C \subset F$.
	Suppose $\eta$ satisfies \(c_2 \gg \eta \gg c_1.\)
	We claim that
	\begin{equation}\label{eq:manyconnectors}
		\text{if~$H_0\subseteq H$ is a~$k$-graph with~$\Delta(H_0)\leq \eta n$, then~$|\fC_{q,tt'}(H-H_0)| \geq \kappa n^k/2$.}
	\end{equation}
    To see this, take a random ordered $k$-tuple $f$, we will estimate the probability that it forms a connecting tuple of a connector in $H - H_0$.
    By \cref{item:connectingsmall-in1} we have $|\fC_{q,tt'}(H)| \geq \kappa n^k$, so the probability that it forms a connecting tuple in $H$ is at least $\kappa$.
    For $f$ to fail being a connector in $H - H_0$ there must be a $(k-1)$-set contained an edge of $C$ which is also in $H_0$.
    Since we can greedily form a connector by sequentially looking at the neighbourhoods of $2k-1$ many $(k-1)$-sets, the probability of $f$ failing to be a connector is, by a union bound, at most $(2k-1) \eta$, where we used to codegree bound on $H_0$.
    In total, the probability of $f$ surviving as a connecting tuple is at least $\kappa - (2k-1) \eta \geq 2 \kappa / 3$, which implies that $|\fC_{q,tt'}(H-H_0)| \geq \kappa n^k/2$, as desired.
	
    Next, we describe the aforementioned random process.
    Suppose that for some~$q\in [r]$, we have already chosen pairwise edge-disjoint collections of connectors~$\cC_1, \dots, \cC_{q-1}$ in~$H$,
    where for each $\ell \in [q-1]$, $\cC_\ell = \{(C_{\ell,tt'},\ell,t,t')\}_{tt'\in M_\ell}$ is a vertex-disjoint family of connectors for $T_\ell$ with $\cQ_\ell = \bigcup_{tt'\in M_\ell} C_{\ell,tt'}$ such that \cref{item:connectingsmall-path} holds.
    Let $\cQ_{<q} = \bigcup_{1 \leq \ell < q} \cQ_{\ell}$.
    If $\Delta(\cQ_{<q}) > \eta n$, then we define~$\cC_q$ to be empty.
    Otherwise, we choose~$\cC_q$ by taking connecting tuples one by one, while avoiding previous choices (including $\cQ_{<q}$).
    More precisely, we fix an arbitrary ordering of the edges of $M_q = \{t_1t_1',\dots,t_{|M_q|}t_{|M_q|}'\}$.
    Suppose that for~$j\in [|M_q|]$, we already have chosen vertex-disjoint connectors~$C_{q,t_1t_1'},\dotsc, C_{q,t_{j-1}t_{j-1}'}$.
    Because of~\eqref{eq:manyconnectors}, there are at least~$\kappa n^k/2$ choices for connecting vertices for~$C_{q,t_jt_j'}$ in $H-\cQ_{<q}$.
    The previous $j-1$ connectors use in total $k(j-1)$ vertices, and each vertex is contained in at most $n^{k-1}$ connecting tuples, so the used vertices can spoil at most $k(j-1)n^{k-1} \leq k |M_q| n^{k-1} \leq k c_1 n^{k}$ choices for the $j$th connector.
    Therefore, using \cref{item:connectingsmall-in0} there are at least 
    \begin{equation}
    	\kappa n^k/2 - (j-1)k n^{k-1} \geq \kappa n^k /2 - k c_1 n^k \geq \kappa n^k/3
    	\label{equation:connectingsmall-choicesforconnector}
    \end{equation}
    connectors which do not use vertices used for~$C_{q,t_1t_1'},\dotsc, C_{q,t_{j-1}t_{j-1}'}$. 
    We pick one such connecting tuple uniformly at random among those available to be the connecting tuple of the new connector $C_{q,t_{j}t_{j}'}$.
    
    For each $q \in [0,r]$, let $\cQ_{\leq q} = \bigcup_{\ell \in [q]} \cQ_{\ell}$ (so in particular $\cQ_{\leq 0} = \es$), and let~$\cS_q$ be the event that~$\Delta(\cQ_{\leq q})\leq \eta n$.
    We claim (and prove later) that
    \begin{equation}
    	\label{equation:connectingsmall-probsr}
    	\Prob[\mathcal{S}_r] > 0\,.
    \end{equation}
    Using \eqref{equation:connectingsmall-probsr}, we can show that the above random process gives the desired output with positive probability.
    Indeed, condition on the event that $\mathcal{S}_r$ holds.
    Since $\mathcal{S}_r \subseteq \mathcal{S}_{r-1} \subseteq \dotsb \subseteq \mathcal{S}_0$, this implies that $\cS_r$ holds for $q \in [0,q]$.
    By our construction, $\cQ_1, \dotsc, \cQ_r$ pack (even if some $\cQ_q$ is empty), which gives \cref{item:connectingsmall-pack}.
    By our description of the process, if $\cS_{q-1}$ holds, then $\cQ_q$ is non-empty and \cref{item:connectingsmall-path} holds for $q$.
    Since each $\cS_q$ holds, this gives \ref{item:connectingsmall-path}.
    Now we claim that also \ref{item:connectingsmall-typical} holds.
    Indeed, if $\mathcal{S}_r$ holds, then for $\cQ = \cQ_{\leq r} = \bigcup_{q=1}^r \cQ_q$ we have $\Delta(\cQ) \leq \eta n$.
    
    It remains to show that inequality~\eqref{equation:connectingsmall-probsr} holds.
    To this end, define for each~$S\in \binom{V(H)}{k-1}$, each~$q\in [r]$, and each $j \in \{0, \dotsc, k-1\}$, the following random variable.
    Let $X_{q, j}(S)$ be the indicator random variable that there is a connector $(C, q, t, t')$ for some $tt' \in M_\ell$ such that $S$ is in the shadow of $C$, and such that $S$ intersects a tuple in $T_q$ in exactly $j$ vertices.
    
    Now fix $S\in \binom{V(H)}{k-1}$ and~$q\in [r]$.
    Since each $\cQ_q$ is a vertex-disjoint collection of $k$-uniform paths, we have $\Delta(\cQ_q) \leq 2$.
    For a fixed $q$, clearly $S$ can be covered by at most one connector in $\cQ_q$.
    Hence, we have 
    \begin{equation}
    	\deg_{\cQ_{\leq q}}(S) \leq 2  \sum_{0 \leq j \leq k-1} \sum _{\ell \in [q]} X_{\ell, j}(S)\,.
    	\label{equation:connectfew-dhatboundbyXj}
    \end{equation}
    Next, let~$I_j(S)\subseteq [r]$ be the set of indices~$q$ for which $S$ intersects a tuple in $T_q$ in exactly $j$ vertices.
    Note that $I_j(S)$ is determined by $\cT$ and $\cZ$, and $I_j(s)$ covers the set of possible indices $q$ where $X_{q, j}(S)$ could be non-zero.
    To estimate $|I_j(S)|$, note that there are $\binom{k-1}{j}$ possibilities for the intersection of $S$ with $t$ or $t'$.
    Once this is chosen, there are at most $n^{k-1-j}$ possibilities to extend it to a $(k-1)$-tuple, and by \ref{item:connectingsmall-in2} there are at most $c_1 n$ indices $q$ where the $(k-1)$-tuple could be a tip in $T_q$.
    Hence, we obtain $|I_j(S)| \leq \binom{k-1}{j} \times n^{k-1-j} \times c_1 n \leq 2^k c_1 n^{k-j}$.
    
    Returning to our probabilistic analysis, we wish to understand the behaviour of the random variables $\sum _{\ell \in [q]} X_{\ell, j}(S)$.
    We will separate the analysis in the cases whenever $j > 0$ or $j = 0$, starting with the former.
    If $j > 0$, note that for every~$q\in[r]$, there is at most one edge~$tt' \in M_q$ for which $S$ intersects $t$ or $t'$ in $j$ vertices, and there is a connector~$(C,q,t,t')$ with~$S\in \partial_{k-1} C$.
    We denote that edge by~$t_{q,S}t_{q,S}'$.
    Thus, for~$q\in I_j(S)$ we have~$X_{q, j}(S)=1$ precisely when $\cS_{q-1}$ holds and, in addition, we chose the connecting tuple $f$ for~$(q, t_{q,S},t_{q,S}')$ to contain the $k-j-1$ vertices of $S \setminus (t \cup t')$.
    Assuming $\cS_{q-1}$, note that
    due to inequality~\eqref{equation:connectingsmall-choicesforconnector}, we always have (no matter the outcome of all of the previous random choices) at least $\kappa n^k / 3$ possibilities for picking the connecting tuple, and of those, at most $2^k n^{j+1}$ contain $S \setminus (t \cup t')$.
    Hence,
    \begin{equation}\label{equ:connectingfew-bounding-prob-hitting}
    	\Prob(X_{q, j}(S)=1 \mid \cS_{q-1}, X_{1, j}(S), \dots, X_{q-1, j}(S)) \leq \frac{3 \times 2^k n^{j+1}}{\kappa n^k}\,.
    \end{equation}
    On the other hand, if~$\cS_{q-1}$ does not hold, then~$\cQ_q=\emptyset$
    and~$X_q(S) = 0$.
    Hence,
    \begin{equation*}
    	\Exp(X_{q, j}(S) =1 \mid X_{1, j}(S), \dots, X_{q-1, j}(S)) \leq \frac{3 \times 2^k}{\kappa n^{k-j-1}}\,.
    \end{equation*}
    Combining this with the bound $|I_j(S)| \leq 2^k c_1 n^{k-j}$, we obtain
    \begin{equation*}
    	\sum_{q\in I_j(S)} \Exp(X_{q, j}(S) =1 \mid X_{1, j}(S), \dots, X_{q-1, j}(S))  \leq |I_j(S)| \frac{3 \times 2^k}{\kappa n^{k-j-1}} \leq \frac{c_1 3 \times 2^{2k}}{\kappa} n \leq \frac{\eta n}{8k}\, .
    \end{equation*}
    Applying Lemma~\ref{lem:freedman} with $\eta n/(8k)$, $|I_j(S)|$ playing the roles of $\mu$, $n$, we get
    \begin{equation}\label{equ:bounding-sum-XS}
    	\Prob \bigg (\sum_{q\in I_j(S)} X_{q,j}(S) \geq \frac{\eta n}{4k}\bigg) \leq \exp \left(-\frac{\eta n}{48 k} \right)\,.
    \end{equation}

    Now we consider the case $j = 0$.
    Again, if~$\cS_{q-1}$ does not hold, then~$\cQ_q=\emptyset$ and~$X_q(S) = 0$.
    In the opposite case, for any $q \in [r]$, we have $X_{q,0}(S) = 1$ if, in addition, there is some connecting tuple $f$ for the connector associated with some $tt' \in M_q$.
    By the same argument as in \eqref{equ:connectingfew-bounding-prob-hitting}, for any such fixed $tt'$, the probability of being $X_{q,0}(S) = 1$ being caused by the connectors associated to $tt'$ is at most
    $\frac{3 \times 2^k n^{j+1}}{\kappa n^k} = \frac{3 \times 2^k}{\kappa n^{k-1}}$.
    Recalling \ref{item:connectingsmall-in0}, there are at most $|M_q| = |T_q|/2 \leq c_1 n$ choices for $tt'$.
    Putting all together, this implies
    \begin{equation*}
    	\Exp(X_{q, 0}(S) =1 \mid X_{1, 0}(S), \dots, X_{q-1, 0}(S)) \leq \frac{3 \times 2^k c_1 }{\kappa n^{k-2}}\,.
    \end{equation*}
    Now we use $|I_0(S)| \leq r \leq n^{k-1}$ to deduce
    \begin{equation*}
    	\sum_{q\in I_0(S)} \Exp(X_{q, 0}(S) =1 \mid X_{1, 0}(S), \dots, X_{q-1, 0}(S)) \leq \frac{3 \times 2^k c_1 }{\kappa n^{k-2}} n^{k-1} = \frac{3 \times 2^{k} c_1}{\kappa} n \leq \frac{\eta n}{8k}\, .
    \end{equation*}
    Given this, the same application of \Cref{lem:freedman} gives that \Cref{equ:bounding-sum-XS} also holds for $j = 0$.
    
    Now, let $\hat{d}(S) = \deg_{\cQ_{\leq r}}(S)$, for each $S \in \binom{V(H)}{k-1}$.
    Note that $\mathcal{S}_r$ is precisely the event that $\max_{S}\hat d(S)\leq \eta n$ holds.
    By inequality~\eqref{equation:connectfew-dhatboundbyXj}, we have that $\mathcal{S}_r$ holds if for every $(k-1)$-set $S$ and every $0 \leq j \leq k-1$ we have $\sum_{q\in I_j(S)} X_{q,j}(S) \leq \eta n / (2k)$.
    Then inequality~\eqref{equ:bounding-sum-XS}, together with a union bound over all $S$ and $j$, implies that $\mathcal{S}_r$ holds with probability at least~$0.99$.
    This proves \eqref{equation:connectingsmall-probsr}, which is what we needed to finish the proof.   
\end{proof}

\subsection{Hamilton path packing} \label{section:hampathpacking-proof}

In this subsection, we prove \cref{lem:Hamilton-path-packing}.
We require two further results, whose proofs are in \Cref{section:almosthampathpack-proof} and \Cref{section:spannificator-proof}. 

The first lemma we need finds an edge-disjoint collection of almost spanning paths.

\begin{lemma}[Almost Hamilton path packing]\label{lem:almost-hamilton-path-packing}
    Let $ 1/k,d \gg \upsilon, \rho, \zeta \gg c_2 \gg c_1 \gg 1/n$, and $1/{\hk} \gg 1/n$, and $\zeta\geq \upsilon$, and $r = \rho \binom{n}{k-1}$. 
    Let~$H$ be an $n$-vertex $k$-graph with density~$d$.
    Let~$(\cT,\cZ)$ be a $(k,r)$-system of restricted tips on $V(H)$ with $\cT = (T_1,\dots,T_r)$ and $\cZ = (Z_1,\dots,Z_r)$.
    Let $\cN$ be a family of vertex-sets.
    Suppose that
    \stepcounter{propcounter}
    \begin{enumerate}[label = {{\rm (\Alph{propcounter}\arabic{enumi})}}]
        \item \label{itm:almost-Hamilton-path-packing-in-T} $T_q=\{t_q,t_q'\}$ and $|Z_q| = \zeta n$ for each $q \in [r]$,
        \item \label{itm:almost-Hamilton-path-packing-in-cN} the family $\cN$ has at most $n^{{\hk}k}$ vertex-sets, each of size at least $\upsilon n$, with $\cZ \subset \cN$ and $V(H) \in \cN$,
        
        \item \label{itm:almost-Hamilton-path-packing-in-k+1} 
        for $j \in [k+1]$, every $j$-set~$D\subseteq V(H)$ is in at most~$(\zeta^{k+1} + c_1)r$ sets~$Z_q$,
        
        \item \label{itm:almost-Hamilton-path-packing-in-H-typical} $H$ is~$(c_1,{\hk})$-typical with respect to~$\cN$,
        \item \label{itm:almost-Hamilton-path-packing-in-tipswelldistributed} 
        for every $j$-set $S$ with $j \in [k-1]$, there are at most $c_1 n^{k-j}$ indices $q \in [r]$ so that $S$ is covered by a $(k-1)$-tuple in $T_q$.
    \end{enumerate}
    Then there is a packing of paths $P_1,P_1'\dots,P_r,P_r' \subset H$ such that for $\cP = \bigcup_{q\in [r]} P_q \cup P'_q$ and for each $q \in [r]$ with $Z_q' = Z_q \sm (V(P_q \cup P_q'))$,
    \begin{enumerate}[label = {{\rm (\Alph{propcounter}\arabic{enumi})}}, resume]
        \item \label{itm:almost-Hamilton-path-packing-out-1} $P_q$ has terminals $  \{t_q, \hat t_q\}$ and $P_q'$ has terminals $  \{t_q', \hat t_q'\}$,

        \item \label{itm:almost-Hamilton-path-packing-out-1.5} for every $j \in [k-1]$ and~$S\in \binom{V(H)}{j}$ there are at most~$2c_1 n^{k-j}$ indices~$q\in[r]$ such that~$S$ is contained in $\hat t_q$ or $\hat t_q'$,

        \item \label{itm:almost-Hamilton-path-packing-out-2} $V(P_q \cup P'_q) \sm V(T_q) \subset Z_q$ and $|Z_q'| = (2 c_2 \pm c_2) |Z_q|$,

        \item \label{itm:almost-Hamilton-path-packing-out-2.25} $|Z_q'| + 2(k-1)$ is divisible by $k$,

        \item \label{itm:almost-Hamilton-path-packing-out-2.5} for every $S\in \binom{V(H)}{k-1}$, there are at most~$2(2c_2)^{k-1} \zeta^{k-1}r$ indices~$q \in [r]$ such that~$S \subset Z_q'$,

        \item \label{itm:almost-Hamilton-path-packing-out-2.75} for each $q' \in [r] \sm \{q\}$, we have $|Z_q' \cap Z_{q'}'| \leq 8 c_2^2 |Z_q|$, and
        
        \item \label{itm:almost-Hamilton-path-packing-out-3} 
        $H-\bigcup_{q \in [r]} P_q \cup P_q'$ is~$(8c_2,{\hk})$-typical with respect to~$\cN' = \cN \cup  \{ Z_q' \}_{q \in [r]}$ with density $d' = d  - k \rho \zeta$.
    \end{enumerate}
\end{lemma}

The second lemma we need is a `spannificator', it will extend the almost-spanning collections of paths given by the previous lemma into Hamilton paths.
For our intended application, we need not just the existence of a Hamilton extension of our paths, but a suitable probability distribution over all possible such extensions. 

Recall that, a~$k$-graph~$G$ whose vertex set~$V(G)$ has a partition~$\cR$ is~\emph{$(\cR,\bi)$-partite} if all its edges have $\cR$-index~$\bi$.
Also recall the definition of $(c, h, \cP)$-typical (\Cref{def:typical-wrt-N}). 

\begin{lemma}[Spannificator]\label{lem:spannificator-partite}
	Let $k\ge 2$, and let $1/k,\,d \gg 1/q \gg c,1/h \gg {1/K} \gg 1/n$.
    Let $\cP = (P_1,\dots,P_k)$ be a partition with each part of size $n$ and $\bi = (1,\dots,1)$ be a $k$-tuple.
	Let $G$ be a $kn$-vertex $(\cP,\bi)$-partite $k$-graph of density $d_{\bi}(G) \geq d$ that $(c,h, \cP)$-typical with respect to $\{V(G)\}$.
	Then for every pair of disjoint tuples $t = (v_1,\dots,v_{k-1})$ with
	$v_i \in P_i$ for $i \in [k-1]$ and $t' = (v_2',\dots,v_{k}')$ with
	$v_i' \in P_i$ for $i \in [2,k]$, there is a distribution on the set of Hamilton
	$(t,t')$-paths in $G$ such that
    \stepcounter{propcounter}
	\begin{enumerate}[label = {{\rm (\Alph{propcounter}\arabic{enumi})}}]
		\item \label{item:spannificator-out-1} for every edge $e \in G$ disjoint from $t \cup t'$, the probability that $e$ is used in the path is at most $K / n^{k-1}$, and
		\item \label{item:spannificator-out-2} for every edge $e \in G$ with $x = |e \cap (t \cup t')| \geq 1$, the probability that $e$ is used in the path is at most $K / n^{k-x}$.
	\end{enumerate}
\end{lemma}

\begin{proof}[Proof of \cref{lem:Hamilton-path-packing}]

Introduce $\eta_4,\dots,\eta_1$ with $c_2 \gg \eta_4 \gg \eta_3  \gg \eta_2 \gg  \eta_1 \gg c_1$ and $K$ with $1/k,d \gg 1/K \gg \upsilon, \rho, \zeta$.
For each $q \in [r]$, let $T_q = \{t_q, t'_q\}$.
We apply Lemma~\ref{lem:almost-hamilton-path-packing} applied with $\eta_1$, $\eta_2$ playing the roles of $c_1,c_2$ to obtain edge-disjoint packing of paths $R_1,R_1'\dots,R_r,R_r' \subset H$ such that for $\cP = \bigcup_{q\in [r]} R_q \cup R_q'$ and for each $q \in [r]$ with $Z'_q = Z_q \sm V(R_q \cup R_q')$,
\stepcounter{propcounter}
\begin{enumerate}[label = {{\rm (\Alph{propcounter}\arabic{enumi})}}]
    \item  $R_q$ has terminals $  \{t_q, \hat t_q\}$ and $R_q'$ has terminals $  \{t_q', \hat t_q'\}$,

    \item \label{itm:factor-connector-S-contained-ends}  for every $j \in [k-1]$ and~$S\in \binom{V(H)}{j}$ there are at most~$\eta_1 n^{k-j}$ indices~$q\in[r]$ such that~$S$ is contained in $\hat t_q$ or $\hat t_q'$,

    \item \label{itm:Z'-equal-size} $V(R_q \cup R'_q) \sm V(T_q) \subset Z_q$ and $|Z'_q | = (2 \eta_2 \pm \eta_2) |Z_q|$,

    \item \label{itm:Z'-divisible} $|Z'_q | + 2(k-1)$ is divisible by $k$,

    \item \label{itm:factor-connector-S-contained-in-Zs} for every $S\in \binom{V(H)}{k-1}$, there are at most~$2(2\eta_2)^{k-1} \zeta^{k-1}r$ indices~$q \in [r]$ such that~$S \subset Z'_q$,

    \item \label{itm:intersection} for $q' \in [r] \sm \{q\}$, we have $|Z'_q \cap Z'_{q'}| \leq 8 \eta_2^2 |Z_q|$, and
    
    \item \label{item:fcp-almost-typical} 
    $H-\bigcup_{q \in [r]} R_q \cup R_q'$ is~$(\eta_2,{\hk})$-typical with respect to~$\cN' = \cN \cup  \{ Z'_q \cup \hat t_q \cup \hat t_q' \}_{q \in [r]}$ with density $d' = d  - k \rho \zeta$.
\end{enumerate}
Next, we describe the random process used to build the cycles.
Suppose for an~$q \in [r]$ and each for each $\ell \in [q-1]$, we have defined a subgraph $Q_\ell$ such that either $P_\ell = Q_\ell \cup R_\ell \cup R_\ell'$ is a path with terminals $T_q$ and $V(P_q) \sm V(T_q) = Z_q$; or $Q_\ell$ is empty.
Let $\cQ_{< q} = \bigcup_{\ell\in [q-1]} Q_\ell$, and let $H_{<q} = H-\bigcup_{q \in [r]} (R_q \cup R_q') - \cQ_{<q}$.
If $\Delta(\cQ_{<q}[Z'_\ell]) > \eta_3 |Z'_\ell|$ for some $\ell \in [r]$, then we define~$Q_q = \es$.
Otherwise, by \ref{item:fcp-almost-typical} and \Cref{lemma:typicalityafterremoval}, we have that $H_{<q}$ is $(2\eta_3,{\hk})$-typical with respect to $Z'_q$, and moreover, its density is at least $d' - 2 \eta_3$.
Since $|\hat t_q \cup \hat t_q'| = 2(k-1)$, we also have that $H_{<q}$ is $(3\eta_3,{\hk})$-typical with respect to $Z'_q \cup \hat t_q \cup \hat t_q'$, with density at least $d' - 3 \eta_3$.

By \ref{itm:Z'-divisible}, we have that $|Z'_q \cup \hat t_q \cup \hat t_q'|$ is divisible by $k$.
Partition $Z'_q \cup \hat t_q \cup \hat t_q'$ randomly into $k$ equal-sized parts $U_1, \dotsc, U_k$ such that the vertices of $\hat t_q$ are in $U_1, \dotsc, U_{k-1}$ and the vertices of $\hat t_q'$ are in $U_2, \dotsc, U_k$.
Let $\mathcal{U} = \{U_1, \dotsc, U_k\}$.
Let $H'_q$ as the restriction of $H_{<q}$ to $Z'_q \cup \hat t_q \cup \hat t_q'$ containing only the $\mathcal{U}$-partite edges.
Let $\bi=(1,\dots,1)$ be a $k$-tuple.
Since $H_{<q}$ is $(3\eta_3,{\hk})$-typical with respect to $Z'_q \cup \hat t_q \cup \hat t_q'$, with density at least $d' - 3 \eta_3$, standard concentration inequalities show that $H'_q$ is a $(\cU,\bi)$-partite $(4\eta_3,{\hk},\cU)$-typical $k$-graph of density $d_\bi(H'_q) \geq d' - 4 \eta_3$ with respect to $\{ V(H'_q) \}$.

We apply \cref{lem:spannificator-partite} with $4\eta_3$ playing the role of $c$ to obtain a probability distribution over the set of spanning $(\hat t_q, \hat t_q')$-paths in $H'_q[Z'_q\cup \hat t_q \cup \hat t_q']$ such that
\begin{enumerate}[resume,label = {{\rm (\Alph{propcounter}\arabic{enumi})}}]
    \item \label{itm:factor-connector-probability-j=0} for every edge $e \in H'_q[Z'_q]$, the probability that $e$ is used in the path is at most $K/|Z'_q|^{k-1}$,
    
    \item \label{itm:factor-connector-probability-j>0} for every edge $e \in H'_q[Z'_q \cup \hat t_q \cup \hat t_q']$ with $x_e = |e \cap (\hat t_q \cup \hat t_q')| \geq 1$, the probability that $e$ is used in the path is at most $K/|Z'_q|^{k-x_e}$.
\end{enumerate}
Choose a path $Q_q$ in that family according to that distribution.
Thus $P_\ell = Q_\ell \cup R_\ell \cup R_\ell'$ is a path with terminals $T_q$ and $V(P_q) \sm V(T_q) = Z_q$.

For each $q \in [0,r]$, let $\cQ_{\leq q} = \bigcup_{\ell \in [q]} Q_\ell$ (so in particular $\cQ_{\leq 0} = \es$), and let~$\cS_q$ be the event that~$\Delta(\cQ_{\leq q}[Z'_\ell]) \leq \eta_3 |Z'_\ell|$ for each $\ell \in [r]$ and also $\Delta(\cQ_{\leq q}) \leq \eta_3 n$.
We claim (and prove later) that
\begin{equation}
    \label{equation:connectingsmall-probsr-new}
    \Prob[\mathcal{S}_r] > 0\,.
\end{equation}
Using \eqref{equation:connectingsmall-probsr-new}, we can show that the above random process gives the desired output with positive probability.
Indeed, condition on the event that $\mathcal{S}_r$ holds.
Since $\mathcal{S}_r \subseteq \mathcal{S}_{r-1} \subseteq \dotsb \subseteq \mathcal{S}_0$, this implies that $\cS_q$ holds for $q \in [0,r]$.
By our construction, $Q_1, \dotsc, Q_r$ pack (even if some $Q_q$ is empty).
By our description of the process, if $\cS_{q-1}$ holds, then $Q_q$ is non-empty and \cref{itm:Hamilton-path-packing-out-1,itm:Hamilton-path-packing-out-2} hold for $q$.
Since each $\cS_q$ holds, this gives \cref{itm:Hamilton-path-packing-out-1,itm:Hamilton-path-packing-out-2}.
Now we claim that also \cref{itm:Hamilton-path-packing-out-3} holds.
Indeed, if $\mathcal{S}_r$ holds, then for $\cQ = \cQ_{\leq r} = \bigcup_{q \in [r]} Q_q$ we have $\Delta(\cQ) \leq \eta_3 n$.
Combining this with \ref{item:fcp-almost-typical} and \Cref{lemma:typicalityafterremoval} then gives \cref{itm:Hamilton-path-packing-out-3}.

It remains to show that inequality~\eqref{equation:connectingsmall-probsr-new} holds.
For convenience of notation, define $Z'_0 = V(H)$.
We define the relevant auxiliary random variables as follows.
For each $q \in [r]$, each $\ell \in [0, r]$, each $j \in [0,k-1]$, and each $S \in \binom{V(H)}{k-1}$, we let $Y^q_{\ell,j}(S)$ be the indicator random variable for the event that $S$ is covered by an edge $e \subset Z_\ell'$ of $Q_q$, and moreover $|S \cap (\hat t_q \cup \hat t_q')  | = j$.
Each path that covers $S$ contributes with at most $2$ to its degree in $\cQ_{\leq r}$.
Hence, we have
\[ \deg_{\cQ_{\leq r}}(S, Z'_\ell) \leq 2 \sum_{j=0}^{k-1} \sum_{q\in [r]} Y^q_{\ell, j}(S).\]
Given this, to prove that \eqref{equation:connectingsmall-probsr-new} holds, it suffices to prove that with non-zero probability, the inequality
\begin{equation}
    \sum_{q\in [r]} Y^q_{\ell, j}(S) \leq \frac{\eta_3 |Z'_\ell|}{2k},
    \label{equation:connectingsmall-probsr-new2}
\end{equation}
holds for all $S$, $\ell$ and $j$.
Indeed, using \eqref{equation:connectingsmall-probsr-new2} for $\ell = 0$ we get $\deg_{\cQ_{\leq r}}(S) \leq \eta_3 n$ for each $S$, thus obtaining $\Delta(\cQ_{\leq r}) \leq \eta_3 n$.
Similarly, for $\ell \in [r]$ we get $\Delta(\cQ_{\leq q}[Z'_\ell]) \leq \eta_3 |Z'_\ell|$.

To prove \eqref{equation:connectingsmall-probsr-new2}, it suffices to prove, for each choice of $S, j, \ell$, the inequality
\begin{equation}
\sum_{q \in [r]} \mathbb{E}(Y^q_{\ell, j}(S) \mid Y^1_{\ell, j}(S), \dotsc, Y^{q-1}_{\ell, j}(S)) \leq \frac{\eta_3}{4 k}|Z'_\ell|.
\label{equation:connectingsmall-probsr-new3}
\end{equation}
Indeed, this inequality allows us to apply \Cref{lem:freedman} with $r$ and $\eta_3|Z'_\ell|/(4k)$ playing the roles of $n$ and $\mu$.
Since $|Z'_\ell| \geq \eta_2 n$ for each $\ell$; the probability that  \eqref{equation:connectingsmall-probsr-new2} fails for a given $S, j, \ell$ is at most $\exp(- \Omega(n))$, so we are done by using an union bound over all the (polynomially in $n$ many) choices of $S, j, \ell$.

Now we focus on \eqref{equation:connectingsmall-probsr-new3}.
For $j \in [0,k-1]$, let $I_{j}(S)\subseteq [r]$ be the set of indices~$q$ for which $S \subseteq Z'_{q} \cup \hat t_q \cup \hat t_q'$ and $|S \cap  (\hat t_q \cup \hat t_q')  | = j$.
By definition, $Y_{\ell,j}^q(S)$ is zero whenever $q \notin I_{j}(S)$.
By \cref{itm:factor-connector-S-contained-ends}, for $j \geq 1$ we can bound $|I_{j}(S)| \leq \eta_1 n^{k-j}$.
For $j=0$, we have $|I_{j}(S)| \leq 2(2\eta_2)^{k-1} \zeta^{k-1}r$ by \cref{itm:factor-connector-S-contained-in-Zs}.

Given $\ell \in [0,r]$, $q \in [r]$, $S \in \binom{V(H)}{k-1}$ and $j \in [0, k-1]$, we analyse the variable $Y_{\ell, j}^q(S)$.
The analysis is different for the cases $j = 0$ and $j \geq 1$, and we begin with the latter case.
Fix $j \in [k-1]$ and $q \in I_j(S)$.
Since $|S \cap (\hat t_q \cup \hat t_q')  | = j$, there are two possible types of edges $e \subseteq Z'_q$ that can cover $S$, edges $e$ such that $|e \cap (\hat t_q \cup \hat t_q')| = j$ and $|e \cap (\hat t_q \cup \hat t_q')| = j+1$.
The number of edges of the first type is at most $|Z'_\ell| \leq n$, and by \cref{itm:factor-connector-probability-j>0} the probability of using one of those edges for $Q_q$ is at most $K/|Z'_q|^{k-j}$.
The number of edges of the second type is at most $2k$, and by \cref{itm:factor-connector-probability-j>0} the probability of using one of those edges for $Q_q$ is at most $K/|Z'_q|^{k-j-1}$.
Together with a union bound, we deduce that the probability that $Y^q_{\ell,j}(S) = 1$ holds is at most $Kn/|Z'_q|^{k-j} + 2kK/|Z'_q|^{k-j-1}$.
Note that the bound on the probability holds no matter the outcomes of $Y^{q'}_{\ell, j}(S)$ for $q' \leq q$ and if $\mathcal{S}_q$ holds or not.
Therefore, we have
\[ \mathbb{E}(Y^q_{\ell, j}(S) \mid Y^1_{\ell, j}(S), \dotsc, Y^{q-1}_{\ell, j}(S)) \leq \frac{Kn}{|Z'_q|^{k-j}} + \frac{2kK}{|Z'_q|^{k-j-1}} \leq \frac{2K}{\eta_2 \zeta (\eta_2 \zeta n)^{k-j-1}} \,, \]
where we used \cref{itm:Z'-equal-size} and \cref{itm:Hamilton-path-packing-in-T} in the last inequality.
Combined with $|I_{j}(S)| \leq \eta_1 n^{k-j}$, we get (using $\eta_1 \ll \eta_2, \eta_3, 1/k$)
\[ \sum_{q \in I_{j}(S)} \mathbb{E}(Y^q_{\ell, j}(S) \mid Y^1_{\ell, j}(S), \dotsc, Y^{q-1}_{\ell, j}(S)) \leq \frac{2K}{\eta_2 \zeta (\eta_2 \zeta n)^{k-j-1}} \eta_1 n^{k-j} \leq \frac{\eta_3 }{4 k}|Z_\ell'| \,, \]
so \eqref{equation:connectingsmall-probsr-new3} holds in this case.

It remains to consider the case $j=0$.
Consider the case $\ell = 0$ first, so $|Z'_0| = n$.
For $q \in I_{j}(S)$, there are at most $|Z'_q|$ edges in $Z'_q$ containing $S$, and by \ref{itm:factor-connector-probability-j=0}, each one of them is covered by $Q_q$ with probability at most $K/|Z'_q|^{k-1}$.
Together with a union bound and \ref{itm:Z'-equal-size}, we obtain
\[ \mathbb{E}(Y^q_{\ell, j}(S) \mid Y^1_{\ell, j}(S), \dotsc, Y^{q-1}_{\ell, j}(S)) \leq \frac{K}{|Z'_q|^{k-2}} \leq \frac{K}{(\eta_2 n)^{k-2}} \,. \]
Together with $|I_{j}(S)| \leq 2\eta_2^{k-1} \zeta^{k-1}r$ and $r \leq \rho n^{k-1}$ , we get
\begin{align*}
    \sum_{q \in I_{j}(S)} \mathbb{E}(Y^q_{\ell, j}(S) \mid Y^1_{\ell, j}(S), \dotsc, Y^{q-1}_{\ell, j}(S))
    & \leq \frac{K}{(\eta_2 n)^{k-2}} 2\eta_2^{k-1} \zeta^{k-1}r \\
    & \leq 2 K \eta_2 \zeta^{k-1} \rho n \leq \frac{\eta_3n}{4k} = \frac{\eta_3 |Z'_0|}{4k},
\end{align*}
where we used $\eta_2 \ll \eta_3 \ll 1/K$ in the last inequality.
Now consider $j = 0$ and $\ell \neq 0$.
Let $q \in I_{j}(S) \sm \{\ell\}$.
There are at most $|Z'_q \cap Z'_\ell|$ edges which contain $S$ and belong both to $Z'_\ell$ and can be covered by $Q_q$.
Using \ref{itm:factor-connector-probability-j=0} and a union bound as before, we deduce
\[ \mathbb{E}(Y^q_{\ell, j}(S) \mid Y^1_{\ell, j}(S), \dotsc, Y^{q-1}_{\ell, j}(S)) \leq \frac{K|Z'_\ell \cap Z'_q|}{|Z'_q|^{k-1}} \leq  8 \eta^2_2 |Z_q| \frac{K}{|Z'_q|^{k-1}} \leq \frac{8 \eta_2 K}{|Z'_q|^{k-2}} \,. \]
where we used \ref{itm:intersection} and \ref{itm:Z'-equal-size}.
Combined with $|I_{j}(S)| \leq 2\eta_2^{k-1} \zeta^{k-1}r$, we get (the extra $+1$ term accounts for the case $q = \ell$)
\[ \sum_{q \in I_{j}(S)} \mathbb{E}(Y^q_{\ell, j}(S) \mid Y^1_{\ell, j}(S), \dotsc, Y^{q-1}_{\ell, j}(S)) \leq \frac{K}{|Z'_q|^{k-2}} 2\eta_2^{k} \zeta^{k-1}r + 1 \leq 4 \eta_2 K |Z'_q| \leq \frac{\eta_3 |Z'_q|}{4k}, \]
where the penultimate inequality uses $|Z'_j| \geq \eta_2 n$ and $1/K \gg \rho, \zeta, \eta_3$.
Hence \eqref{equation:connectingsmall-probsr-new3} holds whenever $j=0$ as well, and this finishes the proof as discussed before.
\end{proof}

\subsection{Covering almost everything} \label{section:almosthampathpack-proof}

Now we show how to extend a collection of tips to edge-disjoint paths, each of which is almost spanning.

Here we prove \cref{lem:almost-hamilton-path-packing}.
To prove this we need the following lemma, which covers almost every edge with edge-disjoint paths. 

\begin{lemma}[Almost cycle-decomposition] \label{lem:almost-cycle-packing}
	Let $1/k, 1/L, \rho, \zeta, 1/h, c_2 \gg \eta \gg c_1 \gg 1/n$.
    Let $1/k, \rho, \zeta \gg \beta >0$.
	Let $H$ be an $n$-vertex $k$-graph.
	Let $r = \rho \binom{n}{k-1} \in \NATS $.
	For every $q \in [r]$, let $Z_i\subseteq V(H)$ be a set of vertices of size~$(\zeta \pm c_1)n$.
    For every $j$-set $S \subseteq V(H)$ with $j \in [k-2]$, let $R(S) \subset [r]$ be a set of size at most $c_1 n^{k-j}$.
	Suppose that
	\stepcounter{propcounter}
	\begin{enumerate}[label = {{\rm (\Alph{propcounter}\arabic{enumi})}}]
		\item \label{item:almostcyclepacking-in-1} $H[Z_q]$ is $(c_1,h)$-typical of density $k\zeta \rho + 2c_1$, and
		\item \label{item:almostcyclepacking-in-2}
        for $j \in [k+1]$, every $j$-set~$D \subset V(H)$ is in $(\zeta^{j} \pm c_1) r$ sets~$Z_q$.
	\end{enumerate}
	Then, 
	\begin{enumerate}[label = {{\rm (\Alph{propcounter}\arabic{enumi})}}, resume]
		\item \label{item:almostcyclepacking-out-1} for every~$q\in [r]$ there is an~$L$-cycle tiling~$\cQ_q$, where~$\cQ_q\subseteq Z_q$ and~$|V(\cQ_q)| \geq (1-c_2)|Z_q|$,
		\item \label{item:almostcyclepacking-out-2} $\cQ = \bigcup\cQ_q$ packs,
		\item \label{item:almostcyclepacking-out-3} $\Delta(H-\cQ)\leq c_2 n$, 
		
        \item \label{item:almostcyclepacking-out-4} for every $v \in V(H)$, there are at most $c_2 r$ indices $q \in [r]$ such that $v \in Z_q$ but $v$ is not covered by $\cQ_q$,
		
        \item \label{item:almostcyclepacking-out-5} for every $S \subseteq V(H)$ with $|S| = j$ and $2 \leq j \leq k-1$, there are at most $n^{k+1-j}/\beta$ indices $q \in [r]$ such that $S$ is covered by one or two cycles of $\mathcal{Q}_i$, and

        \item \label{item:almostcyclepacking-out-5.5} for every $S \subseteq V(H)$ with $|S| = 2$ there are at most $n^{k-2}/\beta$ indices $q \in [r]$ such that $S$ is covered by one cycle of $\mathcal{Q}_i$, and

		\item \label{item:almostcyclepacking-out-6}
        for every $j_1$-set $S \subseteq V(H)$ with $j_1 \in [k-2]$ and $j_2$-set $S' \subset V(H)\sm S$ with $j_1 + j_2 \leq k-1$, there are at most $\eta n^{k + 1 - j_1 - j_2}$ many indices $q \in R(S)$ such that $S'$ is contained in a cycle of $\cQ_q$.
	\end{enumerate}
\end{lemma}

\begin{proof}[Proof of Lemma~\ref{lem:almost-hamilton-path-packing}]
We introduce $\eta_1,\eta_2, \eta_3, \beta, \upsilon >0$ and $L \in \NATS$ with $\beta \gg c_2 \gg  \eta_3 \gg\eta_2\gg 1/L \gg \upsilon \gg \eta_1 \gg c_1$.
We also choose $L$ so that $L \equiv 0 \bmod k$.
Also, set $\zeta' = 2 c_2 \zeta$.

By \cref{itm:almost-Hamilton-path-packing-in-tipswelldistributed}, for every $j$-set $S$ with $j \in [k-1]$, there are at most $c_1 n^{k-j}$ indices $R(S) \subset [r]$ so that $S$ is covered by a $(k-1)$-tuple in $T_q$ with $q \in R(S)$.

We select~$H'$ as a random binomial subgraph of~$H$ of density~$d' := k\zeta\rho + 2\eta_1$.
From \ref{itm:almost-Hamilton-path-packing-in-H-typical} and \Cref{lemma:typical-subsample}, we can assume that both $H'$ and $H-H'$ are $(\eta_1, {\hk})$-typical with respect to $\cN$.
Since $\cZ \subset \cN$, we can assume that both $H'[Z_q]$ is $(\eta_1, {\hk})$-typical for each $q \in [r]$.

Together with \cref{itm:almost-Hamilton-path-packing-in-k+1}, it follows that assumptions \ref{item:almostcyclepacking-in-1}--\ref{item:almostcyclepacking-in-2} of \Cref{lem:almost-cycle-packing} are satisfied with~$H', \eta_1, \upsilon, \eta_2$ in place of~$H, c_1, \eta, c_2$.
From the application of \Cref{lem:almost-cycle-packing} we obtain~$L$-cycle tilings~$\cQ_1,\dots, \cQ_r \subset H'$ satisfying \ref{item:almostcyclepacking-out-1}--\ref{item:almostcyclepacking-out-6}.

Let $\cQ = \bigcup_{q \in [r]} \cQ_q$.
For each cycle in~$\cQ$ remove~$k-1$ consecutive edges chosen uniformly at random,
so that we obtain paths instead of cycles.
Note that this does not change the vertex set of $\cQ$.
Now we will randomly delete cycles in each $\cQ$, and this deletion will be done in two rounds.
Recall that $\zeta' = 2 c_2 \zeta$.
Note that each $\cQ_q$ contains between $(\zeta - \eta_2)n/L$ and $\zeta  n/L$ cycles.
In the first round, for every~$q \in [r]$, randomly remove each cycle with probability $2c_2 = \zeta'/\zeta$ from each~$\cQ_q$.
In the second round of deletion we will delete a constant number of random extra cycles to ensure the number of leftover vertices satisfies certain divisibility constraints.
Denote by $y_q$ the number of non-covered vertices after this random removal.
Denote by $x_q$ the number of remaining cycles after the removal.
Let $z_q \in [k]$ be the smallest integer such that $y_q-x_q+z_q \equiv 2$ modulo $k$.
Then the second round of deletion consists of removing randomly $z_q$ further cycles.
On expectation (considering the two rounds of deletion), there are~$(\zeta' \pm 2\eta_2)n$ non-covered vertices in~$Z_q$.
Let~$\cQ_1',\dots, \cQ_r'$ be the (random) obtained collections of path tilings.
For each $q \in [r]$, let $Z''_q \subseteq Z_q$ be the non-covered vertices, and let $\cZ'' = (Z''_1, \dotsc, Z''_r)$.

For $q \in [r]$, denote $\cQ_q' = \{P_1,\dots,P_{\ell_q}\}$.
Let $\cQ' = \bigcup_{q \in [r]} \cQ_q'$.
We declare an arbitrary terminal of each $\cQ_q'$ to be its \emph{left terminal} and call the other one its \emph{right terminal}.
Let~$(\cT'',\cZ'')$ be a $(k,r)$-system of restricted tips on $V(H)$ with $\cT''=(T''_1,\dots,T''_r)$, where the tips $T''_q$ consist of the terminals of $\cQ'_q$ together with $T_q = \{t_q,t_q'\}$.
Let $\sigma_q \in S_{\ell_q}$ be a random permutation.
Let $\cM=(M_1,\dots,M_r)$ be the family of matchings, where a left terminal of a path $P$ is matched with a right terminal of a path $P'$ if $P'$ is followed directly by $P$ in $\sigma_q$.
Moreover, $t_q$ is matched with the left terminal of the first path under $\sigma_q$ (denoted by $\hat t_q'$), and $t_q'$ is matched to the right terminal of the last path under $\sigma_q$.
So $V(M_q) = T''_q$ for each $q \in [r]$.

Let $\kappa := c_2 d^k/2$.
We wish to apply Lemma~\ref{lem:connectfew} to the hypergraph~$H_0 := H - \cQ'$ and $(\cT'',\cZ'')$ with $\zeta'$, $\eta_3$, $\eta_1$, playing the roles of $\zeta$, $c_2$, $c_1$, respectively.
The next claim verifies the necessary assumptions of Lemma~\ref{lem:connectfew} plus some additional properties that we require for the outcome of \cref{lem:almost-hamilton-path-packing}.

\begin{claim}\label{cla:check-connectfew-conditions}
	The following hold simultaneously with non-zero probability (over the random choices of $\cQ'_1, \dotsc, \cQ'_r$ and $\sigma_1,\dots,\sigma_r$)
 	\begin{enumerate}[\upshape (1)]
        \item \label{item:connectingsmall-check0} $|T''_q| \leq 2\eta_2 n$ and~$|Z_q''|=(\zeta' \pm 2\eta_2)n$ for every~$q\in [r]$,
		\item \label{item:connectingsmall-check1} for each $q \in [r]$ and $tt' \in M_q$, there are at least $\kappa n$ many connectors $(C, q, t, t')$ for $(\cT'', \cZ'')$ in $H_0$,

        \item \label{item:connectingsmall-check1.5} for every~$S \subseteq V(H)$ with $|S| = j \in [k-1]$, there are at most $c_1 n^{k-j}$ indices $q \in [r]$ such that $S$ is covered by $\hat t'_q$,
        
		\item \label{item:connectingsmall-check2} {every~$S\in \binom{V(H)}{k-1}$ is active for at most~$\eta_2 n$ triples~$(q,t,t')$ with~$q\in [r]$ and~$tt' \in M_q$,} and
		\item \label{item:connectingsmall-check3} every~$T\subseteq \binom{V(H)}{k-2}$ is active for at most~$\eta_2 n^2$ triples~$(q,t,t')$ with~$q\in [r]$ and~$tt' \in M_q$,
        
        \item \label{itm:almost-Hamilton-path-packing-claim-2.5} for every $S\in \binom{V(H)}{k-1}$, there are at most~$ 2(2c_2)^{k-1} \zeta^{k-1}r$ indices~$q \in [r]$ such that~$S \subset Z_q''$,
        
        \item \label{itm:almost-Hamilton-path-packing-claim-2.75} for each $q' \in [r] \sm \{q\}$, we have $|Z_q'' \cap Z_{q'}''| \leq 5 c_2^2 |Z_q|$,

        \item \label{itm:almost-Hamilton-path-packing-claim-4} $\Delta_{k-1}(\cQ - \cQ') \leq 5 c_2 n$,

        \item \label{itm:H-H'-Z_q'} $(H-H')[Z_q'']$ is $(\eta_3,\hk)$-typical for each $q \in [r]$.
        \end{enumerate}
\end{claim}

\begin{proofclaim}
    Recall that $\cQ'_q$ is obtained from $\cQ_q$ by two rounds of random deletions.
    We will focus on proving the claims for the family obtained after the first round of deletions.
    The analysis for the family obtained after the second round of deletions is similar (and in fact a bit simpler, because in the second round we delete only a constant number of cycles in each $\cQ_q$; so this round affects the error term only in negligible ways).
    
    For every~$q\in [r]$, we have $|T''_q| \leq 2n/L + 2 \leq 2\eta_2 n$ as $\cQ_q'$ contains at most $n/L$ paths.
    Moreover, we have~$|Z''_q|=( \zeta' \pm 2 \eta_2)n$ with high probability by choice of $\cQ_q'$.
    This gives \cref{item:connectingsmall-check0}.
    
    For \cref{item:connectingsmall-check1}, recall that  $(H-H')[Z_q]$ is $(\eta_1, {\hk})$-typical with density $d-d'$.
    So for any two disjoint $(k-1)$-tuples $a,b$ in $(H-H')[Z_q]$, there are at at least $(1-k\eta_1) (d-d')^k n$ vertices $v \in Z_q$ such that $avb$ forms a path, so $v$ corresponds to a connecting vertex.
    By choice of $\cQ'_q$, each vertex of $Z_q$ survives in $Z''_q$ with probability at least $2 c_2 = \zeta'/\zeta$.
    Hence, the expected number of vertices $v \in Z_q''$ with the property above is at least $2c_2 (1-k\eta_1) (d-d')^k n \geq 2 \kappa n$.
    Since $H - H' \subseteq H_0$, this gives the desired number of $(C, q, t, t')$ connectors.

    Next, we verify \cref{item:connectingsmall-check1.5}.
    Fix a $j$-set $S \subseteq V(H)$, and consider the number of the terminals of $\cQ$ that contain $S$.
    Because the cycles of $\cQ$ are edge-disjoint, the number of~$L$-vertex cycles in~$\cQ$ containing~$S$ in its shadow is at most~$n^{k-j}$.
    The cycles of $\cQ$ have order $L$.
    So for a fixed cycle $C$ in $\cQ$ and $j$ consecutive vertices $S$, the probability that $S$ is contained in a terminal for the path obtained from $C$ is at most $k2/L$.
    So for a fixed set $j$ vertices $S$, the expected number of paths of $\cQ'$ whose terminals involve $S$ is at most~$k2n^{k-j}/L$.
    A concentration inequality proves that with high probability this amounts to at most $k4n^{k-j}/L \leq c_1 n^{k-j}$ for each choice of $S$ simultaneously.
    This (in particular) yields \cref{item:connectingsmall-check1.5}.

    Now we check \cref{item:connectingsmall-check2}.
    Fix a $(k-1)$-set $S \subseteq V(H)$.
    There are two reasons why $S$ can become active: it can correspond precisely to one of the terminals in the set of tips $T''_q$ for some $q \in [r]$; or it can be a set in the path between two `consecutive' such tips.
    The former case contributes at most $k4n/L \leq c_1 n$ as we saw above.
    For the latter case, the number of contributions for tips of the type $\{t_q, t'_q\}$ for some $q \in [r]$ is at most $c_1 n$ indices, by assumption~\ref{itm:almost-Hamilton-path-packing-in-tipswelldistributed}.
    Considering the two bounds just mentioned, we get that at $S$ becomes active for these reasons for at most $2c_1 n \leq \eta_2 n/2$ triples $(q, t, t')$.

    Now we consider the latter case mentioned in the last paragraph, i.e. we count how many times $S$ became active if there is $q \in [r]$ and two consecutive paths in $\mathcal{Q}'_q$ (under the ordering imposed by $\sigma_q$) such that $S$ is contained in the terminals of those two paths.
    Here again there are two cases: either $S$ is disjoint from the initial and final tips $\{t_q, t'_q\}$, or not.
    We consider the former case first. 
    By \ref{item:almostcyclepacking-out-5} applied with $j = k-1$, there are at most $n^2/\beta$ indices $q$ such that $S$ is covered by two cycles in $\mathcal{Q}_q$.
	Since in $\mathcal{Q}'_q$ we ordered the $\ell_q \geq \zeta n / (2L)$ paths at random (with $\sigma_q$), the probability the cycles become consecutive is at most $2L/(\zeta n)$.
    Hence, in expectation at most $2 L n / (\zeta \beta)$ of the indices $q$ is such that $S$ is covered by two consecutive paths in $\mathcal{Q}'_q$ and thus their tips are matched.
	For those paths, the probability of hitting exactly $S$ when turning the cycles into paths is at most $1/L^2$, thus in expectation each $(k-1)$-set becomes active for this reason for at most $2 n / (L \zeta \beta)$ pairs, and by a concentration bound we can assume this is true for all $(k-1)$-sets simultaneously with a slightly worse bound of $4 n / (L \zeta \beta) \leq \eta_2 n/4$.

    The final case we need to consider is if $S$ intersects a tuple in $\{t_q, t'_q\}$ in $j < k-1$ vertices.
    By our construction, then $S$ must cover, say, $j$ vertices in $t_q$ (resp. $t'_q$), and $k-1-j$ vertices with some terminal of $\cQ'$, and in such a case it must be either the first (resp. last) in the random ordering $\sigma_q$.
    For a given $j < k-1$, fix a $j$-set $S'$ in $S$, and $S'' = S \setminus S'$ is a $(k-1-j)$-set.
    Thus $S$ can become active if $S'$ is covered by a tuple in $\{t_q, t'_q\}$, and $S''$ is covered by a terminal of the first, or last, path in $\mathcal{Q}'_q$.
    By \ref{item:almostcyclepacking-out-6} applied with $j_1=j$ and $j_2=k-1-j_1$, there are at most $\upsilon n^2$ many indices $q \in R(S')$ such that $S''$ is contained in a cycle of $\cQ_q$.
    For such indices, the probability that the cycle containing $S''$ is the first or the last one is $2/\ell_q \leq 4L/(\zeta n)$; and the probability of hitting $S''$ when passing from $\cQ_q$ to $\cQ'_q$ is $1/L$.
    Thus, in expectation, the contribution from this case is at most $(\upsilon n^2) \times (4L/(\zeta n)) \times 1/L = 4 \upsilon n /\zeta$.
    By considering all the possible choices of $j$-set $S' \subseteq S$, and the choices of $j < k-1$, 
    in expectation, the contribution from this case is at most $2^{k+1} \upsilon n /\zeta$.
    Together with a concentration bound, we can assume that the contribution is at most $2^{k+2} \upsilon n /\zeta$ for all $(k-1)$-sets simultaneously.
    Now we sum all of the cases considered above to deduce that every~$S\in \binom{V(H)}{k-1}$ is active for at most~$\eta_2 n/2 + \eta_2 n / 4 + (2^{k+1} \upsilon) n \leq \eta_2 n$ triples~$(q,t,t')$ with~$q\in [r]$ and~$tt' \in M_q$.
    This gives \cref{item:connectingsmall-check2}.
	
    Now we check \cref{item:connectingsmall-check3}.
    Fix a $(k-2)$-set $S \subseteq V(H)$.
    The analysis is analogous to case \cref{item:connectingsmall-check2}.
    Similar to before, there are two reasons why $S$ can become active: it can be contained in precisely one of the terminals in the set of tips $T''_q$ for some $q \in [r]$; or it can be a set in the path between two `consecutive' such tips.
    We consider the former case first.
    Here again there are two possibilities: it is in of the terminals of $\cQ$, or it is in of the tips in $T_q = \{t_q, t'_q\}$ for some $q$.
    In the first subcase, the analysis for \cref{item:connectingsmall-check1.5} gives a contribution of at most  $c_1n$.
    On the other hand, the number of contributions for tips of the type $\{t_q, t'_q\}$ for some $q \in [r]$ is at most $c_1 n$ indices, by assumption~\ref{itm:almost-Hamilton-path-packing-in-tipswelldistributed}.
    This leads to a total contribution of $2c_1 n \leq \eta_2 n/2$ triples $(q, t, t')$.
    For the second case, we can assume $k-2 \geq 2$ as otherwise $S$ cannot be covered by two disjoint tips.
    The analysis proceeds as before, using \ref{item:almostcyclepacking-out-5} applied with $j = k-2$ and \ref{item:almostcyclepacking-out-6} applied with $j_1=j$ and $j_2=k-2-j_1$ for all $j \in [k-3]$.
    We omit repeating the details.

    Next, we check \cref{itm:almost-Hamilton-path-packing-claim-2.5}.
    To this end, consider $S \in \binom{V(H)}{k-1}$.
    Suppose that $q \in [r]$ is such that $S \subseteq Z_q$ but there is a vertex that is not covered by $\cQ_q$.
    By \ref{item:almostcyclepacking-out-4} applied to each of the $k-1$ vertices of $S$, there are at most $k \eta_2 r$ indices $q \in [r]$ with this property.
    Next, suppose that $S$ is covered by $\cQ_r$.
    Denote by $r^\ast$, the number of indices $q \in [r]$ such that that $S \subseteq V(Q_q)$ but intersects with fewer than $k-1$ cycles.
    Note that any such $S$ contains an $S' \subset S$ of size $2$ such that $S'$ is covered by exactly one cycle of $\cQ_r$.
    By \ref{item:almostcyclepacking-out-5}, it follows that $r^\ast \leq \binom{k-1}{2} n^{k-2} / \beta \leq \eta_2 r$.
    Finally, we consider $q \in [r]$ such that $S \subseteq V(Q_q)$ and $S$ intersects exactly $k-1$ cycles.
    By \ref{itm:almost-Hamilton-path-packing-in-k+1}, there are at most $(\zeta^{k-1} + c_1)r$ such indices $q$.
    For a fixed $q \in [r]$ with this property, the probability that $S \subseteq Z''_q$ is $(2c_2)^{k-1}$ (because each cycle of $\cQ_q$ is deleted with probability $2c_2$ to form $\cQ'_q$).
    Hence, the expected number of indices $q \in [r]$ such that $S \subseteq Z''_q$ is at most $(2c_2)^{k-1}(\zeta^{k-1} + c_1)r + (k+1)\eta_2 r$.
    Then by a concentration bound we can assume this is true for all $(k-1)$-sets simultaneously with a slightly worse bound of $2(2c_2)^{k-1} \zeta^{k-1}r$.

    Now we check \ref{itm:almost-Hamilton-path-packing-claim-2.75}.
    Fix distinct $q, q' \in [r]$.
    By \ref{item:almostcyclepacking-out-1} there are at most $2 \eta_2 |Z_q|$ vertices in $Z_q \cap Z_{q'}$ which are not covered by $\cQ_q$ or $\cQ_{q'}$.
    Each remaining vertex in $Z_q \cap Z_{q'}$, is included in $Z''_q \cap Z''_{q'}$ with probability $(2c_2)^2$.
    Hence, the expected size of $Z_q \cap Z_{q'}$ is at most $2 \eta_2 |Z_q| + (2c_2)^2|Z_q|$.
    Then by a concentration bound we can assume this is true for all choices of $q, q'$ simultaneously with a slightly worse bound of $5 c^2_2 |Z_q|$.

    To see \ref{itm:almost-Hamilton-path-packing-claim-4}, consider a $(k-1)$-set $S$ and denote by $r^+$ the number of $q \in [r]$ such that $S$ is contained in an edge of $\cQ_q$.
    Note that in this case, $S$ is on exactly one cycle of $\cQ_q$, and in exactly $2$ edges of $\cQ_q$.
    It follows that the expected degree of $S$ in $\cQ - \cQ'$ is $4 c_2 r^+ \leq 4 c_2 n$.
    Standard concentration bounds then show that we obtain a slightly coarser bound of $ 5c_2n$ for all $(k-1)$-sets simultaneously.

    Finally, for \ref{itm:H-H'-Z_q'} we recall that $(H-H')[Z_q]$ is $(\eta_1, \hk)$-typical with density $d - d'$; so it suffices to understand how a fixed set $N \subset V(\cQ_q)$ of size at least $(d-d')^{\hk} |Z_q|/2$ intersects with $Z''_q$.
    There are two possible contributions, one from the vertices in $Z_q \setminus V(\cQ_q)$, and one from the vertices in $V(\cQ_q) \setminus V(\cQ'_q)$.
    The former contributes with at most $\eta_2 |Z_q| \leq (\eta_3/2)|Z''_q|$ vertices, by \ref{item:almostcyclepacking-out-1}.
    The latter contributes, in expectation, with $2c_2 |N|$ vertices.
    Standard concentration bounds show that an intersection of $(2c_2 \pm \eta_3) |N|$ can be guaranteed for all of the at most $n^{\hk}$ common neighbourhoods $N$ simultaneously.
\end{proofclaim}

So by Lemma~\ref{lem:connectfew} there is a collection~$\cC_1,\dots,\cC_r$ where each~$\cC_q = \{(C_{q,tt'},q,t,t')\}_{tt'\in M_q}$ is a vertex-disjoint family of connectors for $T_q$ such that for $\cR_q = \bigcup_{tt'\in M_q} C_{q,tt'}$,
\stepcounter{propcounter}
\begin{enumerate}[label = {{\rm (\Alph{propcounter}\arabic{enumi})}}]
    \item \label{item:connectingsmall-path-used} $(C_{q,tt'},q,t,t')$ is a connector for each $q \in [r]$ and $tt' \in M_q$,
    \item \label{item:connectingsmall-pack-used} $\cR = \bigcup_{q\in [r]} \cR_q$ packs, and
    \item  \label{item:connectingsmall-typical-used} $\Delta_{k-1}(\cR) \leq \eta_3 n$.
\end{enumerate}

Note that this gives, for each $q \in [r]$, a path with terminals $\{t_q, t'_q\}$ that almost spans~$Z_q$.
Let $\hat t_q = t_q$ and recall that $\hat t_q'$ is the left terminal of the first path under $\sigma_q$, so $\hat t_q \hat t'_q \in M_q$.
Denote by $\cS$ the union of the connectors $C_{q,\hat t_q \hat t'_q}$.
Let $P_q$ be the path from $t_q$ to $\hat t_q$, and let $P_q'$ be the path from $t_q'$ to $\hat t_q'$.
Let $Z_q' = Z_q \sm (P_q \cup P_q')$.
To finish, we have to verify properties~\ref{itm:almost-Hamilton-path-packing-out-1} to~\ref{itm:almost-Hamilton-path-packing-out-3}.

Property~\ref{itm:almost-Hamilton-path-packing-out-1} follows by definition of $\{\hat t_q, \hat t_q'\}$.
Property~\ref{itm:almost-Hamilton-path-packing-out-1.5} follows from assumption \ref{itm:almost-Hamilton-path-packing-in-tipswelldistributed} for $\hat t_q = t_q$ and from \cref{cla:check-connectfew-conditions}\ref{item:connectingsmall-check1.5} for $\hat t_q'$.

For property~\ref{itm:almost-Hamilton-path-packing-out-2}, note that clearly $V(P_q \cup P'_q) \sm V(T_q) \subset Z_q$.
Moreover, we have $|Z_q'' \sm Z_q'| \leq 2n/L \leq (\eta_2/2)|Z_q''|$, since $Z_q'' \sm Z_q'$ contains only connecting vertices, there are at most $n/L$ paths to be connected.
Recall that $\zeta'= 2\eta_2 \zeta$.
Together with \cref{cla:check-connectfew-conditions} \cref{item:connectingsmall-check0}, this gives $|Z_q'| = (2 c_2 \pm c_2) |Z_q|$.

To verify Property~\ref{itm:almost-Hamilton-path-packing-out-2.25}, recall that $\cQ'_q$ is obtained from $\cQ_q$ after two rounds of random deletions; $y_q$ denotes the number of leftover vertices after the first round of cycle deletions, and $x_q$ is the number of remaining cycles after the first round of deletion.
In the second round, we deleted additionally $z_q$ cycles.
So $|Z_q'| = y_q + Lz_q - (x_q - z_q)$, where $x_q-z_q$ accounts for connecting the cycles in $\cQ'_q$, and $Lz_q$ accounts for the deletions in the second round.
Since $L$ is divisible by $k$, then we have $|Z'_q| \equiv y_q - x_q + z_q \bmod k$, which shows (by the choice of $z_q$) that $|Z'_q| \equiv 2 \bmod k$.
Then $|Z'_q| + 2(k-1)$ is divisible by $k$, as required.

Properties~\ref{itm:almost-Hamilton-path-packing-out-2.5} and~\ref{itm:almost-Hamilton-path-packing-out-2.75} follow immediately from \cref{cla:check-connectfew-conditions}\ref{itm:almost-Hamilton-path-packing-claim-2.5} and~\ref{itm:almost-Hamilton-path-packing-claim-2.75}, respectively, as $Z_q' \subset Z_q''$.

Finally, for property~\ref{itm:almost-Hamilton-path-packing-out-3}, set $\hat H = H-\bigcup_{q \in [r]} P_q \cup P_q'$.
Note that $\hat H = (H-H') \cup (H' - \cQ') - (\cR - \cS)$.
We recall that by our choice of $H'$, $H-H'$ is $(\eta_1, {\hk})$-typical with respect to $\cN$.
Note that $\Delta_{k-1}(H' - \cQ) \leq \eta_2 n$ by \ref{item:almostcyclepacking-out-3} and $\Delta_{k-1}(\cQ - \cQ') \leq 5c_2 n$ by \cref{cla:check-connectfew-conditions}\ref{itm:almost-Hamilton-path-packing-claim-4}.
So $\Delta_{k-1}(H' - \cQ') \leq 6c_2 n$.
By the choice of $\cS$ and \ref{item:connectingsmall-check2}, we have that $\Delta_{k-1}(\cS) \leq \eta_2 n$.
Finally, $\Delta_{k-1}(\cR) \leq \eta_3 n$ by \ref{item:connectingsmall-typical}.
We conclude that for every $(k-1)$-set, its codegree in $H - H'$ and in $\hat H$ differs by at most $(\eta_3 +  \eta_2 + 6 c_2)n \leq 8 c_2 n$.
Hence \cref{lemma:typicalityafterremoval} implies that $\hat H$ is $(8c_2, \hk)$-typical with respect to $\cN$.
To get~\ref{itm:almost-Hamilton-path-packing-out-3}, it remains to prove that $\hat H$ is $(c_2, \hk)$-typical with respect to $\{Z'_q\}_{q \in [r]}$.

Note that, for $q \in [r]$, $(H-H')[Z_q']$ is $(c_2/2, {\hk})$-typical.
This follows from \cref{cla:check-connectfew-conditions}\ref{itm:H-H'-Z_q'} together with $\eta_3 \ll c_2$ and the fact that $|Z_q''|-|Z_q'|\leq 2n/L \leq \eta_2 n$.
Given this, we can again use that for each $(k-1)$-set its codegree in $H - H'$ and in $\hat H$ differs by at most $2 \eta_3 n$,
to deduce that $\hat H$ is $(c_2, \hk)$-typical with respect to $\{Z'_q\}_{q \in [r]}$.
This proves~\ref{itm:almost-Hamilton-path-packing-out-3}.
\end{proof}

It remains to show \cref{lem:almost-cycle-packing}.

\begin{proof}[Proof of \cref{lem:almost-cycle-packing}]
	We choose auxiliary constants $\eta_1, \eta_2, \eta_3, \xi$ such that 
    \[
    1/k,\,1/L,\, \rho,\,\zeta ,\, 1/h,\, c_2  \gg \xi  >  \eta \gg  \eta_3 \gg \eta_2  \gg \eta_1 \gg c_1 \,.
    \]
	For each~$q\in [r]$, let~$\cC_q$ be the set of~$L$-cycles completely contained in $Z_q$.
	Note that since $H[Z_q]$ is $(c_1, {\hk})$-typical with density $k \zeta \rho + 2 c_1$, the degrees of every vertex are between $(k \zeta \rho + c_1)\binom{|Z_1|}{k-1}$ and $(k \zeta \rho + 3c_1)\binom{|Z_1|}{k-1}$.
	We apply \Cref{theorem:fraccycle} to obtain a function~$\omega_q
	\colon \cC_q \to [0,1]$ such that 
	\begin{align}\label{eq:fractionaldec}
		\frac{e(Z_q)}{(k\zeta\rho + 3c_1)^L|Z_q|^L} 
		\leq \omega_q(C) \leq 
		3\frac{e(Z_q)}{(k\zeta \rho + c_1)^L|Z_q|^L}
		\quad\text{and}\quad
		\sum_{\substack{C\ni e \\ C\in \cC_q}} \omega_q(C) = 1 
	\end{align}
	for every~$C\in \cC_q$ and for every~$e\in H[Z_q]$.
	
	Now let~$J$ be an auxiliary~$2L$-graph defined by
	\begin{align*}
		V(J) 
		&= \{(v,q)\in V(H)\times [r] \colon v\in Z_q\} \cup E(H)\\
		E(J) 
		&=\{e_{C,q}\in V(H)^{2L}\colon C\in \cC_q \text{ and } e_{C,q} = \{(v,q)\colon v\in C\}\cup E(C)\}\,.
	\end{align*}
	
	We wish to select a sufficiently vertex-regular subgraph~${J'}\subseteq J$, with the goal of applying Theorem~\ref{thm:nibbleEGJ-new} to~${J'}$.
	We take~${J'}\subseteq J$ to be a randomly chosen subgraph, where every edge~$e_{C,q}$ is picked with probability~$p_{C,q}= \omega_q(C)$.
	We claim that, with non-zero probability, simultaneously the following two estimates hold:
	\begin{equation} \label{item:almost-cycle-1deg}
		\delta_1({J'}), \Delta_1({J'}) = \frac{\zeta^k \rho}{(k-1)!} \, n^{k-1} \pm \eta_3 n^{k-1}\,,
	\end{equation}
	and
	\begin{equation} \label{item:almost-cycle-2deg}
		\Delta_2(J') = \Theta(n^{k-2})\,.
	\end{equation}
    Moreover, let $q \in [r]$, let $S \subseteq Z_q$ be a subset of size at most $k-1$.
    Define $S_q = \{ (s, q) \colon s \in S \} \subseteq V(J)$, and let $D_q(S) \subseteq N_{J'}(S_q)$ be the set of edges $e_{C,q} \in E(J')$ that contain $S_q$.
    We also claim that with non-zero probability, for all such choices of $S$, we have
    \begin{equation} \label{item:almost-cycle-Sdeg}
    	|D_q(S)| \leq 2 n^{k - |S|}\,.
    \end{equation}
    We prove our claims in the next three steps. \medskip

    \noindent \emph{Step 1: Estimating vertex-degrees.}
    Recall that~$J$ has vertices of the form~$(v,q)$ and vertices in~$E(H)$. 
    To determine the vertex-degrees in ${J'}$ we need to check each of these vertex types separately.
    Let~$(v,q)\in V(J)$ and observe that
    \begin{align*}
    	\Exp(d_{J'}((v,q))) 
    	=&
    	\sum_{e_{q,C}\ni (v,q)} \omega_q(C)
    	=
    	\sum_{\substack{e\ni v \\ e \in H[Z_q]}} \sum_{\substack {C\ni e\\C\in \cC_q}}\frac{\omega_q(C)}{k}
    	= \frac{d_H(v, Z_q)}{k} \\
    	&= \frac{(k\zeta \rho + 2c_1 \pm c_1)}{k} \binom{|Z_q|}{k-1} 
    	= \frac{\zeta^k \rho n^{k-1}}{(k-1)!} \pm \eta_1 n^{k-1}\,.
    \end{align*}
    Similarly, for~$e\in V(J)$, we have 
    \begin{align*}
	\Exp(d_{J'}(e)) 
	=
	\sum_{e_{q,C}\ni e} \omega_q(C) = \sum_{\substack{q\in [r] \\ e \in H[Z_q]}} \sum_{\substack{C\ni e\\ C\in \cC_q}} \omega_q(C) 
	= 
	(\zeta^k\pm c_1) r
	=
	\frac{\zeta^k\rho n^{k-1}}{(k-1)!} \pm \eta_1n^{k-1}\,,
    \end{align*}
    where we used \ref{item:almostcyclepacking-in-2} in the third equality.
    Since $\eta_1 \ll \eta_3$, a concentration inequality together with an union bound over the at most $nr + |E(H)| = O(n^k)$ vertices of $J$ gives that \eqref{item:almost-cycle-1deg} fails with probability at most $1/4$. \medskip

    \noindent \emph{Step 2: Estimating pair-degrees.}
    We estimate the expected common degree of two vertices in $J'$.
    There are three cases to consider, depending if the vertices belong to $\{(v,q) \in V(H) \times [r] \colon v \in Z_q\}$ or to $E(H)$.

    We begin by considering the case of two vertices in $\{(v,q) \in V(H) \times [r] \colon v \in Z_q\}$.
    Note that for~$q\neq q'$ we have~$d_{J}((u,q),(v,q'))=0$.
    Let~$(u,q),(v,q)\in V(J)$, for $u \neq v$.
    We determine the expected value of~$d_{J'}((u,q),(v,q))$ by fixing edges~$e,f\in E(H)$ such that~$u\in e$ and~$v\in f$ and then counting over all cycles in~$\cC_q$ that contain both~$e$ and~$f$. 
    Each cycle in this way is counted~$k^2$ times, giving
    \begin{align*}
    	\Exp[d_{J'}((v,q),(u,q)]
    	= 
    	\sum_{\substack{e,f \in H[Z_q]\\ u\in e ,\, v\in e}} 
    	\sum_{\substack{C \ni e,f \\ C\in \cC_q}} \frac{\omega_q(C)}{k^2}\,.
    \end{align*}
    To estimate the last sum, we separate it into two sums.
    Consider first the case with $e \neq f$.
    In particular $e \cup f$ contains at least $k+1$ vertices, so the number of cycles in $\mathcal{C}_L(Z_q)$ containing $e \cup f$ is at most $|Z_q|^{L - |e \cup f|} = {O(|Z_q|^{L - k - 1})}$.
    Hence, we must have
    $$\sum_{\substack{e,f \in H[Z_q]\\ u\in e \,,\, v\in e, e \neq f}} 
    \sum_{\substack{C\ni e,f \\ \,C\in C_q(u,v)}} 
    \omega_q(C) \leq {O(|Z_q|^{L-k-1})} \cdot\frac{3 e(H[Z_q])}{(k\zeta\rho+c_1)^L|Z_q|^L}  = O\left( \frac{1}{n} \right).$$
    In contrast, for $e = f$, we obtain
    \begin{align*} 
    	\begin{split}
    		\sum_{\substack{e \in H[Z_q] \\ u,v\in e}}\sum_{\substack{C \ni  e \\ C\in \cC_L(Z_i)}} 
    		\!\!\!\omega_q(C) 
    		&=
    		d_{H}(\{u,v\}, Z_q) = \Theta(n^{k-2})\,.
    	\end{split}
    \end{align*}
    We thus get
    \begin{equation}
    	\Exp[d_{J'}((v,q), (u,q))] = \Theta(n^{k-2})\,.
    	\label{equation:almostcycledec-max2degree}
    \end{equation}

Now we consider the case where two vertices are in $E(H)$.
Let~$q \in [r]$ and~$e,f\subseteq Z_q$ be two distinct edges of $H$.
As before, the number of $L$-cycles in $Z_q$ containing both $e$ and $f$ is at most $|Z_q|^{L - |e \cup f|} = O(|Z_q|^{L - k - 1})$.
Using that $r = O(n^{k-1})$, we thus have
\begin{align*} 
		\mathds E(d_{J'}(e,f)) 
		&=
		\sum_{\substack{q \in [r] \\ e,f \in H[Z_q]}} \sum_{\substack{C\ni e,f \\ C\in \cC_q}} \omega_q(C) = O(r |Z_q|^{L - k -1}) \frac{3e(Z_q)}{(k\zeta\rho+c_1)^L|Z_q|^L} = O(n^{k-2}) \,.
\end{align*}
Finally, in the last case, we have one vertex of the form $(v,q)$ and the other is an edge $e \in E(H)$.
We have
\begin{align*}
	\mathds E(d_{J'}(e,(v,q))) 
	=\sum_{\substack{C\in \cC_q \\ C\ni v,\, C\ni e}} \omega_q(C)
	\leq \sum_{\substack{C\in \cC_{L}(Z_q) \\ e\in C}} \omega_q(C) = 1\,,
\end{align*}
where the inequality holds because the range of the sum increases and~$\omega_q$ is positive. 

Thus, the maximum expected value for the pair-degree is $\Theta(n^{k-2})$, attained by vertices of the form considered in~\eqref{equation:almostcycledec-max2degree}.
Applying concentration inequalities, we see that the bound~\eqref{item:almost-cycle-2deg} fails with probability at most $1/4$. \medskip

\noindent \emph{Step 3: Estimating set-degrees.}
Now we focus on obtaining \eqref{item:almost-cycle-Sdeg}.
Let $q \in [r]$ and $S \subseteq Z_q$ have size at most $k-1$.
We estimate the expectation of $|D_q(S)|$ by taking a sum over the edges $e \in H[Z_q]$ that contain $S$,
and then each cycle in $\cC_q$ that contains $e$.
This gives
\begin{align*}
	\Exp[D_q(S)]
	\leq 
	\sum_{\substack{S \subseteq e \in H[Z_q]}} 
	\sum_{\substack{C\ni e \\ C\in \cC_q}} \omega_q(C) = \deg_{H[Z_q]}(S) \leq n^{k-|S|}\,,
\end{align*}
and a concentration inequality together with an union bound over the at most $O(rn^{k-1})$ choices of $(q, S)$, yield that the bound holds simultaneously for all choices of $(q, S)$, with failure probability at most $1/4$. \medskip

\noindent \emph{Step 4: Using the nibble.}
Thus, we can assume that ${J'}$ is such that \eqref{item:almost-cycle-1deg}--\eqref{item:almost-cycle-Sdeg} hold.
Define sets
\begin{align*}
	U_q &=Z_q\times \{q\} 
	=
	\{(v,q) \in V(J) \colon v\in Z_q\}\,, \text{ for every $q \in [r]$,} 
    \\
	U_{S} &= \{e\in E(J) \colon S\subseteq e\}\,,
	\text{ for every $S \subseteq V(H), |S| = k-1$,}\\
	U_v &= \{(v,q) \colon v\in Z_q\}\,,\text{ for every $v \in V(H)$,}
\end{align*}
For every $2 \leq j \leq k-1$ and $S \subseteq V(H)$ with $|S| = j$, let $\omega_S\colon E(J') \rightarrow \{0,1\}$ be the weight function where, for $q \in [r]$, we have $\omega_S(e_{C,q}) = 1$ if and only if $e_{C,q} \in D_q(S)$.
Note that $\omega_S(E(J')) \leq \sum_{q \in [r]} |D_q(S)| \leq 2 n^{k - j} r$ by \eqref{item:almost-cycle-Sdeg}.

For $2 \leq j \leq k-1$ and disjoint sets $S_1, S_2$ with $|S_1|+|S_2| = j$,
we define $\Omega_{S_1, S_2}$ as the collection of disjoint pairs of edges $\{e_{C, q}, e_{\hat{C}, q}\}$ where $q  \in [r]$, and $e_{C,q} \in D_q(S_1)$ and $e_{\hat{C},q} \in D_q(S_2)$.
We have $|\Omega_{S_1, S_2}| \leq \sum_{q \in [r]} |D_q(S_1)| |D_q(S_2)| \leq 4 n^{2k - j} r$ by \eqref{item:almost-cycle-Sdeg}.

For every $j_1 \in [k-2]$ and $j_2$ such that $j_1 + j_2 \leq k-1$, and every disjoint pair of sets $S_1, S_2$ of sets $j_1, j_2$ respectively,
we define a weight function $\omega_{S_1, S_2}\colon E(J') \rightarrow \{0,1\}$.
We will have $\omega_{S_1, S_2}(e_{C, q}) = 1$ if and only if $q \in R(S_1)$ and $e_{C,q} \in D_q(S_2)$.
Note that $\omega_{S_1, S_2}(E(J')) \leq \sum_{q \in R(S_1)} |D_q(S_2)| \leq 2 n^{k - j_2} |R(S_1)| \leq 2 c_1 n^{2k - j_1 - j_2}$ by \eqref{item:almost-cycle-Sdeg} and our assumption on the sizes of $R(S_1)$.

Set $\delta = 1/(2(k-1))$, $\Delta = \Delta_1({J'})$, $t_1 = 2n^{2k}$, and $t_2 = n^{2k}$.
Note that $g({J'}) = \Delta_1({J'}) / \Delta_2({J'}) \geq \Omega(n) \geq \Delta_1({J'})^{\delta}$.
We apply Theorem~\ref{thm:nibbleEGJ-new} with
\begin{center}
    \begin{tabular}{ c  *{4}{|c} }
        object/parameter & ${J'}$  &   $\eta$ & $\omega_S,\, \omega_{S_1,S_2} $ & $\Omega_{S_1,S_2}$   \\
        \hline
        playing the rôle of & $H$   &   $\gamma$    &  $\omega_i$  & $\Omega_i$ 
    \end{tabular}
\end{center}
to find a matching $M \subseteq J'$ such that
\begin{equation}
\omega_S(M)  = (1 \pm \eta) \omega_S(E(J))/\Delta \leq 4 n^{k-j}r/\Delta\
\label{equ:nibble-omegaS}
\end{equation}
for all  $j$-sets $S \subset V(H)$ with $2\leq j \leq k-1$.
Moreover,
\begin{equation}
    \omega_{S_1,S_2}(M) = (1 \pm \eta) \omega_{S_1,S_2}(E(J))/\Delta \leq 4 c_1 n^{2k - j_1 - j_2} / \Delta,
    \label{equ:nibble-omegaS1S2}
\end{equation}
for disjoint $S_1,S_2$ of size $j_1,j_2$, respectively, with $j_1 + j_2 \leq k-1$.
\begin{equation}
    \Omega_{S_1,S_2}(M) = (1 \pm \eta) |\Omega_{S_1,S_2}|/\Delta^2 \leq 8 n^{2k-j} r / \Delta^2
    \label{equ:nibble-pairomegaS1S2}
\end{equation}
for $2 \leq j \leq k-1$ and disjoint sets $S_1, S_2$ with $|S_1|+|S_2| = j$.
Moreover, we have
\begin{align}
    |U_q \cap M| \geq & (1 - \eta)|U_q| \text{ for every $q \in [r]$}, \label{equ:nibble-Uq} \\
    |U_S \cap M| \geq & (1 - \eta)|U_S| \text{ for every $S \subseteq V(H), |S| = k-1$}, \label{equ:nibble-US} \\
    |U_v \cap M| \geq & (1 - \eta)|U_v| \text{ for every $v \in V(H)$}.\label{equ:nibble-Uv}  
\end{align}

By construction of $J$, the matching $M$ corresponds to a packing $\cQ$ of $L$-cycles in $H$, which itself is the edge-disjoint union of collections $\cQ_q$ of vertex-disjoint $L$-cycles contained in $Z_q$, one for each $q \in [r]$.
In particular, it satisfies \ref{item:almostcyclepacking-out-2}.
By \eqref{equ:nibble-Uq}, we obtain \ref{item:almostcyclepacking-out-1}.
By \eqref{equ:nibble-US}, we obtain \ref{item:almostcyclepacking-out-3}.
By \eqref{equ:nibble-Uv}, we obtain \ref{item:almostcyclepacking-out-4}.

For \ref{item:almostcyclepacking-out-5}, fix a $j$-set $S$ with $2 \leq j \leq k-1$.
We first count the number of indices $q \in [r]$ such that $S$ is covered by exactly one cycle.
By \eqref{equ:nibble-omegaS}, this number is at most $4 n^{k-j}r / \Delta \leq n^{k-j+1}/(2\beta)$, where we used $r \leq n^{k-1}$ and \eqref{item:almost-cycle-1deg}.
Now we count the number of indices $q \in [r]$ such that $S$ is covered by exactly two cycles.
Consider an arbitrary partition $S_1 \cup S_2$ of $S$ with $|S_1|=j_1$ and $|S_2|=j_2$.
By \eqref{equ:nibble-pairomegaS1S2}, the number of indices $q \in [r]$ such that $S_1, S_2$ are covered by two distinct cycles of $\cQ_q$ is at most
$8 n^{2k-j} r / \Delta^2 \leq n^{k-j+1}/(2^{k}\beta)$, where we used $\beta \ll 1/k, \rho, \zeta$.
By considering the at most $2^{k-1}$ partitions of $S$ into two non-empty sets, we get the desired bound. 

For \ref{item:almostcyclepacking-out-5.5}, consider any $2$-set $S \subseteq V(H)$.
The number of indices $q \in [r]$ such that $S$ is covered by exactly one cycle is at most $4 n^{k-2}r / \Delta \leq n^{k-2}/\beta$, by \eqref{equ:nibble-omegaS}.

Finally, for \ref{item:almostcyclepacking-out-6}, consider a $j_1$-set $S$ with $j \in  [k-2]$ and a $j_2$-set $S' \subset V(H) \sm S$ with $j_1 + j_2 \leq k-1$.
By assumption, $|R(S_1)| \leq c_1 n^{k-j_1}$.
Note also that $c_1 n^k/\Delta \leq \eta n$.
So by definition of $\omega_{S_1,S_2}$ and~\eqref{equ:nibble-omegaS1S2}, there are at most $4c_1n^{2k-j_1-j_2}/\Delta \leq \eta n^{k+1-j_1-j_2}$ indices $q \in R(S_1)$ such that $S_2$ is contained in a cycle of $\cQ_q$.
\end{proof}

\subsection{Spannificator} \label{section:spannificator-proof}

We prove \cref{lem:spannificator-partite} using a randomised version of the standard `absorption' approach of Rödl, Ruci\'nski and Szemer\'edi~\cite{RRS09a}.
A similar idea (but in a different context, and with a different implementation) was used by Joos, Kühn, and Schülke~\cite{JKS23}.

We begin with an auxiliary lemma which we will need in the proof.
A cycle in the context of \cref{lem:spannificator-partite} is called \emph{naturally ordered} if its cyclic order follows $P_1,P_2,\dots,P_k$.
The following lemma allows us to find an almost perfect cycle tiling in a typical, partite $k$-graph.
Its proof follows from the fact that `typical' hypergraphs satisfy some weak quasirandom conditions, see e.g.~\cite{ACH+17}.
We give a simple proof that works in our context based on standard techniques.

\begin{lemma} \label{lem:almost-factor-typicality}
	Let $k,h \ge 2$, and let $1/k,\,d,\, \eps,\,1/m \gg c \gg 1/n$.
    {Let $\cP = (P_1,\dots,P_k)$ be a partition with each part of size $n$ and $\bi = (1,\dots,1)$ be a $k$-tuple.
	Let $G$ be a $kn$-vertex $(\cP,\bi)$-partite $k$-graph of density $d_{\bi}(G) \geq d$ that $(c,h, \cP)$-typical with respect to $\{V(G)\}$.}
	Let $U_i\subseteq P_i$ with $|U_i|\ge\eps n$ for every $i\in[k]$.
	Then
	%			\[
	$e_G(U_1,\dots,U_k) \ge \frac d2 \prod_{i \in [k]}|U_i|$.
	%			\]
	Moreover, $G$ contains a tiling of naturally ordered cycles of order $km$ that covers all but $\eps k n$ vertices of $G$.
\end{lemma}

\begin{proof}
	Let $\mathcal S = \{ \{u_1,\dots,u_{k-1}\} \colon u_i \in U_i \}$.
	For $v\in P_k$, let $a_v$ be the number of $S\in\mathcal S$ such that $S\cup\{v\}\in G$. 
	Double-counting, together with typicality for a single set gives
	\[
	\sum_{v \in P_k } a_v
	=\sum_{S \in \mathcal S} |N(S)|
	=(1\pm c)dn |\mathcal S|\,.
	\]
	Separating the diagonal terms together with typicality for two sets gives
	\[
	\begin{aligned}
		\sum_{v \in P_k}a_v^2
		&=\sum_{S,T \in \mathcal S} |N(S) \cap N(T)|
		\le (1+2c)d^2n |\mathcal S|^2 + 2dn| \mathcal S|\,.
	\end{aligned}
	\]
	Consequently,
	\[
	\sum_{v\in P_k}(a_v-d| \mathcal S|)^2
	\le4cd^2n|\mathcal S|^2+2dn|\mathcal S|\,.
	\]
	By Cauchy--Schwarz,
	\[
	e_G(U_1,\dots,U_k) = \sum_{v\in U_k}a_v
	\ge d |\mathcal S| |U_k| - \sqrt{|U_k| \bigl(4cd^2n| \mathcal S |^2+2dn| \mathcal S| \bigr)}\ge \frac d2 \prod_{i \in [k]}|U_i|\,,
	\]
	where the last inequality follows from $\eps,d \gg c$ and $n$ sufficiently large.
	This shows the first part.
	
	For the second part, take a maximal collection of vertex-disjoint naturally ordered cycles of order $km$.
    We claim that all but $\eps kn$ vertices are covered by this collection.
	Indeed, suppose otherwise.
    Since each cycle is balanced, the leftover vertex sets $U_i \subset V_i$ for $i \in [k]$ must satisfy $|U_i|\geq \eps n$.
	By the first part, $G'=G[U_1 \cup \cdots \cup U_k]$ has density at least $d/2$.
	Thus a classic result of Erd\H{o}s~\cite{Erd64} yields a copy of $K^{(k)}_{m,\dots,m}$ in $G'$, from which we may extract a naturally ordered tight cycle of order $km$ in $G'$, a contradiction.
\end{proof} 

\begin{proof}[Proof of \cref{lem:spannificator-partite}]
	Choose auxiliary constants $\beta, \alpha, \eta, m, K_0, K_1$ such that
	\[
	1/k,\,d \gg 1/q \gg \beta \gg \alpha \gg \eta \gg 1/m \gg c,1/h \gg 1/K_0 \gg 1/K_1 \gg 1/K \gg 1/n\, .
	\]
    As mentioned before, we will follow a randomised version of the `absorption' method.
    The method traditionally consists on three main steps: to build a short absorbing path, to find an almost spanning path, and finish using the properties of the absorbing path to cover the leftover vertices.
    In our proof, we follow the same three steps but in each part we build a random version of the required object.
    By doing this, we obtain a probability distribution over the set of spanning paths.   

	\medskip
	
	\noindent\emph{Step 1: Building an absorbing path.}
    Given any $X \subset V(G)$ with one vertex in each part, an \emph{$X$-absorber} is a balanced path $P \subset G - X$ such that its starting tuple lies in $P_1,\dots,P_{k-1}$, and its ending $(k-1)$-tuple is in $P_2,\dots,P_k$; and the path is such that there exists a path $P'$ with the same terminals as $P$ and vertex set $V(P) \cup X$.
    Moreover, we will require that in the path $P'$ the vertices of $X$ appear at least $k$ vertices apart. 

    We begin by showing that every balanced $k$-set has many absorbers.
	More precisely, we claim that for every balanced $k$-set $X \subset V(G)$ there are at least $\beta n^{kq}$ $X$-absorbers, each with exactly $q$ vertices in every part.
	Indeed, by typicality, there are $\beta n^{kq}$ balanced sets $A_X \subset V(G )\sm X$ with $q$ vertices in each part such that all balanced edges of $G[A_X\cup X]$, except possibly $X$ itself, are present.
	One can easily find an $X$-absorber in this (almost) complete partite configuration.

    The next claim states that we can find a suitable probability distribution over families of vertex-disjoint absorbers.
	
	\begin{claim}\label{cla:absorption-set}
		There is a distribution ${\cD_A}$ that produces a family $A \subset G-V(t \cup t')$ consisting of {$\alpha n/(2kq)$} vertex-disjoint balanced absorbers of order $kq$
        such that, for every balanced $k$-set $X$, at least $\eta kn$ members of $A$ are $X$-absorbers.
        
		Moreover, for every edge $e \in G-V(t \cup t')$, the probability that $e$ is used in a path of $A$ is at most $K_0 / n^{k-1}$.
		Finally, for every $1 \le r \le k$ and every $r$-set $S \subset V(G) \sm (t \cup t')$,
		the probability that $S$ is covered by some path of $A$ is at most $K_0 / n^{r-1}$.
	\end{claim}

    The construction of such a family is somewhat standard (e.g.~\cite[Proposition 3.2]{Lan23}), so we only sketch the proof.
    The usual proof of the existence of one such family, given that there are at least $\beta n^{kq}$ $X$-absorbers for every $X$, is to select a random set of absorbers by including each $kq$-path with probability $\Theta(n^{-kq+1})$.
    In this way, the expected number of included paths is $\Theta(n)$.
    By choosing the constants carefully, one can show that with probability at least $1/2$, the following `good event' occurs: the family has size at most $\eta k n$ elements, at most $\eta k n$ pairs of elements that share vertices, and that for every $k$-set $X$ there are at least $2 \eta k n$ many $X$-absorbers in our family.
    In this case, deleting one element from each overlapping pair gives a family as desired.
    The observation now is that this process naturally gives the desired distribution as well, when conditioned on the good event.
    This is easily seen to satisfy the `moreover' properties as well.
    Since the good event occurs with probability $1/2$, conditioning on this event only affects the probabilities by a constant factor, which is okay.
    We omit further details.
  
	The next step is to find short paths connecting two disjoint $(k-1)$-sets of vertices.
    The proof of the next claim is an easy consequence of typicality.
	
	\begin{claim}\label{cla:connectedness-typicality}
		Let $ v_1,\dots, v_{k-1}$ and $u_1,\dots,u_{k-1}$ be disjoint with $v_i,u_i \in P_i$ for $i \in [k-1]$.
		Then there are at least $(d/2)^{k} n$ vertices $w \in P_k$ such that $v_1 \dots v_{k-1} w u_1 \dots u_{k-1}$ forms a path in $G$.
        \qed
	\end{claim} 
    
	We use this claim through the following construction.
	Suppose that two disjoint balanced paths have ending tuple $(v_2,\dots,v_k)$ with $v_i \in P_i$ for $2 \leq i \leq k$, and starting tuple $(u_1,\dots,u_{k-1})$ with $u_i\in P_i$ for $i\in [k-1]$.
	Choose successively $z_i \in P_i$ for each $i\in[k-1]$, each time uniformly among the unused neighbours of the preceding $k-1$ vertices, and then choose $z_k \in P_k$ uniformly among the unused vertices supplied by \cref{cla:connectedness-typicality} for the tuples $(z_1,\dots,z_{k-1})$ and $(u_1,\dots,u_{k-1})$.
	In the application below, the vertices of $A$, the prescribed endpoints, and the previously chosen connectors together forbid at most $\alpha n$ vertices in each part.
	Before these exclusions, typicality gives at least $dn/2$ choices for each of $z_1,\dots,z_{k-1}$, while \cref{cla:connectedness-typicality} gives at least $(d/2)^kn$ choices for $z_k$.
	Hence every choice is made from, at least, $((d/2)^k - \alpha)n \geq \beta n$ possibilities.
	The resulting sequence $v_2\dots v_k z_1\dots z_k u_1\dots u_{k-1}$ forms a path.
	We call $z_1,\dots,z_k$ a \emph{balanced connector}, and note that it contains exactly one new vertex from each part.

    To transform the path -family $A$ obtained from \Cref{cla:absorption-set} into an absorbing path, we do the following.
    First, assign a random ordering to the paths of $A$.
    Then apply the balanced connector construction repeatedly, each time choosing the new vertices uniformly from the available choices outside $V(A) \cup t \cup t'$ and the previously chosen connectors, we may connect (consecutive in the ordering) paths of $A$ from \cref{cla:absorption-set} in random order into a single balanced path $P_A$ of length at most $\alpha kn$.
	This gives a balanced path $P_A$, disjoint from $t \cup t'$, with at most $\alpha n$ vertices in each part, with starting tuple $\bar t$ in $P_1,\dots,P_{k-1}$ and ending tuple $\bar t'$ in $P_2,\dots,P_k$.
	Moreover, for every edge $e \in G-V(t \cup t')$, the probability that $e$ is used in $P_A$ is at most $K_1 / n^{k-1}$.
	Indeed, the only extra edges not already used by the absorbers are edges in the connector paths.
	If $e$ contains no vertex from either boundary tuple, then the probability that it is used by one of the $\alpha n$ balanced connectors is at most $(\beta n)^{-k} \leq K_1 / n^{k-1}$.
	Otherwise, since no connector edge meets both boundary tuples, there is $r \in [k-1]$ such that $e$ contains $r$ vertices with exactly one of them.
	The probability that these $r$ vertices appear in a relevant boundary tuple is at most $K_0 / n^{r-1}$ by \cref{cla:absorption-set}, and, conditionally on this, the remaining $k-r$ vertices are chosen with probability at most $(\beta n)^{-(k-r)})$.
	Overall, the probability of $e$ being covered by $P_A$ is at most $K_1 / n^{k-1}$, as required.
	
	\medskip
	
	\noindent \emph{Step 2: Almost spanning path.}
    Now we turn $P_A$ into an almost spanning path.
    The first task is to find a `reservoir', which is a small set of vertices to be used to find connections.
    
	Conditioning on $P_A$, choose a balanced $R\subset V(G)\sm(V(P_A)\cup t\cup t')$ with $\eta n/3$ vertices in each part uniformly at
	random.
	A standard Chernoff estimate and a union bound show that with probability at least $2/3$ the following holds for every $i\in[k]$, every $ \ell \in [k]$, and every collection of distinct crossing $(k-1)$-sets $S_1,\dots,S_\ell$ disjoint from~$P_i$:
	\[
	\left| R\cap P_i \cap \bigcap_{j \in [\ell]} G(S_j) \right| \ge (d/2)^\ell \eta n/3.
	\]
	Fix such an $R$.
	Since $ (d/2)^k\eta \gg 1/m $, after excluding any set $U\subset R$ with $|U\cap P_i|\le 2n/m$ for every $i\in[k]$, every common neighbourhood above still contains at least $(d/2)^k\eta n/6$ available vertices.
	This implies in particular that the balanced connector construction above can be carried out with all connector vertices in $R \sm U$, each chosen uniformly from at least $(d/2)^k\eta n/6$ available choices.

    With the reservoir $R$ already chosen, we cover most of the remaining vertices with short cycles.
	\begin{claim} \label{claim:spannificator-F}
		Conditioning on the choices of $P_A$ and $R$,
        there is a distribution ${\cD_F}$ that produces {a} tiling $F \subset G$, disjoint from $P_A$ and $R$, of naturally ordered cycles of order $km$ and that leaves at most $(\eta/2)n$ vertices in each part uncovered.
		Moreover, for every edge $e \in G$, the probability that $e$ is used in $F$ is at most $K_1 / n^{k-1}$.
	\end{claim} 
	\begin{proofclaim}
		Choose $\eps,\delta,\rho,M$ with $\eta\gg \eps ,\delta, 1/m \gg \rho \gg 1/M \gg c,1/h$.
        An application of
		\cref{lem:almost-factor-typicality} implies that every $U_i\subset P_i$ with $|U_i|\ge\rho n$ satisfies $e_G(U_1,\dots,U_k)\ge(d/2)\prod_i|U_i|$.
		By a standard concentration analysis, a random balanced $kM$-set $B \subset V(G) \setminus (V(P_A) \cup t \cup t' \cup R)$ has, with probability at least $1-\delta$, the property that $G[B]$ is still $(2c,h)$-typical.
		Call such a set $B$ \emph{good}.
		By \cref{lem:almost-factor-typicality}, a good set has a tiling by naturally ordered cycles of order $km$ covering all but $\eps M$ vertices in each part.
		Put $n_i = |P_i \setminus (V(P_A) \cup t \cup t' \cup R)|$, and let $b=\lfloor\min_i n_i/M\rfloor$.
        Form $b$ disjoint balanced random sets of size $M$ per part.
		By the above discussion, the expected number of non-good blocks is at most $\delta b$; so we may condition on having at most $2\delta b$ bad blocks, which by Markov's inequality occurs with probability at least $1/2$.
        After finding cycle-tilings in the good blocks, the number of vertices left uncovered in each part is at most
		$2M+(2\delta+\eps )bM\le(\eta/2)n$.
		For a fixed edge $e \in E(G)$, the conditional probability that all its vertices lie in one selected block is at most $2b\prod_{i=1}^k(M/n_i)=2bM^k/\prod_i n_i \le K_1/n^{k-1}$.
		Hence the same upper bound holds for the probability that $e$ is used in $F$.
	\end{proofclaim}
	
	Now, we extend the prescribed endpoint tuples $t$ and $t'$ using the reservoir property above.
	Choose a path $P_t$ of order $2k$ which starts with $t$, otherwise uses vertices of $R$, and ends with a fresh tuple $\tilde t$ in parts $P_2,\dots,P_k$, disjoint from $t\cup t'$.
	Similarly, choose a path $P_{t'}$ of order $2k$ which starts with a fresh tuple $\tilde t'$ in parts $P_1,\dots,P_{k-1}$, otherwise uses vertices of $R$, and ends with $t'$.
	In these two endpoint extensions, all new vertices are chosen one by one, uniformly from the available $(d/2)^{k} \eta n/6$ choices.
	
	Next, orient each cycle of $F$ according to the natural ordering and cut it uniformly at random at one of the $m$ positions for which the resulting path starts in $P_1,\dots,P_{k-1}$ and hence ends in $P_2,\dots,P_k$.
	Note that for every $r \in [k]$ and every $r$-set $S \subset V(G')$, the probability that $S$ forms the first or last $r$ vertices of a path in $F$ is at most $K_1 / n^{r-1}$.
	We now place $P_t$ first and $P_{t'}$ last, put the paths from $F$ and the path $P_A$ between them in random order, and join each consecutive pair using a balanced connector whose new vertices lie in $R$.
    As before, each new reservoir vertex is chosen uniformly from the available choices.
	If $s$ is the number of cycles in $F$, then $s\le n/m$.
	The $s+1$ balanced connectors, together with the two endpoint extensions, use at most $s+4\le n/m+5\le 2n/m$ vertices of $R$ in any part.
	Thus the lower bounds on the size of remaining vertices in the reservoir remain valid throughout the construction.
	The resulting path $P$ is a random $(t,t')$-path containing $P_A$.
	Moreover, $V(P)$ is balanced because every piece and every connector is balanced.
		
	\medskip
	
	\noindent\emph{Step 3: Absorption.}
	Denote the leftover by $L=V(G)\sm V(P)$.
	Then $L$ is balanced and has at most $(\eta/2)n + (\eta/3)n \leq \eta n$ vertices in each part.
	We partition $L$ arbitrarily into balanced blocks of $k$ vertices each.
	Then assign each block $X$, one at a time, uniformly at random, to an unused member of $A$ that is an $X$-absorber.
	There are at most $\eta n$ blocks, whereas every block has at least $\eta kn$ suitable absorbers.
	Hence, whenever a block $X$ is assigned, there are always at least $\eta n$ choices for an $X$-absorber available.
	Replacing each assigned absorber inside $P_A$ by its $X$-absorbing version yields a Hamilton $(t,t')$-path in $G$.
    This finishes the randomised construction of the Hamilton $(t, t')$-path in $G$. \medskip

	It remains to check the probabilities for containing an edge, that is, to show \ref{item:spannificator-out-1} and~\ref{item:spannificator-out-2}.
    We begin with~\ref{item:spannificator-out-1}.
	Fix an edge $e \in G$ with $e \cap (t \cup t')=\es$.
	By the construction of $P_A$ and \Cref{claim:spannificator-F}, the probability that $e$ is already used in $P_A \cup F$ is at most $2K_1/n^{k-1}$.
	The extensions $P_t, P_{t'}$ have bounded length and use only new vertices chosen from at least $(d/2)^k \eta n / 6$ available choices in each step. Since $e\cap(t\cup t')=\es$ and $d, \eta \gg 1/K_1$, their contribution is at most $K_1 / n^k$.
	We next consider the connector edges added when joining the paths and cycles using the reservoir.
	If $e$ contains no vertex from a boundary tuple of one of the pieces being connected, then, for any fixed connector, all vertices of $e$ must be the $k$ newly chosen connector vertices, which has probability $((d/2)^k \eta n / 6)^{-k}$.
	There are only $O(n/m)$ such connectors, and since $d, \eta, 1/m \gg 1/K_1$, the contribution in this case is at most $K_1 / n^{k-1}$.
	Otherwise, we consider the case where $e$ contains $1\le r\le k-1$ vertices from one a boundary tuple of one of the pieces being connected.
    Since a balanced connector has $k$ internal vertices, no connector edge meets both boundary tuples.
    Also, any subset of a boundary tuple is contained in an edge of the corresponding path or cycle.
    Then the probability that these $r$ vertices appear in a relevant boundary tuple belonging to $P_A$ or to a path cut from $F$ is at most
	$n^{k-r} \cdot K_1 n^{-(k-1)} = K_1n^{-(r-1)}$; here the $n^{k-r}$ counts the number of possible extensions to an edge, and $K_1 n^{-(k-1)}$ is the relevant probability of $P_A$ or $F$ covering each fixed edge.
    In the case where the endpoint is in $\tilde t$ and $\tilde t'$, a similar argument gives the same bound.
	The remaining $k-r$ vertices of $e$ must then be chosen among the internal vertices of the bounded connector, which has probability $((d/2)^k \eta n / 6)^{-(k-r)}$.
    Since $d, \eta \gg 1/K_1$; all reservoir connectors together contribute at most $2 K_1 n^{-(k-1)}$.
	
	Finally, consider the replacement of $P_A$ during absorption.
	Consider an edge introduced when an absorber $A_0$ is replaced by its absorbing version for a block $X$, and let $r=|e\cap X|$.
	By our construction, no edge of the absorbing version contains two vertices of $X$, and hence $r\in\{0,1\}$.
    If $r=0$, then $e$ has to be contained in one of the absorbers of $A$, which has probability $K_0 n^{-(k-1)}$ by the final assertion of \cref{cla:absorption-set} with $r=k$.
    Now suppose that $r=1$.
	For each $x\in e$, consider the event that $e\cap X=\{x\}$.
	The final assertion of \cref{cla:absorption-set}, applied to $e\sm\{x\}$, shows that the probability that the other $k-1$ vertices of $e$ lie in one member $A_0$ of $A$ is $K_0 n^{-(k-2)}$.
	Since $A$ is a tiling, this member is unique if it exists.
	Conditionally on all previous choices, the random assignment of the block $X$ selects it with probability $(\eta n)^{-1}$, because in the absorption stage there are always at least $\eta n$ available absorbers and we choose uniformly at random.
	Summing over the at most $k$ choices for $x$, and using $1/k, \eta, 1/K_0 \gg 1/K_1$ this case occurs with probability $K_1 n^{-(k-1)}$.
	
	Summing all the cases above and using $1/K_0, 1/K_1 \gg 1/K$, the probability that $e$ is used in the final path is at most $K/n^{k-1}$.
	This proves \ref{item:spannificator-out-1}.
	
	It remains to prove \ref{item:spannificator-out-2}.
	Fix an edge $e \in G$ with $x = |e \cap (t\cup t')|\ge 1$.
	All vertices of $P_A$, $F$, the reservoir connectors, and the final absorbing replacement are disjoint from $t\cup t'$.
	Hence $e$ can only be used in one of the two short endpoint extensions $P_t$ and $P_{t'}$.
	Each of these extensions have length $k+1$, and every vertex outside $t\cup t'$ which appears in it is chosen sequentially from at least $(d/2)^k \eta n / 6$ available choices.
    Since $|e \setminus (t\cup t')| = k - x$, the probability of $e \setminus (t\cup t')$ being used in the final path is at most $K/n^{k-x}$.
	This proves \ref{item:spannificator-out-2}.
\end{proof}

\subsection*{Acknowledgments}

R. Lang was supported by the Ramón y Cajal programme (RYC2022-038372-I) and by grant PID2023-147202NB-I00 funded
by MICIU/AEI/10.13039/501100011033.

N. Sanhueza-Matamala was supported by ANID-FONDECYT Iniciaci\'{o}n Nº11220269 grant and ANID-FONDECYT Regular Nº1251121 grant.

\bibliographystyle{plain}
\bibliography{bibliography.bib}

\end{document}